\documentclass[10pt,a4paper]{article}
\usepackage[utf8]{inputenc}
\usepackage{amsmath}
\usepackage{amsfonts}
\usepackage{amssymb}
\usepackage{amsthm}
\usepackage{color}
\usepackage{enumerate}
\usepackage{marvosym}
\usepackage{hyperref}
\usepackage{comment}
\usepackage{multicol}
\usepackage{slashed}
\usepackage{bbm}
\usepackage{mathtools}
\usepackage{shuffle}

\usepackage[a4paper, margin=4cm]{geometry}
 \newtheorem{thm}{Theorem}[section]

 \newtheorem*{thm*}{Theorem}
 \newtheorem{cor}[thm]{Corollary}
 \newtheorem{lem}[thm]{Lemma}
 \newtheorem{prop}[thm]{Proposition}
 \theoremstyle{definition}
 \newtheorem{defn}[thm]{Definition}
  \newtheorem{hyp}[thm]{Hypothesis}
 \newtheorem{nota}[thm]{Notation}
 
 \theoremstyle{remark}
 \newtheorem{rem}[thm]{Remark}

 \newtheorem{ex}[thm]{Example}
 
 \numberwithin{equation}{section}
 
\newcommand{\vertiii}[1]{{\left\vert\kern-0.25ex\left\vert\kern-0.25ex\left\vert #1
  \right\vert\kern-0.25ex\right\vert\kern-0.25ex\right\vert}}

\newcommand{\p}{\partial}

\newcommand{\Tr}{\operatorname{Tr}}
\newcommand{\tr}{\operatorname{tr}}
\newcommand{\dom}{\operatorname{dom}}

\newcommand{\re}{\operatorname{Re}}
\newcommand{\ind}{\operatorname{ind}}

\newcommand{\slim}{\operatorname{s-lim}}
\newcommand{\Id}{\operatorname{d}}

\newcommand{\IN}{\mathbb{N}}
\newcommand{\IR}{\mathbb{R}}
\newcommand{\IC}{\mathbb{C}}

\newcommand{\one}{\mathbbm{1}}
\newcommand{\h}{\mathcal{H}}

\newcommand{\dbrac}[1]{\left\langle\left\langle#1\right\rangle\right\rangle}

\newcommand{\norm}[1]{\left\lVert#1\right\rVert}

\newcommand{\VERT}[1]{{\left\vert\kern-0.25ex\left\vert\kern-0.25ex\left\vert #1 
    \right\vert\kern-0.25ex\right\vert\kern-0.25ex\right\vert}}

\title{Trace, Witten Index, and Generalized Spectral Flow for Robbin--Salamon-type Operators with Unbounded Perturbations}
\author{Oliver F\"urst\footnote{\textsc{O. F\"urst, Mathematisches Institut, Rheinische Friedrich-Wilhelms-Universit\"at Bonn, Endenicher Allee 60, 53115 Bonn}, \url{ofuerst@math.uni-bonn.de}}, Jilly Kevo\footnote{\textsc{J. Kevo, Institute for Applied Mathematics, Rheinische Friedrich-Wilhelms-Universit\"at Bonn, Endenicher Allee 60, 53115 Bonn}, \url{jkevo@uni-bonn.de}}}
\date{\today}

\begin{document}
	\maketitle
	
	\begin{abstract}
		We consider Robbin--Salamon-type operators on $L^2(\IR,H)$
        of the form
        $ D=\p_{x}+A(x)$, where the perturbation $A(x)$ is the multiplication operator of a function of self-adjoint 
     (and possibly unbounded) operators in a separable Hilbert space $H$. In particular, perturbations which are not relatively compact are permitted in the setting of this paper.
     We derive a formula for the super trace $e^{-tD^{\ast}D}-e^{-tDD^{\ast}}$ which holds for all $t>0$. \\
     The framework of the 
     "Index = Spectral Flow" result 
     in the context of the 
     Atiyah-Patodi-Singer Theorem
     is then extended beyond the Fredholm case, with other examples including fractional Schr\"odinger operators, Maxwell's Equations on $\mathbb{R}^3$,
      families of Dirac operators under general metric variations and unitarily equivalent families of Dirac operators.

	\end{abstract}

\tableofcontents

\section{Introduction}

The goal of this paper is to study the trace
\begin{align}\label{eq:intro:1}
    \Tr_{L^2(\IR,H)}\left(e^{-tD^{\ast}D}-e^{-tDD^{\ast}}\right),~t>0.
\end{align}
Throughout the paper $H$ is a separable complex Hilbert space and $A_{-}$ is a (unbounded) self-adjoint operator in $H$, and $D$ is the operator acting in $L^2(\IR,H)$ given by
\begin{align}\label{eq:intro:2}
    D=\p+A,
\end{align}
where $\p f(x):=f'(x)$ is the derivative on first order $L^2$-Sobolev functions $f\in W^{1,2}(\IR,H)=H^{1}(\IR,H)$, and $A$ is the multiplication operator
\begin{align}
    (Af)(x):=A(x)f(x),~f\in L^2(\IR,\h),
\end{align}
where $A(x)$, as a function of $x\in\IR$, takes values in the (unbounded) operators of $H$ with $\dom A(x)=\h$, $x\in\IR$, and $\h:=\dom A_{-}$ is to be understood as a Hilbert space equipped with the graph norm of $A_{-}$.

The main motivation of this paper is to extend the known results, which we shall discuss below, for the operator $D$ and the trace \eqref{eq:intro:1} to the novel case where $A(x)-A_{-}$ can be an unbounded family of operators, which are not necessarily relatively compact with respect to $A_{-}$.

The guiding example one should have in mind (and which we shall discuss in the examples section \ref{examples}), is a family of geometric differential operators (for example, Laplace-Beltrami, Laplace-Bochner, Dirac-operators etc.) in Riemannian geometry, obtained from a change of the metric if the underlying manifold is non-compact. If $T_{s}$ is a geometric differential operator associated with a (bundle) metric $g_{s}$ after unitary conjugation to the fixed $L^2$-space associated with $g_{0}$, then even conformal changes of the metric $g_{0}$ to $g_{s}$ will in general lead to $T_{s}-T_{0}$ having the same order as $T_{0}$ and thus being unbounded, while $(T_{s}-T_{0})(|T_{0}|+1)^{-1}$ will fail to be trace class operator in general for dimensional reasons; see Examples \ref{ex:conformaledirac} and \ref{ex:deformeddirac}.

The assumptions on the operator-valued function $A$ are collected in Hypothesis \ref{hyp:mainhyp}. Their first central ingredient is the trace-class condition
\begin{equation}\label{eq:intro:3}
    \begin{aligned}
    &\int_{\IR}\norm{\overline{\langle A_{-}\rangle^{-\frac{1}{2}}A'(x)\langle A_{-}\rangle^{\frac{1}{2}-\alpha}}}_{S^{1}(H)}\Id x<\infty,~\alpha>1,\\
    &\int_{\IR}\norm{A'(x)\langle A_{-}\rangle^{-1}}_{S^{1}(H)}\Id x<\infty,~\alpha\leq 1,\\
    &\langle A_{-}\rangle:=(A_{-}^2+1)^{\frac{1}{2}},
\end{aligned}
\end{equation}
where $S^1(X)$ denotes the trace-class of a separable Hilbert space $X$, and increasing the parameter $\alpha$ weakens the trace-class requirement on $A'$. In case $\alpha\leq 1$, this is precisely the framework of \cite{GLMST}, while in case $\alpha>1$ the trace-class condition corresponds roughly\footnote{"Roughly" here means that we allow in this paper a factor $\langle A_{-}\rangle^{-\frac{1}{2}}$ to be shifted to the other side of $A'$, which is strictly speaking a weaker requirement; however this is just a minor relaxation of the conditions in \cite{CLPS}.} to the setting in \cite{CLPS} with $\alpha=p+1$.

For $\alpha>1$ the weaker trace-class assumption alone is no longer sufficient for stability of domains and resolvent estimates in operator norm needed in the proof of the trace formula shown in case $\alpha\leq 1$ in \cite{GLMST}. In \cite{CLPS} the main hypothesis includes that the perturbation family $A-A_{-}$ is a family of bounded operators, which would be automatic for $\alpha\leq 1$. In this regard, we deviate crucially from the setting of \cite{CLPS}, because we admit operator functions for which $A-A_{-}$ can be a family of unbounded operators. 

We highlight that the possible unboundedness of the perturbation $A(x)-A_{-}$ even allows us to consider such $A(x)-A_{-}$ which is are necessarily relatively compact with respect to $A_{-}$. 
It will turn out that, reminiscent of the incremental Fredholm pair definition of spectral flow by John Phillips \cite{Phillips_1996}, the trace \eqref{eq:intro:1} will no longer depend only on the "endpoints" $A_{\pm}=\lim_{x\to\pm\infty}A(x)$.

Thus, let us briefly discuss what other conditions we impose on the operator function $A$ in addition to \ref{eq:intro:3} in the case of $\alpha>1$, which are the content of Hypothesis \ref{hyp:mainhyp} 2.(a)-(c)).
\begin{itemize}
    \item For $s\in[0,\alpha-1]$ the operator function $A$ is absolutely continuous with weak derivative $A'$, with respect to the operator norm of $B(\h^{s+1},\h^{s})$, where $\h^{s}:=\dom \langle A_{-}\rangle^{s}$ equipped with its graph norm is the Hilbert scale generated by $A_{-}$. Also the endpoints $A_{\pm}$ exist as $B(\h^{s+1},\h^{s})$-limits of $A(x)$ as $x\to\pm\infty$.
    \item We assume that $\dom\langle A(x)\rangle^{\alpha}=\h^{\alpha}$ and that the graph norms are $x$-uniformly equivalent to the $\h^{\alpha}$-norm.
    \item For $s\in[0,\alpha-1]$ the weak derivative $A'$ satisfies $A'\in L^2_{\mathrm{loc}}
        \left(\IR,B(\h^{s+1},\h^s)\right)$ with
    \begin{equation}\label{eq:intro:5}
    \begin{aligned}
        &\lim_{z\to\infty}\sigma_{s,0}(A',z)=0,~s\in\IN_{0},\\
         \exists\epsilon>0:&\lim_{z\to\infty}\sigma_{s,\epsilon_s}(A',z)=0,~s\notin\IN_{0},
    \end{aligned}
    \end{equation}
    where $\sigma_{s,\epsilon}$ is defined in Definition \ref{def:sigmaepsilon}.    
\end{itemize}
Although the last condition \ref{eq:intro:5} is technical, it is in some sense the mildest requirement. For example \ref{eq:intro:5} is automatically satisfied if $A'\in L^{\infty}(\IR,B(\h^{s+1},\h^s))$ for $s\in[0,\alpha-1]$.
Let us outline a few consequences of these assumptions.

First, there exist limiting endpoints at $\pm\infty$ of $A$, i.e. in the norm of $B(\h,H)$ we have limits
\begin{align}
    A_{\pm}=\lim_{x\to\pm\infty}A(x),
\end{align}
and the limiting operator $A_{+}$ will be self-adjoint on $\h$. The operator $D$ is closed with adjoint 
\begin{align}
    D^{\ast}f=-\p+A,~\dom D^{\ast}=\dom D=H^1(\IR,H)\cap L^2(\IR,\h).
\end{align}
Moreover, the assumptions guaranty that the trace \eqref{eq:intro:1} is well-defined and allow us to show the following trace-formula, which is the central result of this paper:
\begin{thm}[Theorem \ref{thm:finaltheorem}]
    Assume that $A$ satisfies Hypothesis \ref{hyp:mainhyp} with $\alpha>1$. Then there exists $N\in\IN$ and monotonously increasing $b_{j}\in\IR\cup\{\pm\infty\}$ with $b_{0}=-\infty$ and $b_{N}=+\infty$ such that for $t>0$,
        \begin{align}\label{eq:intro:7}
            \Tr_{L^2(\IR,H)}\left(e^{-tD^{\ast}D}-e^{-tDD^{\ast}}\right)=\frac{t^{\frac{1}{2}}}{\pi^{\frac{1}{2}}}\sum_{j=1}^{N}\tr_{H}\int_{0}^{1}e^{-\frac{t}{2}\widetilde{A}_{j}(u)^2}Q_{j}e^{-\frac{t}{2}\widetilde{A}_{j}(u)^2}\Id u,
        \end{align}
        where the integral on the right hand side is a $S^1(H)$-Bochner integral with increments
        \begin{align}
            Q_{j}=A(b_{j})-A(b_{j-1}),
        \end{align}
        and the affine self-adjoint operator valued function is given by
        \begin{align}
            \widetilde{A}_{j}(u)=A(b_{j-1})+uQ_{j},~u\in[0,1].
        \end{align}
\end{thm}

In comparison, if Hypothesis \ref{hyp:mainhyp} holds with $\alpha\leq 1$, we paraphrase the main trace formula of \cite{GLMST} in the notation of this paper:
\begin{thm}[Theorem 2.2 \cite{GLMST}]
    Assume that $A$ satisfies Hypothesis \ref{hyp:mainhyp} with $\alpha\leq 1$. Then for $z\in \IC\backslash[0,\infty)$
    \begin{equation}
         \begin{aligned}
        &\Delta_{z}:=(D^{\ast}D-z)^{-1}-(DD^{\ast}-z)^{-1}\in S^1(L^2(\IR,H)),\\
        &g_{z}(A_{+})-g_{z}(A_{-})\in S^1(H),~g_{z}(x):=x(x^2-z)^{-\frac{1}{2}},~x\in\IR,
    \end{aligned}
    \end{equation}
   and
        \begin{align}\label{eq:intro:4}
            \Tr_{L^2(\IR,H)}\Delta_{z}=-\frac{1}{2z}\tr_{H}\left(g_{z}(A_{+})-g_{z}(A_{-})\right).
        \end{align}
\end{thm}

At first glance these formulas look distinct, however the resolvent difference $\Delta_{z}$ being trace-class implies that the semi group difference in \eqref{eq:intro:1} is trace-class by holomorphic functional calculus. 
By turning to the trace formula \eqref{eq:intro:4} and rewriting the right hand side using the affine operator function $\widetilde{A}(u)=A_{-}+u(A_{+}-A_{-})$ and the fundamental theorem of calculus under the trace, followed by an application of  holomorphic functional calculus, we obtain the (to \eqref{eq:intro:4} equivalent) trace formula
\begin{equation}\label{eq:intro:6}
    \begin{split}
       &\Tr_{L^2(\IR,H)}\left(e^{-tD^{\ast}D}-e^{-tDD^{\ast}}\right)\\
       =&\frac{t^{\frac{1}{2}}}{\pi^{\frac{1}{2}}}\tr_{H}\int_{0}^{1}e^{-\frac{t}{2}\widetilde{A}(u)^2}(A_{+}-A_{-})e^{-\frac{t}{2}\widetilde{A}(u)^2}\Id u. 
    \end{split}
\end{equation}

In \cite{CLPS} it is shown that \ref{eq:intro:6} holds not only under the assumption \eqref{eq:intro:3} in case of $\alpha\leq 1$, but for $A-A_{-}$ being a bounded operator function which is a $p$-relative trace class perturbation for some $p\geq 1$ (\cite{CLPS}[Definition 2.1]), which in our notation corresponds to $\alpha=p+1$. 
In any case, we emphasize that in either \cite{GLMST} or the generalized version in \cite{CLPS}, we only have dependence of the trace on the endpoints $A_{\pm}$ due to the fact that the conditions imposed on $A$ imply that $A$ is a family of relative compact perturbations of $A_{-}$. This property is crucially suspended in the case $\alpha>1$ in the setting of this paper. As a consequence, we may not simply use the proof idea developed in \cite{GLMST} and generalized in \cite{CLPS}. There, the authors reduce the problem through a trace norm convergence theorem to the case where the family $A$ is approximated by $A_{n}=A_{-}+P_{n}(A-A_{-})P_{n}$, with $P_{n}=\one_{[-n,n]}(A_{-})$ the spectral truncations of $A_{-}$, to the setting of Pushnitski \cite{Push}, whose trace formula then extends to the limit $n\to\infty$.

In this paper we have developed a new proof of the principal trace formula \eqref{eq:intro:7}, which is independent of Pushnitski's proof, inspired by the heat operator based approach developed for the multidimensional analogue, the Callias operator, by the first author in the Euclidean case in \cite{Furst1} and adapted by the second author in the hyperbolic case in \cite{Kevo2026}.

The proof of the principal trace formula \eqref{eq:intro:7} is then followed up by an adapted version of a generalized spectral flow akin to the definition in \cite{CarLev1}[Definition 5.3.1]. With this notion of generalized spectral flow we can easily deduce the "Index=Spectral Flow"-Theorem in terms of the Witten index (cf.  Definition \ref{def:wittenindex}) from the principal trace formula \eqref{eq:intro:7}.

\begin{thm}[Corollary \ref{cor:indexspecflow}]
    Let $A_{-}$ be a self-adjoint operator in a complex separable Hilbert space $H$, let $\alpha>1$ and let $A\in\Gamma_{\alpha}(A_{-})$. Assume that $\operatorname{sf}(A)$ as defined in Definition \ref{defn:specflow} exists. Then $D=\p+A$ admits the Witten index
    \begin{align}
        \ind_{W} D=\operatorname{sf}(A).
    \end{align}
\end{thm}
Here the space of amenable paths from $A_{-}$, $\Gamma_{\alpha}(A_{-})$ is also defined in Defintion \ref{defn:specflow}. It is simply the space of operator functions $A$ which satisfy Hypothesis \ref{hyp:mainhyp} with $\alpha>1$ and model operator $A_{-}$. We also show that our version of generalized spectral flow still retains some version of the (axiomatic) properties of (Fredholm) spectral flow, namely the concatenation, homotopy and normalization property (cf. \cite{lesch2005}), where especially the homotopy property has to be heavily weakened. 

We then conclude the paper in Section \ref{examples} with some examples showcasing the amenability of the conditions imposed in Hypothesis \ref{hyp:mainhyp} for some well-known types of self-adjoint operator families.

Before we end the introduction, let us briefly present the wider historical context of the problem, especially in its non-Fredholm incarnations.\\

Operators of the type \eqref{eq:intro:2} appear prominently in the seminal series of papers \cite{APS1,APS2,APS3} by M. Atiyah, V. Patodi and I. Singer in their study of the index of Dirac operators on compact manifolds with boundary. Near the boundary the Dirac operator is, up to a bundle isomorphism, of the form \eqref{eq:intro:2}, where the function $A$ is itself a family Dirac operators on the boundary. Because the operators $A(x)$ are elliptic on the compact boundary, their spectrum is necessarily discrete.
In this setting, the operator $D$ is Fredholm, and its index can be calculated via the trace \eqref{eq:intro:1}, which, due to the discreteness of the spectrum of $D$, is constant in $t$. In particular, in \cite{APS3}, the authors show that in this case, the index of $D$ equals the spectral flow of the operator function $A$, which at this historical stage was defined as the quantity counting the signed crossing number of eigenvalues of $A$ passing through $0$. A generalization of this result in the case of abstract families of operators with discrete spectra is presented in \cite{RobSal}.

The first explicit trace formula, which is the equivalent version of \eqref{eq:intro:4} for resolvents instead of semi-groups, has been found in the finite-dimensional case $\dim H<\infty$ by Callias \cite{Cal}[equation (3.14)]. Pushnitski then showed  in \cite{Push}  the same resolvent trace formula as Callias, but  under conditions which correspond  to the case $\alpha=0$ in this paper. 
In particular, he was the first to overcome the restriction of discrete spectra of the operators $A(x)$. This result was then generalized by Gesztesy--Latushkin--Makarov--Sukochev--Tomilov in \cite{GLMST} to  hold in the case where $\alpha=1$, and later by Carey--Levitina--Potapov--Sukochev \cite{CLPS} for $p$-relative trace class perturbations for some $p\geq 1$, as we have presented above.

In all settings \cite{Push},\cite{GLMST},\cite{CLPS} it is possible that $D$ is not Fredholm anymore, and the authors show that one may find a regularization of the "index=spectral flow"-theorem, where the index is replaced by the Witten index (in this case the limit of \eqref{eq:intro:1} as $t\to\infty$ whenever it exists), and the spectral flow through $0$ is replaced by the limit at $0$ of the spectral shift function of the pair $(A_{+},A_{-})$. In its most general version (\cite{CLPS} Theorem 7.9]) the regular limit of the spectral shift function of $(A_{+},A_{-})$ is even replaced by the weaker condition that the spectral shift function of the pair $(A_{+},A_{-})$ has a left and right Lebesgue point limit at $0$. The Witten index is then the mean value of these limits.

All the above results from \cite{Push},\cite{GLMST},\cite{CLPS} and more are contained in the detailed monograph \cite{CarLev1}, which we also recommend as a useful reference for further reading, both for its comprehensive bibliography and for its broader exposition of the non-Fredholm theory, in particular the role of spectral shift functions, which goes beyond the scope of this paper. For the Fredholm theory surrounding the "Index=Spectral Flow"-Theorem, including  its incarnation in $K$-theory and more, we recommend the monograph \cite{DollSchuBaWater}.

\section{Setup and notations }

\begin{nota}
    Denote by $S^{p}\left(H\right)$ the $p$-th Schatten-von Neumann class of $H$, and by $B\left(H\right)$ the linear bounded operators of $H$. 
Write $\langle T\rangle_{\mu}:=\left(T^{\ast}T+\mu\right)^{\frac{1}{2}}$, $\mu \geq 1$, and $\langle T\rangle:=\langle T\rangle_{1}$, for an operator $T$ in a Hilbert space and denote, for a measurable function $g:\IR\to\IR$, by $g\left(X\right)$ the multiplication operator in $L^2\left(\IR,H\right)$, given by $\left(g\left(X\right)f\right)\left(x\right):=g\left(x\right)f\left(x\right)$, $x\in\IR$. For $\mu\in\rho\left(T\right)$, the resolvent set of $T$, set $R_{\mu}\left(T\right):=\left(T+\mu\right)^{-1}$.
\end{nota}

\begin{defn}
    Let $I\subseteq\IR$ be an interval and $(X_{s})_{s\in I}$ a scale of separable Hilbert spaces, i.e. we have $X_{s}\hookrightarrow X_{s'}$ densely for $s>s'$. Assume that for $s, s-r\in I$ we have a a family of operators $(T(t))_{t\in\IR}$ from $X_{s}$ to $X_{s-r}$ such that for $\phi\in X_{s}$ the map
    \begin{align}
        \IR\ni t\mapsto T(t)\phi\in X_{s-r}
    \end{align}
    is measurable. We write for such an operator function $T\in L^{0}(\IR,(X_{s},X_{s-r}))$ and call it $(X_{s},X_{s-r})$-measurable.
    For $p\in[1,\infty]$ we write $T\in L^{p}_{(loc)}(\IR,(X_{s},X_{s-r}))$ if $T\in L^{0}(\IR,(X_{s},X_{s-r}))$ and for all $\phi\in X_{s}$, $\psi\in X_{s-r}$,
    \begin{align}
        u\mapsto\langle T(u)\phi,\psi\rangle_{s-r}\in L^p_{(loc)}(\IR).
    \end{align}
    If for an operator function $T\in L^{0}(\IR,(X_{s},X_{s-r}))$ there exists an operator function $T'\in L^{1}_{loc}(\IR,(X_{s},X_{s-r}))$, such that for all $a<b$, $a,b\in\IR$, $\phi\in X_{s}$, $\psi\in X_{s-r}$,
    \begin{align}
        \langle T(b)\phi-T(a)\phi,\psi\rangle_{s-1}=\int_{a}^{b}\langle T'(u)\phi,\psi\rangle_{s-1}\Id u,
    \end{align}
    we write $T\in AC(\IR,(X_{s},X_{s-r}))$ and call $T'$ its weak derivative. \\
    Suppose additionally that $r\geq0$ and that, for every $t \in \mathbb{R}$, the 
    operator 
    $T(t):X_s\subset X_{s-r}\longrightarrow X_{s-r}$ is closable in $X_{s-r}$. 
    Denote its closure in 
    $X_{s-r}$ by $\overline{T(t)}$, and let $P_t$ be the
orthogonal projection in $X_{s-r}\oplus X_{s-r}$ onto its graph closure,
\[
    \mathcal G(\overline{T(t)})
    =
    \overline{
        \bigl\{(u,T(t)u):u\in X_s\bigr\}
    }^{\,X_{s-r}\oplus X_{s-r}}.
\]
We then say that the family of closures 
$(\overline{T(t)})_{t\in\mathbb{R}}$  
is Nussbaum-measurable or $N$-measurable 
   if 
   \[
    t\longmapsto
    \langle P_t U,V\rangle_{X_{s-r}\oplus X_{s-r}},
\]
is Lebesgue measurable for every
$U,V\in X_{s-r}\oplus X_{s-r}$.
\end{defn}

\begin{rem}
    If $T(t)$ is self-adjoint for every 
    $t \in \mathbb{R}$, then 
    $(T(t))_{t\in\mathbb{R}}$ 
    is $N$-measurable if and only if,
for one, and hence every, 
$z\in\mathbb C\setminus\mathbb{R}$, the resolvent family  $t\longmapsto (T(t)-z)^{-1}$ is weakly operator measurable, that is, $t\longmapsto
    \bigl\langle (T(t)-z)^{-1}u,v\bigr\rangle_H$ is Lebesgue measurable for every $u,v\in H$.
    Since $H$ is separable, this is equivalent to
measurability of $t\longmapsto (T(t)-z)^{-1}u$ as an $H$-valued function  for every $u\in H$. 
\end{rem}

\begin{defn}\label{def:weakderB}
Throughout this paper, let $A_{-}$ be a self-adjoint operator in $H$. Let $\h:=\dom A_-$, equipped with
the graph-norm of $A_{-}$.
Let $\mathbb R\ni x\mapsto B(x)$ be a family of symmetric
operators in $H$ with
$\dom B(x)\supseteq\h$.
Set
\[
    A(x):=A_-+B(x),
    \qquad \dom A(x)=\h.
\]
Whenever the scalar functions
\[
    x\longmapsto
    \langle u,B(x)\langle A_-\rangle^{-1}v\rangle_H,
    \qquad u,v\in H,
\]
are locally absolutely continuous and satisfy
\[
    \frac{\Id}{\Id x}
    \langle u,B(x)\langle A_-\rangle^{-1}v\rangle_H
    =
    \langle u,A'(x)\langle A_-\rangle^{-1}v\rangle_H
\]
for almost every $x\in\mathbb R$, we call $A'$ a weak
derivative of $A$ or $B$ on $\h$.
\end{defn}

\begin{nota}
    For $s\geq 0$ set $\h^{s}:=\dom\langle A_{-}\rangle^{s}$ equipped with the graph norm $\norm{\phi}_{\h^{s}}:=\norm{\langle A_{-}\rangle^{s}\phi}_{H}$, which turns $\h^{s}$ into a separable Hilbert space with $\h^{0}=H$, and $\h^{s}\hookrightarrow\h^{s'}$, for $s\geq s'\geq 0$. We consider $\h^{-s}:=\left(\h^{s}\right)'$, where the duality is with respect to the $H$-inner product. Then the continuous inclusions extend to all $s\geq s'$ and $(\h^{s})_{s\in\IR}$ forms a Hilbert scale. We shall refer to it as the Hilbert scale generated by $A_{-}$. The use of Hilbert scales in the context of geometric analysis has been popularized by Palais in \cite{palais1965seminar}[§ 8].
\end{nota}

\begin{defn}\label{def:sigmaepsilon}
For $s,\epsilon\geq 0$, $z>0$, and $T\in L^{2}_{loc}(\IR,B(\h^{s+1},\h^{s}))$ define
\begin{align}\label{def:sigma}
    \sigma_{s,\epsilon}(T,z):=z^{-1+2\epsilon}\sup_{x\in\IR}\int_{x}^{x+z^{-1}}\norm{T(y)}^{2}_{B(\h^{s+1},\h^{s})}\Id y.
\end{align}
    For $S$ an operator function on $\IR$ such that $\langle A_{-}\rangle^{-\frac{1}{2}}S(x)\langle A_{-}\rangle^{\frac{1}{2}-\alpha}$ is densely defined for all $x\in\IR$ with bounded oeprator extensions $\overline{\langle A_{-}\rangle^{-\frac{1}{2}}S(x)\langle A_{-}\rangle^{\frac{1}{2}-\alpha}}$ and such that  $x\mapsto\overline{\langle A_{-}\rangle^{-\frac{1}{2}}S(x)\langle A_{-}\rangle^{\frac{1}{2}-\alpha}}\in L^{0}(\IR,(H,H))$ define
    \begin{align}
        \tau_{\alpha}(S):=\int_{\IR}\norm{\overline{\langle A_{-}\rangle^{-\frac{1}{2}}S(x)\langle A_{-}\rangle^{\frac{1}{2}-\alpha}}}_{S^{1}(H)}\Id x.
    \end{align}
\end{defn}

\begin{hyp}\label{hyp:mainhyp}
We distinguish two cases:
\begin{enumerate}
    \item For $\alpha \leq 1$, we are in the case of \cite{GLMST}. 
Just as in Hypothesis $2.1.$ \cite{GLMST}, we suppose that
    \begin{enumerate}[(a)]
    \item Each $B(x)$ is closed and the family $B$ admits a weak
    derivative $A'$ in the sense of Definition \ref{def:weakderB}, represented by
    closed symmetric operators satisfying
    \[
\dom A'(x)\supseteq\h,
        \qquad x\in\mathbb R;
    \]
        \item  
        $A'(x) \langle A_{-}\rangle^{-1} \in S^1(H)$ for a.e. $x \in \mathbb{R}$ and 
        \begin{equation}
            \int_{\mathbb{R}}\norm{A'(x) \langle A_{-}\rangle^{-1}}_{S^1(H)} \Id x < \infty;
        \end{equation}
        \item  The families of bounded operators
    \begin{equation}
        \bigl\{(I+|B(x)|^2)^{-1}\bigr\}_{x\in\mathbb R}
        \quad\text{and}\quad
        \bigl\{(I+|A'(x)|^2)^{-1}\bigr\}_{x\in\mathbb R},
    \end{equation}
    are weakly measurable;
    \item
    The perturbation is normalized by
    \begin{equation}
        \lim_{x\to-\infty}
        \|B(x)\langle A_-\rangle^{-1}\|_{B(H)}=0.
    \end{equation}
    \end{enumerate}
  Together,  these conditions imply
that the families $\{B(x)\}_{x\in\mathbb R}$ and
$\{A'(x)\}_{x\in\mathbb R}$ are $N$-measurable
in the sense of \cite[Definition~A.3]{GLMST},
see \cite[Lemma~A.10]{GLMST}.

Finally define
\begin{equation}
    A_+:=A_-+\int_{\IR}A'(x)\,\Id x,
    \qquad \dom A_+=\h,
\end{equation}
where the integral is a Bochner integral in
$B(\h,H)$.

\item For $\alpha>1$, let $(A(x))_{x\in\IR}$ be a family of self-adjoint operators in $H$ with domain $\dom A(x)=\h$ for all $x\in\IR$ and assume the following:
\begin{enumerate}[(a)]
    \item For every $s\in[0,\alpha-1]$,
    \begin{equation}
        A\in AC\bigl(\IR,(\h^{s+1},\h^s)\bigr).
    \end{equation}
    The limits of $A(x)$ as $x\to\pm\infty$ exist
    in $B(\h^{s+1},\h^s)$, and
    \begin{equation}
   \lim_{x\to-\infty}
        \norm{A(x)-A_-}_{B(\h^{s+1},\h^s)}
        =0.     
    \end{equation}
    We denote the positive endpoint by $A_+$ and 
    the weak derivative of $A$  by
    $A'$.
     \item For every $x\in\IR$ we have $\dom\langle A(x)\rangle^\alpha=\h^\alpha$. Moreover,
    there exist constants
    \begin{equation}
       0<c(A)\leq 1\leq C(A)<\infty,
    \end{equation}
    such that, for every $x\in\IR$ and
    $\phi\in\h^\alpha$,
    \begin{equation}
        c(A)\norm{\langle A(x)\rangle^\alpha\phi}_H
        \leq \norm{\phi}_{\h^\alpha}
        \leq
        C(A)\norm{\langle A(x)\rangle^\alpha\phi}_H.
    \end{equation}
     \item
    For every $s\in[0,\alpha-1]$,
    \begin{equation}
       A'\in L^2_{\mathrm{loc}}
        \left(\IR,B(\h^{s+1},\h^s)\right). 
    \end{equation}
    There are then two cases to consider:
    \begin{enumerate}[(i)]
        \item  If $s\in\IN_0$, assume that
    \begin{equation}
        \lim_{z\to\infty}\sigma_{s,0}(A',z)=0.
    \end{equation}
    \item If $s\notin\IN_0$, assume that there exists
    $\epsilon_s>0$ such that
    \begin{equation}
        \lim_{z\to\infty}
        \sigma_{s,\epsilon_s}(A',z)=0,
    \end{equation}
    where $\sigma_{s,\epsilon}$ is defined
    in Definition \ref{def:sigmaepsilon}.
    \end{enumerate}
   \item \begin{equation}
            \tau_\alpha(A')<\infty.
    \end{equation}
\end{enumerate}
We say a term $R(A,z)\geq 0$, dependent on $A$ and $z$, is $\alpha$-controlled, if there exists a continuous function in finitely many variables of the type $c(A)^{-1}, C(A)$, $\sigma_{s,\epsilon}(A',z)$ and $z$, for $r\in[0,\alpha]$, $s\in[0,\alpha-1]$ and $\epsilon\geq 0$.
\end{enumerate}

\end{hyp}

\begin{rem}
    Complex interpolation (cf. \cite{GLST}) shows that if $A$ satisfies Hypothesis \ref{hyp:mainhyp} then for $r\in[0,\alpha]$ and $\phi\in\h^{r}$ we have
    \begin{align}
        c(r,A)\norm{\langle A(x)\rangle^{r}f}_{H}\leq\norm{f}_{\h^{r}}\leq C(r,A)\norm{\langle A(x)\rangle^{r}f}_{H},
    \end{align}
    where
    \begin{align}
        c(r,A)=c(A)^{\frac{r}{\alpha}},~C(r,A)=C(A)^{\frac{r}{\alpha}}.
    \end{align}
\end{rem}

\begin{rem}
    The Hypothesis that $A-A_{-}$ and $A'$ are Nussbaum measurable is, for instance, satisfied whenever $A'$ is continuous 
    in the strong operator topology (SOT) between $\h$ and $H$.
\end{rem}

\begin{rem}
    Hypothesis \ref{hyp:mainhyp} implies, either directly or together with 
    a Kato-Rellich argument (see \cite{Kato}[Theorem 4.3 V.4.1]), that for all
    $x_0 \in \mathbb{R}\cup\{\pm\infty\}$, 
    $A(x_0) = A_- + B(x_0)$ can 
    be taken as the model operator $A_-$. 
\end{rem}

\begin{rem}
    We note that if $A$ satisfies the conditions imposed in Hypothesis \ref{hyp:mainhyp} in case $\alpha=1$ automatically also satisfy the conditions of Hypothesis \ref{hyp:mainhyp} 2.(a),(b) and (d) with the exception of 2.(c). It should however be noted that condition 2.(c) is arguably the weakest requirement on $A$ in applications (cf. \ref{examples}).
\end{rem}

\begin{rem}
    Let us recall why the conditions in \cite{GLMST} respectively \cite{CLPS} force $(A(x)-A_{-})\langle A_{-}\rangle^{-1}$ to be a compact operator.
    In the setting of \cite{GLMST}, we have
    \begin{align}
        \int_{\IR}\norm{A'(x)\langle A_{-}\rangle^{-1}}_{S^1(H)}\Id x<\infty,
    \end{align}
    which implies that
    \begin{align}
        \norm{(A(x)-A_{-})\langle A_{-}\rangle^{-1}}_{S^1(H)}\leq\int_{-\infty}^{x}\norm{A'(y)\langle A_{-}\rangle^{-1}}_{S^1(H)}\Id y<\infty,
    \end{align}
    is trace-class and hence compact.

    In the setting of \cite{CLPS}, the operators $A(x)-A_{-}$ are bounded, say by $C$, and for some $p\geq 0$,
    \begin{align}
        \int_{\IR}\norm{A'(x)\langle A_{-}\rangle^{-1-p}}_{S^1(H)}\Id x<\infty,
    \end{align}
    which again implies that $(A(x)-A_{-})\langle A_{-}\rangle^{-1-p}$ is trace-class. Let $P_{n}:=\one_{[-n,n]}(A_{-})$ for $n\in\IN$. Then
    \begin{equation}
         \begin{aligned}
        &\norm{(A(x)-A_{-})\langle A_{-}\rangle^{-1}-(A(x)-A_{-})\langle A_{-}\rangle^{-1-p}\left[\langle A_{-}\rangle^{p}P_{n}\right]}_{B(H)}\\
        =&\norm{(A(x)-A_{-})\langle A_{-}\rangle^{-1-p}(1-P_{n})}_{B(H)}\leq C\langle n\rangle^{-1-p}\xrightarrow{n\to\infty}0,
    \end{aligned}
    \end{equation}
    which implies that $(A(x)-A_{-})\langle A_{-}\rangle^{-1}$ is the norm limit of compact operators, and hence compact itself.

    Let us contrast this with a simple example which satisfies Hypothesis \ref{hyp:mainhyp} with $\alpha>1$ such that $(A(x)-A_{-})\langle A_{-}\rangle^{-1}$ is not compact. Let $\phi\in C_{c}^{\infty}(\IR)$, $H=l^2(\IN)$ and $A_{-}e_{n}:=2^{n}e_{n}$, $n\in\IN$, where $(e_{n})_{k}:=\delta_{kn}$, $k\in\IN$.
    Define
    \begin{align}
        A(x)e_{n}:=2^n(1+\phi(x))e_{n}.
    \end{align}
    All conditions of Hypothesis \ref{hyp:mainhyp} hold for any $\alpha>1$, in particular we have
    \begin{align}
        \tau_{\alpha}(A')=\norm{\phi'}_{L^1(\IR)}\sum_{n=1}^{\infty}2^n\langle 2^{n}\rangle^{-\alpha}\leq \norm{\phi'}_{L^1(\IR)}\sum_{n=1}^{\infty}2^{-n(\alpha-1)}<\infty.
    \end{align}
    So $(A(x)-A_{-})\langle A_{-}\rangle^{-\alpha}$ is trace-class, but 
    \begin{align}
        (A(x)-A_{-})\langle A_{-}\rangle^{-1}e_{n}=\phi(x)2^{n}\langle 2^{n}\rangle^{-1}e_{n},
    \end{align}
    which is diagonal with entries converging to $\phi(x)$ as $n\to\infty$, and so $(A(x)-A_{-})\langle A_{-}\rangle^{-1}$ is bounded but not compact, whenever $\phi(x)\neq 0$.
\end{rem}

\section{Trace-Class membership of the difference of semigroups}

\subsection{Operator estimates on Hilbert scales}

Before we can determine whether the semigroup difference $e^{-tD^{\ast}D}-e^{-tDD^{\ast}}$ is trace class in $L^2(\IR,H)$ we need to first check that the involved operators are well-defined. In particular, we need to make sure that $D$ is a closed operator on the obvious domain $H^{1}(\IR,H)\cap L^2(\IR,\h)$, which is the domain of the closed operator $D_{0}=\p+A_{-}$. In the case $\alpha>1$ the classical Kato-Rellich-type argument is not available immediately. We will need some preparatory statements on Sobolev functions.

\begin{lem}\label{lem:uniformlocalsobolev}
    Let $s\in\left(\frac{1}{2},1\right]$, then there exists a constant $C_{s}$ such that $f\in H^{s}(\IR)$ is continuous and
    \begin{align}
    \sum_{j\in\mathbb{Z}}\norm{f}_{L^{\infty}([k,k+1])}^{2}\leq C_{s}\norm{f}_{H^{s}}^{2}.
    \end{align}
\end{lem}

\begin{proof}
 Since $\IR\ni\xi\mapsto(1+|\xi|^{2})^{-s}$ is integrable for $s>\frac{1}{2}$, there is a constant $C'_{s}$ such that
    \begin{align}
        \norm{f}_{\infty}^2\leq C'_{s}\norm{f}_{H^{s}}^{2},
    \end{align}
    and that $f$ is continuous.
    Next we show that there are positive constants $c_{s}$, $c_{s}'$ such that
    \begin{align}\label{eq:lem:uniformlocalsobolev:1}
        c'_{s}(\norm{f}_{L^2}^{2}+[f]_{s}^{2})\leq\norm{f}_{H^{s}}^{2}\leq c_{s}(\norm{f}_{L^2}^{2}+[f]_{s}^{2}),
    \end{align}
    where
    \begin{align}
        [f]_{s}^{2}:=\begin{cases}
            \int_{\IR^{2}}\frac{|f(x)-f(y)|^{2}}{|x-y|^{1+2s}}\Id y\Id x,&s\in(0,1),\\
            \norm{f'}_{L^2}^{2},&s=1.
        \end{cases}
    \end{align}
    Indeed, for $s=1$ the constants are trivially $c_{1}=c'_{1}=1$, while for $s\in(0,1)$ we have by Plancherel's theorem
    \begin{align}
        [f]_{s}^{2}=\frac{1}{2\pi}\int_{\IR}\left(\int_{\IR}\frac{1}{|h|^{1+2s}}|e^{ih\xi}-1|^{2}\Id h\right)|\widehat{f}(\xi)|^{2}\Id\xi
    \end{align}
    Change of variables gives
    \begin{align}
        \frac{1}{2\pi}\int_{\IR}\frac{1}{|h|^{1+2s}}|e^{ih\xi}-1|^{2}\Id h=|\xi|^{2s}\frac{1}{2\pi}\int_{\IR}\frac{2(1-\cos(u))}{|u|^{1+2s}}\Id u=:\widetilde{c}_{s}|\xi|^{2s},
    \end{align}
    Since there exist positive constants $c_{s}, c'_{s}$ such that
    \begin{align}
        c'_{s}(1+\widetilde{c}_{s}|\xi|^{2s})\leq(1+|\xi|^{2})^{s}\leq c_{s}(1+\widetilde{c}_{s}|\xi|^{2s}),~\xi\in\IR,
    \end{align}
    the claimed equivalence of norms \eqref{eq:lem:uniformlocalsobolev:1} follows.

    Now let $\chi\in C_{c}^{\infty}(\IR)$, such that $\chi\equiv 1$ on $[0,1]$ and $\operatorname{supp}\chi\subseteq[-1,2]$. Denote $\chi_{k}(x)=\chi(x-k)$ for $k\in\mathbb{Z}$. Since, for fixed $x\in\IR$, only for a uniformly bounded finite number of $k\in\mathbb{Z}$ the values $\chi_{k}(x)$ are non-zero, there is a constant $C_{\chi}$ such that
    \begin{align}\label{eq:lem:uniformlocalsobolev:2}
        \sum_{k}|\chi_{k}(x)|^2\leq C_{\chi},~ x\in\IR.
    \end{align}
    We thus have
    \begin{align}\label{eq:lem:uniformlocalsobolev:3}
        \norm{f}_{L^{\infty}([k,k+1])}^{2}\leq\norm{\chi_{k}f}_{L^{\infty}(\IR)}^{2}\leq C'_{s}\norm{\chi_{k}f}_{H^{s}}^{2}\leq c_{s}C'_{s}(\norm{\chi_{k}f}_{L^2}^{2}+[\chi_{k}f]_{s}^{2}),
    \end{align}
    and note that
    \begin{align}\label{eq:lem:uniformlocalsobolev:4}
        \sum_{k\in\mathbb{Z}}\norm{\chi_{k}f}^{2}_{L^2}\leq C_{\chi}\norm{f}_{L^2}^{2}.
    \end{align}
    By writing $\chi_{k}(x)f(x)-\chi_{k}(y)f(y)=\chi_{k}(x)(f(x)-f(y))+(\chi(x)-\chi(y))f(y)$, and using $|a+b|^{2}\leq 2(a^2+b^2)$, we obtain the estimate
    \begin{align}\label{eq:lem:uniformlocalsobolev:5}
        [\chi_{k}f]_{s}^{2}\leq 2A_{k}+2B_{k},
    \end{align}
    where
    \begin{equation}
    \begin{aligned}
        A_{k}&:=\int_{\IR}|\chi_{k}(x)|^{2}\int_{\IR}\frac{|f(x)-f(y)|^2}{|x-y|^{1+2s}}\Id y\Id x,\\
        B_{k}&:=\int_{\IR}|f(y)|^{2}\int_{\IR}\frac{|\chi_{k}(x)-\chi_{y}(y)|^2}{|x-y|^{1+2s}}\Id x\Id y.
    \end{aligned}
    \end{equation}
    By \eqref{eq:lem:uniformlocalsobolev:2} we have
    \begin{align}\label{eq:lem:uniformlocalsobolev:6}
        \sum_{k\in\mathbb{Z}}A_{k}\leq C_{\chi}[f]_{s}^{2}.
    \end{align}
    Because $\chi$ is compactly supported and Lipschitz, there exists a constant $L$ such that $|\chi_{k}(x)-\chi_{k}(y)|^{2}\leq L\min(|x-y|^{2},1)$, $x,y\in\IR$. For fixed $x,y\in \IR$ there exists a uniformly bounded finite number of $k\in\mathbb{Z}$ such that $|\chi_{k}(x)-\chi_{k}(y)|$ is non-zero. Thus there exists a constant $C'_{\chi}$ such that
    \begin{align}
        \sum_{k\in\mathbb{Z}}|\chi_{k}(x)-\chi_{k}(y)|^2\leq C'_{\chi}\min(|x-y|^{2},1).
    \end{align}
    So we find
    \begin{align}\label{eq:lem:uniformlocalsobolev:7}
        \sum_{k\in\mathbb{Z}}B_{k}\leq C'_{\chi}\norm{f}^{2}_{L^2}\int_{\IR}\frac{\min(|h|^{2},1)}{|h|^{1+2s}}\Id s=:C'_{s,\chi}\norm{f}^{2}_{L^2}.
    \end{align}
    We insert the estimate \eqref{eq:lem:uniformlocalsobolev:6} and \eqref{eq:lem:uniformlocalsobolev:7} into \eqref{eq:lem:uniformlocalsobolev:5}, which we insert together with \eqref{eq:lem:uniformlocalsobolev:4} into \eqref{eq:lem:uniformlocalsobolev:3} such that we obtain a constant $C_{s,\chi}$ such that
    \begin{align}
        \sum_{k\in\mathbb{Z}}\norm{f}_{L^{\infty}([k,k+1])}^{2}\leq C_{s,\chi}(\norm{f}_{L^2}^{2}+[f]_{s}^2),
    \end{align}
    which together with the equivalence \eqref{eq:lem:uniformlocalsobolev:1} finishes the proof.
\end{proof}

\begin{lem}\label{lem:normsobolevmultiplier}
    Let $T:\IR\to B(H)$ be a strongly measurable operator function which is in $L^2_{loc}(\IR,B(H))$. Then, for $s\in\left(\frac{1}{2},1\right]$, there are positive constants $C_{s}$, $C'_{s}$ such that for $z>0$,  
    \begin{equation}\label{eq:lem:normsobolevmultiplier:0}
    \begin{aligned}
       & C'_{s}z^{1-2s}\sup_{x\in\IR}\norm{\int_{x}^{x+\frac{1}{z}}T(y)^{\ast}T(y)\Id y}_{B(H)} \\
        &\leq\norm{T(\p+z)^{-s}}_{B(L^2(\IR,H))}^2\leq C_{s}z^{1-2s}\sup_{x\in\IR}\int_{x}^{x+\frac{1}{z}}\norm{T(y)}_{B(H)}^{2}\Id y.
    \end{aligned}
    \end{equation}
\end{lem}

\begin{proof}
    By functional calculus we have that $(\p+1)^{-s}$ is an isometry of $L^2(\IR,H)$ onto $H^s(\IR,H)$. By Lemma \ref{lem:uniformlocalsobolev} we estimate
    \begin{equation}\label{eq:lem:normsobolevmultiplier:1}       
    \begin{aligned}
        &\norm{T(\p+1)^{-s}}_{B(L^2(\IR,H))}^2=\norm{T}_{H^{s}(\IR,H)\to L^2(\IR,H)}^2 \\
        &\leq\sup_{\norm{u}_{H^{s}(\IR,H)}=1}\sum_{k\in\mathbb{Z}}\int_{k}^{k+1}\norm{T(y)}_{B(H)}^{2}\norm{u(y)}_{H}^{2}\Id y\\
        &\leq \sup_{\norm{u}_{H^{s}(\IR,H)}=1}\left(\sum_{k\in\mathbb{Z}}\norm{u}_{L^{\infty}([k,k+1],H)}^{2}\right)\sup_{x\in\IR}\int_{x}^{x+1}\norm{T(y)}_{B(H)}^{2}\Id y\\
        &\leq C_{s}\sup_{x\in\IR}\int_{x}^{x+1}\norm{T(y)}_{B(H)}^{2}\Id y.
    \end{aligned}
    \end{equation}
    On the other hand there exists $C'_{s}$ such that for $\epsilon>0$ there is $u\in C_{c}^{\infty}(\IR)$ with $u\equiv 1$ on $[0,1]$, and $\norm{u}_{H^{s}(\IR)}^{2}\leq (C'_{s})^{-1}+\epsilon$. Then for any $x\in\IR$, and $\phi\in H$ with $\norm{\phi}_{H}=1$ we have $\norm{u(\cdot-x)\otimes\phi}_{H^s(\IR,H)}^2\leq (C'_{s})^{-1}+\epsilon$, and
    \begin{equation}
        \begin{aligned}
        \norm{T}_{H^s(\IR,H)\to L^2(\IR,H)}^{2}&\geq\frac{1}{(C'_{s})^{-1}+\epsilon}\int_{x}^{x+1}\norm{T(y)\phi}^{2}_{H}\Id y \\
        &=\frac{1}{(C'_{s})^{-1}+\epsilon}\left\langle\left(\int_{x}^{x+1}T(y)^{\ast}T(y)\Id y\right)\phi,\phi\right\rangle_{H}.
    \end{aligned}
    \end{equation}
    Taking the supremum on both sides over $\epsilon>0$, $\norm{\phi}_{H}=1$ and $x\in\IR$, we obtain together with \eqref{eq:lem:normsobolevmultiplier:1}
    \begin{equation}\label{eq:lem:normsobolevmultiplier:2}
         \begin{aligned}
        &C'_{s}\sup_{x\in\IR}\norm{\int_{x}^{x+1}T(y)^{\ast}T(y)\Id y}_{B(H)}\leq\norm{T(\p+1)^{-s}}_{B(L^2(\IR,H))}^2 \\
        \leq & C_{s}\sup_{x\in\IR}\int_{x}^{x+1}\norm{T(y)}_{B(H)}^{2}\Id y.
    \end{aligned}
    \end{equation}
    For $z>0$ consider the unitary operator $(U_{z}g)(x):=z^{\frac{1}{2}}g(zx)$ in $L^2(\IR,H)$. Then $U_{z}^{-1}(\p+z)U_{z}=z(\p+1)$ and thus $U_{z}^{-1}(\p+z)^{-s}U_{z}=z^{-s}(\p+z)^{-s}$. We also have $U_{z}^{-1}TU_{z}=T(z^{-1}\cdot)$, which implies that
    \begin{align}
        \norm{T(\p+z)^{-s}}_{B(L^2(\IR,H))}^2=z^{-2s}\norm{T(z^{-1}\cdot)(\p+1)^{-s}}_{B(L^2(\IR,H))}^{2}.
    \end{align}
    We apply \eqref{eq:lem:normsobolevmultiplier:2} and obtain
    \begin{equation}
        \begin{aligned}
        &\frac{C'_{s}}{z^{2s}}\sup_{x\in\IR}\norm{\int_{x}^{x+1}T(y/z)^{\ast}T(y/z)\Id y}_{B(H)}\leq\norm{T(\p+z)^{-s}}_{B(L^2(\IR,H))}^2 \\
        \leq &\frac{C_{s}}{z^{2s}}\sup_{x\in\IR}\int_{x}^{x+1}\norm{T(y/z)}_{B(H)}^{2}\Id y,
    \end{aligned}
    \end{equation}
 which, after a change of variables, is equivalent to \eqref{eq:lem:normsobolevmultiplier:0}.
\end{proof}

\begin{rem}
    Throughout the paper we will not need the left hand side of the inequality \eqref{eq:lem:normsobolevmultiplier:0}. The reason for including it is that it shows that in the case of $H$ being finite dimensional, due to equivalence of all operator norms on $H$, the inequality \eqref{eq:lem:normsobolevmultiplier:0} establishes an equivalence of norms.
\end{rem}
An immediate consequence of the Kato-Rellich theorem for closed operators\\
\cite{Kato}[Theorem 1.1 IV.1.1] is the following corollary.

\begin{cor}
    Let $T:\IR\to B(H)$ be a strongly measurable operator function which is in $L^2_{loc}(\IR,B(H))$ and assume that there exists $z>0$ such that
    \begin{align}
        C_{1}z^{-1}\sup_{x\in\IR}\norm{T}_{L^2\left([x,x+\frac{1}{z}],B(H)\right)}^2<1.
    \end{align}
    Then the operators $\pm\p+T$ are densely defined in $L^2(\IR,H)$ and the domain of their closures is $H^{1}(\IR,H)$.
\end{cor}

The next lemma deals with the derivative of the operator function $\langle T\rangle^{r}$ for a sufficiently regular operator function $T$ and a parameter $r\in\IR$. We will need this derivative for the stability of the closedness of the operator $D$ under conjugation by $\langle A\rangle^{r}$.

\begin{defn}
    For $r\in\IR$, consider the following function $\lambda\mapsto\dbrac{\lambda}_{\pm}^{r}$ given by
    \begin{align}
        \dbrac{\lambda}_{\pm}^{r}:=\begin{cases}
            \langle\lambda\rangle^{r},& r\notin\mathbb{Z},\\
            (\lambda\pm i)^{r},& r\in\mathbb{Z},
        \end{cases},~\lambda\in\IR.
    \end{align}
\end{defn}

\begin{lem}\label{lem:scalederivative}
    Let $\gamma\geq 1$ and let $T$ be a strongly measurable function on $\IR$ of self-adjoint operators in a separable Hilbert space $X$ with common domains
    \begin{equation}
     \mathcal{D}^{r}=\dom \langle T(x)\rangle^{r},  \quad x\in\IR, \quad  r\in[0,\gamma], 
    \end{equation}
    and uniformly equivalent graph-norms for each $r$, i.e. there are positive constants $c(r,T)$, $C(r,T)$ such that for $f\in\mathcal{D}^{r}$,
    \begin{align}
        c(r,T)\norm{\dbrac{T(x)}^{r}f}_{X}^{2}\leq\norm{f}_{\mathcal{D}^{r}}^{2}\leq C(r,T)\norm{\dbrac{T(x)}^{r}f}_{X}^{2}.
    \end{align}
    We assume that $T\in AC(\IR,(\mathcal{D}^\gamma,X))$ with derivative $T'$, such that,
    \begin{align}
        T'\in L^{1}_{loc}(\IR, B(\mathcal{D}^{r},\mathcal{D}^{r-1})),~r\in[1,\gamma].
    \end{align}
   Then we have the following four cases:
    \begin{enumerate}
        \item If $r\in(0,\gamma)$, $r\notin\IN$, then there exists $\epsilon>0$ small enough such that $\langle T\rangle^{r}\in AC(\IR,B(\mathcal{D}^{r+\epsilon},X))$ and a constant $C_{r,\epsilon,\delta}$ such that for $\delta\in(0,1)$, $\delta\leq\gamma-r$,
        \begin{equation}
    \begin{aligned}
        &\norm{\left(\langle T\rangle^{r}\right)'(x)}_{B(\mathcal{D}^{r+\epsilon},X)}^{2} \\
        \leq & C_{r,\epsilon,\delta}\Bigl(\frac{C(1,T)}{c(r+\epsilon,T)}\norm{T'(x)}_{B(\mathcal{D}, X)}^2 \\
        &+\frac{C(r+\delta-1,T)}{c(r+\epsilon,T)c(r+\delta,T)}\norm{T'(x)}_{B(\mathcal{D}^{r+\delta},\mathcal{D}^{r+\delta-1})}^{2}\Bigr),
    \end{aligned}
\end{equation}
        \item If $r\in\IN$, $r\leq\gamma$, then $(T\pm i)^{r}\in AC(\IR,B(\mathcal{D}^{r},X))$ and there is a constant $C_{r}$ such that that
        \begin{equation}
    \begin{aligned}
        \norm{((T\pm i)^{r})'(x)}_{B(\mathcal{D}^{r},X)}^{2} \leq C_{r}\sum_{j=0}^{r-1}\frac{C(j+1,T)}{c(j,T)c(r,T)}\norm{T'(x)}^{2}_{B(\mathcal{D}^{j+1},\mathcal{D}^j)}.
    \end{aligned}
\end{equation}
        \item If $r\in(0,\gamma)$, $r\notin\IN$, then there exists $\epsilon,\delta>0$ small enough such that for $\beta\in[0,\epsilon+\delta]$ we have $\langle T\rangle^{-r}\in AC(\IR,B(\mathcal{D}^{\epsilon+\delta-\beta},\mathcal{D}^{r-\beta}))$ and a constant $C_{r,\epsilon,\beta,\delta}$ such that
        \begin{equation}
    \begin{aligned}
        &\norm{\Bigl(\langle T\rangle^{-r}\Bigr)'(x)}_{B(\mathcal{D}^{\epsilon+\delta-\beta},\mathcal{D}^{r-\beta})}^{2} \\
        \leq& C_{r,\epsilon,\beta,\delta}\Bigl(\Bigl(\frac{C(r-\beta,T)C(1,T)}{c(\epsilon+\delta-\beta,T)}\\
        &+\frac{C(r-\beta,T)}{C(1,T)c(\epsilon+\delta-\beta,T)}\Bigr)\norm{T'(x)}_{B(\mathcal{D},X)}^2 \\
        &+\frac{C(r+\delta-\beta,T)C(r-\beta,T)}{c(\epsilon+\delta-\beta,T)c(r+\delta-\beta-1,T)}\norm{T'(x)}_{B(\mathcal{D}^{r+\delta-\beta},\mathcal{D}^{r+\delta-\beta-1})}^{2}\Bigr).
    \end{aligned}
\end{equation}
    \item If $r\in\IN$, $r\leq \gamma$, then $(T\pm i)^{-r}\in AC(\IR,B(X,\mathcal{D}^{r}))$ and there is a constant $C_{r}$ such that
        \begin{equation}
    \begin{aligned}
        &\norm{((T\pm i)^{-r})'(x)}_{B(\mathcal{D}^{r},X)}^{2}\\
        \leq& C_{r}\sum_{j=0}^{r-1}\frac{C(j+1,T)C(r,T)}{c(r,T)}\norm{T'(x)}^{2}_{B(\mathcal{D}^{j+1},\mathcal{D}^j)}.
    \end{aligned}
\end{equation}
    \end{enumerate}
\end{lem}

\begin{proof}
    \setlength{\emergencystretch}{3em}
    We first note that the conditions imply that $T$ is absolutely continuous in $B(\mathcal{D}^{r},\mathcal{D}^{r-1})$-norm for $r\in[1,\gamma]$.
    
    Let $r\in\IN$. Then the Leibniz rule of absolutely continuous functions can be applied and we obtain that $(T\pm i)^{r}$ is absolutely continuous in $B(\mathcal{D}^{r},X)$-norm with derivative
    \begin{align}
        ((T\pm i)^{r})'=\sum_{j=0}^{r-1}(T\pm i)^{j}T'(T\pm i)^{r-1-j}.
    \end{align}
    In particular, since the graph-norms of $T(x)^{j}$ are uniformly equivalent to that of $\mathcal{D}^{j}$, we obtain a constant $C_{r}$, such that
    \begin{equation}
    \begin{aligned}
        &\norm{((T\pm i)^{r})'(x)}_{B(\mathcal{D}^{r},X)}^{2} \\
         \leq& C_{r}\sum_{j=0}^{r-1}\frac{C(j+1,T)}{c(j,T)c(r,T)}\norm{T'(x)}^{2}_{B(\mathcal{D}^{j+1},\mathcal{D}^j)}.
    \end{aligned}
\end{equation}
    Now let $r>0$ and $r\notin\IN$. Then consider the representation
    \begin{align}
        \langle\lambda\rangle^{-r}=\frac{1}{\Gamma\left(\frac{r}{2}\right)}\int_{0}^{\infty}e^{-s\lambda^{2}}s^{\frac{r}{2}-1}e^{-s}\Id s,
    \end{align}
    which implies
    \begin{equation}
    \begin{aligned}
        &\frac{\langle\lambda\rangle^{-r}-\langle\mu\rangle^{-r}}{\lambda-\mu} \\
         =&-\frac{\lambda+\mu}{\Gamma\Bigl(\frac{r}{2}\Bigr)}\int_{0}^{\infty}\int_{0}^{s}e^{-(s-u)\lambda^{2}}e^{-u\mu^{2}}\Id u~ s^{\frac{r}{2}-1}e^{-s}\Id s.
    \end{aligned}
\end{equation}
    We thus obtain
    \begin{equation}\label{eq:lem:scalederivative:2}
    \begin{aligned}
        &\langle T(x)\rangle^{-r}-\langle T(y)\rangle^{-r} \\
        =&-\frac{1}{\Gamma\Bigl(\frac{r}{2}\Bigr)}\int_{0}^{\infty}\int_{0}^{s}e^{-(s-u)T(x)^{2}} \\
        &\Bigl(T(x)\int_{y}^{x}T'(v)\Id v+\int_{y}^{x}T'(v)\Id v~ T(y)\Bigr) \\
        & e^{-uT(y)^{2}}\Id u~ s^{\frac{r}{2}-1}e^{-s}\Id s,
    \end{aligned}
\end{equation}
    and we have the estimate for $\epsilon,\delta>0$ small enough, and $\beta\in[0,\epsilon+\delta]$,
    \begin{equation}\label{eq:lem:scalederivative:1}
    \begin{aligned}
        &\norm{\dbrac{T(x)}_{\pm}^{-r}-\dbrac{T(y)}_{\pm}^{-r}}_{\mathcal{D}^{\epsilon+\delta-\beta}\to\mathcal{D}^{r-\beta}} \\
        \leq &\frac{1}{\Gamma\Bigl(\frac{r}{2}\Bigr)}(A_{1}+A_{2}+A_{3}+A_{4}),
    \end{aligned}
\end{equation}
        where
        \begin{equation}
  \begin{aligned}
A_{1}
=& \int_{0}^{\infty}
   \int_{0}^{\frac{s}{2}}
   \int_{y}^{x}
   \norm{T(x)e^{-(s-u)T(x)^{2}}}
        _{B(X,\mathcal{D}^{r-\beta})}
   \norm{T'(v)}_{B(\mathcal{D}, X)}
   \notag\\
&\cdot
   \norm{e^{-uT(y)^{2}}}
        _{B(\mathcal{D}^{\epsilon+\delta-\beta},\mathcal{D})}
   \Id v\,\Id u\,
   s^{\frac r2-1}e^{-s}\Id s,
\\
A_{2}
=& \int_{0}^{\infty}
   \int_{0}^{\frac{s}{2}}
   \int_{y}^{x}
   \norm{e^{-(s-u)T(x)^{2}}}
        _{B(\mathcal{D}',\mathcal{D}^{r-\beta})}
   \norm{T'(v)}_{B(X,\mathcal{D}')}
   \\
&\cdot
   \norm{T(y)e^{-uT(y)^{2}}}
        _{B(\mathcal{D}^{\epsilon+\delta-\beta}, X)}
   \Id v\,\Id u\,
   s^{\frac r2-1}e^{-s}\Id s,
\\
A_{3}
=& \int_{0}^{\infty}
   \int_{\frac{s}{2}}^{s}
   \int_{y}^{x}
   \norm{T(x)e^{-(s-u)T(x)^{2}}}
        _{B(\mathcal{D}^{r+\delta-\beta-1},\mathcal{D}^{r-\beta})}
   \\
&\cdot
   \norm{T'(v)}
        _{B(\mathcal{D}^{r+\delta-\beta},\mathcal{D}^{r+\delta-\beta-1})}
   \norm{e^{-uT(y)^{2}}}
        _{B(\mathcal{D}^{\epsilon+\delta-\beta},\mathcal{D}^{r+\delta-\beta})}
 \\
&\cdot
   \Id v\,\Id u\,
   s^{\frac r2-1}e^{-s}\Id s,
\\
A_{4}
=& \int_{0}^{\infty}
   \int_{\frac{s}{2}}^{s}
   \int_{y}^{x}
   \norm{e^{-(s-u)T(x)^{2}}}
        _{\mathcal{D}^{r+\delta-\beta-1}
          \to\mathcal{D}^{r-\beta}}
   \\
&\cdot
   \norm{T'(v)}
        _{B(\mathcal{D}^{r+\delta-\beta},\mathcal{D}^{r+\delta-1-\beta})}
   \norm{T(y)e^{-uT(y)^{2}}}
        _{B(\mathcal{D}^{\epsilon+\delta-\beta},\mathcal{D}^{r+\delta-\beta})}
   \\
&\cdot
   \Id v\,\Id u\,
   s^{\frac r2-1}e^{-s}\Id s.
\end{aligned}
 \end{equation}
    Here $\mathcal{D}'$ denotes the dual of $\mathcal{D}$ with respect to the inner product of $X$. Since $T'(x)$ is symmetric, it follows that it extends to a bounded linear operator from $X$ to $\mathcal{D}'$ with
    \begin{align}
        \norm{T'(x)}_{B(\mathcal{D},X)}=\norm{T'(x)}_{B(X,\mathcal{D}')}.
    \end{align}
    By uniform equivalence of the graph norms and functional calculus, we obtain a constant $C_{r,\epsilon,\beta,\delta}''$ such that
    \begin{equation}
    \begin{aligned}
        A_{1}\leq & C_{r,\epsilon,\beta,\delta}''\Bigl(\frac{C(r-\beta,T)C(1,T)}{c(\epsilon+\delta-\beta,T)}\Bigr)^{\frac{1}{2}} \quad \Bigl(\int_{y}^{x}\norm{T'(v)}_{B(\mathcal{D}, X)}\Id v\Bigr) \\
        &\int_{0}^{\infty}\int_{0}^{\frac{s}{2}}\Bigl(1+(s-u)^{-\frac{r+1-\beta}{2}}\Bigr) \quad \Bigl(1+u^{-\frac{1-\epsilon-\delta+\beta}{2}}\Bigr)\Id u~ s^{\frac{r}{2}-1}e^{-s}\Id s.
    \end{aligned}
\end{equation}
    The integral over $u$ exists and is of type $O(s^{-\frac{r-\epsilon-\delta}{2}})$ as $s\to 0$ and of type $O(s)$ for $s\to\infty$, which makes the integral over $s$ convergent. Analogously, we find a constant $C_{r,\epsilon,\beta,\delta}'$ such that
    \begin{equation}\label{eq:lem:scalederivative:4}
    \begin{aligned}
        &A_{1}+A_{2}+A_{3}+A_{4} \\
        \leq& C_{r,\epsilon,\beta,\delta}'\Bigl(\Bigl(\Bigl(\frac{C(r-\beta,T)C(1,T)}{c(\epsilon+\delta-\beta,T)}\Bigr)^{\frac{1}{2}} \\
        &+\Bigl(\frac{C(r-\beta,T)}{C(1,T)c(\epsilon+\delta-\beta,T)}\Bigr)^{\frac{1}{2}}\Bigr)\int_{y}^{x}\norm{T'(v)}_{B(\mathcal{D},X)}\Id v \\
        &+\Bigl(\frac{C(r+\delta-\beta,T)C(r-\beta,T)}{c(\epsilon+\delta-\beta,T)c(r+\delta-\beta-1,T)}\Bigr)^{\frac{1}{2}} \\
        &\cdot\int_{y}^{x}\norm{T'(v)}_{B(\mathcal{D}^{r+\delta-\beta},\mathcal{D}^{r+\delta-\beta-1})}\Id v\Bigr).
    \end{aligned}
\end{equation}
    If we return to \eqref{eq:lem:scalederivative:1}, we have shown that $\langle T\rangle^{-r}$ is absolutely continuous in $B(\mathcal{D}^{\epsilon+\delta-\beta},\mathcal{D}^{r-\beta})$-norm. By the Lebesgue differentiation theorem, the derivative $\left(\dbrac{T}_{\pm}^{-r}\right)'(x)$ has to coincide a.e. with the limit of the difference quotient of $\dbrac{T}_{\pm}^{-r}$ at $x$ in $B(\mathcal{D}^{\epsilon+\delta-\beta},\mathcal{D}^{r-\beta})$-norm. According to \eqref{eq:lem:scalederivative:2} this limit is
    \begin{equation}
    \begin{aligned}
        &\left(\langle T\rangle^{-r}\right)'(x) \\
        =&-\frac{1}{\Gamma\left(\frac{r}{2}\right)}\int_{0}^{\infty}\int_{0}^{s}e^{-(s-u)T(x)^{2}} \\
        &\left(T(x)T'(x)+T'(x)T(x)\right)e^{-uT(x)^{2}}\Id u~ s^{\frac{r}{2}-1}e^{-s}\Id s,
    \end{aligned}
\end{equation}
    and we inherit the norm estimate from \eqref{eq:lem:scalederivative:4} with some constant $C_{r,\epsilon,\beta,\delta}$,
    \begin{equation}
    \begin{aligned}
        &\norm{\left(\langle T\rangle^{-r}\right)'(x)}_{B(\mathcal{D}^{\epsilon+\delta-\beta},\mathcal{D}^{r-\beta})}^{2} \\
        \leq& C_{r,\epsilon,\beta,\delta}\Bigl(\Bigl(\frac{C(r-\beta,T)C(1,T)}{c(\epsilon+\delta-\beta,T)} \\
        &+\frac{C(r-\beta,T)}{C(1,T)c(\epsilon+\delta-\beta,T)}\Bigr)\norm{T'(x)}_{B(\mathcal{D},X)}^2 \\
        &+\frac{C(r+\delta-\beta,T)C(r-\beta,T)}{c(\epsilon+\delta-\beta,T)c(r+\delta-\beta-1,T)} \\
        &\cdot \norm{T'(x)}_{B(\mathcal{D}^{r+\delta-\beta},\mathcal{D}^{r+\delta-\beta-1})}^{2}\Bigr).
    \end{aligned}
\end{equation}
    We now turn to remaining cases. The resolvent identity implies that
    \begin{equation}\label{eq:lem:scalederivative:3}
    \begin{aligned}
        &\dbrac{T(x)}_{\pm}^{r}-\dbrac{T(y)}_{\pm}^{r} \\
        =&-\dbrac{T(x)}_{\pm}^{r}\Bigl(\dbrac{T(x)}_{\pm}^{-r}-\dbrac{T(y)}_{\pm}^{-r}\Bigr)\dbrac{T(y)}_{\pm}^{r}.
    \end{aligned}
\end{equation}
    If $r\in\IN$, we find that $(T\pm i)^{-r}\in AC(\IR,B(X,\mathcal{D}^{r}))$, and after taking the difference quotient limit using \eqref{eq:lem:scalederivative:3}, with derivative
    \begin{align}
        ((T\pm i)^{-r})'=-\sum_{j=0}^{r-1}(T\pm i)^{j-r}T'(T\pm i)^{-1-j},
    \end{align}
    and estimate
    \begin{equation}
    \begin{aligned}
        &\norm{((T\pm i)^{-r})'(x)}_{B(\mathcal{D}^{r},X)}^{2} \\
        \leq& C_{r}\sum_{j=0}^{r-1}\frac{C(j+1,T)C(r,T)}{c(r,T)}\norm{T'(x)}^{2}_{B(\mathcal{D}^{j+1},\mathcal{D}^j)}.
    \end{aligned}
\end{equation}
    If $r\notin\IN$, $r>0$, we have that for $\langle T\rangle^{r}\in AC(\IR,B(\mathcal{D}^{r+\epsilon},X))$, with derivative
    \begin{equation}
    \begin{aligned}
        &(\langle T\rangle^{r})' \\
        =&\frac{1}{\Gamma\Bigl(\frac{r}{2}\Bigr)}\int_{0}^{\infty}\int_{0}^{s}\langle T\rangle^{r}e^{-(s-u)T^{2}} \\
        &\cdot\Bigl(TT'+T'T\Bigr)\langle T\rangle^{r}e^{-uT^{2}}\Id u~ s^{\frac{r}{2}-1}e^{-s}\Id s,
    \end{aligned}
\end{equation}
    with estimate
    \begin{equation}
    \begin{aligned}
        &\norm{\Bigl(\langle T\rangle^{r}\Bigr)'(x)}_{B(\mathcal{D}^{r+\epsilon},X)}^{2} \\
        \leq& C_{r,\epsilon,\delta}\Bigl(\frac{C(1,T)}{c(r+\epsilon,T)}\norm{T'(x)}_{B(\mathcal{D},X)}^2 \\
        &+\frac{C(r+\delta-1,T)}{c(r+\epsilon,T)c(r+\delta,T)}\norm{T'(x)}_{B(\mathcal{D}^{r+\delta},\mathcal{D}^{r+\delta-1})}^{2}\Bigr),
    \end{aligned}
\end{equation}
    where $\delta\in(0,1)$ with $\delta\leq\gamma-r$.
\end{proof}

We come to the first result concerning the closedness of the operator $D$ and the domain of its adjoint $D^{\ast}$.
\begin{nota}
    Denote by $D_{\pm}$ the operators with domain $\dom D_{\pm}=H^1(\IR,H)\cap L^2(\IR,\h)$ given by
    \begin{align}
        D_{\pm}:=\pm\p+A.
    \end{align}
\end{nota}

 \begin{lem}\label{lem:ddomain}
    Assume that $A'\langle A_{-}\rangle^{-1}\in L^2_{loc}(\IR,B(H))$, and that
    \begin{align}
        \lim_{z\to\infty}\sigma_{0,0}(A',z)=0,
    \end{align}
    Then $D$ is closed with $\dom D^{\ast}=\dom D=H^1(\IR,H)\cap L^2(\IR,\h)$, with graph norm-estimates
    \begin{equation}
        \begin{aligned}
        &\norm{u}_{H^1(\IR,H)\cap L^2(\IR,\h)}^{2} \\
        \leq&\frac{C(1,A)+1}{1-\frac{(C(1,A)+1)\sigma_{0,0}(A',z)}{2}}\norm{D_{\pm}u}_{L^2(\IR,H)}^2\\
        &+\frac{(C(1,A)+1)(C(1,A)+1+z^2)\sigma_{0,0}(A',z)}{2-(C(1,A)+1)\sigma_{0,0}(A',z)}\norm{u}_{L^2(\IR,H)}^{2},
     \end{aligned}
    \end{equation}
    provided that $\sigma_{0,0}(A',z)$ is small enough, and
    \begin{align}
        \norm{D_{\pm}u}_{L^2(\IR,H)}^2+\norm{u}_{L^2(\IR,H)}^{2}\leq\left(\frac{2}{c(1,A)}+1\right)\norm{u}_{H^1(\IR,H)\cap L^2(\IR,\h)}^{2}.
    \end{align}
    In particular, the equivalence constants of the graph norm of $D_{\pm}$ with the standard norm on $H^1(\IR,H)\cap L^2(\IR,\h)$ is $\alpha$-controlled.
\end{lem}

\begin{proof}
    Consider the symmetric quadratic form $t_{0}$ given by
    \begin{align}
        t_{0}(u) :=\norm{u'}^{2}+\norm{A_{-}u}^{2}, \quad \dom t_{0}=H^{1}(\IR,H)\cap L^2(\IR,\h).
    \end{align}
    Because $A_{-}$ is self-adjoint, and in particular closed, it follows that $t_{0}$ is closed. Now consider the symmetric quadratic form $t$ with $\dom t=H^{1}(\IR,H)\cap L^2(\IR,\h)$,
    \begin{align}
        t(u):=\norm{u'}^{2}+\norm{Au}^{2}.
    \end{align}
    Since $A(x)$ and $A_{-}$ have uniformly equivalent graph norms it follows that also $t$ is closed. 
    In particular we have the graph-norm estimate
    \begin{align}
        \norm{u}_{H^1(\IR,H)\cap L^2(\IR,\h)}^{2}=t_{0}(u)+\norm{u}^{2}\leq(C(1,A)+1)(t(u)+\norm{u}^2).
    \end{align}
    
    Now consider the perturbation $p_{\pm}$ with $\dom p_{\pm}=H^{1}(\IR,H)\cap L^2(\IR,\h)$,
    \begin{align}
        p_{\pm}(u):=\mp\langle A'u,u\rangle
    \end{align}
    Then we have
    \begin{align}
        \left| p_{\pm}(u)\right|\leq\norm{\overline{\langle A_{-}\rangle^{-1}A'}(\p+z)^{-1}}_{B(L^2(\IR,H))}\norm{(\p+z)u}_{L^2(\IR,H)}\norm{\langle A_{-}\rangle u}_{L^2(\IR,H)},
    \end{align}
    and, by Lemma \ref{lem:normsobolevmultiplier} and Cauchy-Schwarz, we obtain
    \begin{align}
        \left| p_{\pm}(u)\right|\leq\frac{\sigma_{0,0}(A',z)}{2}\left(\norm{u'}^{2}+\norm{A_{-}u}^{2}+(1+z^2)\norm{u}^{2}\right).
    \end{align}
    It follows that
    \begin{align}
        \left| p_{\pm}(u)\right|\leq\frac{(C(1,A)+1)\sigma_{0,0}(A',z)}{2}t(u)+\frac{(C(A,1)+1+z^2)\sigma_{0,0}(A',z)}{2}\norm{u}^{2}.
    \end{align}
    Since $\sigma_{0,0}(A',z)\to 0$ as $z\to\infty$, $p_{\pm}$ is $t$-relatively bounded with bound less than $1$, we conclude by \cite{Kato}[Theorem 1.33 VI.1.6] that $q_{\pm}=t+p_{\pm}$ are closed symmetric forms with domain $\dom q_{\pm}=H^1(\IR,H)\cap L^2(\IR,H)$.

    On the other hand for $u\in H^1(\IR,H)\cap L^2(\IR,\h)$, we have
    \begin{align}
        \norm{D_{\pm}u}^2=q_{\pm}(u),
    \end{align}
    which implies that $D=D_{+}$ is closed on $H^1(\IR,H)\cap L^2(\IR,\h)$ and that the domain of $D^{\ast}=D_{-}$ must be $H^1(\IR,H)\cap L^2(\IR,\h)$. By using $t(u)\leq q_{\pm}(u)-|p_{\pm}(u)|$ and rearranging the estimates, we have the graph norm estimate
    \begin{equation}
        \begin{aligned}
       & t_{0}(u)+\norm{u}^{2} \\
        \leq&\frac{C(1,A)+1}{1-\frac{(C(1,A)+1)\sigma_{0,0}(A',z)}{2}}\norm{D_{\pm}u}^2\\
        &+\frac{(C(1,A)+1)(C(1,A)+1+z^2)\sigma_{0,0}(A',z)}{2-(C(1,A)+1)\sigma_{0,0}(A',z)}\norm{u}^{2}.
    \end{aligned}
    \end{equation}
    By Cauchy-Schwarz we also have the trivial estimate
    \begin{align}    \norm{D_{\pm}u}^2+\norm{u}^{2}\leq\left(\frac{2}{c(1,A)}+1\right)(t_{0}(u)+\norm{u}^{2}).
    \end{align}
\end{proof}

\begin{nota}
    In the following, let us write 
\begin{align}
    H_{-}:=D^{\ast}D,~H_{+}:=DD^{\ast}.
\end{align}
\end{nota}

As differential operators we have $H_{\pm}=-\p^{2}+A^2\pm A'$. We notice that for $u\in C_{c}^{\infty}(\IR)\otimes\h^2$ we have $\langle H_{\pm}u,u\rangle=\norm{D_{\pm}u}^{2}$, which implies the following corollary of Lemma \ref{lem:ddomain}.

\begin{cor}\label{cor:simplehpmdomain}
Assume that $A'\langle A_{-}\rangle^{-1}\in L^2_{loc}(\IR,B(H))$, and that
    \begin{align}
        \lim_{z\to\infty}\sigma_{0,0}(A',z)=0.
    \end{align}
    Then $\dom H_{\pm}^{\frac{1}{2}}=H^{1}(\IR,H)\cap L^2(\IR,\h)$, with
    \begin{align}
        \norm{H_{\pm}^{\frac{1}{2}}u}^2=\norm{D_{\pm}u}^{2},
    \end{align}
    where the right hand side satisfies the graph-norm estimates from Lemma \ref{lem:ddomain}.
\end{cor}

 For $s\in\IR$ denote
    \begin{align}
        \dbrac{\lambda}_{\pm}^{s}:=\begin{cases}\langle\lambda\rangle^{s},&s\notin\mathbb{Z},\\
        (\lambda\pm i)^{s},&s\in\mathbb{Z}.
        \end{cases}
    \end{align}

For a factorization related to the semigroup difference $e^{-tH_{-}}-e^{-tH_{+}}$ we will need that the closed operators $D_{\pm}$ are also well behaved on the Hilbert scale $\h^{\bullet}$. Naively one would consider the conjugation of $D_{\pm}$ by a power of $\langle A_{-}\rangle$, however in our setup it is more sensible to conjugate with powers of $\dbrac{A}_{\pm}$ instead. This fact also justifies why we needed to discuss the differentiability of $\dbrac{A}_{\pm}^{r}$. In any case we enter the realm of sectorial operators. We will call an operator sectorial only if its angle (i.e. the opening angle of the sector containing its numerical range with the real axis) is less than $\frac{\pi}{2}$.

We recall the following results from classical perturbation theory of sectorial forms and operators which are compiled from \cite{Kato}.

\begin{lem}\label{lem:formkato}
    Let $T$ be a non-negative operator in a Hilbert space $H$ with domain $\dom T$. By $t$ we denote the associated symmetric quadratic form with form domain $\dom t=\dom T^{\frac{1}{2}}$. Let $p$ be a quadratic form which is defined on $\dom t$ such that it is $b$-relative bounded by $t$ with $b<1$, i.e. there exists $a\geq 0$ such that for $u\in\dom t$,
    \begin{align}\label{eq:lem:annex:1}
        |p(u)|\leq bt(u)+a\norm{u}^{2}_{H}
    \end{align}
    Then the quadratic form $q:=t+p$, $\dom q=\dom t$ is $(\gamma,\theta)$-sectorial and closed with
    \begin{align}\label{eq:lem:annex:2}
        \theta=\arctan\left(\frac{b}{1-b}\right),~\gamma=-\frac{a}{1-b}.
    \end{align}
    In particular the numerical range of the $m$-sectorial operator $Q$ associated to $q$ is contained in the sector
    \begin{align}\label{eq:lem:annex:3}
        \Gamma:=\{z\in\IC:\operatorname{Re}(z)\geq\gamma,~\arg(z-\gamma)\leq\theta\}.
    \end{align}
    For $\mu\notin\Gamma$ the resolvent $(Q-\mu)^{-1}$ maps $H$ continuously into $\dom T^{\frac{1}{2}}$, equipped with its graph norm, with norm
    \begin{align}\label{eq:lem:annex:4}
        \norm{(Q-\mu)^{-1}}_{H\to\dom T^{\frac{1}{2}}}^{2}\leq R_{\mu}^{2}+\frac{R_{\mu}+(a+\operatorname{Re}\mu)_{+}R_{\mu}^{2}}{1-b},
    \end{align}
    where $R_{\mu}:=\norm{(Q-\mu)^{-1}}_{B(H)}$.
\end{lem}

\begin{proof}
    It follows from \cite{Kato}[Theorem 1.33, VI.1.6] that $q=t+p$ is indeed sectorial and closed, by comparing the estimates on the real and imaginary part of $q$ in the proof of loc. cit. (1.47) and (1.48), shows that $\gamma=-\frac{a}{1-b}$ is a vertex and $\theta=\arctan\left(\frac{b}{1-b}\right)$ a half-angle of the sector containing the numerical range of $q$, and is thus contained in $\Gamma$. By \cite{Kato}[Theorem 2.1. VI.2.1] $q$ induces a unique $m$-sectorial operator $Q$ such that $\dom Q\subseteq\dom q=\dom T^{\frac{1}{2}}$ with $\langle Qu,v\rangle=q(u,v)$, $u\in\dom Q$, $v\in\dom q$, and that the numerical range of $Q$ is also contained in $\Gamma$. Now let $\mu\notin\Gamma$. Then $\mu\in\rho(Q)$ and for $f\in H$ let $u:=(Q-\mu)^{-1}f$. So for $u\in\dom Q\subseteq\dom T^{\frac{1}{2}}$, and
    \begin{align}
        t(u)+p(u)-\mu\norm{u}^{2}=\langle f,u\rangle.
    \end{align}
    We take the real part and apply \eqref{eq:lem:annex:1}
    \begin{align}
        (1-b)t(u)\leq (a+\operatorname{Re}\mu)\norm{u}^{2}+\operatorname{Re}\langle f,u\rangle.
    \end{align}
    By Cauchy-Schwarz inequality and estimating $\norm{u}\leq R_{\mu}\norm{f}$ we obtain
    \begin{align}
        t(u)\leq\frac{(a+\operatorname{Re}\mu)_{+}R_{\mu}^{2}+R_{\mu}}{1-b}\norm{f}^{2}.
    \end{align}
    If we equip $\dom T^{\frac{1}{2}}$ with its graph norm $\norm{u}_{\dom T^{\frac{1}{2}}}^{2}=\norm{u}^{2}+t(u)$, we arrive at
    \begin{align}
        \norm{u}_{\dom T^{\frac{1}{2}}}^{2}\leq \left(R_{\mu}^{2}+\frac{R_{\mu}+(a+\operatorname{Re}\mu)_{+}R_{\mu}^{2}}{1-b}\right)\norm{f}^{2},
    \end{align}
    which gives \eqref{eq:lem:annex:4}.
\end{proof}

\begin{lem}\label{lem:sectorialextension}
    Assume the operator function $A$ satisfies Hypothesis \ref{hyp:mainhyp}. Then for $s\in[0,\alpha)$ there exists an $m$-sectorial operator $T_{s}=T_{s}^{\pm}$ with sector $\Gamma_{s}$ for which vertex and angle are $\alpha$-controlled, and with $\dom T_{s}\subseteq\dom H_{\pm}^{\frac{1}{2}}$, such that if $-\mu\notin\Gamma_{s}\cup[0,\infty)$, for $s\in\IN$, the operator $S_{s}(\mu)=\dbrac{A}^{-s}_{+}(H_{\pm}+\mu)^{-1}\dbrac{A}^{s}_{+}$, defined on $\h^{s}$, admits the bounded extension $(T_{s}+\mu)^{-1}$. \\ 
    Also, $\operatorname{rg}(H_{\pm}+\mu)^{-1}\dbrac{A}^{-s}_{-}\subseteq\h^{s}$, and the adjoint $T_{s}^{\ast}$ is also $m$-sectorial with sector $\Gamma_{s}$ and with $\dom T_{s}^{\ast}\subseteq\dom H_{\pm}^{\frac{1}{2}}$, and
    \begin{align}
        \dbrac{A}^{s}_{-}(H_{\pm}+\mu)^{-1}\dbrac{A}^{-s}_{-}=(T_{s}^{\ast}+\mu)^{-1}.
    \end{align}
\end{lem}

\begin{proof}
   
    Define the operators in $H$ given by
    \begin{equation}\label{eq:lem:sectorialextension:0}
        \begin{aligned}
        V_{2,s}(x)&:=\overline{\dbrac{A}^{s}_{-}(x)(\dbrac{A}^{-s}_{-})'(x)}, \\
        V_{1,s}(x)&:=\overline{\dbrac{A}^{-s}_{+}(x)(\dbrac{A}^{s}_{+})'(x)}=-V_{2,s}(x)^{\ast},
    \end{aligned}
    \end{equation}
    where the last equality follows from $\overline{S}=S^{\ast\ast}$, and \eqref{eq:lem:scalederivative:3}, after taking the difference quotient limit.
    
    If $s\in\IN$ then there is a constant $C_{s}$, such that by Lemma \ref{lem:scalederivative} we have
    \begin{align}
        \norm{V_{i,s}(x)}^{2}_{B(H)}\leq C_{s}\sum_{j=0}^{s-1}\frac{C(j+1,A)}{c(j,A)c(s,A)^{2}}\norm{A'(x)}^{2}_{B(\h^{j+1},\h^j)}.
    \end{align}
    and so
    \begin{align}
        z^{-1}\sup_{x\in\IR}\int_{x}^{x+z^{-1}}\norm{V_{i,s}(y)}^{2}_{B(H)}\Id y\leq C_{s}\sum_{j=0}^{s-1}\frac{C(j+1,A)}{c(j,A)c(s,A)^{2}}\sigma_{j}(A',z)\xrightarrow{z\to\infty}0.
    \end{align}
    If $s\notin\IN$, then by Lemma \ref{lem:scalederivative} we have for $\epsilon,\delta>0$ small enough, with the understanding that if $a<0$ we interpret $\h^{a}$ as $\left(\h^{-a}\right)'$ with duality with respect to the inner product in $H$,
    \begin{equation}\label{eq:lem:sectorialextension:3}
        \begin{split}
             &\norm{V_{2,s}(x)\langle A_{-}\rangle^{-\epsilon}}_{B(H)}^{2} \\
        \leq& C_{s,\epsilon,0,\delta}\bigg(\left(\frac{C(s,A)C(1,A)}{c(\epsilon+\delta,A)c(s,A)}+\frac{C(s,A)}{C(1,A)c(\epsilon+\delta,A)c(s,A)}\right)\norm{A'(x)}_{B(\h, H)}^2 \\ 
    &+\frac{C(s+\delta,A)C(s,A)}{c(s+\delta-1,A)c(\epsilon+\delta,A)c(s,A)}\norm{A'(x)}_{B(\h^{s+\delta},\h^{s+\delta-1})}^{2}\bigg),
        \end{split}
    \end{equation}
    We also have
    \begin{equation}
        \begin{split}
          &\norm{V_{1,s}(x)\langle A_{-}\rangle^{-\epsilon-\delta}}_{B(H)}^{2} \\
        =&\norm{\langle A_{-}\rangle^{-\epsilon-\delta}V_{2,s}(x)}_{B(H)}^{2} \\
        \leq& C_{s,\epsilon,\epsilon+\delta,\delta}\bigg(\left(\frac{C(s-\epsilon-\delta,A)C(1,A)}{c(s-\epsilon-\delta,A)}+\frac{C(s-\epsilon-\delta,A)}{C(1,A)c(s-\epsilon-\delta,A)}\right)\\
        &\cdot\norm{A'(x)}_{B(\h,H)}^2 +\frac{C(s-\epsilon,A)C(s-\epsilon-\delta,A)}{c(s-\epsilon-1,A)c(s-\epsilon-\delta,A)}\norm{A'(x)}_{B(\h^{s-\epsilon},\h^{s-\epsilon-1})}^{2}\bigg),   
        \end{split}
    \end{equation}
    and so
    \begin{equation}
        \begin{aligned} 
        &z^{2\epsilon-1}\sup_{x\in\IR}\int_{x}^{x+z^{-1}}\norm{V_{2,s}(y)\langle A_{-}\rangle^{-\epsilon}}^{2}_{B(H)}\Id y\\
        \leq& C_{s,\epsilon,0,\delta}\bigg(\left(\frac{C(s,A)C(1,A)}{c(\epsilon+\delta,A)c(s,A)}+\frac{C(s,A)}{C(1,A)c(\epsilon+\delta,A)c(s,A)}\right)\sigma_{0,\epsilon}(A',z)\\
        &+\frac{C(s+\delta,A)C(s,A)}{c(s+\delta-1,A)c(\epsilon+\delta,A)c(s,A)}\sigma_{s-\epsilon-1,\epsilon}(A',z)\bigg)\xrightarrow{z\to\infty}0,
    \end{aligned}
    \end{equation}
    and
    \begin{equation}
        \begin{aligned}
&z^{2(\epsilon+\delta)-1}\sup_{x\in\IR}\int_{x}^{x+z^{-1}}\norm{V_{1,s}(y)\langle A_{-}\rangle^{-\epsilon-\delta}}^{2}_{B(H)}\Id y \\
\leq &C_{s,\epsilon,\epsilon+\delta,\delta}\bigg(\left(\frac{C(s-\epsilon-\delta,A)C(1,A)}{c(s-\epsilon-\delta,A)}+\frac{C(s-\epsilon-\delta,A)}{C(1,A)c(s-\epsilon-\delta,A)}\right)\sigma_{0,\epsilon+\delta}(A',z)\\
&+\frac{C(s-\epsilon,A)C(s-\epsilon-\delta,A)}{c(s-\epsilon-1,A)c(s-\epsilon-\delta,A)}\sigma_{s-\epsilon-1,\epsilon+\delta}(A',z)\bigg)\xrightarrow{z\to\infty}0.
    \end{aligned}
    \end{equation}
    It follows from Lemma \ref{lem:normsobolevmultiplier} and from Lemma \ref{lem:ddomain} that for $s\in\IN$
    \begin{align}
        \norm{V_{i,s}(|D_{\pm}|+z)^{-1}}_{B(L^2(\IR,H))}\leq C\norm{V_{i,s}(\p+z)^{-1}}_{B(L^2(\IR,H))}\xrightarrow{z\to\infty} 0,
    \end{align}
    and for $s\notin\IN$,
    \begin{equation}
         \begin{aligned}
        &\norm{V_{2,s}(|D_{\pm}|+z)^{-1}}_{B(L^2(\IR,H))}\\
        \leq& C'\norm{V_{2,s}\langle A_{-}\rangle^{-\epsilon}(\p+z)^{-1+\epsilon}}_{B(L^2(\IR,H))}\xrightarrow{z\to\infty} 0,\\
        &\norm{V_{1,s}(|D_{\pm}|+z)^{-1}}_{B(L^2(\IR,H))}\\
        \leq& C''\norm{V_{1,s}\langle A_{-}\rangle^{-\epsilon-\delta}(\p+z)^{-1+\epsilon+\delta}}_{B(L^2(\IR,H))}\xrightarrow{z\to\infty} 0,
    \end{aligned}
    \end{equation}
    where $C,C'$ and $C''$ are $\alpha$-controlled quantities. In any case $V_{i,s}$ is $0$-relatively bounded by $D_{\pm}$. So the quadratic form
    \begin{equation}
        \begin{aligned}
        p_{s}(f,g):=&\pm\left\langle V_{1,s}f,D_{\pm}g\right\rangle_{L^2(\IR,H)}\pm\left\langle D_{\pm}f,V_{2,s}g\right\rangle_{L^2(\IR,H)}\\
        &+\left\langle V_{1,s}f,V_{2,s}g\right\rangle_{L^2(\IR,H)},
    \end{aligned}
    \end{equation}
    is $0$-relatively bounded by the quadratic form $t(f,g):=\langle D_{\pm}f,D_{\pm}g\rangle_{L^2(\IR,H)}$. In particular by Lemma \ref{lem:formkato} the quadratic form $q_{s}:=t+p_{s}$ is sectorial with sector $\Gamma_{s}$, which has $\alpha$-controlled vertex and angle, and the $m$-sectorial operator $T_{s}$ associated with $q_{s}$ satisfies that the resolvent $(T_{s}+\mu)^{-1}$ maps $H$ continuously to $\dom D_{\pm}$ for $-\mu\notin\Gamma_{s}$. By \cite{Kato}[Theorem 2.5, VI.2.1] and the fact that also $p_{s}^{\ast}$ is $0$-relatively bounded by $t$, it follows that the $m$-sectorial operator $T_{s}^{\ast}$ is associated with the form $q_{s}^{\ast}$ with the same sector $\Gamma_{s}$.

    We find for $f,g\in C^{\infty}_{c}(\IR)\otimes\h^{s}$,
    \begin{equation}\label{eq:lem:sectorialextension:1}
        \begin{aligned}
        &q_{s}(f,g)=\langle T_{s}f,g\rangle_{L^2(\IR,H)}=\langle D_{\pm}f,D_{\pm}g\rangle_{L^2(\IR,H)}\pm\left\langle V_{1,s}f,D_{\pm}g\right\rangle_{L^2(\IR,H)}\\
        &\pm\left\langle D_{\pm}f,V_{2,s}g\right\rangle_{L^2(\IR,H)}\pm\left\langle V_{1,s}'f,V_{2,s}g\right\rangle_{L^2(\IR,H)}\\
        =&\langle D_{\pm}f,D_{\pm}g\rangle_{L^2(\IR,H)}+\left\langle\left[\pm\p,\dbrac{A}^{s}_{+}\right]f,\dbrac{A}^{-s}_{-}D_{\pm}g\right\rangle_{L^2(\IR,H)}\\
        &+\left\langle\dbrac{A}^{s}_{+}D_{\pm}f,\left[\pm\p,\dbrac{A}^{-s}_{-}\right]g\right\rangle_{L^2(\IR,H)}\\
        &+\left\langle\left[\pm\p,\dbrac{A}^{s}_{+}\right]f,\left[\pm\p,\dbrac{A}^{-s}_{-}\right]g\right\rangle_{L^2(\IR,H)}\\
        =&\left\langle D_{\pm}\dbrac{A}^{s}_{+}f,D_{\pm}\dbrac{A}^{-s}_{-}g\right\rangle_{L^2(\IR,H)}.
    \end{aligned}
    \end{equation}
    For $f\in L^2(\IR,H)$ we have that $u=(T_{s}+\mu)^{-1}f$, if and only if $u\in \dom q_{s}$ and for all $g\in\dom q_{s}$,
    \begin{align}
        \mu\langle u,g\rangle_{L^2(\IR,H)}+q_{s}(u,g)=\langle f,g\rangle_{L^2(\IR,H)}.
    \end{align}
    On the other hand we have for $f\in\h^{s}$ and $v:=S_{s}(\mu)f\in\dbrac{A}^{-s}_{+}\left(\dom H_{\pm}\right)\subset\dom q_{s}$, and $h\in\dbrac{A}_{-}^{s}\left(C^{\infty}_{c}(\IR)\otimes\h^{s}\right)\subset\dom q_{s}$,
    \begin{equation}\label{eq:lem:sectorialextension:2}
        \begin{aligned}
        &~\left\langle\dbrac{A}_{+}^{s}f,h\right\rangle_{L^2(\IR,H)}=\left\langle(H_{\pm}+\mu)\dbrac{A}_{+}^{s}v,h\right\rangle_{L^2(\IR,H)},\\
        \Rightarrow&~\left\langle f,\dbrac{A}_{-}^{s}h\right\rangle_{L^2(\IR,H)}=\mu\left\langle v,\dbrac{A}_{-}^{s}h\right\rangle_{L^2(\IR,H)}\\
        &~+\left\langle D_{\pm}\dbrac{A}_{+}^{s}v,D_{\pm}h\right\rangle_{L^2(\IR,H)},
    \end{aligned}
    \end{equation}
    and thus for all $g\in C^{\infty}_{c}(\IR)\otimes\h^{s}$ with $h:=\dbrac{A}_{-}^{s}g$, and by \eqref{eq:lem:sectorialextension:1},
    \begin{align}
        \left\langle f,g\right\rangle_{L^2(\IR,H)}=\mu\left\langle v,g\right\rangle_{L^2(\IR,H)}+q_{s}(v,g),
    \end{align}
    which implies that $v=u$. So $(T_{s}+\mu)^{-1}$ is a (bounded) extension of $S_{s}(\mu)$.

    Now let $n\in\IN$, and let $\chi_{n}(x):=\one_{[-n,n]}(x)$, $x\in\IR$. For $f,g\in L^2(\IR,H)$ we have
    \begin{equation}
        \begin{aligned}
        &\left\langle\dbrac{A}^{s}_{-}\chi_{n}(A)(H_{\pm}+\mu)^{-1}\dbrac{A}^{-s}_{-}f,g\right\rangle_{L^2(\IR,H)}\\
        =&\left\langle f,(T_{s}+\mu)^{-1}\chi_{n}(A)g\right\rangle_{L^2(\IR,H)}=\left\langle\chi_{n}(A)(T_{s}^{\ast}+\mu)^{-1}f,g\right\rangle_{L^2(\IR,H)},
    \end{aligned}
    \end{equation}
    so $\dbrac{A}^{s}_{-}\chi_{n}(A)(H_{\pm}+\mu)^{-1}\dbrac{A}^{-s}_{-}=\chi_{n}(A)(T_{s}^{\ast}+\mu)^{-1}$, and we may take the limit in SOT as $n\to\infty$. Because $\dbrac{A}^{s}_{-}$ is closed, it follows that $(H_{\pm}+\mu)^{-1}\dbrac{A}^{-s}_{-}f\in\h^{s}$, and
    \begin{align}
        \dbrac{A}^{s}_{-}(H_{\pm}+\mu)^{-1}\dbrac{A}^{-s}_{-}=(T_{s}^{\ast}+\mu)^{-1}.
    \end{align}
\end{proof}

We used conjugation by powers of $\dbrac{A}$ instead of $\langle A_{-}\rangle$ in order to obtain Kato-Rellich type estimates on the relevant quadratic forms, ensuring their sectoriality. In the factorization in Proposition \ref{prop:boundedfactors} below we need to return to conjugation by powers of $\langle A_{-}\rangle$, which motivates the next lemma.

\begin{lem}\label{lem:factorh1bounded}
Let $s\in[0,\alpha-1]$. Then the operator $X_{s}=\langle A_{-}\rangle^{s}\dbrac{A}^{-s}_{-}$ admits a bounded extension as an operator from $\dom H_{0}^{\frac{1}{2}}$ to itself, and for $\mu\geq\mu_{0}$, where $\mu_{0}$ is $\alpha$-controlled, the operator norm
\begin{align}
    \norm{\overline{(H_{0}+\mu)^{\frac{1}{2}}X_{s}(H_{0}+\mu)^{-\frac{1}{2}}}}_{B(L^2(\IR,H))}
\end{align}
is $\alpha$-controlled.
\end{lem}

\begin{proof}
    We have to show that the following quantity is uniformly $\alpha$-controlled for $f\in\dom H_{0}^{\frac{1}{2}}$,
    \begin{align}\label{eq:lem:factorh1bounded:1}
        \frac{\norm{\langle A_{-}\rangle^{s}\left(\dbrac{A}_{-}^{-s}f\right)'}^{2}+\norm{\langle A_{-}\rangle^{s+1}\dbrac{A}_{-}^{-s}f}^{2}+\mu\norm{\langle A_{-}\rangle^{s}\dbrac{A}_{-}^{-s}f}^{2}}{\norm{f'}^{2}+\norm{A_{-}f}^{2}+\mu\norm{f}^{2}}.
    \end{align}
    We note that the second and third summand of the numerator can be bounded using the uniform graph norm equivalence of $\langle A(x)\rangle^{s}$ with $\h^{s}$, i.e.
    \begin{equation}
        \begin{aligned}
        \norm{\langle A_{-}\rangle^{s+1}\dbrac{A}_{-}^{-s}f}&\leq\frac{C(s+1,A)}{c(1,A)}\norm{f}_{L^2(\IR,\h)},\\
        \norm{\langle A_{-}\rangle^{s}\dbrac{A}_{-}^{-s}f}&\leq C(s,A)\norm{f}_{L^2(\IR,H)}.
    \end{aligned}
    \end{equation}
    For the first summand we note,
    \begin{align}
        \left(\dbrac{A}_{-}^{-s}f\right)'=\dbrac{A}_{-}^{-s}V_{2,s}f+\dbrac{A}_{-}^{-s}f'.
    \end{align}
    We have the estimate
    \begin{align}
        \norm{\langle A_{-}\rangle^{s}\dbrac{A}_{-}^{-s}f'}\leq C(s,A)\norm{f'},
    \end{align}
    and by the proof of Lemma \ref{lem:sectorialextension}, we have for $s\in\IN$,
    \begin{align}
        \norm{\langle A_{-}\rangle^{s}\dbrac{A}_{-}^{-s}V_{2,s}f}\leq C(s,A)\norm{V_{2,s}(\p+1)^{-1}}_{B(L^2(\IR,H))}\left(\norm{f'}^{2}+\norm{f}^{2}\right),
    \end{align}
    which is $\alpha$-controlled, and for $s\notin\IN$, and $\epsilon>0$ small enough,
    \begin{equation}
        \begin{split}
             &\norm{\langle A_{-}\rangle^{s}\dbrac{A}_{-}^{-s}V_{2,s}f}^2\\
             \leq &C(s,A)^2\norm{V_{2,s}\langle A_{-}\rangle^{-\epsilon}(\p+1)^{-1+\epsilon}}^{2}_{B(L^2(\IR,H))}\left(\norm{f'}^{2}+\norm{A_{-}f}^{2}+\norm{f}^{2}\right), 
        \end{split}
    \end{equation}
    which is also $\alpha$-controlled by the proof of Lemma \ref{lem:sectorialextension}. It follows that the operator norm \eqref{eq:lem:factorh1bounded:1} is $\alpha$-controlled.
\end{proof}

We arrive at the main result of this section which shows that sufficiently high powers of the resolvent of the operators $H_{\pm}$ map continuously into $H^{1}(\IR,\h^{\alpha-1})\cap L^2(\IR,\h^{\alpha})$.

\begin{prop}\label{prop:boundedfactors}
    Let $N=\lfloor\alpha\rfloor$. Then there exists $\mu_{0}>0$ which is $\alpha$-controlled, such that the operator 
    \begin{align}
        (H_{0}+\mu)^{\frac{1}{2}}\langle A_{-}\rangle^{\alpha-1}(H_{\pm}+\mu)^{-N},
    \end{align}
    is densely defined and has a bounded operator extension in $L^2(\IR,H)$ for $\mu\geq\mu_{0}$ and such that the operator norm its bounded extension is $\alpha$-controlled.
\end{prop}

\begin{proof}
    For $s\in[0,\alpha-1]$ Lemma \ref{lem:sectorialextension} implies
    \begin{align}\label{eq:prop:boundedfactors:1}
        \dbrac{A}^{s}(H_{\pm}+\mu)^{-1}\dbrac{A}^{-s}=(T_{s}^{\ast}+\mu)^{-1}.
    \end{align}
    Since $(T_{s}^{\ast}+\mu)^{-1}$ maps $L^2(\IR,H)$ boundedly into $\dom D_{\pm}=H^{1}(\IR,H)\cap L^2(\IR,\dom A_{-})$ with $\alpha$-controlled operator norm, by Lemma \ref{lem:sectorialextension} and Lemma \ref{lem:ddomain}, it follows that the operator
    \begin{align}\label{eq:prop:boundedfactors:2}
        (H_{0}+\mu)^{\frac{1}{2}}\dbrac{A}^{s}_{-}(H_{\pm}+\mu)^{-1}\dbrac{A}^{-s}_{-},
    \end{align}
    is bounded. We thus have the following factorization of bounded operators,
    \begin{equation}
        \begin{split}
             &(H_{0}+\mu)^{\frac{1}{2}}\langle A_{-}\rangle^{\alpha-1}(H_{\pm}+\mu)^{-N} \\
             =&\left[(H_{0}+\mu)^{\frac{1}{2}}\langle A_{-}\rangle^{\alpha-1}\dbrac{A}^{1-\alpha}_{-}(H_{0}+\mu)^{-\frac{1}{2}}\right] \\
             &\left[(H_{0}+\mu)^{\frac{1}{2}}\dbrac{A}^{\alpha-1}_{-}(H_{\pm}+\mu)^{-1}\dbrac{A}^{1-\alpha}_{-}\right] \\
             &\left[\dbrac{A}^{\alpha-1}_{-}(H_{\pm}+\mu)^{-1}\dbrac{A}_{-}^{1-N}\right]\prod_{j=0}^{N-2}\left[\dbrac{A}^{j+1}_{-}(H_{\pm}+\mu)^{-1}\dbrac{A}_{-}^{-j}\right].     
        \end{split}
    \end{equation}
    Each of the operators in $[]$-brackets possesses a bounded extension by Lemma \ref{lem:factorh1bounded} and \eqref{eq:prop:boundedfactors:2} with $\alpha$-controlled operator norm.
\end{proof}

\subsection{Proof of the trace-class membership}

The goal of this section is to show that 
\begin{align}\label{eq:semigroupdifference}
        e^{-tD^{\ast}D}-e^{-tDD^{\ast}}\in S^{1}(L^2(\IR,H)).
    \end{align}
    The proof proceeds in three steps.
    First, we establish a Hilbert-Schmidt factorization in Lemma \ref{lem:hilbertschmidtfactor}. Next, we use this factorization to obtain trace-class estimates in Corollary \ref{cor:traceclassfactor}.
Finally, a Duhamel type formula allows us to factor the difference of heat semigroups associated with $D^*D$ and $DD^*$ into
bounded and trace-class operators, which 
yields \eqref{eq:semigroupdifference} in Theorem \ref{thm:heatcomparable}.\\
The following Lemma is a slight generalization and correction of the proof of\\ \cite{GLMST}[Lemma 4.6] for the case $\alpha\geq 1$. \\
Throughout this section, we use the following version of polar decomposition
\begin{align}
    T=|T^{\ast}|^{\frac{1}{2}}U_{T}|T|^{\frac{1}{2}},
\end{align}
where $U_{T}$ is a suitable partial isometry that depends measurably on $T$.

\begin{lem}\label{lem:hilbertschmidtfactor}
    Assume Hypothesis \ref{hyp:mainhyp}. Let $\rho\in\left(\frac{1}{2},1\right]$, $\sigma\in\left[\frac{1}{2},\alpha-\frac{1}{2}\right]$ and $\mu\geq 1$. Then we have
    \begin{equation}\label{eq:lem:hilbertschmidtfactor:1}
        \begin{aligned}
        S_{\mu}(\rho):=\left|\langle A_{-}\rangle^{\sigma-\alpha}A'\langle A_{-}\rangle^{-\sigma}\right|^{\frac{1}{2}}\langle A_{-}\rangle^{\rho-\frac{1}{2}}(H_{0}+\mu)^{-\frac{\rho}{2}}\in S^{2}(L^2(\IR,H)),\\
        T_{\mu}(\rho):=\left|\langle A_{-}\rangle^{-\sigma}(A')^{\ast}\langle A_{-}\rangle^{\sigma-\alpha}\right|^{\frac{1}{2}}\langle A_{-}\rangle^{\rho-\frac{1}{2}}(H_{0}+\mu)^{-\frac{\rho}{2}}\in S^{2}(L^2(\IR,H)),
    \end{aligned}
    \end{equation}
    and
    \begin{align}
        \left\|S_{\mu}(\rho)\right\|_{S^2(L^2(\IR,H))}^2, \left\|T_{\mu}(\rho)\right\|_{S^2(L^2(\IR,H))}^2\leq C_{\rho}\tau_{\alpha}(A').
    \end{align}
\end{lem}

\begin{proof}
 Hypothesis \ref{hyp:mainhyp} guaranties that both $t\mapsto V(t)=\langle A_{-}\rangle^{\sigma - \alpha}A'(t)\langle A_{-}\rangle^{-\sigma}$, $t\mapsto V(t)^{\ast}=\langle A_{-}\rangle^{-\sigma}(A'(t))^{\ast}\langle A_{-}\rangle^{\sigma-\alpha}\in L^1(\IR,S^{1}(H))$, and thus also $|V|$ and $|V^{\ast}|$ are in $L^1(\IR,S^1(H))$ with norm bounded by $\tau(A')$. Let 
\begin{equation}
    W:=\int_{\IR}|V(t)|\Id t\in S^1(H),
\end{equation}
for which $\left\|W\right\|_{S^1(H)}\leq\tau(A')$. By functional calculus and the Fourier transform, we have that the integral kernel of $(H_{0}+1)^{-\frac{\rho}{2}}$, denoted by $(H_{0}+1)^{-\frac{\rho}{2}}(s,t)$, satisfies
\begin{align}\label{eq:lem:hilbertschmidtfactor:2}
    (H_{0}+1)^{-\frac{\rho}{2}}(s,t)=\frac{1}{2\pi}\int_{\IR}\int_{\sigma(A_{-})}e^{i(s-t)\xi}(\xi^2+\lambda^2+1)^{-\frac{\rho}{2}}\Id E_{A_{-}}(\lambda)\Id\xi,
\end{align}
where $\xi,s,t\in\IR$ and $s\neq t$. Then
\begin{equation}\label{eq:lem:hilbertschmidtfactor:3}
    \begin{aligned}
        &\left\|S_{1}(\rho)\right\|_{S^2(L^2(\IR,H))}^2\\
        =&\Tr_{L^2(\IR,H)}\left((H_{0}+1)^{-\frac{\rho}{2}}\langle A_{-}\rangle^{\rho-\frac{1}{2}}|V|\langle A_{-}\rangle^{\rho-\frac{1}{2}}(H_{0}+1)^{-\frac{\rho}{2}}\right)\\
        =&\int_{\IR^2}\left\||V(t)|^{\frac{1}{2}}\langle A_{-}\rangle^{\rho-\frac{1}{2}}(H_{0}+1)^{-\frac{\rho}{2}}(t,s)\right\|_{S^{2}(H)}^{2}\Id s\Id t\\
        =&\int_{\IR}\left\|W^{\frac{1}{2}}\langle A_{-}\rangle^{\rho-\frac{1}{2}}(H_{0}+1)^{-\frac{\rho}{2}}(0,s)\right\|_{S^{2}(H)}^{2}\Id s,
  \end{aligned}
\end{equation}
where the last line follows from translation invariance of $H_0$, 
a change of variables in the $s$-integral,
Fubini's Theorem and the definition of $W$. \\
Combining equation \eqref{eq:lem:hilbertschmidtfactor:2} with equation \eqref{eq:lem:hilbertschmidtfactor:3} yields
\begin{equation}
    \begin{aligned}
        &\int_{\IR}\left\|\frac{1}{2\pi}\int_{\IR}\int_{\sigma(A_{-})}e^{is\xi}(\xi^2+\lambda^2+1)^{-\frac{\rho}{2}}\langle\lambda\rangle^{\rho-\frac{1}{2}}W^{\frac{1}{2}}\Id E_{A_{-}}(\lambda)\Id\xi\right\|_{S^{2}(H)}^{2}\Id s\\
        =&\int_{\sigma(A_{-})}\left\|s\mapsto\frac{1}{2\pi}\int_{\IR}e^{is\xi}(\xi^{2}+\lambda^2+1)^{-\frac{\rho}{2}}\Id\xi\right\|_{L^2(\IR)}^{2}\\
        &\langle \lambda\rangle^{2\rho-1}\tr_{H}\left(W \Id E_{A_{-}}(\lambda)\right)\\                           
\leq&\tau(A')\sup_{\lambda\in\IR}\langle\lambda\rangle^{2\rho-1}\frac{1}{2\pi}\int_{\IR}(\xi^2+\lambda^2+1)^{-\rho}d\xi \\
=& \frac{1}{2\pi}\int_{\IR}(\xi^2+1)^{-\rho}d\xi~\tau(A'),
    \end{aligned}
\end{equation}
with the first equality being derived from the fact that the joint spectral measure of the pair of self-adjoint operators $(A_-, A_-)$ is supported on the diagonal. Finally we remark that the operator $(H_{0}+1)^{\frac{\rho}{2}}(H_{0}+\mu)^{-\frac{\rho}{2}}$ is bounded in operator norm by $1$ for $\mu\geq 1$, and so the result follows for $S_{\mu}(\rho)$. If we replace $V$ by $V^{\ast}$, the argument for $T_{\mu}(\rho)$ is analogous.
\end{proof}

\begin{cor}\label{cor:traceclassfactor}
Assume Hypothesis \ref{hyp:mainhyp}. Let $\rho,\rho'\in\left(\frac{1}{2},1\right]$, $\sigma\in\left[\frac{1}{2},\alpha-\frac{1}{2}\right]$ and $\mu\geq 1$. Then we have
\begin{equation}\label{eq:cor:traceclassfactor:1}
        \begin{aligned}
            R:=\langle A_{-}\rangle^{\rho'+\sigma-\frac{1}{2}-\alpha}(H_{0}+\mu)^{-\frac{\rho'}{2}}A'\langle A_{-}\rangle^{\rho-\sigma-\frac{1}{2}}(H_{0}+\mu)^{-\frac{\rho}{2}}\in S^{1}(L^2(\IR,H)),\\
            R^{\ast}=\langle A_{-}\rangle^{\rho-\sigma-\frac{1}{2}}(H_{0}+\mu)^{-\frac{\rho}{2}}A'\langle A_{-}\rangle^{\rho'+\sigma-\frac{1}{2}-\alpha}(H_{0}+\mu)^{-\frac{\rho'}{2}}\in S^{1}(L^2(\IR,H)).
        \end{aligned}
    \end{equation}
    Both terms are bounded in $S^1(L^2(\IR,H))$-norm by $C_{\rho}\tau_{\alpha}(A')$, where $C_{\rho}$ is a constant only depending on $\rho$.
\end{cor}

\begin{proof}
    Since $A'$ is symmetric with domain containing $\dom H_{0}^{\frac{1}{2}}$, both operators in \eqref{eq:cor:traceclassfactor:1} are bounded and the second statement follows from the first by taking adjoints. The polar decomposition
    \begin{align}
    T=|T^{\ast}|^{\frac{1}{2}}U_{T}|T|^{\frac{1}{2}},
\end{align}
with $T=\langle A_{-}\rangle^{\sigma-\alpha}A'\langle A_{-}\rangle^{-\sigma}$ gives $R=T_{\mu}^{\ast}(\rho')U_{T}S_{\mu}(\rho)$, with the Hilbert-Schmidt operators $T_{\mu}(\rho')$ and $S_{\mu}(\rho)$ from Lemma \ref{lem:hilbertschmidtfactor}.
\end{proof}

We come to the main result of this section. The key idea here is to rewrite the semigroup difference \eqref{eq:semigroupdifference} via a Duhamel type formula as a Bochner integral of trace-class operators. That the integrand is indeed (absolutely integrable) trace-class valued follows from factorizing into bounded operators of the type from Proposition \ref{prop:boundedfactors} and trace-class factors of the type from Corollary \ref{cor:traceclassfactor}.

\begin{thm}\label{thm:heatcomparable}
    Assume Hypothesis \ref{hyp:mainhyp}, and let $t>0$. Then
    \begin{align}
        e^{-tD^{\ast}D}-e^{-tDD^{\ast}}\in S^{1}(L^2(\IR,H)).
    \end{align}
    Moreover precisely, let $N=\lfloor\alpha\rfloor$. Then there exists $\alpha$-controlled $\mu_{0}>0$, such that for $\mu\geq\mu_{0}$ we have the $S^{1}(L^2(\IR,H))$-valued Bochner integral
    \begin{align}
        e^{-tD^{\ast}D}-e^{-tDD^{\ast}}=2\int_{0}^{\frac{t}{2}}Y_{1}(s,\mu)\Id s+2\int_{\frac{t}{2}}^{t}Y_{2}(s,\mu)\Id s,
    \end{align}
    where
    \begin{equation}\label{eq:thm:heatcomparable:1}
    \begin{aligned}
        Y_{1}(s,\mu)=(D^{\ast}D+\mu)^{\frac{1}{2}}e^{-sD^{\ast}D}W_{\mu}R^{\ast}_{\mu}V_{\mu}(DD^{\ast}+\mu)^{N}e^{-(t-s)DD^{\ast}},\\
        Y_{2}(s,\mu)=(D^{\ast}D+\mu)^{N}e^{-sD^{\ast}D}V_{\mu}'R_{\mu} W_{\mu}'(DD^{\ast}+\mu)^{\frac{1}{2}}e^{-(t-s)DD^{\ast}},
    \end{aligned}
    \end{equation}
    with
    \begin{align}
        R_{\mu}=(H_{0}+\mu)^{-\frac{1}{2}}\langle A_{-}\rangle^{1-\alpha}A'(H_{0}+\mu)^{-\frac{1}{2}}
    \end{align}
    and
    \begin{equation}
        \begin{aligned}
        W_{\mu}&=\overline{(D^{\ast}D+\mu)^{-\frac{1}{2}}(H_{0}+\mu)^{\frac{1}{2}}}, \\
        W_{\mu}'&=(H_{0}+\mu)^{\frac{1}{2}}(DD^{\ast}+\mu)^{-\frac{1}{2}},\\
        V_{\mu}&=(H_{0}+\mu)^{\frac{1}{2}}\langle A_{-}\rangle^{\alpha-1}(DD^{\ast}+\mu)^{-N}, \\
        V_{\mu}'&=\left((H_{0}+\mu)^{\frac{1}{2}}\langle A_{-}\rangle^{\alpha-1}(D^{\ast}D+\mu)^{-N}\right)^{\ast}.
    \end{aligned}
    \end{equation}
    All the operator $V_{\mu},V_{\mu}',W_{\mu}$, and $W_{\mu}'$ are bounded and their operator norms are $\alpha$-controlled. $R_{\mu}$ is trace-class and its trace norm is bounded by $C\tau_{\alpha}(A')$ for some universal constant $C$.
\end{thm}

\begin{proof}
Let $\phi\in C^{\infty}_{c}(\IR)$ such that $\phi\equiv 1$ in a neighbourhood of $0$.
    For $n\in\IN$ let $\phi_{n}(x)=\phi(n^{-1}x)$, $x\in\IR$ and
    \begin{align}
        P_{n}:=\phi_{n}\one_{[-n,n]}(H_{0}).
    \end{align}
    Then $P_{n}\to\one_{L^2(\IR,H)}$ in SOT as $n\to\infty$, and by Leibniz rule also
    \begin{align}
        Q_{n}^{k,j}:=(H_{0}+\mu)^{k}\langle A_{-}\rangle^{j}P_{n}\langle A_{-}\rangle^{-j}(H_{0}+\mu)^{-k}\xrightarrow{n\to\infty}\one_{L^2(\IR,H)}
    \end{align}
    in SOT as $n\to\infty$ for any $k\in\IN_{0}$, $j\geq 0$ and $\mu>0$. Complex interpolation (cf. \cite{GLST}) allows us to extend this result to any $k\geq 0$. By taking adjoints we see that $\left(Q_{n}^{k,j}\right)^{\ast}f$ converges to $f$ for $f\in\dom H_{0}^{k}\langle A_{-}\rangle^{j}$, which is dense in $L^2(\IR,H)$. Since $\norm{\left(Q_{n}^{k,j}\right)^{\ast}}=\norm{Q_{n}^{k,j}}$ is uniformly bounded, we conclude that also $\left(Q_{n}^{k,j}\right)^{\ast}$ converges in SOT to $\one_{L^2(\IR,H)}$ as $n\to\infty$, for all $k,j\geq 0$. Moreover we have that $\operatorname{rg}P_{n}\subset C^{\infty}_{c}(\IR,\h^{j})$
    for any $j\in\IN_{0}$.
    
    We have the following formula for $f\in\dom DD^{\ast}$.
    \begin{equation}
    \begin{aligned}
        &e^{-tD^*D}-e^{-tDD^*}f  \\
        =&
        \int_0^t \partial_s 
        \left( e^{-sD^*D}e^{-(t-s)DD^*}f
        \right)
        \Id s \\
        =&\int_{0}^{t}\left(-D^{\ast}De^{-sD^{\ast}D}e^{-(t-s)DD^{\ast}}f+e^{-sD^{\ast}D}DD^{\ast}e^{-(t-s)DD^{\ast}}f\right)\Id s
    \end{aligned}
\end{equation}
The integrals converge in $L^2(\IR,H)$ because $\dom H_{\pm}^{\frac{1}{2}}=\dom H_{0}^{\frac{1}{2}}$, which implies by functional calculus that the first summand of the integrand can be bounded in norm by $O((t-s)^{-\frac{1}{2}}s^{-\frac{1}{2}}$, and the second simply by $O(1)$ as $s\to 0$ or $s\to t$. We proceed to discuss the integrand for $s\in(0,t)$. Using the operator sequence $P_{n}$,
\begin{equation}
    \begin{aligned}
    &-D^{\ast}De^{-sD^{\ast}D}e^{-(t-s)DD^{\ast}}f+e^{-sD^{\ast}D}DD^{\ast}e^{-(t-s)DD^{\ast}}f\\
    &=\lim_{n\to\infty}e^{-sD^{\ast}D}(DD^{\ast}-D^{\ast}D)P_{n}e^{-(t-s)DD^{\ast}}f.
\end{aligned}
\end{equation}
We also have $(DD^{\ast}-D^{\ast}D)P_{n}=2A'P_{n}$, and thus we need to estimate the trace norm of
\begin{align}
    Y_{n}(s):=e^{-sD^{\ast}D}A'P_{n}e^{-(t-s)DD^{\ast}}
\end{align}
First we consider the case $s\in\left(0,\frac{t}{2}\right)$. Let $V_{\mu}$ denote the bounded operator from Proposition \ref{prop:boundedfactors} which extends
\begin{align}
    (H_{0}+\mu)^{\frac{1}{2}}\langle A_{-}\rangle^{\alpha-1}(DD^{\ast}+\mu)^{-N},
\end{align}
let $R^{\ast}=(H_{0}+\mu)^{-\frac{1}{2}}A'(H_{0}+\mu)^{-\frac{1}{2}}\langle A_{-}\rangle^{1-\alpha}\in S^{1}(L^2(\IR,H))$, according to Corollary \ref{cor:traceclassfactor}, and let $W_{\mu}$ denote the bounded operator obtained from Corollary \ref{cor:simplehpmdomain} which extends the operator
\begin{align}
    (D^{\ast}D+\mu)^{-\frac{1}{2}}(H_{0}+\mu)^{\frac{1}{2}}.
\end{align}
Recall that the operator norms of $V_{\mu}$ and $W_{\mu}$ are $\alpha$-controlled, while the trace norm of $R^{\ast}$ is bounded by $C\tau_{\alpha}(A')$, where $C$ is some universal constant. We then find that
\begin{align}
    Y_{n}(s)=(D^{\ast}D+\mu)^{\frac{1}{2}}e^{-sD^{\ast}D}W_{\mu}R^{\ast}Q_{n}^{\frac{1}{2},\alpha-1}V_{\mu}(DD^{\ast}+\mu)^{N}e^{-(t-s)DD^{\ast}}.
\end{align}
Because
\begin{align}
    \left(Q_{n}^{\frac{1}{2},\alpha-1}V_{\mu}(DD^{\ast}+\mu)^{N}e^{-(t-s)DD^{\ast}}\right)^{\ast}\xrightarrow{n\to\infty}\left(V_{\mu}(DD^{\ast}+\mu)^{N}e^{-(t-s)DD^{\ast}}\right)^{\ast}
\end{align}
in SOT, we conclude by Lemma \ref{lem:traceconvergence} that $Y_{n}(s)$ converges in trace norm to
\begin{align}
    Y_{1}(s,\mu):=(D^{\ast}D+\mu)^{\frac{1}{2}}e^{-sD^{\ast}D}W_{\mu}R^{\ast}V_{\mu}(DD^{\ast}+\mu)^{N}e^{-(t-s)DD^{\ast}},
\end{align}
which is trace-class with trace norm bounded, by functional calculus,
\begin{align}
    \norm{Y_{1}(s,\mu)}_{S^{1}(L^2(\IR,H))}\leq \tau_{\alpha}(A')g(s,\mu),
\end{align}
where $\sup_{s\in\left(0,\frac{t}{2}\right)}s^{\frac{1}{2}} g(s,\mu)$ is $\alpha$-controlled. In particular, the $S^1(L^2(\IR,H))$-Bochner integral of $Y_{1}(s,\mu)$ over the interval $s\in\left(0,\frac{t}{2}\right)$ exists.

Now consider the case $s\in\left[\frac{t}{2},t\right)$. Then let $R=\langle A_{-}\rangle^{1-\alpha}(H_{0}+\mu)^{-\frac{1}{2}}A'(H_{0}+\mu)^{-\frac{1}{2}}\in S^{1}(L^2(\IR,H))$, according to Corollary \ref{cor:traceclassfactor}, let $V_{\mu}'$ denote the adjoint of the bounded extension from Proposition \ref{prop:boundedfactors} of the operator
\begin{align}
    (H_{0}+\mu)^{\frac{1}{2}}\langle A_{-}\rangle^{\alpha-1}(D^{\ast}D+\mu)^{-N},
\end{align}
and let $W_{\mu}'$ denote the bounded operator obtained from Corollary \ref{cor:simplehpmdomain} which extends the operator
\begin{align}
    (H_{0}+\mu)^{\frac{1}{2}}(DD^{\ast}+\mu)^{-\frac{1}{2}}.
\end{align}
Again, the operator norms of $V_{\mu}'$ and $W_{\mu}'$ are $\alpha$-controlled, while the trace norm of $R$ is bounded by $C\tau_{\alpha}(A')$, where $C$ is some universal constant. We have the factorization
\begin{align}
    Y_{n}(s)=(D^{\ast}D+\mu)^{N}e^{-sD^{\ast}D}V_{\mu}'RQ_{n}^{\frac{1}{2},0}W_{\mu}'(DD^{\ast}+\mu)^{\frac{1}{2}}e^{-(t-s)DD^{\ast}}.
\end{align}
Because
\begin{align}
    \left(Q_{n}^{\frac{1}{2},0}W_{\mu}'(DD^{\ast}+\mu)^{\frac{1}{2}}e^{-(t-s)DD^{\ast}}\right)^{\ast}\xrightarrow{n\to\infty}\left(W_{\mu}'(DD^{\ast}+\mu)^{\frac{1}{2}}e^{-(t-s)DD^{\ast}}\right)^{\ast}
\end{align}
in SOT, we conclude by Lemma \ref{lem:traceconvergence} that $Y_{n}(s)$ converges in trace norm to
\begin{align}
    Y_{2}(s,\mu):=(D^{\ast}D+\mu)^{N}e^{-sD^{\ast}D}V_{\mu}'R W_{\mu}'(DD^{\ast}+\mu)^{\frac{1}{2}}e^{-(t-s)DD^{\ast}},
\end{align}
which is trace-class with trace norm bounded, by functional calculus,
\begin{align}
    \norm{Y_{2}(s,\mu)}_{S^{1}(L^2(\IR,H))}\leq \tau_{\alpha}(A')h(s,\mu),
\end{align}
where $\sup_{s\in\left[\frac{t}{2},t\right)}(t-s)^{\frac{1}{2}} h(s,\mu)$ is $\alpha$-controlled. In particular, the $S^1(L^2(\IR,H))$-Bochner integral of $Y_{2}(s,\mu)$ over the interval $s\in\left[\frac{t}{2},t\right)$ exists.

Altogether we conclude that $Y_{n}(s)$ is $n$-uniformly bounded in trace-norm by a function of type $O((t-s)^{-\frac{1}{2}}s^{-\frac{1}{2}})$, as $s\to 0$ or $s\to t$, which allows us to use the dominated convergence theorem to conclude that for $f\in\dom DD^{\ast}$,
\begin{align}
    (e^{-tD^*D}-e^{-tDD^*})f=2\left(\int_{0}^{\frac{t}{2}}Y_{1}(s,\mu)\Id s+\int_{\frac{t}{2}}^{t}Y_{2}(s,\mu)\Id s\right)f.
\end{align}
Because the right hand side is a trace-class operator applied to $f$, and $\dom DD^{\ast}$ is dense, the claim follows.
\end{proof}

\section{Approximation scheme for the operator-valued function $A$}

The crucial technical achievement in \cite{GLMST}, which allows one to generalize the trace formula shown by Pushnitski in \cite{Push} is the implementation of an approximating sequence of operator functions $A_{n}=A_{-}+P_{n}(A-A_{-})P_{n}$ with $P_{n}=\one_{[-n,n]}(A_{-})$, which converges to $A$ in a suitable sense, such that the associated resolvent difference $(H_{-,n}-z)^{-1}-(H_{+,n}-z)^{-1}$ converges in trace norm to $(H_{-}-z)^{-1}-(H_{+}-z)^{-1}$, while the functions $A_{n}$ satisfy the prerequisites on an operator function in \cite{Push}. Thus, the trace formula in \cite{Push} then extends by interchanging limits to the situation under weaker requirements in \cite{GLMST}.

In principle, such an approximation scheme is also necessary under the prerequisites assumed in Hypothesis \ref{hyp:mainhyp} to prove the trace formula. However, in particular due to the case $\alpha>1$ we also treat here, the operator family $A$ is not necessarily a family of relative compact perturbations with respect to the model operator $A_{-}$. It turns out that we have to heavily modify the approximating operator functions. In spirit, we use an idea similar to the partition of an interval for a Fredholm operator function in \cite{Phillips_1996} used for the construction of the spectral flow of that Fredholm operator function, such that on each partition interval the norm differences are sufficiently small, because relative compactness is not available.

Throughout this section we assume that $\alpha> 1$, as the case $\alpha\leq 1$ has been treated in \cite{GLMST}.

\subsection{The partition construction}

For $\alpha>1$ denote by $\mathbb{S}$ a finite subset of the interval $[0,\alpha-1]$, which we determine implicitly a posteriori.

\begin{lem}\label{lem:partitiondef}
    Let $\epsilon>0$. Then there exists a covering of $\IR$ consisting of finitely many intervals $(I_{j}^{\epsilon}=(a_{j}^{\epsilon},b_{j}^{\epsilon}))_{j=1}^{N_{\epsilon}}$ such that for $s\in\mathbb{S}$ we have the uniform estimates
    \begin{align}
        \sup_{x,y\in I_{j}^{\epsilon}}\norm{A(x)-A(y)}_{B(\h^{s+1},\h^{s})}<\epsilon.
    \end{align}
\end{lem}

\begin{proof}
    By Hypothesis \ref{hyp:mainhyp} the operator function $A$ has limits at $\pm\infty$ and is continuous on $\IR$ with respect to the norm $B(\h^{s+1},\h^{s})$. Since continuous functions on compact intervals are uniformly continuous, and we impose the condition for finitely many choices of $s$, the claim follows.
\end{proof}

\begin{defn}
    Let $(\phi_{j}^{\epsilon})_{j=1}^{N_{\epsilon}}\subset C^{\infty}(\IR)$ be a partition of unity subordinated to $(I_{j}^{\epsilon})_{j=1}^{N_{\epsilon}}$. Let $S^{\epsilon}_{j}:=\sum_{l=1}^{j}\phi_{l}^{\epsilon}$. Then define
    \begin{align}
        A_{j}^{\epsilon}(x):=S_{j}^{\epsilon}(x)A(x)+(1-S_{j}^{\epsilon}(x))A(b_{j}^{\epsilon}),
    \end{align}
    with convention $A_{0}^{\epsilon}:=A_{-}$.
\end{defn}

\begin{lem}\label{lem:universalconstants}
    Assume $T\in AC(\IR,(\h^{s+1},\h^{s}))$ for $s\in[0,\alpha-1]$, such that $T(x)$ is symmetric on $\h$ for all $x\in\IR$, and for all $s\in\mathbb{S}$,
    \begin{align}
        \forall x\in\IR~\exists y\in\IR\cup\{\pm\infty\}:\norm{T(x)-A(y)}_{B(\h^{s+1},\h^{s})}\leq\frac{c(A)^{\frac{s}{\alpha}}}{2C(A)^{\frac{s+1}{\alpha}}},
    \end{align}
    then $T(x)$ is self-adjoint for all $x\in\IR$, and $C(T),c(T)^{-1}\in[1,\infty)$ are $\alpha$-controlled.
\end{lem}

\begin{proof}
Let $s\in\mathbb{S}$, and $x\in\IR$. Then
    \begin{equation}
        \begin{aligned}
        &\norm{(T(x)-A(y))\langle A(y)\rangle^{-1}}_{B(H)}\\
        \leq&\norm{(T(x)-A(y))\langle A_{-}\rangle^{-1}}_{B(H)}\norm{\langle A_{-}\rangle\langle A(y)\rangle^{-1}}_{B(H)}\\
        \leq& C(A)^{\frac{1}{\alpha}}\norm{T(x)-A(y)}_{B(\h,H)}\leq\frac{1}{2}<1.
    \end{aligned}
    \end{equation}
    By \cite{Kato}[Theorem 4.3 V.4.1] we conclude that $T(x)$ is self-adjoint on $\dom A(y)=\h$.

    Let $m:=\lfloor \alpha\rfloor$, and $\theta:=\alpha-m$. Then
    \begin{equation}\label{eq:lem:universalconstants:1}
    \begin{aligned}
        &\langle A(y)\rangle^{\alpha}(T(x)+i)^{-m}\langle T(x)\rangle^{-\theta}\\
        =&\left(\prod_{k=0}^{m-1}\langle A(y)\rangle^{k+\theta+1}(T(x)+i)^{-1}\langle A(y)\rangle^{-k-\theta}\right)\langle A(y)\rangle^{\theta}\langle T(x)\rangle^{-\theta}.
    \end{aligned}
    \end{equation}
    We have the following Neumann series:
    \begin{equation}
        \begin{aligned}
        &\langle A(y)\rangle^{k+\theta+1}(T(x)+i)^{-1}\langle A(y)\rangle^{-k-\theta}\\
        =&\langle A(y)\rangle(A(y)+i)^{-1}\sum_{l=0}^{\infty}\left(\langle A(y)\rangle^{k+\theta}(A(y)-T(x))\langle A(y)\rangle^{-k-\theta}(A(y)+i)^{-1}\right)^{l}.
    \end{aligned}
    \end{equation}
    To justify its convergence we estimate
    \begin{equation}
        \begin{aligned}
        &\norm{\langle A(y)\rangle^{k+\theta}(A(y)-T(x))\langle A(y)\rangle^{-k-\theta}(A(y)+i)^{-1}}_{B(H)}\\
        \leq&\frac{C(k+\theta+1,A)}{c(k+\theta,A)}\norm{A(y)-T(x)}_{B(\h^{k+\theta+1},\h^{k+\theta})}<\frac{C(A)^{\frac{k+\theta+1}{\alpha}}}{c(A)^{\frac{k+\theta}{\alpha}}}\leq\frac{1}{2}.
    \end{aligned}
    \end{equation}
    We thus have convergence of the Neumann series in operator norm with
    \begin{align}
        \norm{\langle A(y)\rangle^{k+\theta+1}(T(x)+i)^{-1}\langle A(y)\rangle^{-k-\theta}}_{B(H)}\leq 2, 
    \end{align}
   so that, in particular,
    \begin{align}
        \norm{\langle A(y)\rangle(T(x)+i)^{-1}}_{B(H)}\leq 2.
    \end{align}
    Complex interpolation and functional calculus then imply that
    \begin{align}
        \norm{\langle A(y)\rangle^{\theta}\langle T(x)\rangle^{-\theta}}_{B(H)}\leq 2^{\theta}.
    \end{align}
    By functional calculus we have
    \begin{align}
        \norm{(T(x)+i)^{m}\langle T(x)\rangle^{\theta}\langle T(x)\rangle^{-\alpha}}_{B(H)}\leq 1,
    \end{align}
    and so we conclude that $C(T)\in[1,\infty)$ is $\alpha$-controlled.

    We also have the factorization,
    \begin{equation}\label{eq:lem:universalconstants:2}
        \begin{aligned}
        &\langle T(x)\rangle^{\theta}(T(x)+i)^{m}\langle A(y)\rangle^{-\alpha}\\
        =&\langle T(x)\rangle^{\theta}\langle A(y)\rangle^{-\theta}\prod_{k=0}^{m-1}\langle A(y)\rangle^{\alpha-k-1}(T(x)+i)\langle A(y)\rangle^{-\alpha+k}.
    \end{aligned}
    \end{equation}
    We estimate the factors,
\begin{equation}
     \begin{aligned}
        &\norm{\langle A(y)\rangle^{\alpha-k-1}(T(x)+i)\langle A(y)\rangle^{-\alpha+k}}_{B(H)}\\
        \leq& 2+\frac{C(A)^{\frac{\alpha-k}{k}}}{c(A)^{\frac{\alpha-k-1}{\alpha}}}\norm{T(x)-A(y)}_{B(\h^{\alpha-k},\h^{\alpha-k-1})}\leq\frac{5}{2}.
    \end{aligned}
\end{equation}
    Because
    \begin{align}
        \norm{\langle T(x)\rangle\langle A(y)\rangle^{-1}}_{B(H)}\leq\frac{5}{2},
    \end{align}
    complex interpolation implies that
    \begin{align}
        \norm{\langle T(x)\rangle^{\theta}\langle A(y)\rangle^{-\theta}}_{B(H)}\leq\left(\frac{5}{2}\right)^{\theta}.
    \end{align}
    By functional calculus we have
    \begin{align}
        \norm{\langle T(x)\rangle^{\alpha}\langle T(x)\rangle^{-\theta}(T(x)+i)^{-m}}_{B(H)}\leq 1,
    \end{align}
    and so we conclude by \eqref{eq:lem:universalconstants:2} that $c(T)^{-1}\in[1,\infty)$ is finite and $\alpha$-controlled.
\end{proof}

The next lemma shows that we can find a partition fine enough such that the smoothly truncated and constantly extended operator functions $A_{j}^{\epsilon}$ retain $\alpha$-controlled equivalence of graph norms to $\h^{\alpha}$.

\begin{lem}\label{lem:partitionuninormstable}
     There exists $\alpha$-controlled $\epsilon_{0}>0$ such that for $\epsilon\in(0,\epsilon_{0})$, $j=0,\ldots,N_{\epsilon}$ and $x\in\IR$ the operator $A_{j}^{\epsilon}(x)$ is self-adjoint with $\dom A_{j}^{\epsilon}(x)=\h$. Moreover there exists $\alpha$-controlled $\epsilon_{0}>0$ such that for $\epsilon\in(0,\epsilon_{0})$ the graph-norms of $\langle A_{j}^{\epsilon}(x)\rangle^{\alpha}$ are uniformly equivalent to $\h^{\alpha}$ and $C(A_{j}^{\epsilon}),c(A_{j}^{\epsilon})^{-1}\in[1,\infty)$ are $\alpha$-controlled.
\end{lem}

\begin{proof}
     On $(-\infty,a_{j+1}^{\epsilon})$ we have $A_{j}^{\epsilon}\equiv A$, while on $(b_{j}^{\epsilon},\infty)$ we have $A_{j}^{\epsilon}\equiv A(b_{j}^{\epsilon})$. We therefore only need to check the claim for $x\in(a_{j+1}^{\epsilon},b_{j})\subset I_{j}^{\epsilon}$. Lemma \ref{lem:partitiondef} implies for $s\in\mathbb{S}$,
     \begin{equation}\label{eq:lem:partitionuninormstable:0}
         \begin{aligned}
        \norm{A_{j}^{\epsilon}(x)-A(b_{j}^{\epsilon})}_{B(\h^{s+1},\h^{s})}
        &=\norm{\phi_{j}^{\epsilon}(x)(A(x)-A(b_{j}^{\epsilon}))}_{B(\h^{s+1},\h^{s})}\\
        &\leq\sup_{y,z\in I_{j}^{\epsilon}}\norm{A(y)-A(z)}_{B(\h^{s+1},\h^{s})}<\epsilon.
    \end{aligned}
     \end{equation}
    Now let
    \begin{align}
   \epsilon_{0}=\min_{s\in\mathbb{S}}\frac{c(A)^{\frac{s}{\alpha}}}{2C(A)^{\frac{s+1}{\alpha}}}>0.
    \end{align}
    So $\epsilon_{0}$ is $\alpha$-controlled and the statement for $\epsilon\in(0,\epsilon_{0})$ follows from Lemma \ref{lem:universalconstants}.
\end{proof}

The next lemma shows that the remaining conditions stipulated in Hypothesis \ref{hyp:mainhyp} are also satisfied by the operator functions $A_{j}^{\epsilon}$.

\begin{lem}\label{lem:partitionhypsatisfied}
    There exists $\alpha$-controlled $\epsilon_{0}>0$ such that for $\epsilon\in(0,\epsilon_{0})$ and $j=0,\ldots, N_{\epsilon}$ the operator function $A_{j}^{\epsilon}$ satisfies Hypothesis \ref{hyp:mainhyp}. More precisely for $s\in\mathbb{S}$ we have operator norm limits in $B(\h^{s+1},\h^{s})$
    \begin{align}
        \lim_{x\to-\infty}A^{\epsilon}_{j}(x)=A_{-},~\lim_{x\to+\infty}A^{\epsilon}_{j}(x)=A(b_{j}^{\epsilon}),~j=0,\ldots,N_{\epsilon}.
    \end{align}
    There exists $\alpha$-controlled constants $c(A_{j}^{\epsilon})^{-1},C(A_{j}^{\epsilon})\in[1,\infty)$, and for $s\in\mathbb{S}$, $\delta\in[0,1)$ and $z>0$,
    \begin{align}\label{eq:lem:partitionhypsatisfied:1}
        \sigma_{s,\delta}((A_{j}^{\epsilon})',z)\leq 2\sigma_{s,\delta}(A',z)+2\epsilon^2\norm{(\phi_{j}^{\epsilon})'}_{L^{\infty}(\IR)}^2z^{-2+2\delta}\xrightarrow{z\to\infty}0,
    \end{align}
    We also have
    \begin{align}
        \tau_{\alpha}((A_{j}^{\epsilon})')\leq\left(1+\norm{(\phi_{j}^{\epsilon})'}_{L^{1}(\IR)}\right)\tau_{\alpha}(A')<\infty.
    \end{align}
\end{lem}

\begin{proof}
    The existence of the limits of $A_{j}^{\epsilon}$ at $\pm\infty$ follow directly from its definition. Apart from the statements already shown in Lemma \ref{lem:partitionuninormstable}, it remains to be shown that we may bound $\sigma_{s,\delta}(\cdot,z)$ and $\tau_{\alpha}$ of $(A_{j}^{\epsilon})'$ in the claimed way. To that end we first note that
    \begin{align}
        (A_{j}^{\epsilon})'(x)=\begin{cases}
            0,&x>b_{j}^{\epsilon},\\
            (\phi_{j}^{\epsilon})'(x)(A(x)-A(b_{j}^{\epsilon}))+\phi_{j}^{\epsilon}(x)A'(x),&x\in(a_{j+1}^{\epsilon},b_{j}^{\epsilon})\subset I_{j}^{\epsilon},\\
            A'(x),&x<a_{j+1}^{\epsilon}.
        \end{cases}
    \end{align}
    Because $\norm{A(x)-A(b_{j}^{\epsilon})}_{B(\h^{s+1},\h^{s})}<\epsilon$ for $x\in I_{j}^{\epsilon}$, and by the estimate $(a+b)^2\leq 2 a^2+2b^2$, we obtain the estimate \eqref{eq:lem:partitionhypsatisfied:1}. By replacing $A(x)-A(b_{j}^{\epsilon})$ by $\int_{b_{j}^{\epsilon}}^{x}A'(y)\Id y$, we obtain the estimate
    \begin{align}
        \tau_{\alpha}((A_{j}^{\epsilon})')\leq\left(1+\norm{(\phi_{j}^{\epsilon})'}_{L^{1}(\IR)}\right)\tau_{\alpha}(A')<\infty.
    \end{align}
\end{proof}

\subsection{Mollification and spectral truncation of the perturbation}

After having smoothly truncated and constantly extended $A$ into operator functions $A_{j}^{\epsilon}$, we will now implement two types of approximation which we will later apply one after another. The first is convolution by a mollifier sequence which gives us smoothness. The second is a variant of the spectral truncation approximation used in \cite{GLMST}.

\begin{defn}
    Let $\delta_{1}\in C_{c}^{\infty}(\IR)$ be non-negative with $\operatorname{supp}\delta_{1}\subseteq(-1,1)$ and $\int_{\IR}\delta_{1}(x)\Id x=1$. For $m\in\IN$ let $\delta_{m}$ be the associated delta sequence, i.e.
    \begin{align}
        \delta_{m}(x):=m\delta_{1}(mx).
    \end{align}
    Define for $m\in\IN$, $\phi\in\h$ and $A$ satisfying Hypothesis \ref{hyp:mainhyp} the operator function
    \begin{align}
        (\delta_{m}\ast A)(x)\phi:=\int_{\IR}\delta_{m}(x-y)A(y)\phi\Id y.
    \end{align}
    A priori, the integral exists as a Bochner integral in $H$.
\end{defn}

\begin{defn}
    For $n\in\IN$ and $A$ satisfying Hypothesis \ref{hyp:mainhyp} set 
    \begin{equation}
      P_{n,j}^{\epsilon}:=\one_{[-n,n]}(A(b_{j-1}^{\epsilon})), 
    \end{equation}
   and define for $\epsilon>0$, $j=1,\ldots,N_{\epsilon}$, and $x\in\IR$
    \begin{align}
        A_{j,n}^{\epsilon}:=A_{j-1}^{\epsilon}+P_{n,j}^{\epsilon}(A_{j}^{\epsilon}-A_{j-1}^{\epsilon})P_{n,j}^{\epsilon},~\dom A_{j,n}^{\epsilon}(x)=\h,
    \end{align}
    and $A_{0,n}^{\epsilon}(x):=A_{-}$.
\end{defn}

We will need the following convergence improving property of trace class operators. The proof relies on the density of finite rank operators in the trace class.

\begin{lem}[Lemma 3.4,\cite{GLMST}]\label{lem:traceconvergence}
    Let $S_{n},S\in S^{1}(H)$, and $R,R_{n},T,T_{n}\in B(H)$ for all $n\in\IN$, and assume that
    \begin{equation}
        \begin{aligned}
            &\slim_{n\to\infty}R_{n}=R,\\
            &\slim_{n\to\infty}T_{n}^{\ast}=T^{\ast},\\
            &\lim_{n\to\infty}\norm{S_{n}-S}_{S^{1}(H)}=0.
        \end{aligned}
    \end{equation}
    Then
    \begin{align}
        \lim_{n\to\infty}\norm{R_{n}S_{n}T_{n}-RST}_{S^{1}(H)}=0.
    \end{align}
\end{lem}

\begin{lem}\label{lem:partitionapproxuniform}
    There exists $\alpha$-controlled $\epsilon>0$ such that for $n,m\in\IN$, $j=1,\ldots,N_{\epsilon}$ the operator functions $A_{j,n}^{\epsilon}$ and $\delta_{m}\ast A$ satisfy Hypothesis \ref{hyp:mainhyp}. More precisely for $s\in\mathbb{S}$ we have operator norm limits in $B(\h^{s+1},\h^{s})$,
    \begin{equation}
        \begin{aligned}
        &\lim_{x\to-\infty}A^{\epsilon}_{j,n}(x)=A_{-}, \\ 
        &\lim_{x\to+\infty}A^{\epsilon}_{j,n}(x)=A(b_{j-1}^{\epsilon})+P_{n,j}^{\epsilon}(A(b^{\epsilon}_{j})-A(b_{j-1}^{\epsilon}))P_{n,j}^{\epsilon},\\
        &\lim_{x\to\pm\infty}(\delta_{m}\ast A)(x)=A_{\pm}.
    \end{aligned}
    \end{equation}
    There exist $\alpha$-controlled $n$-uniform, respectively $m$-uniform constants $c(A_{j,n}^{\epsilon})^{-1}$,\\
    $C(A_{j,n}^{\epsilon})\in[1,\infty)$, and $c(\delta_{m}\ast A)^{-1},C(\delta_{m}\ast A)\in[1,\infty)$. For $s\in\mathbb{S}$ we have for $\delta\in[0,1)$, $z>0$, and all $n,m\in\IN$,
    \begin{equation}\label{eq:lem:partitionapproxuniform:3}
        \begin{aligned}
        &\sigma_{s,\delta}(\delta_{m}\ast A,z)\leq\sigma_{s,z}(A',z)\xrightarrow{z\to\infty}0,\\
        &\sigma_{s,\delta}((A_{j,n}^{\epsilon})',z)\leq 4\left(1+\frac{C(A)^{\frac{4s+2}{\alpha}}}{c(A)^{\frac{4s+2}{\alpha}}}\right) \\
   &\cdot\left(\epsilon^2\left(\norm{(\phi_{j-1}^{\epsilon})'}_{L^{\infty}(\IR)}^2+\norm{(\phi_{j}^{\epsilon})'}_{L^{\infty}(\IR)}^2\right) z^{-2+2\delta}+\sigma_{s,\delta}(A',z)\right)\xrightarrow{z\to\infty}0.
    \end{aligned}
    \end{equation}
    We also have the following $n,m$-uniform estimates
    \begin{equation}
        \begin{aligned}
        \tau_{\alpha}(\delta_{m}\ast A)\leq&\tau_{\alpha}(A)<\infty,\\
        \tau_{\alpha}((A_{j,n}^{\epsilon})')\leq&\bigg(1+\norm{(\phi_{j-1}^{\epsilon})'}_{L^1(\IR)}+\frac{C(A)}{c(A)}\norm{(\phi_{j}^{\epsilon})'}_{L^1(\IR)} \\
        &+2\frac{C(A)}{c(A)}+\frac{C(A)}{c(A)}\norm{(\phi_{j-1}^{\epsilon})'}_{L^1(\IR)}\bigg)\tau_{\alpha}(A')<\infty.
    \end{aligned}
    \end{equation}
\end{lem}

\begin{proof}
    We first note that the existence of the claimed limits as $x\to\pm\infty$ is a simple consequence of the definition of $\delta_{m}\ast A$ and $A_{j,n}^{\epsilon}$, and the properties of the underlying partition of unity. For $m\in\IN$, $x\in\IR$ we estimate
    \begin{align}
        \norm{(\delta_{m}\ast A)(x)-A(x)}_{B(\h^{s+1},\h^{s})}\leq\sup_{z\in\left(x-\frac{1}{m},x+\frac{1}{m}\right)}\norm{A(z)-A(x)}_{B(\h^{s+1},\h^{s})}.
    \end{align}
    Since $A$ is uniformly continuous on $\IR$ in the topology of $B(\h^{s+1},\h^{s})$ for $s\in\mathbb{S}$, there exists $m_{0}\in\IN$ such that for $m\geq m_{0}$ and $s\in\mathbb{S}$, $x\in\IR$,
    \begin{align}
        \sup_{z\in\left(x-\frac{1}{m},x+\frac{1}{m}\right)}\norm{A(z)-A(x)}_{B(\h^{s+1},\h^{s})}\leq \frac{c(A)^{\frac{s}{\alpha}}}{2C(A)^{\frac{s+1}{\alpha}}}.
    \end{align}
    We may apply Lemma \ref{lem:universalconstants} to conclude that $(\delta_{m}\ast A)(x)$ is self-adjoint with domain $\h^{1}$, and that $C(\delta_{m}\ast A), c(\delta_{m}\ast A)^{-1}\in[1,\infty)$ are $m$-uniformly $\alpha$-controlled.

    We also have the $m$-uniform estimates
    \begin{align}
        \tau_{\alpha}(\delta_{m}\ast A)\leq\norm{\delta_{m}}_{L^1(\IR)}\tau_{\alpha}(A)=\tau_{\alpha}(A),
    \end{align}
    and
    \begin{align}
        \sigma_{s,\delta}(\delta_{m}\ast A,z)\leq &z^{-1+2\delta}\sup_{x\in\IR}\int_{x}^{x+z^{-1}}\norm{\delta_{m}}_{L^1(\IR)}\int_{\IR}\delta_{m}(z)\norm{A'(y-z)}_{B(\h^{s+1},\h^{s})}^2\Id z~\Id y \nonumber\\  \leq&\norm{\delta_{m}}_{L^1(\IR)}^2\sigma_{s,z}(A',z)=\sigma_{s,z}(A',z)\xrightarrow{z\to\infty}0.
    \end{align}       
   Note the following cases for the values of $A_{j,n}^{\epsilon}$,
    \begin{equation}
\label{eq:partitionapprox}
A_{j,n}^{\epsilon}(x)=
\begin{cases}
A(x),
& x\in(-\infty,a_j^\epsilon],\\
\begin{aligned}
&A(b_{j-1}^\epsilon)
+\phi_{j-1}^\epsilon(x)
  \bigl(A(x)-A(b_{j-1}^\epsilon)\bigr)\\
&+(1-\phi_{j-1}^\epsilon(x))
  P_{n,j}^\epsilon
  \bigl(A(x)-A(b_{j-1}^\epsilon)\bigr)
  P_{n,j}^\epsilon,
\end{aligned}
& x\in(a_j^\epsilon,b_{j-1}^\epsilon],\\

A(b_{j-1}^\epsilon)+\phi_j^\epsilon(x)P_{n,j}^\epsilon
  \bigl(A(x)-A(b_{j-1}^\epsilon)\bigr)
  P_{n,j}^\epsilon,& x\in(b_{j-1}^\epsilon,b_j^\epsilon],\\
A(b_{j-1}^\epsilon)
+P_{n,j}^\epsilon\bigl(A(b_j^\epsilon)-A(b_{j-1}^\epsilon)\bigr)
  P_{n,j}^\epsilon,& x\in(b_j^\epsilon,\infty).
\end{cases}
\end{equation}
    In particular, on $(-\infty,a_{j}^{\epsilon})$ we have $A^{\epsilon}_{j,n}\equiv A$, so for $x\in(-\infty,a_{j}^{\epsilon}]$ there is nothing to show, when it comes to self-adjointness and the uniform equivalence of graph-norms. For $x\in(a_{j}^{\epsilon},\infty)$ we consider $A^{\epsilon}_{j,n}(x)$ as a perturbation of $A(b_{j-1}^{\epsilon})$. Keeping this in mind for $s\in\mathbb{S}$, we have, because $P_{n,j}^{\epsilon}$ commutes with $A(b_{j-1}^{\epsilon})$,
\begin{equation}\label{eq:lem:partitionapproxuniform:1}
\begin{aligned}
&\norm{
    P_{n,j}^{\epsilon}
    (A(x)-A(b_{j-1}^{\epsilon}))
    P_{n,j}^{\epsilon}
}_{B(\h^{s+1},\h^{s})}\\
\leq&
\norm{
    \langle A_{-}\rangle^{s}
    \langle A(b_{j-1}^{\epsilon})\rangle^{-s}
}_{B(H)}
\norm{
    \langle A(b_{j-1}^{\epsilon})\rangle^{s}
    \langle A_{-}\rangle^{-s}
}_{B(H)}
\\
&\cdot
\norm{
    A(x)-A(b_{j-1}^{\epsilon})
}_{B(\h^{s+1},\h^{s})}
\\
&\cdot
\norm{
    \langle A_{-}\rangle^{s+1}
    \langle A(b_{j-1}^{\epsilon})\rangle^{-s-1}
}_{B(H)}
\norm{
    \langle A(b_{j-1}^{\epsilon})\rangle^{s+1}
    \langle A_{-}\rangle^{-s-1}
}_{B(H)}
\\
\leq&
\left(\frac{C(A)}{c(A)}\right)^{\frac{2s+1}{\alpha}}
\norm{
    A(x)-A(b_{j-1}^{\epsilon})
}_{B(\h^{s+1},\h^{s})},    
\end{aligned}
\end{equation}
    which we apply to obtain
    \begin{equation}\label{eq:lem:partitionapproxuniform:2}
        \begin{aligned}
        &\norm{A(b^{\epsilon}_{j-1})-A^{\epsilon}_{j,n}(x)}_{B(\h^{s+1},\h^{s})}\\
        \leq& 2\left(\frac{C(A)}{c(A)}\right)^{\frac{2s+1}{\alpha}}\sup_{x\in I_{j}^{\epsilon}}\norm{A(b^{\epsilon}_{j-1})-A(x)}_{B(\h^{s+1},\h^{s})}\leq 2\epsilon\left(\frac{C(A)}{c(A)}\right)^{\frac{2s+1}{\alpha}}.
    \end{aligned}
    \end{equation}
    So if we set
    \begin{align}
        \epsilon_{0}:=\frac{c(A)^{\frac{3s+1}{\alpha}}}{4C(A)^{\frac{3s+2}{\alpha}}},
    \end{align}
    we have for $\epsilon\in(0,\epsilon_{0})$ that
    \begin{align}
        \norm{A(b^{\epsilon}_{j-1})-A^{\epsilon}_{j,n}(x)}_{B(\h^{s+1},\h^{s})}\leq\frac{c(A)^{\frac{s}{\alpha}}}{2C(A)^{\frac{s+1}{\alpha}}},
    \end{align}
    so Lemma \ref{lem:universalconstants} implies that $A_{j,n}^{\epsilon}(x)$ is self-adjoint with domain $\h$, and that $C(A_{j,n}^{\epsilon})$, 
$c(A_{j,n}^{\epsilon})^{-1}\in[1,\infty)$ are $n$-uniformly $\alpha$-controlled for $\epsilon\in(0,\epsilon_{0})$ for $\alpha$-controlled $\epsilon_{0}>0$. \\
    For estimates on the derivative of $A_{j,n}^{\epsilon}$ we first note that
    \begin{equation}\label{eq:partitionapproxderivative}
    \begin{aligned}
(A_{j,n}^{\epsilon})'(x)=
\begin{cases}
A'(x),
& x\in(-\infty,a_{j}^{\epsilon}],\\
\begin{aligned}
&(\phi_{j-1}^{\epsilon})'(x)
  (A(x)-A(b_{j-1}^{\epsilon}))+\phi_{j-1}^{\epsilon}(x)A'(x)\\
&-(\phi_{j-1}^{\epsilon})'(x)
  P_{n,j}^{\epsilon}
  (A(x)-A(b_{j-1}^{\epsilon}))
  P_{n,j}^{\epsilon}\\
&+(1-\phi_{j-1}^{\epsilon}(x))
  P_{n,j}^{\epsilon}A'(x)P_{n,j}^{\epsilon},
\end{aligned}
& x\in(a_{j}^{\epsilon},b_{j-1}^{\epsilon}],\\
\begin{aligned}
&(\phi_{j}^{\epsilon})'(x)
  P_{n,j}^{\epsilon}
  (A(x)-A(b_{j-1}^{\epsilon}))
  P_{n,j}^{\epsilon}\\
&+\phi_{j}^{\epsilon}(x)
  P_{n,j}^{\epsilon}A'(x)P_{n,j}^{\epsilon},
\end{aligned}
& x\in(b_{j-1}^{\epsilon},b_{j}^{\epsilon}],\\
0,
& x\in(b_{j}^{\epsilon},\infty).
\end{cases}
    \end{aligned}
\end{equation}
    Similar to \eqref{eq:lem:partitionapproxuniform:1}, we obtain
    \begin{align}    \norm{P_{n,j}^{\epsilon}A'(x)P_{n,j}^{\epsilon}}_{B(\h^{s+1},\h^{s})}\leq\frac{C(A)^{\frac{s}{\alpha}+\frac{s+1}{\alpha}}}{c(A)^{\frac{s}{\alpha}+\frac{s+1}{\alpha}}}\norm{A'(x)}_{B(\h^{s+1},\h^{s})},
    \end{align}
    which together with \eqref{eq:lem:partitionapproxuniform:1} allows for the estimate
    \begin{align}
\norm{(A_{j,n}^{\epsilon})'(x)}_{B(\h^{s+1},\h^{s})}^{2}
\leq
\begin{cases}
\norm{A'(x)}_{B(\h^{s+1},\h^{s})}^{2},
& x\leq a_j^\epsilon,\\
0,
& x>b_j^\epsilon,
\end{cases}
\end{align}
and, for $x\in(a_j^\epsilon,b_{j-1}^\epsilon]$,
\begin{equation}
    \begin{aligned}
&\norm{(A_{j,n}^{\epsilon})'(x)}_{B(\h^{s+1},\h^{s})}^{2}\\
\leq&
4\left(
1+\left(\frac{C(A)}{c(A)}\right)^{\frac{4s+2}{\alpha}}
\right)
\left(
\epsilon^2\norm{(\phi_{j-1}^{\epsilon})'}_{L^{\infty}(\IR)}^2
+\norm{A'(x)}_{B(\h^{s+1},\h^{s})}^{2}
\right).
\end{aligned}
\end{equation}

For $x\in(b_{j-1}^\epsilon,b_j^\epsilon]$, we similarly obtain
\begin{equation}
\begin{aligned}
&\norm{(A_{j,n}^{\epsilon})'(x)}_{B(\h^{s+1},\h^{s})}^{2}\\
\leq&
2\left(\frac{C(A)}{c(A)}\right)^{\frac{4s+2}{\alpha}}
\left(
\epsilon^2\norm{(\phi_j^\epsilon)'}_{L^{\infty}(\IR)}^2
+\norm{A'(x)}_{B(\h^{s+1},\h^{s})}^{2}
\right),
\end{aligned}
\end{equation}
    which in any case gives \eqref{eq:lem:partitionapproxuniform:3}. \\
    Similarly, noting $\frac{C(A)}{c(A)}=\frac{C(A)^{\frac{1}{2\alpha}+\frac{\alpha-\frac{1}{2}}{\alpha}}}{c(A)^{\frac{1}{2\alpha}+\frac{\alpha-\frac{1}{2}}{\alpha}}}$, gives
    \begin{equation}
    \begin{aligned}
        \tau_{\alpha}((A_{j,n}^{\epsilon})')\leq&\bigg(1+\norm{(\phi_{j-1}^{\epsilon})'}_{L^1(\IR)}+\frac{C(A)}{c(A)}\norm{(\phi_{j}^{\epsilon})'}_{L^1(\IR)}\\
        &+2\frac{C(A)}{c(A)}+\frac{C(A)}{c(A)}\norm{(\phi_{j-1}^{\epsilon})'}_{L^1(\IR)}\bigg)\tau_{\alpha}(A')<\infty.
    \end{aligned}
    \end{equation}
\end{proof}

\begin{defn}
    Assume that $A$ satisfies Hypothesis \ref{hyp:mainhyp}. Let $\epsilon>0$. Define for $j=0,\ldots,N_{\epsilon}$, $m,n\in\IN$,
    \begin{align}
&D_{j}^{\epsilon}:=\p+A_{j}^{\epsilon},~D_{j,n}^{\epsilon}:=\p+A_{j,n}^{\epsilon},~D_{m}:=\p+(\delta_{m}\ast A),  \\
&\dom D_{j}^{\epsilon}=\dom D_{j,n}^{\epsilon}=\dom D_{m}=H^{1}(\IR,H)\cap L^2(\IR,\h).
    \end{align}
\end{defn}

The next two results ensure that the operator $D$ associated to the approximating operator functions retains its properties uniformly for the approximation sequence.

\begin{lem}\label{lem:partitionddomain}
    There is $\alpha$-controlled $\epsilon_{0}>0$ such that for $\epsilon\in(0,\epsilon_{0})$, the operators $D_{j}^{\epsilon}, D_{j,n}^{\epsilon},D_{m}$ are closed. The graph-norms of $D_{j}^{\epsilon}$, $D_{j,n}^{\epsilon}$, $D_{m}$, respectively of their adjoints, are $n,m$-uniformly equivalent to the norm of $H^{1}(\IR,H)\cap L^2(\IR,\h)$, and the equivalence constants are $n,m$-uniformly $\alpha$-controlled.
\end{lem}

\begin{proof}
    Since $A_{j}^{\epsilon}$, $A_{j,n}^{\epsilon}$, and $\delta_{m}\ast A$ satisfy Hypothesis \ref{hyp:mainhyp} according to Lemma \ref{lem:partitionuninormstable} respectively Lemma \ref{lem:partitionapproxuniform} we may apply Lemma \ref{lem:ddomain} to conclude the statement.
\end{proof}

\begin{defn}
    For a suitable operator function $A$, such that $D_{A}:=\p+A$, $D_{A}^{\ast}=-\p+A$ are defined on $H^{1}(\IR,H)\cap L^2(\IR,\h)$ we denote for $t\geq 0$ the operators
    \begin{equation}
        \begin{aligned}
        H_{-}(A)&:=D_{A}^{\ast}D_{A},~H_{+}(A):=D_{A}D_{A}^{\ast},\\
        X_{t}(A)&:=e^{-tH_{-}(A)}-e^{-tH_{+}(A)}.
    \end{aligned}
    \end{equation}
\end{defn}

\begin{thm}\label{thm:partitiontraceclass}
    Assume $A$ satisfies Hypothesis \ref{hyp:mainhyp}. Then there exists $\alpha$-controlled $\epsilon>0$ such that for $j=0,\ldots,N_{\epsilon}$, $n,m\in\IN$ and $t>0$, and $\widetilde{A}\in\{A_{j}^{\epsilon},A_{j,n}^{\epsilon},\delta_{m}\ast A\}$,
    \begin{align}
        X_{t}(\widetilde{A})\in S^1(L^2(\IR,H)),
    \end{align}
    with an $n,m$-uniform upper trace-norm bound. With $N=\lfloor\alpha\rfloor$ there exists $\alpha$-controlled $\mu_{0}>0$, such that for $\mu\geq\mu_{0}$ we have the $S^{1}(L^2(\IR,H))$-valued Bochner integral
    \begin{align}\label{eq:thm:partitiontraceclass:1}
        X_{t}\left(\widetilde{A}\right)=2\int_{0}^{\frac{t}{2}}Y_{1}\left(s,\mu,\widetilde{A}\right)\Id s+2\int_{\frac{t}{2}}^{t}Y_{2}\left(s,\mu,\widetilde{A}\right)\Id s,
    \end{align}
    which converges $n,m$-uniformly, where
    \begin{equation}\label{eq:thm:partitiontraceclass:2}
        \begin{aligned}
        Y_{1}\left(s,\mu,\widetilde{A}\right):=&\left(D_{\widetilde{A}}^{\ast}D_{\widetilde{A}}+\mu\right)^{\frac{1}{2}}e^{-sD_{\widetilde{A}}^{\ast}D_{\widetilde{A}}}W_{\mu}\left(\widetilde{A}\right)R^{\ast}_{\mu}\left(\widetilde{A}\right)V_{\mu}\left(\widetilde{A}\right)\\
        &\left(D_{\widetilde{A}}D_{\widetilde{A}}^{\ast}+\mu\right)^{N}e^{-(t-s)D_{\widetilde{A}}D_{\widetilde{A}}^{\ast}},\\
        Y_{2}\left(s,\mu,\widetilde{A}\right):=&\left(D_{\widetilde{A}}^{\ast}D_{\widetilde{A}}+\mu\right)^{N}e^{-sD_{\widetilde{A}}^{\ast}D_{\widetilde{A}}}V_{\mu}'\left(\widetilde{A}\right)R_{\mu}\left(\widetilde{A}\right)W_{\mu}'\left(\widetilde{A}\right)\\
        &\left(D_{\widetilde{A}}D_{\widetilde{A}}^{\ast}+\mu\right)^{\frac{1}{2}}e^{-(t-s)D_{\widetilde{A}}D_{\widetilde{A}}^{\ast}},
    \end{aligned}
    \end{equation}
    with \begin{align}\label{eq:thm:partitiontraceclass:3}
        R_{\mu}\left(\widetilde{A}\right)=(H_{0}+\mu)^{-\frac{1}{2}}\langle A_{-}\rangle^{1-\alpha}\left(\widetilde{A}\right)'(H_{0}+\mu)^{-\frac{1}{2}},
    \end{align}
    and
    \begin{equation}\label{eq:thm:partitiontraceclass:4}
        \begin{aligned}
        W_{\mu}\left(\widetilde{A}\right) 
&:=\overline{\left(D_{\widetilde{A}}^{\ast}D_{\widetilde{A}}+\mu\right)^{-\frac{1}{2}}(H_{0}+\mu)^{\frac{1}{2}}}, \\
W_{\mu}'\left(\widetilde{A}\right)&:=(H_{0}+\mu)^{\frac{1}{2}}\left(D_{\widetilde{A}}D_{\widetilde{A}}^{\ast}+\mu\right)^{-\frac{1}{2}},\\
        V_{\mu}\left(\widetilde{A}\right)&:=(H_{0}+\mu)^{\frac{1}{2}}\langle A_{-}\rangle^{\alpha-1}\left(D_{\widetilde{A}}D_{\widetilde{A}}^{\ast}+\mu\right)^{-N}, \\
V_{\mu}'\left(\widetilde{A}\right)&:=\left((H_{0}+\mu)^{\frac{1}{2}}\langle A_{-}\rangle^{\alpha-1}\left(D_{\widetilde{A}}^{\ast}D_{\widetilde{A}}+\mu\right)^{-N}\right)^{\ast}.
    \end{aligned}
    \end{equation}
    All the operators $V_{\mu}\left(\widetilde{A}\right),V_{\mu}'\left(\widetilde{A}\right),W_{\mu}\left(\widetilde{A}\right)$, and $W_{\mu}'\left(\widetilde{A}\right)$ are bounded and their operator norms are $n,m$-uniformly $\alpha$-controlled. $R_{\mu}\left(\widetilde{A}\right)$ is trace-class and its trace-norm $n,m$-uniformly bounded.
\end{thm}

\begin{proof}
     Since all operator functions amenable for $\widetilde{A}$ satisfy Hypothesis \ref{hyp:mainhyp} according to Lemma \ref{lem:partitionuninormstable} and Lemma \ref{lem:partitionapproxuniform} we may apply Theorem \ref{thm:heatcomparable} to conclude the statement.
\end{proof}

\begin{lem}\label{lem:sotconvergence}
    Let $T,T_{n}$ be closed densely defined operators in a separable Hilbert space $X$ with common domains $\mathcal{D}=\dom T=\dom T^{\ast}=\dom T_{n}=\dom T_{n}^{\ast}$. Assume that for $\phi\in\mathcal{D}$ we have
    \begin{align}
        \lim_{n\to\infty}T_{n}\phi=T\phi,~\lim_{n\to\infty}T_{n}^{\ast}\phi=T^{\ast}\phi.
    \end{align}
    Then for $\phi\in\mathcal{D}$,
    \begin{align}\label{eq:lem:sotconvergence:1}
        \lim_{n\to\infty}|T_{n}|\phi=|T|\phi,~\lim_{n\to\infty}|T_{n}^{\ast}|\phi=|T^{\ast}|\phi,
    \end{align}
    and for all continuous bounded functions $f:\IR\to\IC$ we have for $\phi\in X$,
    \begin{align}\label{eq:lem:sotconvergence:2}
        \lim_{n\to\infty}f(T_{n}^{\ast}T_{n})\phi=f(T^{\ast}T)\phi,~\lim_{n\to\infty}f(T_{n}T_{n}^{\ast})\phi=f(TT^{\ast})\phi.
    \end{align}
\end{lem}

\begin{proof}
    In $Y:=X\oplus X$ consider the operators,
    \begin{align}
        S_{n}:=\begin{pmatrix}0 & T_{n}^{\ast}\\
        T_{n} & 0
        \end{pmatrix},~S:=\begin{pmatrix}0 & T^{\ast}\\
        T & 0
        \end{pmatrix}.
    \end{align}
    We have that $\dom S_{n}=\dom S=\mathcal{E}:=\mathcal{D}\oplus\mathcal{D}$, and $S_{n}$, $S$ are self-adjoint. By assumption we have that $\lim_{n\to\infty}S_{n}\psi=S\psi$ for $\psi\in\mathcal{E}$. For $z\in\IC\backslash\IR$ the resolvent identity then implies for $\psi\in Y$ that
    \begin{align}
        \lim_{n\to\infty}(S_{n}-z)^{-1}\psi=(S-z)^{-1}\psi.
    \end{align}
    Then Borel functional calculus implies that for any $\psi\in Y$, and any $f:\IR\to\IC$ continuous and bounded we have
    \begin{align}
        \lim_{n\to\infty}f(S_{n})\psi=f(S)\psi,
    \end{align}
    which for $m\in\IN$, and$f_{m}(x):=\min\{|x|,m\}$ implies that for $\psi\in Y$
    \begin{align}
        \lim_{n\to\infty}f_{m}(S_{n})\psi=f_{m}(S)\psi.
    \end{align}
    Moreover, Borel functional calculus yields, for any $\psi\in\mathcal{E}$,
    \begin{align}
        \lim_{m\to\infty}f_{m}(S)\psi=|S|\psi.
    \end{align}
    We also have the point-wise estimate
    \begin{align}
        \left||x|-f_{m}(x)\right|^{2}\leq x^2-f_{m}(x)^2,~x\in\IR, 
    \end{align}
    and for $\psi\in\mathcal{E}$, 
    \begin{equation}
        \begin{aligned}
&\limsup_{n\to\infty}
\norm{|S_n|\psi-|S|\psi}_Y^2
\\
\leq&
3\limsup_{m\to\infty}\limsup_{n\to\infty}
\Bigl(
\norm{|S_n|\psi-f_m(S_n)\psi}_Y^2
\\
&+\norm{f_m(S_n)\psi-f_m(S)\psi}_Y^2
+\norm{|S|\psi-f_m(S)\psi}_Y^2
\Bigr)\\
\leq&
3\limsup_{m\to\infty}\limsup_{n\to\infty}
\Bigl(
\norm{S_n\psi}_Y^2
-\norm{f_m(S_n)\psi}_Y^2+\norm{|S|\psi-f_m(S)\psi}_Y^2
\Bigr)\\
=&
3\limsup_{m\to\infty}
\Bigl(
\norm{S\psi}_Y^2
-\norm{f_m(S)\psi}_Y^2+\norm{|S|\psi-f_m(S)\psi}_Y^2
\Bigr)
=0.
\end{aligned}
    \end{equation}
    
    Since
    \begin{align}
        |S_{n}|=\begin{pmatrix}
            |T_{n}| & 0\\
            0 & |T_{n}^{\ast}|
        \end{pmatrix},~|S|=\begin{pmatrix}
            |T| & 0\\
            0 & |T^{\ast}|
        \end{pmatrix},
    \end{align}
    we conclude that \eqref{eq:lem:sotconvergence:1} holds. 
The resolvent identity and Borel functional calculus then imply \eqref{eq:lem:sotconvergence:2}.
\end{proof}

\begin{thm}\label{thm:traceclassconvergence}
    Assume $A$ satisfies Hypothesis \ref{hyp:mainhyp}. Then there exists $\alpha$-controlled $\epsilon>0$, such that the following limits exist in trace-norm of $L^2(\IR,H)$ for $t>0$, and $j=0,\ldots,N_{\epsilon}$,
    \begin{equation}
        \begin{aligned}
        X_{t}(A)&=\lim_{m\to\infty}X_{t}(\delta_{m}\ast A),\\
        X_{t}(A_{j}^{\epsilon})&=\lim_{n\to\infty} X_{t}(A_{j,n}^{\epsilon}).
    \end{aligned}
    \end{equation}
\end{thm}

\begin{proof}
    According to Theorem \ref{thm:partitiontraceclass} it suffices to show that the integrands of the uniformly convergent $S^1(L^2(\IR,H))$-Bochner integral \eqref{eq:thm:partitiontraceclass:1} converge in trace-norm, i.e. for $\mu\geq\mu_{0}$,
    \begin{equation}
        \begin{aligned}
        \lim_{m\to\infty}Y_{1}(s,\mu,\delta_{m}\ast A) &=Y_{1}(s,\mu,A),~s\in\left(0,\frac{t}{2}\right),\\
        \lim_{n\to\infty}Y_{1}(s,\mu,A_{j,n}^{\epsilon})&=Y_{1}(s,\mu,A_{j}^{\epsilon}),~s\in\left(0,\frac{t}{2}\right),\\
        \lim_{m\to\infty}Y_{2}(s,\mu,\delta_{m}\ast A)&=Y_{2}(s,\mu,A),~s\in\left(\frac{t}{2},t\right),\\
        \lim_{n\to\infty}Y_{2}(s,\mu,A_{j,n}^{\epsilon})&=Y_{2}(s,\mu,A_{j}^{\epsilon}),~s\in\left(\frac{t}{2},t\right).
    \end{aligned}
    \end{equation}
    We want to apply Lemma \ref{lem:traceconvergence}, and thus we need to show that for $U\in\{W_{\mu},(W_{\mu}')^{\ast}$,\\
    $V_{\mu}',(V_{\mu})^{\ast}\}$ the following limits
    \begin{align}\label{eq:thm:traceclassconvergence:1}
        \lim_{m\to\infty}U(\delta_{m}\ast A)=U(A),~\lim_{n\to\infty}U(A_{j,n}^{\epsilon})=U(A_{j}^{\epsilon}),
    \end{align}
    exist in SOT, and the limits
    \begin{align}\label{eq:thm:traceclassconvergence:2}
        \lim_{m\to\infty}R_{\mu}(\delta_{m}\ast A)=R_{\mu}(A),~\lim_{n\to\infty}R_{\mu}(A_{j,n}^{\epsilon})=R_{\mu}(A_{j}^{\epsilon}),
    \end{align}
    exist in trace-norm. For the convergences in SOT, we need to show that we have SOT convergence for $\widetilde{A}\in\{\delta_{m}\ast A,A_{j,n}^{\epsilon}\}$ for $K(0)=\frac{1}{2}$, $K(\alpha-1)=N$, and $\beta\in\{0,\alpha-1\}$,
    \begin{align}
        \overline{\left(H_{\pm}\left(\widetilde{A}\right)+\mu\right)^{-K(\beta)}(H_{0}+\mu)^{\frac{1}{2}}\langle A_{-}\rangle^{\beta}}.
    \end{align}
    Because the operator norms are $n,m$-uniformly $\alpha$-controlled by Theorem \ref{thm:partitiontraceclass}, it suffices to show SOT convergence on a dense subspace of $L^2(\IR,H)$. This means it suffices to show SOT convergence of $\left(H_{\pm}\left(\widetilde{A}\right)+\mu\right)^{-K(\beta)}$, which in turn follows by Lemma \ref{lem:sotconvergence} if we show that for $f\in H^{1}(\IR,H)\cap L^2(\IR,\h)$,
    \begin{equation}
        \begin{aligned}
        \lim_{n\to\infty}D_{j,n}^{\epsilon}f=D_{j}^{\epsilon}f,~\lim_{n\to\infty}(D_{j,n}^{\epsilon})^{\ast}f=(D_{j}^{\epsilon})^{\ast}f,\\
        \lim_{m\to\infty}D_{m}f=Df,~\lim_{m\to\infty}D_{m}^{\ast}f=D^{\ast}f,
    \end{aligned}
    \end{equation}
    which follows from
    \begin{equation}
        \begin{aligned}
        \lim_{m\to\infty}A_{m}f=Af,~f\in L^2(\IR,\h^1),\\
        \lim_{n\to\infty}A_{j,n}^{\epsilon}f=A_{j}^{\epsilon}f,~f\in L^2(\IR,\h^1).
    \end{aligned}
    \end{equation}
    The first line follows from $A\in C_{b}(\IR,B(\h,H))$ and standard results about $\delta$-sequences, while the second line follows from the fact that $P_{n,j}$ converges strongly to the identity operator in both $H$ and $\h=\dom A(b_{j}^{\epsilon})$. We conclude that \eqref{eq:thm:traceclassconvergence:1} holds. \\
    We now turn to the trace-norm convergence of \eqref{eq:thm:traceclassconvergence:2}. By Corollary \ref{cor:traceclassfactor} we have
    \begin{equation}
        \begin{aligned}
        &\norm{R_{\mu}(\delta_{m}\ast A)-R_{\mu}(A)}_{S^1(L^2(\IR,H))}=\norm{R_{\mu}(\delta_{m}\ast A-A)}_{L^2(\IR,H)} \nonumber\\
        \leq& C\tau_{\alpha}(\delta_{m}\ast A'-A')\xrightarrow{m\to\infty}0,
    \end{aligned}
    \end{equation}
    because $\delta_{m}$ is a delta-sequence of $L^1(\IR)$. Similarly by Corollary \ref{cor:traceclassfactor} we have, with
    \begin{align}
        T_{j}^{\epsilon}:=\langle A(b_{j-1}^{\epsilon})\rangle^{-\frac{1}{2}}\left((A_{j}^{\epsilon})'-(A_{j-1}^{\epsilon})'\right)(x)\langle A(b_{j-1}^{\epsilon})\rangle^{\frac{1}{2}-\alpha},
    \end{align}
    that
    \begin{equation}
        \begin{aligned}
        &\norm{R_{\mu}(A_{j,n}^{\epsilon})-R_{\mu}(A_{j}^{\epsilon})}_{S^1(L^2(\IR,H))}=\norm{R_{\mu}\left((A_{j,n}^{\epsilon})'-(A_{j}^{\epsilon})'\right)}_{S^1(L^2(\IR,H))} \\
        \leq& C\tau_{\alpha}\left((A_{j,n}^{\epsilon})'-(A_{j}^{\epsilon})'\right)\\
        \leq& C\frac{C(A)^{\frac{\alpha-\frac{1}{2}}{\alpha}}}{c(A)^{\frac{1}{2\alpha}}}\int_{\IR}\norm{\langle A(b_{j-1}^{\epsilon})\rangle^{-\frac{1}{2}}\left((A_{j,n}^{\epsilon})'-(A_{j}^{\epsilon})'\right)(x)\langle A(b_{j-1}^{\epsilon})\rangle^{\frac{1}{2}-\alpha}}_{S^{1}(H)}\Id x\\
        =&C\frac{C(A)^{\frac{\alpha-\frac{1}{2}}{\alpha}}}{c(A)^{\frac{1}{2\alpha}}}\int_{\IR}\norm{P_{n,j}^{\epsilon} T_{j}^{\epsilon}P_{n,j}^{\epsilon}- T_{j}^{\epsilon}}_{S^{1}(H)}\Id x\xrightarrow{n\to\infty}0,
    \end{aligned}
    \end{equation}
    where the last step follows from the fact that $T_{j}^{\epsilon}\in L^1(\IR,S^1(H))$, the dominated convergence theorem, and Lemma \ref{lem:traceconvergence}.
\end{proof}

\subsection{Small-time trace norm estimates for partition increments} 

The results in the preceding two sections establish trace-class membership and convergence of the approximating operator families for each positive time $t>0$.  
We now study the difference between consecutive regularized partition stages as the heat parameter tends to zero and establish estimates needed for the proof of the final trace formula. \\
Let $A$ satisfy Hypothesis \ref{hyp:mainhyp}. In the following paragraph fix $m\in\IN$, choose $\epsilon_{m}>0$ small enough, write $N=N_{\epsilon_{m}}$, fix $n\in\IN$ and let
\begin{align}
    (\delta_{m}\ast A)_{j,n}^{\epsilon_{m}},~j=0,\ldots,N.
\end{align}

\begin{lem}\label{lem:babytraceclass}
    Let $T\in L^1(\IR,S^1(H))$. Then if $s>\frac{1}{2}$ we have
    \begin{align}
        \langle\p\rangle^{-s}T\langle\p\rangle^{-s}\in S^1(L^2(\IR,H)).
    \end{align}
\end{lem}

\begin{proof}
    Similar to the proof of Lemma \ref{lem:hilbertschmidtfactor} we employ the isometry between $L^2$-integral kernels and Hilbert-Schmidt operators to obtain,
    \begin{equation}
        \begin{split}
       &\norm{\langle\p\rangle^{-s}T\langle\p\rangle^{-s}}_{S^1(L^2(\IR,H))}\\
       \leq&\norm{|T|^{\frac{1}{2}}\langle\p\rangle^{-s}}_{S^2(L^2(\IR,H))}\norm{|T^{\ast}|^{\frac{1}{2}}\langle\p\rangle^{-s}}_{S^2(L^2(\IR,H))}\\
        =&\int_{\IR}\norm{T}_{S^{1}(H)}\Id x\int_{\IR}\left|\frac{1}{2\pi}\int_{\IR}e^{iy\xi}\langle\xi\rangle^{-s}\Id\xi\right|^2\Id y=C_{s}\norm{T}_{L^1(\IR,S^{1}(H))},       
        \end{split}
    \end{equation}
    with $C_{s}:=\int_{\IR}\langle\xi\rangle^{-2s}\Id s<\infty$ for $s>\frac{1}{2}$.
\end{proof}

\begin{lem}\label{lem:differencesmoothdecomposition}
    We have the following membership of functions
    \begin{align}
        x\mapsto&\overline{((\delta_{m}\ast A)_{j,n}^{\epsilon_{m}}(x))^2-((\delta_{m}\ast A)_{j-1}^{\epsilon_{m}}(x))^{2}} \nonumber \\
        &\pm\left(\left((\delta_{m}\ast A)_{j,n}^{\epsilon_{m}}\right)'(x)-\left((\delta_{m}\ast A)_{j-1}^{\epsilon_{m}}\right)'(x)\right) \\&\in C^{\infty}_{c}(\IR,S^{1}(H))+P_{n,j}^{\epsilon_{m}}C_{b}^{\infty}(\IR,B(H))P_{n,j}^{\epsilon_{m}}.\nonumber
    \end{align}
\end{lem}

\begin{proof}
     The properties of convolution with a $\delta$-sequence implies that the operator function $\delta_{m}\ast A\in C_{b}^{\infty}(\IR,B(\h^{s+1},\h^{s}))$ for $s\in[0,\alpha-1]$. With slight abuse of notation we fix $m$ and denote in this proof $\delta_{m}\ast A$ by $A$ again. We have
     \begin{align}
        A_{j,n}^{\epsilon}-A_{j-1}^{\epsilon}=P_{n,j}^{\epsilon}\left(\phi_{j}^{\epsilon}(A-A(b_{j}^{\epsilon
        }))+(1-S_{j-1}^{\epsilon})(A(b_{j}^{\epsilon})-A(b_{j-1}^{\epsilon}))\right)P_{n,j}^{\epsilon}.
    \end{align}
    Since $\dom\langle A(b_{j-1})\rangle^{s}=\h^{s}$ for $s\in[0,\alpha]$, and because $\tau_{\alpha}(A')<\infty$, it follows that $A_{j,n}^{\epsilon}-A_{j-1}^{\epsilon}\in P_{n,j}^{\epsilon}C_{b}^{\infty}(\IR,S^1(H))P_{n,j}^{\epsilon}$ with $\operatorname{supp}\left(A_{j,n}^{\epsilon}-A_{j-1}^{\epsilon}\right)\subseteq(a_{j}^{\epsilon},\infty)$. On $(a_{j}^{\epsilon},\infty)$ we have $A_{j-1}^{\epsilon}\equiv(1-S_{j-1}^{\epsilon}) A(b_{j-1}^{\epsilon})+\phi_{j-1}^{\epsilon}A$, which, since $A(b_{j-1}^{\epsilon})$ commutes with $P_{n,j}^{\epsilon}$ and $\phi_{j-1}^{\epsilon}$ is compactly supported, implies that
    \begin{equation}\label{eq:lem:differencesmoothdecomposition:1}
        \begin{split}
        x\mapsto&\overline{\left(A_{j,n}^{\epsilon}(x)-A_{j-1}^{\epsilon}(x)\right)A_{j-1}^{\epsilon}(x)}\\
        &\in C^{\infty}_{c}(\IR,S^{1}(H))+P_{n,j}^{\epsilon_{m}}C_{b}^{\infty}(\IR,B(H))P_{n,j}^{\epsilon_{m}}.       
        \end{split} 
        \end{equation}
    Similarly on $(a_{j}^{\epsilon},\infty)$ we have $A_{j,n}^{\epsilon}\in A(b_{j-1}^{\epsilon})+C_{c}^{\infty}(\IR,B(H))+P_{n,j}^{\epsilon_{m}}C_{b}^{\infty}(\IR,B(H))P_{n,j}^{\epsilon_{m}}$, which gives
\begin{equation}\label{eq:lem:differencesmoothdecomposition:2}
    \begin{split}
        x\mapsto&\overline{A_{j,n}^{\epsilon}(x)\left(A_{j,n}^{\epsilon}(x)-A_{j-1}^{\epsilon}(x)\right)}\\
        &\in C^{\infty}_{c}(\IR,S^{1}(H))+P_{n,j}^{\epsilon_{m}}C_{b}^{\infty}(\IR,B(H))P_{n,j}^{\epsilon_{m}}.  
    \end{split}
\end{equation}
    We add \eqref{eq:lem:differencesmoothdecomposition:1} and \eqref{eq:lem:differencesmoothdecomposition:2} and get
       \begin{align}
        x\mapsto\overline{(A_{j,n}^{\epsilon}(x))^2-(A_{j-1}^{\epsilon}(x))^2}\in C^{\infty}_{c}(\IR,S^{1}(H))+P_{n,j}^{\epsilon_{m}}C_{b}^{\infty}(\IR,B(H))P_{n,j}^{\epsilon_{m}}.
    \end{align}
    The claim then follows by noting that
    \begin{equation}
\begin{aligned}
\left(A_{j,n}^{\epsilon}\right)'
 -\left(A_{j-1}^{\epsilon}\right)'
=
&\begin{cases}
0,
& x<a_j^\epsilon,\\[4pt]
\begin{aligned}
P_{n,j}^{\epsilon}\bigl(
&-(\phi_{j-1}^{\epsilon})'
  (A-A(b_{j-1}^{\epsilon}))\\
&+(1-\phi_{j-1}^{\epsilon})A'
\bigr)P_{n,j}^{\epsilon},
\end{aligned}
& x\in[a_j^\epsilon,b_{j-1}^\epsilon),\\[8pt]
\begin{aligned}
P_{n,j}^{\epsilon}\bigl(
&(\phi_j^\epsilon)'
  (A-A(b_{j-1}^{\epsilon}))\\
&+\phi_j^\epsilon A'
\bigr)P_{n,j}^{\epsilon},
\end{aligned}
& x\in[b_{j-1}^\epsilon,b_j^\epsilon),\\[8pt]
0,
& x\geq b_j^\epsilon,
\end{cases}
\end{aligned}
\end{equation}
  which  implies that $\left(A_{j,n}^{\epsilon}\right)'-\left(A_{j-1}^{\epsilon}\right)'\in C_{c}^{\infty}(\IR,S^{1}(H))$.
\end{proof}

\begin{lem}
Let $\rho\in(0,1]$ and $s\in[0,\alpha-\rho]$. Then the operators $M_{s}(\widetilde{A})=\langle A_{-}\rangle^{s}\langle \widetilde{A}\rangle^{-s}$, $\widetilde{A}\in\{(\delta_{m}\ast A)^{\epsilon}_{j},(\delta_{m}\ast A)_{j,n}^{\epsilon}\}$, are bounded as operators from $\dom H_{0}^{\frac{\rho}{2}}$ to itself.
\end{lem}

\begin{proof}
The case $\rho=1$ corresponds to Lemma \ref{lem:factorh1bounded}. Let $\rho\in(0,1)$. Functional calculus and that there exist constants $C_{\rho},c_{\rho}$ such that for $x,y\in\IR$
\begin{align}
     c_{\rho}\left(\langle x\rangle^{2\rho}+\langle y\rangle^{2\rho}\right)\leq(1+x^{2}+y^{2})^{\rho}\leq C_{\rho}\left(\langle x\rangle^{2\rho}+\langle y\rangle^{2\rho}\right),
\end{align}
    implies that it is enough to show that for $g\in L^2(\IR,H)$
    \begin{align}
        M_{s}(H_{0}+\mu)^{-\frac{\rho}{2}}g\in H^{\rho}(\IR,H)\cap L^2(\IR,\h^{\rho}),
    \end{align}
    with finite operator norm. For $M_{s}(H_{0}+\mu)^{-\frac{\rho}{2}}g\in L^2(\IR,\h^{\rho})$ we have
    \begin{equation}
        \begin{split}
      &\norm{M_{s}(H_{0}+\mu)^{-\frac{\rho}{2}}}_{B(L^2(\IR,H), L^2(\IR,\h^{\rho}))} \\
        &=\norm{\langle A_{-}\rangle^{\rho+s}\langle \widetilde{A}\rangle^{-s}\langle A_{-}\rangle^{-\rho}\langle A_{-}\rangle^{\rho}(H_{0}+\mu)^{-\frac{\rho}{2}}}_{B(L^2(\IR,H))}\\
        &\leq\frac{C(A)^{\frac{\rho+s}{\alpha}}}{c(A)^{\frac{\rho}{\alpha}}}.        
        \end{split}
    \end{equation}
    For the Sobolev norm we use \eqref{eq:lem:uniformlocalsobolev:1} and we write for $f=(H_{0}+\mu)^{-\frac{\rho}{2}}g$,
    \begin{equation}\label{eq:lem:factorpowernearalpha:1}
        \begin{split}
        &\norm{M_{s}(x)f(x)-M_{s}(y)f(y)}^2_{H}  \\
        &\leq 2\left(\norm{M_{s}(x)}_{B(H)}^{2}\norm{f(x)-f(y)}_{H}^{2}+\norm{(M_{s}(x)-M_{s}(y))f(y)}_{H}^{2}\right).    
        \end{split}
    \end{equation}
    We have $M_{s}'(x)=\langle A_{-}\rangle^{s}\langle\widetilde{A}(x)\rangle^{-s}V_{2,s}(x)$ by \eqref{eq:lem:sectorialextension:0}.\\
    Because $\widetilde{A}\in C^{\infty}_{b}(\IR,B(\h^{u+1},\h^{u}))$ for $u\in[0,\alpha-1]$ by convolution, we have for $\epsilon>0$ small enough by \eqref{eq:lem:sectorialextension:3}
    \begin{align}
        \norm{(M_{s}(x)-M_{s}(y))\langle A_{-}\rangle^{-\epsilon}}_{B(H)}^{2}\leq C\min(1,|x-y|^{2}),
    \end{align}
    and thus
    \begin{equation}
        \begin{split}
            &\int_{\IR^{2}}\frac{\norm{(M_{s}(x)-M_{s}(y))f(y)}_{H}^{2}}{|x-y|^{1+2\rho}}\Id x~\Id y \\
        \leq& C\norm{\langle A_{-}\rangle^{\epsilon}(H_{0}+\mu)^{-\frac{\rho}{2}}g}_{L^2(\IR,H)}^{2}\int_{\IR}\min(|x|^{-1-2\rho},|x|^{1-2\rho})\Id x\\
        \leq& C'\norm{g}_{L^2(\IR,H)}^{2},      
        \end{split}
    \end{equation}
    where $C'<\infty$. Since $\norm{M_{s}(x)}_{B(H)}$ is uniformly bounded by $C(A)^{\frac{s}{\alpha}}$, it follows from \eqref{eq:lem:factorpowernearalpha:1}, that
    \begin{align}
        [M_{s}(H_{0}+\mu)^{-\frac{\rho}{2}}g]_{\rho}^2\leq 2 C(A)^{\frac{2s}{\alpha}}[(H_{0}+\mu)^{-\frac{\rho}{2}}g]_{\rho}^2+2C'\norm{g}_{L^2(\IR,H)}^{2},
    \end{align}
    and thus by \eqref{eq:lem:uniformlocalsobolev:1} we conclude that there is a finite constant $C''$, such that
    \begin{align}
        \norm{M_{s}(H_{0}+\mu)^{-\frac{\rho}{2}}}_{B(L^2(\IR,H),H^{\rho}(\IR,H))}\leq C''.
    \end{align}
\end{proof}

\begin{thm}\label{thm:vanishatzero}
    Let $j=1,\ldots,N$. Then
    \begin{align}
        \lim_{t\searrow 0}\norm{X_{t}((\delta_{m}\ast A)_{j,n}^{\epsilon_{m}})-X_{t}(\delta_{m}\ast A)_{j-1}^{\epsilon_{m}})}_{S^{1}(L^2(\IR,H))}=0.
    \end{align}
\end{thm}

\begin{proof}
 With slight abuse of notation we fix $m$ and denote in this proof $\delta_{m}\ast A$ by $A$ again. We first note that
    \begin{align}
        \overline{H_{\pm}(A_{j,n}^{\epsilon})-H_{\pm}(A_{j-1}^{\epsilon})}=\overline{(A_{j,n}^{\epsilon})^{2}-(A_{j-1}^{\epsilon})^{2}\pm\left(\left(A_{j,n}^{\epsilon}\right)'-\left(A_{j-1}^{\epsilon}\right)'\right)},
    \end{align}
    which by Lemma \ref{lem:differencesmoothdecomposition} is the multiplication operator of a function in $C^{\infty}_{c}(\IR,S^{1}(H))+P_{n,j}^{\epsilon}C_{b}^{\infty}(\IR,B(H))P_{n,j}^{\epsilon}$. Because $P_{n,j}^{\epsilon}$ is self-adjoint and maps $H$ continuously to $\dom \langle A(b_{j-1}^{\epsilon})\rangle^{\alpha}=\dom \langle A_{j-1}^{\epsilon}(x)\rangle^{\alpha}=\dom \langle A_{j,n}^{\epsilon}(x)\rangle^{\alpha}=\h^{\alpha}$ with $x$-uniformly equivalent graph-norms, it follows that $\overline{H_{\pm}(A_{j,n}^{\epsilon})-H_{\pm}(A_{j-1}^{\epsilon})}$ is a multiplication operator given by a function in
    \begin{align}
        C^{\infty}_{c}(\IR,S^{1}(H))+\langle \widetilde{A}\rangle^{-\alpha}C_{b}^{\infty}(\IR,B(H))\langle\widetilde{A}\rangle^{-\alpha},
    \end{align}
    for any $\widetilde{A}\in\{A_{-},A_{j-1}^{\epsilon},A_{j,n}^{\epsilon}\}$. By Duhamel's principle it follows that all the following integrals are Bochner integral in $B(L^2(\IR,H))$-norm, 
    \begin{equation}
        \begin{split}
       &X_{t}(A_{j,n}^{\epsilon})-X_{t}(A_{j-1}^{\epsilon}) \\
        =&2\int_{0}^{t}e^{-sH_{-}(A_{j,n}^{\epsilon})}(A_{j,n}^{\epsilon})'e^{-(t-s)H_{+}(A_{j,n}^{\epsilon})}\Id s  \\
        & \qquad \qquad-2\int_{0}^{t}e^{-sH_{-}(A_{j-1}^{\epsilon})}(A_{j-1}^{\epsilon})'e^{-(t-s)H_{+}(A_{j-1}^{\epsilon})}\Id s, \\
        &e^{-sH_{\pm}(A_{j,n}^{\epsilon})}-e^{-sH_{\pm}(A_{j-1}^{\epsilon})} \\
        =&-\int_{0}^{s}e^{-uH_{\pm}(A_{j,n}^{\epsilon})}\overline{H_{\pm}(A_{j,n}^{\epsilon})-H_{\pm}(A_{j-1}^{\epsilon})}e^{-(s-u)H_{\pm}(A_{j-1}^{\epsilon})}\Id u,        
        \end{split}
    \end{equation}
    which gives
    \begin{equation}\label{eq:thm:vanishatzero:1}
\begin{aligned}
&X_t(A_{j,n}^{\epsilon})-X_t(A_{j-1}^{\epsilon})\\
&=-2\int_0^t\int_0^s
e^{-uH_-(A_{j,n}^{\epsilon})}
\overline{H_-(A_{j,n}^{\epsilon})-H_-(A_{j-1}^{\epsilon})}\\
&\qquad\qquad \cdot
e^{-(s-u)H_-(A_{j-1}^{\epsilon})}
(A_{j,n}^{\epsilon})'
e^{-(t-s)H_+(A_{j-1}^{\epsilon})}
\,\Id u\,\Id s\\[6pt]
&\quad+2\int_0^t
e^{-sH_-(A_{j,n}^{\epsilon})}
\left((A_{j,n}^{\epsilon})'-(A_{j-1}^{\epsilon})'\right)\\
&\qquad\qquad \cdot
e^{-(t-s)H_+(A_{j-1}^{\epsilon})}
\,\Id s\\[6pt]
&\quad-2\int_0^t\int_0^{t-s}
e^{-uH_-(A_{j-1}^{\epsilon})}
(A_{j-1}^{\epsilon})'
e^{-uH_+(A_{j,n}^{\epsilon})}\\
&\qquad\qquad \cdot
\overline{H_+(A_{j,n}^{\epsilon})-H_+(A_{j-1}^{\epsilon})}
e^{-(t-s-u)H_+(A_{j-1}^{\epsilon})}
\,\Id u\,\Id s.
\end{aligned}
\end{equation}
    We claim that each integrand in \eqref{eq:thm:vanishatzero:1} is absolutely integrable in trace-norm. We first note that every operator factor in the integrands is a bounded operator. Also, any term of \eqref{eq:thm:vanishatzero:1} for which the integrand includes at least one factor belonging to a multiplication operator by a function in $C_{c}^{\infty}(\IR,S^1(H))$ will be denoted by 
    \begin{equation}
      \left[X_{t}(A_{j,n}^{\epsilon})-X_{t}(A_{j-1}^{\epsilon})\right]_{0},  
    \end{equation}
    which gives by Lemma \ref{lem:babytraceclass}, the fact that $\dom H_{\pm}(A_{j-1}^{\epsilon})^{\frac{1}{2}}=\dom H_{\pm}(A_{j,n}^{\epsilon})^{\frac{1}{2}}=\dom H_{0}^{\frac{1}{2}}\subseteq\dom\langle\p\rangle$ by Corollary \ref{cor:simplehpmdomain}, and functional calculus that it is trace-class, and that its trace-norm can be estimated for $t\searrow 0$ by
    \begin{align}
        \norm{\left[X_{t}(A_{j,n}^{\epsilon})-X_{t}(A_{j-1}^{\epsilon})\right]_{0}}_{S^1(L^2(\IR,H))}=O(t^{1-\beta}),~\beta\in\left(\frac{1}{2},1\right],
    \end{align}
    which vanishes if $t\searrow 0$ if we choose $\beta<1$. The remaining terms of \eqref{eq:thm:vanishatzero:1} are of the form
    \begin{align}
        &-2\int_{0}^{t}\int_{0}^{s}e^{-uH_{-}(A_{j,n}^{\epsilon})}F_{1}e^{-(s-u)H_{-}(A_{j-1}^{\epsilon})}(A_{j,n}^{\epsilon})'e^{-(t-s)H_{+}(A_{j-1}^{\epsilon})}\Id u~\Id s,\\
        &-2\int_{0}^{t}\int_{0}^{t-s}e^{-sH_{-}(A_{j-1}^{\epsilon})}(A_{j-1}^{\epsilon})'e^{-uH_{+}(A_{j,n}^{\epsilon})}F_{2}e^{-(t-s-u)H_{+}(A_{j-1}^{\epsilon})}\Id u~\Id s,
    \end{align}
    where $F_{1}$ and $F_{2}$ are multiplication operators given by functions in 
    \begin{equation}
      \langle \widetilde{A}\rangle^{-\alpha}C^{\infty}_{b}(\IR,B(H))\langle\widetilde{A}\rangle^{-\alpha},  
    \end{equation}
    for any $\widetilde{A}\in\{A_{j-1}^{\epsilon},A_{j,n}^{\epsilon}\}$. By taking the adjoint both terms can be treated analogously since the properties of the operators $(\widetilde{A})'$ and $H_{\pm}(\widetilde{A})$ we will be using are independent of the choice $\widetilde{A}\in\{A_{j-1}^{\epsilon},A_{j,n}^{\epsilon}\}$. We exemplarily consider the second term with factor $F_{2}$. \\
    By Lemma \ref{lem:sectorialextension} for $\delta>\frac{1}{2}$ the operator $\langle A_{j,n}^{\epsilon}\rangle^{\alpha-\delta}\left(H_{+}(A_{j,n}^{\epsilon})+\mu\right)^{-1}\langle A_{j,n}^{\epsilon}\rangle^{\delta-\alpha}$ is bounded and equals $(T_{\alpha-\delta}^{\ast}+\mu)^{-1}$ where $T_{\alpha-\delta}^{\ast}$ is a $m$-sectorial operator with\\
    $\dom T_{\alpha-\delta}^{\ast}\subseteq\dom H_{0}^{\frac{1}{2}}$. $T_{\alpha-\delta}^{\ast}$ generates an analytic semi-group $S_{\alpha-\delta}^{\ast}(\cdot)$ with constants $C,\omega$ such that
    \begin{align}
        \norm{S_{\alpha-\delta}^{\ast}(v)}\leq Ce^{\omega v},~\norm{T_{\alpha-\delta}^{\ast}S_{\alpha-\delta}^{\ast}(v)}\leq Cu^{-1}e^{\omega v},~v>0.
    \end{align}
    In particular if $\dom T_{\alpha-\delta}^{\ast}$ is equipped with the graph norm, we have for $v\in(0,t]$,
    \begin{align}
        \norm{S_{\alpha-\delta}^{\ast}(v)}_{B(L^2(\IR,H))}\leq C_{0},~\norm{S_{\alpha-\delta}^{\ast}(v)}_{B(L^2(\IR,H),\dom T_{\alpha-\delta}^{\ast})}\leq C_{1}v^{-1}.
    \end{align}
    Since $\dom T_{\alpha-\delta}^{\ast}=\dom\langle T_{\alpha-\delta}^{\ast}\rangle$, and $\dom\langle T_{\alpha-\delta}^{\ast}\rangle^{s}$ is the $s$-interpolation space between $L^2(\IR,H)$ and $\dom\langle T_{\alpha-\delta}^{\ast}\rangle$, we obtain from complex interpolation for $s\in[0,1]$ a constant $C_{s}$ such that for $v\in(0,t]$,
    \begin{align}\label{eq:thm:vanishatzero:2}
        \norm{\langle T_{\alpha-\delta}^{\ast}\rangle^{s}S_{\alpha-\delta}^{\ast}(v)}_{B(L^2(\IR,H))}\leq C_{s}v^{-s}.
    \end{align}

    The analytic semigroup $S_{\alpha-\delta}^{\ast}(v)$ equals the bounded operator 
   \begin{equation}
       \begin{split}
       \langle A_{j,n}^{\epsilon}\rangle^{\alpha-\delta}e^{-v\ H_{+}(A_{j,n}^{\epsilon})}\langle A_{j,n}^{\epsilon}\rangle^{\delta-\alpha},    
       \end{split}
   \end{equation} 
     for $v>0$. Indeed,
\begin{align}
        (H_{+}(A_{j,n}^{\epsilon})+\mu)^{-k}\langle A_{j,n}^{\epsilon}\rangle^{\delta-\alpha}=\langle A_{j,n}^{\epsilon}\rangle^{\delta-\alpha}(T_{\alpha-\delta}^{\ast}+\mu)^{-k},~k\in\IN,
    \end{align}
    and thus, if $\kappa$ such that $\operatorname{Re}T_{\alpha-\delta}^{\ast}+\kappa\geq 0$,
    \begin{equation}
        \begin{split}
            \langle A_{j,n}^{\epsilon}\rangle^{\delta-\alpha}S_{\alpha-\delta}^{\ast}(v)&=e^{v\kappa}\slim_{k\to\infty}\langle A_{j,n}^{\epsilon}\rangle^{\delta-\alpha}\left(1+\frac{v}{k}(T_{\alpha-\delta}^{\ast}+\kappa)\right)^{-k}\\&=e^{v\kappa}\slim_{k\to\infty}\left(1+\frac{v}{k}(H_{+}(A_{j,n}^{\epsilon})+\kappa)\right)^{-k}\langle A_{j,n}^{\epsilon}\rangle^{\delta-\alpha}\\
        &=e^{-vH_{+}(A_{j,n}^{\epsilon})}\langle A_{j,n}^{\epsilon}\rangle^{\delta-\alpha}.    
        \end{split}
    \end{equation}
    We factorize
    \begin{equation}\label{eq:thm:vanishatzero:3}
\begin{aligned}
&e^{-sH_-(A_{j-1}^{\epsilon})}
(A_{j-1}^{\epsilon})'
e^{-uH_+(A_{j,n}^{\epsilon})}F_2\\
&=(H_-(A_{j-1}^{\epsilon})+1)^{\frac12}
e^{-sH_-(A_{j-1}^{\epsilon})}\\
&\quad\cdot
\overline{
(H_-(A_{j-1}^{\epsilon})+1)^{-\frac12}
(H_0+1)^{\frac12}}\\
&\quad\cdot
\left[
(H_0+1)^{-\frac12}(A_{j-1}^{\epsilon})'
\langle A_-\rangle^{\delta-\alpha}
(H_0+1)^{-\frac{\delta}{2}}
\right]\\
&\quad\cdot
(H_0+1)^{\frac{\delta}{2}}
\langle T_{\alpha-\delta}^{\ast}\rangle^{-\delta}
\langle T_{\alpha-\delta}^{\ast}\rangle^{\delta}\\
&\quad\cdot
S_{\alpha-\delta}^{\ast}(u)
\langle A_{j,n}^{\epsilon}\rangle^{\alpha-\delta}F_2.
\end{aligned}
\end{equation}
    The operator 
   \begin{align}
   (H_{0}+1)^{-\frac{1}{2}}(A_{j-1}^{\epsilon})'\langle A_{-}\rangle^{\delta-\alpha}(H_{0}+1)^{-\frac{\delta}{2}},
   \end{align}
is trace-class by Corollary \ref{cor:traceclassfactor}, while all other factors are bounded operators. Indeed,
\begin{align}
    (H_{-}(A_{j-1}^{\epsilon})+1)^{\frac{1}{2}}e^{-sH_{-}(A_{j-1}^{\epsilon})}\in B(L^2(\IR,H)),
\end{align}
by functional calculus with norm bound $O(s^{-\frac{1}{2}})$ for $s\searrow 0$,
\begin{align}
    \overline{(H_{-}(A_{j-1}^{\epsilon})+1)^{-\frac{1}{2}}(H_{0}+1)^{\frac{1}{2}}}\in B(L^2(\IR,H)),
\end{align}
because $\dom H_{-}(A_{j-1}^{\epsilon})^{\frac{1}{2}}=\dom H_{0}^{\frac{1}{2}}$, 
\begin{align}
    (H_{0}+1)^{\frac{\delta}{2}}\langle T_{\alpha-\delta}^{\ast}\rangle^{-\delta}\in B(L^2(\IR,H)),
\end{align}
given that we may apply complex interpolation to $\dom\langle T_{\alpha-\delta}^{\ast}\rangle=\dom T_{\alpha-\delta}^{\ast}\subseteq\dom H_{0}^{\frac{1}{2}}$,
\begin{align}
    \langle T_{\alpha-\delta}^{\ast}\rangle^{\delta}S_{\alpha-\delta}^{\ast}(u)\in B(L^2(\IR,H)),
\end{align}
by \eqref{eq:thm:vanishatzero:2} with norm bound $O(u^{-\delta})$ for $u\searrow 0$ and
\begin{align}
    \langle A_{j,n}^{\epsilon}\rangle^{\alpha-\delta}F_{2}\in  B(L^2(\IR,H)),
\end{align}
since
\begin{align}
    F_{2}\in\langle A_{j,n}^{\epsilon}\rangle^{-\alpha}C^{\infty}_{b}(\IR,B(H)).
\end{align}
We conclude from \eqref{eq:thm:vanishatzero:3} that
\begin{align}
&\int_{0}^{t}\int_{0}^{t-s}\norm{e^{-sH_{-}(A_{j-1}^{\epsilon})}(A_{j-1}^{\epsilon})'e^{-uH_{+}(A_{j,n}^{\epsilon})}F_{2}e^{-(t-s-u)H_{+}(A_{j-1}^{\epsilon})}}_{S^1(L^2(\IR,H))}\Id u~\Id s \nonumber \\
&\leq C\int_{0}^{t}\int_{0}^{t-s}(1+s^{-\frac{1}{2}})(1+u^{-\delta})\Id u~\Id s=O(t^{2-\frac{1}{2}-\delta}),~t\searrow 0,
\end{align}
which goes to $0$ if $\delta>\frac{1}{2}$ is chosen small enough.
\end{proof}

\section{Construction of integral kernels and main result}

The goal of this section is the construction of a suitable integral kernel for operators associated with the semigroup difference $X_{t}=e^{-tH_{-}}-e^{-tH_{+}}$. \\
The following result will play a crucial role in determining which integral kernel of a trace class operator in $L^2(\IR,H)$ is the correct choice if we want that \eqref{eq:thm:brusee:1} holds. An arbitrary integral kernel might not do the job, because we can change any integral kernel arbitrarily on the diagonal, which is a null-set in the product space $\IR\times\IR$, thus not altering the underlying operator. The following result is probably folklore, the first author became aware of this statement in the cited paper below.

\begin{thm}[Br\"uning, Seeley \cite{BruSee}Appendix]\label{thm:brusee}
		Let $Y$ be a separable Hilbert space, and $T\in S^1\left(L^2\left(\IR,Y\right)\right)$. Then there exists a unique $S^{1}\left(Y\right)$-valued measurable integral kernel $t$ of $T$, such that
		\begin{align}
			\left(Tf\right)\left(x\right)=\int_{\IR}t\left(x,y\right)f\left(y\right)\Id y,\ f\in L^2\left(\IR,Y\right),
		\end{align}
		and
		\begin{align}
			h\mapsto\left(x\mapsto t\left(x+h,x\right)\right),
		\end{align}
		is a bounded continuous map of $\IR$ to $L^1\left(\IR,S^1\left(Y\right)\right)$. Moreover
        \begin{equation}\label{eq:thm:brusee:1}
            \begin{aligned}
			\int_{\IR}\left\|t\left(x,x\right)\right\|_{S^1\left(Y\right)}\Id x&\leq\left\|T\right\|_{S^1\left(L^2\left(\IR,Y\right)\right)},\\
			\int_{\IR}\tr_{Y}\left(t\left(x,x\right)\right)\Id x&=\Tr_{L^2\left(\IR,Y\right)}\left(T\right).
		\end{aligned}
        \end{equation}
	\end{thm}
	
	\begin{rem}\label{rem:brusee}
		We note that the variational principle and the separability of $Y$ imply that if we find a jointly continuous $B\left(Y\right)$-valued integral kernel $\tilde{t}$ of $T$, by the above stated uniqueness, we have already $t=\tilde{t}$ as elements of $C_{b}\left(\IR,L^1\left(\IR,S^1\left(Y\right)\right)\right)$. Therefore if we want to calculate the trace of $T$, it suffices to integrate the $Y$-trace of the diagonal of the continuous kernel of $T$, if it exists.
	\end{rem}

    The core idea of how to extract a useful integral kernel is given by the next lemma, which shows that the semi-group difference can essentially be described as an integral over two commutators. We will show that only the term with the commutator by $\p$ will contribute, and due to integration by parts, will only do so at the endpoints at $\pm\infty$. 

    \begin{lem}\label{lem:delcommutatordecomposition}
    Let $t >\epsilon> 0$, then
    \begin{equation}
X_{t}(A)-X_{\epsilon}(A)
=\int_\epsilon^t \left(\overline{ \left[\partial,D^{\ast}e^{-sDD^{\ast}}   
\right] }
+ \overline{\left[ A, D^{\ast}e^{-sDD^{\ast}}  \right]}\right) \Id s.
    \end{equation}
\end{lem}

\begin{proof}
    For $s>0$, $f\in H^{1}(\IR,H)\cap L^2(\IR,\h)$,
    \begin{align}
        D^{\ast}De^{-sD^{\ast}D}f=D^{\ast}e^{-sDD^{\ast}}Df.
    \end{align}
    Because the left hand side is bounded, the density of $H^{1}(\IR,H)\cap L^2(\IR,\h)$ in $L^2(\IR,H)$ implies that
    \begin{align}
        D^{\ast}De^{-sD^{\ast}D}=\overline{D^{\ast}e^{-sDD^{\ast}}D}.
    \end{align}
   Because for $f\in\dom DD^{\ast}$, we have $D^{\ast}f\in\dom D=H^{1}(\IR,H)\cap L^2(\IR,\h)$, we obtain
   \begin{equation}
        \begin{aligned}
       &-D^{\ast}De^{-sD^{\ast}D}+DD^{\ast}e^{-sD^{\ast}D}=\overline{\left[D,D^{\ast}e^{-sDD^{\ast}}\right]}\\
       =&\overline{ \left[\partial,D^{\ast}e^{-sDD^{\ast}}   
\right] }
+ \overline{\left[ A, D^{\ast}e^{-sDD^{\ast}}  \right]}.
   \end{aligned}
   \end{equation}
  
    The claim follows then from the operator norm convergent integrals
    \begin{equation}
        \begin{aligned}
        X_{t}(A)-X_{\epsilon}(A)
&=\int_\epsilon^t \p_{s}\left(e^{-sD^{\ast}D}-e^{-sDD^{\ast}}\right)\Id s\\
&=\int_\epsilon^t \left(-D^{\ast}De^{-sD^{\ast}D}+DD^{\ast}e^{-sD^{\ast}D}\right)\Id s.
    \end{aligned}
    \end{equation}
\end{proof}

\subsection{Derivation of the trace formula}

    Throughout the chapter we assume that $\widetilde{A}$ satisfies Hypothesis \ref{hyp:mainhyp}, and for $m,n\in\IN$ we consider an operator function 
\begin{align}
   A=(\delta_{m}\ast \widetilde{A})_{j,n}^{\epsilon_{m}},
\end{align}
where $\epsilon_{m}>0$ is sufficiently small and $j=0,\ldots,N_{\epsilon_{m}}$. Note that $A$ satisfies Hypothesis \ref{hyp:mainhyp} by Lemma \ref{lem:partitionapproxuniform} and $A\in C_{b}^{\infty}(\IR,B(\h^{s+1},\h^{s}))$ for $s\in[0,\alpha-1]$.

\begin{defn}
    For $x\in\IR$ denote $a_{x}(\phi,\psi):=\langle A(x)\phi,A(x)\psi\rangle_{H}$ for $\phi,\psi\in\dom a_{x}=\h$. Let $t_{A}(f,g):=\langle f',g'\rangle_{L^2(\IR,H)}+\int_{\IR}a_{x}(f(x),g(x))\Id x$ with
    \begin{align}
        \dom t_{A}:=\mathcal{G}:=H^1(\IR,H)\cap L^2(\IR,\h).
    \end{align}
\end{defn}

\begin{lem}\label{lem:H_Adomain}
    The quadratic form $t_{A}$ is densely defined, closed symmetric and non-negative. Let $H_{A}$ be the associated self-adjoint non-negative operator according to \cite{Kato}[Theorem VI.2.2.1]. Then $\dom H_{A}=H^2(\IR,H)\cap \dom A^2$, and there are constants $c,C\in(0,\infty)$,
    \begin{equation}
        \begin{split}
&c\left(\norm{H_{A}u}_{L^2(\IR,H)}^2+\norm{u}_{L^2(\IR,H)}^{2}\right)\\
\leq&\norm{u}_{H^2(\IR,H)}^2+\int_{\IR}\norm{A(x)^2u(x)}_{H}^{2}\Id x  \\
\leq &C\left(\norm{H_{A}u}_{L^2(\IR,H)}^2+\norm{u}_{L^2(\IR,H)}^{2}\right),~u\in H^2(\IR,H)\cap \dom A^2.        \end{split}
    \end{equation}
\end{lem}

\begin{proof}
By uniform equivalence of the graph norms of $A(x)$
with the norm of $\mathcal H$, there are constants
$c,C>0$ such that
\begin{equation}\label{eq:lem:H_Adomain:1}
    c\|\phi\|_{\mathcal H}^2
    \leq
    a_x(\phi,\phi)+\|\phi\|_H^2
    \leq
    C\|\phi\|_{\mathcal H}^2,
    \qquad x\in\mathbb R,\quad \phi\in\mathcal H.
\end{equation}
Consequently,
\[
    t_A(u,u)+\|u\|_{L^2(\mathbb R,H)}^2
    \asymp
    \|u\|_{\mathcal G}^2, 
\]
and since $\mathcal G$ is complete, $t_A$ is closed.
Its domain is dense because it contains finite sums
of functions $\rho\phi$, where
$\rho\in C_c^\infty(\mathbb R)$ and $\phi\in\mathcal H$ and
symmetry and nonnegativity follow from the definition. \\
We first show that $\operatorname{dom}H_A
    \subseteq
    H^2(\mathbb R,H)\cap H^1(\mathbb R,\mathcal H)$.
For $h\neq 0$, define the difference quotient,
\begin{align}
    (\delta_{h}u)(x):=h^{-1}(u(x+h)-u(x)).
\end{align}
Then 
\begin{align}\label{eq:lem:H_Adomain:5}
    \norm{\delta_{h}u}_{L^2(\IR,H)}\leq\norm{u'}_{L^2(\IR,H)},~u\in H^1(\IR,H),
\end{align}
and discrete integration by parts gives
$\delta_h^*=-\delta_{-h}$.
Since translations preserve $\mathcal{G}$,
\begin{align}
    \delta_{h}u,~\delta_{-h}\delta_{h}u\in\mathcal{G},~u\in\mathcal{G},h\neq 0.
\end{align}
Now let $u\in\dom H_{A}$, and $f:=H_{A}u$. Then
  \begin{align}\label{eq:lem:H_Adomain:3}
        t_{A}(u,v)=\langle f,v\rangle_{L^2(\IR,H)},~v\in\mathcal{G}.
    \end{align}
    Choose $v:=-\delta_{-h}\delta_{h}u$.
    Discrete integration by parts gives
    \begin{equation}\label{eq:lem:H_Adomain:2}
        \begin{split}
          t_A(u,v)
    &=
    \|\delta_hu'\|_{L^2(\mathbb R,H)}^2
    -h^{-1}\int_{\mathbb R}
        a_x(u(x),\delta_hu(x))\,dx\\
    &\quad
    +h^{-1}\int_{\mathbb R}
        a_{x+h}(u(x+h),\delta_hu(x))\,dx\\
    &=
    \|\delta_hu'\|_{L^2(\mathbb R,H)}^2
    +\int_{\mathbb R}
        h^{-1}(a_{x+h}-a_x)
        (u(x),\delta_hu(x))\,dx\\
    &\quad
    +\int_{\mathbb R}
        a_{x+h}(\delta_hu(x),\delta_hu(x))\,dx.         
        \end{split}
    \end{equation}
    For $\phi,\psi\in\h$ we have
    \begin{align}
        h^{-1}(a_{x+h}-a_{x})(\phi,\psi)=\langle(\delta_{h}A)(x)\phi,A(x+h)\psi\rangle_{H}+\langle A(x)\phi,(\delta_{h}A)(x)\psi\rangle_{H}.
    \end{align}
    Because for all $h\neq 0$,
    \begin{align}
\sup_{x\in\IR}\norm{\delta_{h}A}_{B(\h,H)}\leq\sup_{x\in\IR}\norm{A'}_{B(\h,H)}<\infty,
    \end{align}
   there is a constant $C'>0$, independent of $x$ and $h$,
such that
    \begin{align}
     \left|
        h^{-1}(a_{x+h}-a_x)(\phi,\psi)
    \right|
    \leq C'\|\phi\|_{\mathcal H}\|\psi\|_{\mathcal H}, \quad \phi, \psi \in \mathcal{H},
    \end{align}
    and thus
 \begin{align}\label{eq:lem:H_Adomain:4}
        \left|\int_{\IR}h^{-1}(a_{x+h}-a_{x})(u(x),\delta_{h}u(x))\Id x\right|\leq C'\norm{u}_{L^2(\IR,\h)}\norm{\delta_{h}u}_{L^2(\IR,\h)}.
    \end{align}
    From \eqref{eq:lem:H_Adomain:3}, \eqref{eq:lem:H_Adomain:2}, \eqref{eq:lem:H_Adomain:4}, and \eqref{eq:lem:H_Adomain:5} we then obtain
   \begin{equation}
       \begin{split}
           &\norm{\delta_{h}u'}_{L^2(\IR,H)}^{2}+\int_{\IR}a_{x+h}(\delta_{h}u(x))\Id x \\
    \leq&\left|\langle f,\delta_{-h}\delta_{h}u\rangle_{L^2(\IR,H)}\right|+C'\norm{u}_{L^2(\IR,\h)}\norm{\delta_{h}u}_{L^2(\IR,\h)}\\
        \leq&\norm{f}_{L^2(\IR,H)}\norm{\delta_{h}u'}_{L^2(\IR,H)}+C'\norm{u}_{L^2(\IR,\h)}\norm{\delta_{h}u}_{L^2(\IR,\h)}.    
       \end{split}
   \end{equation}
    By \eqref{eq:lem:H_Adomain:1} we have
    \begin{align}
        c\norm{\delta_{h}u}_{L^2(\IR,\h)}^{2}\leq\int_{\IR}a_{x+h}(\delta_{h}u(x))\Id x+\norm{\delta_{h}u}_{L^2(\IR,H)}^2,
    \end{align}
    which gives
    \begin{equation}
        \begin{split}
&\norm{\delta_{h}u'}_{L^2(\IR,H)}^{2}+c\norm{\delta_{h}u}_{L^2(\IR,\h)}^{2}\\
\leq&\norm{f}_{L^2(\IR,H)}\norm{\delta_{h}u'}_{L^2(\IR,H)}+\norm{\delta_{h}u}_{L^2(\IR,H)}^2+C'\norm{u}_{L^2(\IR,\h)}\norm{\delta_{h}u}_{L^2(\IR,\h)},   
        \end{split}
    \end{equation}
    which by Young's inequality applied to the first and third summand of the right hand side and \eqref{eq:lem:H_Adomain:5}, gives a constant $C''$ independent of $h\neq 0$, such that
    \begin{equation}
        \begin{split}
&\norm{\delta_{h}u'}_{L^2(\IR,H)}^{2}+\norm{\delta_{h}u}_{L^2(\IR,\h)}^{2}\\
\leq& C''\left(\norm{H_{A}u}^{2}_{L^2(\IR,H)}+\norm{u'}_{L^2(\IR,H)}^{2}+\norm{u}_{L^2(\IR,\h)}^{2}\right)\\
=&C''\left(\norm{H_{A}u}^{2}_{L^2(\IR,H)}+\norm{u}_{\mathcal{G}}^{2}\right).     
        \end{split}
    \end{equation}
    Hence $\delta_{h}u'$, $\delta_{h}u$ are uniformly bounded in $L^2(\IR,H)$ and $L^2(\IR,\h)$ respectively. By Banach-Alaoglu theorem we may find a sequence $h_{n}\xrightarrow{n\to\infty}0$ such that $\delta_{h_{n}}u'\xrightarrow{n\to\infty}w\in L^2(\IR,H)$, and $\delta_{h_{n}}u\xrightarrow{n\to\infty}\widetilde{w}\in L^2(\IR,\h)$ weakly in the respective Hilbert space. Then
    for $\rho\in C_{c}^{\infty}(\IR)$ and $\phi\in H$,
    \begin{equation}
        \begin{split}
            \int_{\mathbb R}
        \langle w(x),\phi\rangle_H\rho(x)\Id x
    &=
    -\lim_{n\to\infty}
    \int_{\mathbb R}
        \langle u'(x),\phi\rangle_H
        \delta_{-h_n}\rho(x)\Id x\\
    &=
    -\int_{\mathbb R}
        \langle u'(x),\phi\rangle_H\rho'(x)\Id x,
        \end{split}
    \end{equation}
    which implies that $w$ is the distributional derivative of $u'$, and thus $u''=w\in L^2(\IR,H)$. The same argument in $\mathcal H$ identifies $u'=\widetilde{w}\in L^2(\IR,\h)$, so $u\in H^2(\IR,H)\cap H^{1}(\IR,\h)$ and 
    weak lower semicontinuity gives
    \begin{align}\label{eq:lem:H_Adomain:6}
        \norm{u''}_{L^2(\IR,H)}^{2}+\norm{u'}_{L^2(\IR,\h)}^{2}\leq C''\left(\norm{H_{A}u}^{2}_{L^2(\IR,H)}+\norm{u}_{\mathcal{G}}^{2}\right).
    \end{align}
Moreover, 
\begin{equation}
    \begin{split}
        \|u\|_{\mathcal G}^2
    &\leq
    C\left(
        t_A(u,u)+\|u\|_{L^2(\mathbb R,H)}^2
    \right)\\
    &=
    C\left(
        \langle H_Au,u\rangle_{L^2(\mathbb R,H)}
        +\|u\|_{L^2(\mathbb R,H)}^2
    \right)\\
    &\leq
    C'\left(
        \|H_Au\|_{L^2(\mathbb R,H)}^2
        +\|u\|_{L^2(\mathbb R,H)}^2
    \right),
    \end{split}
\end{equation}
and hence 
\begin{equation}
    \begin{split}
        \|u\|_{H^2(\mathbb R,H)}^2
    +
    \|u\|_{H^1(\mathbb R,\mathcal H)}^2
    \leq
    C\left(
        \|H_Au\|_{L^2(\mathbb R,H)}^2
        +\|u\|_{L^2(\mathbb R,H)}^2
    \right).
    \end{split}
\end{equation}
We next identify $A^2u$. 
    For $\rho\in C_{c}^{\infty}(\IR)$ and $\phi\in\h$, testing with $\rho\phi$ and
integrating by parts yields
    \begin{align}
        \int_{\IR}a_{x}(u(x),\phi)\overline{\rho(x)}\Id x=\int_{\IR}\langle f(x)+u''(x),\phi\rangle_{H}\overline{\rho(x)}\Id x,
    \end{align}
    which by separability of $\h$ implies that for a.e. $x\in\IR$,
    \begin{align}
        \forall\phi\in\h: a_{x}(u(x),\phi)=\langle f(x)+u''(x),\phi\rangle_{H}.
    \end{align}
    For a fixed $x\in\IR$ the domain of $A(x)^2$ consists of those $\psi\in \h$, such that there exists $\theta\in H$ with
    \begin{align}
        a_{x}(\psi,\phi)=\langle\theta,\phi\rangle_{H},~\phi\in\h,
    \end{align}
    and in that case $A(x)^2\psi=\theta$. We thus have $u(x)\in\dom A(x)^2$ and $A(x)^2 u(x)=f(x)+u''(x)$ for a.e. $x\in\IR$. Because $f+u''\in L^2(\IR,H)$ it follows that $u\in\dom A^2$, and by \eqref{eq:lem:H_Adomain:6} that there is a constant $C'''$, such that
    \begin{align}
        \int_{\IR}\norm{A(x)^2 u(x)}^2\Id x\leq C'''\left(\norm{H_{A}u}^{2}_{L^2(\IR,H)}+\norm{u}_{\mathcal{G}}^{2}\right).
    \end{align}
    This concludes $\dom H_{A}\subseteq H^2(\IR,H)\cap \dom A^2$ with the corresponding estimates of the graph norms.

    For the remaining opposite direction, let $u\in H^2(\IR,H)\cap\dom A^2$. Then $u\in\mathcal{G}$ and for any $v\in\mathcal{G}$,  integration by parts and the definition of $\dom A(x)^2$ yield 
    \begin{equation}
        \begin{split}
         t_{A}(u,v)=&\langle u',v'\rangle_{L^2(\IR,H)}+\int_{\IR}a_{x}(u(x),v(x))\Id x\\
        =&\langle -u'',v\rangle_{L^2(\IR,H)}+\int_{\IR}\langle A(x)^2u(x),v(x)\rangle_{H}\Id x=\langle w,v\rangle_{L^2(\IR,H)},   
        \end{split}
    \end{equation}
    where $w=-u''+A^2u\in L^2(\IR,H)$. So by definition we have $u\in\dom H_{A}$, and clearly
    \begin{align}
        \norm{H_{A}u}_{L^2(\IR,H)}\leq\norm{u''}_{L^2(\IR,H)}+\norm{A^2 u}_{L^2(\IR,H)},~u\in H^2(\IR,H)\cap\dom A^2,
    \end{align}
    which proves the remaining graph-norm estimate.
\end{proof}

\begin{rem}
   The proof also establishes the continuous inclusion
\begin{equation}
    \operatorname{dom}H_A
    =
    H^2(\mathbb R,H)\cap\operatorname{dom}A^2
    \hookrightarrow H^1(\mathbb R,\mathcal H),
\end{equation}
where $\dom H_A$ is equipped with its
graph norm.
\end{rem}

\begin{lem}\label{lem:hpm_exponentialpert_domain}
We have
\begin{equation}
    \operatorname{dom}H_\pm
    =
    \mathcal L
    :=
    H^2(\mathbb R,H)\cap\operatorname{dom}A^2,
\end{equation}
and
\begin{equation}
    H_\pm u=-u''+A^2u\pm A'u,
    \qquad u\in\mathcal L.
\end{equation}
Moreover, there are constants $c,C>0$ such that
\begin{equation}
    \begin{aligned}
    c\left(
        \|H_\pm u\|_{L^2(\mathbb R,H)}^2
        +\|u\|_{L^2(\mathbb R,H)}^2
    \right)
    &\leq
    \|u\|_{H^2(\mathbb R,H)}^2
    +\int_{\mathbb R}\|A(x)^2u(x)\|_H^2\,dx\\
    &\leq
    C\left(
        \|H_\pm u\|_{L^2(\mathbb R,H)}^2
        +\|u\|_{L^2(\mathbb R,H)}^2
    \right),
    \end{aligned}
\end{equation}
for all $u\in\mathcal L$.
\end{lem}

\begin{proof}
    Since $H_{\pm}$ are self-adjoint operators it suffices to have the equation of sets $\dom H_{\pm}=\mathcal{L}:=H^2(\IR,H)\cap \dom A^2$ to conclude the equivalence of norms. \\
    Define $P:=A'|_{\mathcal L}$.
Differentiating the  identity
$\langle A(x)\phi,\psi\rangle_H
    =
    \langle\phi,A(x)\psi\rangle_H$, $\phi,\psi\in\mathcal H$,
shows that $A'(x)$ is symmetric on $\mathcal H$, hence that
 $P$ is a densely defined symmetric
operator on $L^2(\mathbb R,H)$.
Since
$A'\in C_b(\mathbb R,B(\mathcal H,H))$
and the graph norms of $A(x)$ are uniformly equivalent
to the norm of $\mathcal H$, we have, for $u\in\mathcal L$,
\begin{equation}
    \begin{split}
          \|Pu\|_{L^2(\mathbb R,H)}^2
    &\leq C\|u\|_{L^2(\mathbb R,\mathcal H)}^2\\
    &\leq C'\left(
        \|Au\|_{L^2(\mathbb R,H)}^2
        +\|u\|_{L^2(\mathbb R,H)}^2
    \right)\\
    &\leq C'\left(
        t_A(u,u)+\|u\|_{L^2(\mathbb R,H)}^2
    \right)\\
    &=C'\left(
        \langle H_Au,u\rangle_{L^2(\mathbb R,H)}
        +\|u\|_{L^2(\mathbb R,H)}^2
    \right),
    \end{split}
\end{equation}
so, by Cauchy--Schwarz and Young's inequality, for every
$\epsilon>0$ there is $C_\epsilon<\infty$ such that 
\begin{equation}
     \|Pu\|_{L^2(\mathbb R,H)}
    \leq
    \epsilon\|H_Au\|_{L^2(\mathbb R,H)}
    +C_\epsilon\|u\|_{L^2(\mathbb R,H)}.
\end{equation}
Hence  $P$ is $H_{A}$-relatively bounded with relative
bound zero, and thus by \cite{Kato}[Theorem V.4.1.4.3] it follows that $H_{A}\pm P$ is self-adjoint with domain $\dom (H_{A}\pm P)=\dom H_{A}=\mathcal{L}$. 
We next identify these operators with $H_\pm$.
For $u\in\mathcal{L}\subset\mathcal{G}$ and $v\in\mathcal{G}$, expanding the quadratic form of $H_\pm$ yields
\begin{equation}
    \begin{split}
        h_\pm(u,v)
    &=
    \langle D_\mp u,D_\mp v\rangle_{L^2(\mathbb R,H)}\\
    &=
    t_A(u,v)
    \mp\left(
        \langle u',Av\rangle_{L^2(\mathbb R,H)}
        +
        \langle Au,v'\rangle_{L^2(\mathbb R,H)}
    \right)\\
    &=
    \langle H_Au,v\rangle_{L^2(\mathbb R,H)}
    \pm
    \langle A'u,v\rangle_{L^2(\mathbb R,H)}\\
    &=
    \langle(H_A\pm P)u,v\rangle_{L^2(\mathbb R,H)},
    \end{split}
\end{equation}
        which shows that $u\in\dom H_{\pm}$, and that $H_{\pm}u=(H_{A}\pm P)u$, hence $(H_{A}\pm P)\subset H_{\pm}$. 
        Since both operators are self-adjoint,  it follows by taking adjoints that $(H_{A}\pm P)=H_{\pm}$, and thus that $\dom H_{\pm}=\mathcal{L}$.
\end{proof}

Next we will need an argument from geometric analysis, which produces heat kernel bounds of Gaussian type. The trick we use is a modification of an idea from Davies \cite{Davies1989}[§3].

\begin{defn}
    Let $g\in C_{c}^{\infty}(\IR)$, $0\leq g\leq 1$, such that $g\equiv 1$ in a neighbourhood of $0$. Let $\rho\in\IR$ and define $f_{n}\in C_{b}^{\infty}(\IR)$ for $n\in\IN$ by
    \begin{align}
        f_{n}(x):=\rho\int_{0}^{x}g\left(\frac{y}{n}\right)\Id y.
    \end{align}
    Let $f(X)$ denote the multiplication operator in $L^2(\IR,H)$ associated to the scalar function $x\mapsto f(x)$ for $f:\IR\to\IC$ Borel. Define the operator $S^{\pm}_{n}$ with domain $\dom S^{\pm}_{n}=\mathcal{L}$ by
    \begin{align}
        S_{n}^{\pm}=e^{f_{n}(X)}H_{\pm}e^{-f_{n}(X)}.
    \end{align}
    Define the quadratic forms $s^{\pm}_{\rho}$ with $\dom s^{\pm}_{\rho}=\dom s_{n}^{\pm}=\mathcal{G}$ by, for $u,v\in\mathcal{G}$,
    \begin{equation}
        \begin{aligned}
         s_{n}^{\pm}(u,v)&=h_{\pm}(u,v)+\left\langle\left(f'_{n}(X)\p+\p f'_{n}(X)-(f_{n}')^2(X)\right)u,v\right\rangle_{L^2(\IR,H)},\\
        s^{\pm}_{\rho}(u,v)&=h_{\pm}(u,v)+2\rho\langle u',v\rangle_{L^2(\IR,H)}-\rho^{2}\langle u,v\rangle_{L^2(\IR,H)}.
    \end{aligned}
    \end{equation}
\end{defn}

\begin{lem}\label{lem:exponentialpertdomain}
     Let $\rho\in\IR$. Then $s^{\pm}_{\rho}$ and $s_{n}^{\pm}$ are densely defined closed sectorial forms with uniform vertex $\gamma=-2\rho^2$ and angle $\theta=\frac{\pi}{4}$. The $m$-sectorial operators $S_{\rho}^{\pm}$ and $S_{n}^{\pm}$ associated to $s_{\rho}^{\pm}$ respectively $s_{n}^{\pm}$ satisfy $\dom S_{\rho}^{\pm}=\dom H_{\pm}=\mathcal{L}$, and
     \begin{align}
         S_{\rho}^{\pm}=H_{\pm}+2\rho\p-\rho^{2},
     \end{align}
     and for $u,v\in C_{c}^{\infty}(\IR,H)$,
     \begin{align}
         \langle e^{-tH_{\pm}}e^{-\rho X}u,e^{\rho X}v\rangle_{L^2(\IR,H)}=\langle e^{-tS_{\rho}^{\pm}}u,v\rangle_{L^2(\IR,H)},~t\geq 0,
     \end{align}
     where $t\mapsto e^{-tS_{\rho}^{\pm}}$ is the semi-group generated by $S_{\rho}^{\pm}$.
\end{lem}

\begin{proof}
    Let $u\in\mathcal{G}$, then
    \begin{equation}\label{eq:lem:exponentialpertdomain:0}
        \begin{aligned}
        \operatorname{Re}s_{\rho}^{\pm}(u)&=h_{\pm}(u)-\rho^{2}\norm{u}_{L^2(\IR,H)}^{2},\\
        \operatorname{Im}s_{\rho}^{\pm}(u)&=\frac{2\rho}{i}\langle u',u\rangle_{L^2(\IR,H)},\\
        \operatorname{Re}s_{n}^{\pm}(u)&=h_{\pm}(u)-\norm{f_{n}'(X)u}_{L^2(\IR,H)}^{2},\\
        \operatorname{Im}s_{n}^{\pm}(u)&=\frac{1}{i}\left(\langle f_{n}'(X) u',u\rangle_{L^2(\IR,H)}-\langle f_{n}'(X)u,u'\rangle_{L^2(\IR,H)}\right),
    \end{aligned}
    \end{equation}
    which shows that any $\gamma\leq-\rho^{2}$ is a vertex of $s_{\rho}^{\pm}$ and $s_{n}^{\pm}$, because $\norm{f_{n}'}_{\infty}=|\rho|$. For $\gamma=-2\rho^2$ we furthermore have
    \begin{equation}
        \begin{split}
        |\operatorname{Im}s_\rho^\pm(u)|
        \leq & 
2|\rho|h_\pm(u)^{1/2}\|u\|_{L^2(\IR,H)} \\
\leq & 
    h_\pm(u)+\rho^2\|u\|_{L^2(\IR,H)}^2 \\
    =&
    \operatorname{Re}s_\rho^\pm(u)
    -\gamma\|u\|_{L^2(\IR,H)}^2,
        \end{split}
    \end{equation}
    and also 
    \begin{equation}
        \begin{split}
        |\operatorname{Im}s_n^\pm(u)|
        \leq& 2h_\pm(u)^{1/2}\|f_n'u\|_{L^2(\IR,H)} \\
        \leq& h_\pm(u)+\rho^2\|u\|_{L^2(\IR,H)}^2 \\
        \leq& \operatorname{Re}s_n^\pm(u)
    -\gamma\|u\|_{L^2(\IR,H)}^2,
        \end{split}
    \end{equation}
    which shows that both forms $s_{\rho}^{\pm}$ and $s_{n}^{\pm}$ are sectorial with vertex
$\gamma=-2\rho^2$ and angle  $\pi/4$. \\
    For closedness, note that for $0<\varepsilon<1$, $s^{\pm}\in\{s_{\rho}^{\pm},s_{n}^{\pm}\}$,
\begin{equation}\label{eq:lem:exponentialpertdomain:2}
        \begin{split}
       |(s^{\pm}-h_{\pm})(u)|&\leq 2|\rho|h_{\pm}(u)^{\frac{1}{2}}\norm{u}_{L^2(\IR,H)}+\rho^{2}\norm{u}_{L^2(\IR,H)}^{2} \\
        &\leq \epsilon h_{\pm}(u)+\rho^{2}\left(\frac{1}{\epsilon}+1\right)\norm{u}^{2}_{L^2(\IR,H)}.     
        \end{split}
    \end{equation}
    Hence, by \cite{Kato}[Theorem VI.1.6.1.33], $s_{\rho}^{\pm}$ and $s_{n}^{\pm}$ are closed. \\
    Let $u\in\mathcal{L}$, $v\in\mathcal{G}$. Then
    \begin{equation}
        \begin{aligned}
        s^{\pm}_{\rho}(u,v)&=\left\langle (H_{\pm}+2\rho\p-\rho^{2})u,v\right\rangle_{L^2(\IR,H)},\\
        s^{\pm}_{n}(u,v)&=\langle S_{n}^{\pm}u,v\rangle_{L^2(\IR,H)},
    \end{aligned}
    \end{equation}
    so $\mathcal{L}\subseteq\dom S_{\rho}^{\pm}\cap \dom \widetilde{S}_{n}^{\pm}$, where $\widetilde{S}_{n}^{\pm}$ are the $m$-sectorial operators associated to $s_{n}^{\pm}$. \\
    For $u\in\dom S_{\rho}^{\pm}$ there exists $w=S_{\rho}^{\pm}u\in L^2(\IR,H)$ such that for all $v\in\mathcal{G}$, we have $s^{\pm}_{\rho}(u,v)=\langle w,v\rangle_{L^2(\IR,H)}$. Then
    \begin{align}
        h_{\pm}(u,v)=\langle w-2\rho u'+\rho^{2}u,v\rangle_{L^2(\IR,H)},
    \end{align}
    which shows that $u\in\dom H_{\pm}=\mathcal{L}$ and hence $\dom S_{\rho}^{\pm}=\mathcal{L}$. Furthermore, we have shown that $S_{\rho}^{\pm}=H_{\pm}+2\rho\p-\rho^{2}$. \\
 Similarly, for $u\in\dom\widetilde{S}_{n}^{\pm}$ there exists $w\in L^2(\IR,H)$ such that for all $v\in\mathcal{G}$ we have $s^{\pm}_{n}(u,v)=\langle w,v\rangle_{L^2(\IR,H)}$. Then
    \begin{align}
        h_{\pm}(u,v)=\left\langle w-2f_{n}'(X)u'-f_{n}''(X)u+(f_{n}')^2(X)u,v\right\rangle_{L^2(\IR,H)},
    \end{align}
    which shows that $u\in\dom H_{\pm}=\mathcal{L}$ and hence $\dom \widetilde{S}_{n}^{\pm}=\mathcal{L}$. Moreover, we have shown that $S_{n}^{\pm}=\widetilde{S}_{n}^{\pm}$. \\
    Denote by $\Gamma$ the sector given by the vertex and angle $(\gamma,\theta)$. For $z\notin\Gamma$, $z$ is contained in the resolvent sets of $S_{\rho}^{\pm}$ and all $S_{n}^{\pm}$. For $u\in L^2(\IR,H)$ the resolvent identity gives
    \begin{equation}\label{eq:lem:exponentialpertdomain:1}
        \begin{split}
       &\norm{(S_{n}^{\pm}-z)^{-1}u-(S_{\rho}^{\pm}-z)^{-1}u}_{L^2(\IR,H)}\leq\operatorname{dist}(z,\Gamma)^{-1}\\
        &\cdot\norm{\left[(f_{n}')^2(X)-\rho^2+2(\rho-f_{n}'(X))\p-f_{n}''(X)\right](S_{\rho}^{\pm}-z)^{-1}u}_{L^2(\IR,H)}.     
        \end{split}
    \end{equation}
    Since $f_{n}(x)\xrightarrow{n\to\infty}\rho x$, $f_{n}'(x)\xrightarrow{n\to\infty}\rho$, and $f_{n}''(x)\xrightarrow{n\to\infty}0$ for $x\in\IR$, and $(S_{\rho}^{\pm}-z)^{-1}u\in\mathcal{L}$ it follows that \eqref{eq:lem:exponentialpertdomain:1} converges to $0$. After choosing a curve enclosing $\Gamma$ such that its image is still contained in a sector, holomorphic functional calculus implies that for $t\geq0$,
    \begin{align}
        \slim_{n\to\infty}e^{-tS_{n}^{\pm}}=e^{-tS_{\rho}^{\pm}}.
    \end{align}
    On the other hand, for $h=(H_{\pm}-z)^{-1}u$, we have
    \begin{align}
        (S_{n}^{\pm}-z)e^{f_{n}(X)}h=e^{f_{n}(X)}(H_{\pm}-z)h=e^{f_{n}(X)}u.
    \end{align}
   Hence $e^{f_{n}(X)}(H_{\pm}-z)^{-1}=(S_{n}^{\pm}-z)^{-1}e^{f_{n}(X)}$, which implies, together with holomorphic functional calculus, that for $t\geq 0$,
    \begin{align}
        e^{-tS_{n}^{\pm}}=e^{f_{n}(X)}e^{-tH_{\pm}}e^{-f_{n}(X)}.
    \end{align}     
    So for $u,v\in C_{c}^{\infty}(\IR,H)$, $t\geq 0$,
    \begin{equation}
        \begin{split}
            \langle e^{-tS_{\rho}^{\pm}}u,v\rangle_{L^2(\IR,H)}&=\lim_{n\to\infty}\langle e^{-tS_{n}^{\pm}}u,v\rangle_{L^2(\IR,H)} \\
            &=\lim_{n\to\infty}\langle e^{-tH_{\pm}}e^{-f_{n}(X)}u,e^{f_{n}(X)}v\rangle_{L^2(\IR,H)}\\
        &=\langle e^{-tH_{\pm}}e^{-\rho X}u,e^{\rho X}v\rangle_{L^2(\IR,H)}.  
        \end{split}
    \end{equation}
\end{proof}

\begin{lem}\label{lem:analyticsemigroupestimates}
    Let $\rho\in\IR$ and $t>0$. Let $R_{2}:\mathcal{L}\to L^2(\IR,H)$, $R_{1}:\mathcal{G}\to L^2(\IR,H)$ and $R_{0}:L^2(\IR,H)\to L^2(\IR,H)$ be continuous linear operators. Denote $\mathcal{L}^{\frac{1}{2}}:=\mathcal{G}$, $\mathcal{L}^{0}:=L^2(\IR,H)$. Then there are constants $C_{i}$ independent of $\rho$, $t$, and $R_{i}$, such that
    \begin{align}
        \norm{R_{i}e^{-tS_{\rho}^{\pm}}}_{B(L^2(\IR,H))}\leq C_{i}\norm{R_{i}}_{B(\mathcal{L}^{\frac{i}{2}}, L^2(\IR,H))}
        e^{2 \rho^2 t}
        \left(1+ \vert \rho \vert + t^{- \frac{1}{2}}\right)^{i},
    \end{align}
    where $i=0,1,2$.
\end{lem}

\begin{proof}
    Let $\gamma = -2 \rho^2$ be a vertex of $S_{\rho}^{\pm}$. Then $P=S_{\rho}^{\pm}-\gamma$ is $m$-accretive and so $\norm{e^{-tP}}\leq 1$, which implies $\norm{e^{-tS_{\rho}^{\pm}}}\leq e^{-\gamma t}\leq e^{2\rho^2 t}$. Moreover the analytic extension $e^{-zP}$ is also contractive for the sector $|\arg z|<\frac{\pi}{2}-\theta$. The closed ball centered at $t>0$ with radius $r<\frac{t}{\sqrt{2}}$ is contained in that sector, and thus holomorphic functional calculus implies, after choosing the boundary of that ball as integration curve,
    \begin{align}
        \norm{Pe^{-tP}}\leq r^{-1},
    \end{align}
    which holds for all $r<\frac{t}{\sqrt{2}}$ and thus
    \begin{align}
        \norm{Pe^{-tP}}\leq \frac{\sqrt{2}}{t},
    \end{align}
    so that
    \begin{equation}\label{eq:lem:analyticsemigroupestimates:0}
        \begin{split}
           \norm{S_{\rho}^{\pm}e^{-tS_{\rho}^{\pm}}}&\leq e^{-\gamma t}\norm{(P+\gamma)e^{-tP}} \\
           &\leq e^{-\gamma t}\left(\frac{\sqrt{2}}{t}+|\gamma|\right) \\
           &\leq e^{2\rho^2t}\left(\frac{\sqrt{2}}{t}+2\rho^2\right). 
        \end{split}
    \end{equation}
    We then have for $u\in L^2(\IR,H)$, $t>0$,
    \begin{equation}
    \begin{split}
         \re s_{\rho}^{\pm}(e^{-tS_{\rho}^{\pm}}u)&=\re\langle S_{\rho}^{\pm}e^{-tS_{\rho}^{\pm}}u,e^{-tS_{\rho}^{\pm}}u\rangle_{L^2(\IR,H)} \\
         &\leq\norm{S_{\rho}^{\pm}e^{-tS_{\rho}^{\pm}}}\norm{e^{-tS_{\rho}^{\pm}}}\norm{u}^2,
         \end{split}
    \end{equation}
    which implies by \eqref{eq:lem:analyticsemigroupestimates:0}, together with, for $v \in \mathcal{L}$,
    \begin{equation}
        \begin{split}
            \|v\|_{\mathcal G}^2
    &\leq C\bigl(h_\pm(v)+\|v\|_{L^2}^2\bigr)\\
    &=C\bigl(
        \operatorname{Re}\langle S_\rho^\pm v,v\rangle
        +(1+\rho^2)\|v\|_{L^2}^2
    \bigr)\\
    &\leq C\bigl(
        \|S_\rho^\pm v\|_{L^2}\|v\|_{L^2}
        +(1+\rho^2)\|v\|_{L^2}^2
    \bigr), 
        \end{split}
    \end{equation}
    for $v = e^{-tS_\rho^\pm}u$, 
    \begin{equation}
        \begin{split}
            \|e^{-tS_\rho^\pm}u\|_{\mathcal G}^2
    \leq
    C e^{4\rho^2t}
    (1+\rho^2+t^{-1})\|u\|_{L^2}^2.
        \end{split}
    \end{equation}
    Hence, 
    \begin{equation}\label{eq:lem:analyticsemigroupestimates:1}
         \|R_1e^{-tS_\rho^\pm}\|
    \leq
    C\|R_1\|_{B(\mathcal G,L^2)}
    e^{2\rho^2t}(1+|\rho|+t^{-1/2}),
    \end{equation}
    for some suitable constant $C$ independent of $\rho$ and $t$. For the remaining estimate let $C'=\norm{(H_{\pm}+1)^{-1}}_{B(L^2(\IR,H),\mathcal{L})}$. Then
    \begin{equation}
        \begin{split}
      &\norm{R_{2} e^{-tS_{\rho}^{\pm}}} \\
      \leq& C'\norm{R_{2}}_{B(\mathcal{L}, L^2(\IR,H))}\norm{(H^{\pm}+1) e^{-tS_{\rho}^{\pm}}} \\
      \leq& C'\norm{R_{2}}_{B(\mathcal{L}, L^2(\IR,H))}\left(\norm{S_{\rho}^{\pm}e^{-tS_{\rho}^{\pm}}}+2|\rho|\norm{\p e^{-tS_{\rho}^{\pm}}}+\langle\rho\rangle^{2}\norm{e^{-tS_{\rho}^{\pm}}}\right),      
        \end{split}
    \end{equation}
    which gives by $\norm{\p}_{B(\mathcal{G}, L^2(\IR,H))}\leq 1$, \eqref{eq:lem:analyticsemigroupestimates:1}, and \eqref{eq:lem:analyticsemigroupestimates:0},
    \begin{align} 
        \norm{R_{2} e^{-tS_{\rho}^{\pm}}}\leq C''\norm{R_{2}}_{B(\mathcal{L}, L^2(\IR,H))}e^{2 \rho^2 t}\left(1+ \vert \rho \vert + t^{- \frac{1}{2}}\right)^2.
    \end{align}
\end{proof}

We now may conclude Gaussian type estimates on the integral kernels we consider.

\begin{prop}\label{prop:kernelproperties}
    For $t>0$ the operator $e^{-tH_{\pm}}$ admits an $B(H)$-norm continuous integral kernel $t\mapsto k^{\pm}(t,\cdot,\cdot)\in C(\IR^{+},C_{b}(\IR^2,B(H)))$ with the following additional properties. 
    For every fixed $c>2$, there is a constant $C$ such that, for all 
    $t >0$ and $x,y \in \mathbb{R}$,
    \begin{equation}
        \begin{split}
            &\norm{k^{\pm}(t,x,y)}_{B(H)}\leq  C (1+t^{\frac{1}{2}})q_{ct}(x-y), \\
            &\norm{M_{x}k^{\pm}(t,x,y)}_{B(H)}\leq 
            C (1+t)t^{-\frac{1}{2}}q_{ct}(x-y),\\
            &\norm{\p_{x}k^{\pm}(t,x,y)}_{B(H)} 
            \leq C (1+t)t^{-\frac{1}{2}}q_{ct}(x-y),
    \qquad M\in\{A,A_-\}.
        \end{split}
    \end{equation}
    Moreover, 
    \begin{equation}
        \norm{\langle A_{-}\rangle^{\frac{1}{2}}k^{\pm}(t,x,y)}_{B(H)}\leq 
         C(1+t^{\frac{1}{2}})^\frac{1}{2}(1+t)^\frac{1}{2}t^{-\frac{1}{4}}q_{ct}(x-y). 
    \end{equation}

\end{prop}

\begin{proof}
    For $x\in\IR$ denote by $ev_{x}:H^1(\IR,H)\to H$ the linear functional given by $ev_{x}u:=u(x)$. We have the standard estimate
    \begin{equation}\label{eq:prop:kernelproperties:1}
        \begin{split}
    \norm{ev_{x}u}_{H}&\leq\left(2\int_{-\infty}^{x}\norm{u'(y)}_{H}\norm{u(y)}_{H}\Id y\right)^{\frac{1}{2}}\\ &\leq\sqrt{2}\norm{u'}_{L^2(\IR,H)}^{\frac{1}{2}}\norm{u}_{L^2(\IR,H)}^{\frac{1}{2}},~u\in H^{1}(\IR,H).        
        \end{split}  
        \end{equation}
    On the other hand for $x\geq y$,
    \begin{align}
        \norm{ev_{x}u-ev_{y}u}_{H}\leq\int_{y}^{x}\norm{u'(z)}_{H}\Id z\leq |x-y|^{\frac{1}{2}}\norm{u}_{H^1(\IR,H)},
    \end{align}
    shows that $x\mapsto ev_{x}$ is operator norm continuous. Since for $t>0$, the semigroups $e^{-tS_{\rho}^{\pm}}$, $\rho\in\IR$ and $e^{-tH_{\pm}}$ map $L^2(\IR,H)$ continuously into $\mathcal{L}$ by Lemma \ref{lem:exponentialpertdomain}, we obtain the $B(H)$-norm continuous function $t\mapsto k_{\rho}(t,\cdot,\cdot)\in C(\IR^{+},C_{b}(\IR^2,B(H)))$,
    \begin{align}
        k_{\rho}^{\pm}(t,x,y):=\left(ev_{x}e^{-\frac{t}{2}S_{\rho}^{\pm}}\right)\left(ev_{y}(e^{-\frac{t}{2}(S_\rho^\pm)^*}\right)^{\ast},~x,y\in\IR.
    \end{align}
For $u  \in C_c^\infty(\mathbb R,H)$, 
duality gives 
\begin{equation}
    \int_{\IR}\bigl( ev_y e^{-\frac t2(S_\rho^\pm)^*}\bigr)^*u(y) \Id y = 
    e^{-\frac t2S_\rho^\pm}u,
\end{equation}
where the integral is a Bochner integral in $L^2(\mathbb R,H)$, since the integrand is continuous and compactly supported.
Applying $ev_x e^{-\frac t2S_\rho^\pm}$ 
therefore yields with $(S_\rho^\pm)^* = S^\pm_{-\rho}$,
\begin{equation}
    (e^{-tS_\rho^\pm}u)(x) = 
    \int_{\IR} k_\rho^\pm(t,x,y)u(y)\Id y,
\end{equation}
hence $k_{\rho}^{\pm}(t,\cdot,\cdot)$ is an integral kernel of $e^{-tS_{\rho}^{\pm}}$. With the analogous argument with $H_{\pm}$ instead of $S_{\rho}^{\pm}$ we find an integral kernel $t\mapsto k^{\pm}(t,\cdot,\cdot)\in C(\IR^{+}, C_{b}(\IR^{2},B(H)))$ of $e^{-tH_{\pm}}$, $t>0$. On the other hand by Lemma \ref{lem:exponentialpertdomain}
    \begin{align}
         \langle e^{-tH_{\pm}}e^{-\rho X}u,e^{\rho X}v\rangle_{L^2(\IR,H)}=\langle e^{-tS_{\rho}^{\pm}}u,v\rangle_{L^2(\IR,H)},
     \end{align}
     it follows that for any $\rho\in\IR$,
     \begin{align}
         k^{\pm}(t,x,y)=e^{-\rho(x-y)}k_{\rho}^{\pm}(t,x,y),~t>0,~x,y\in\IR.
     \end{align}
    For $T\in\{\p,A,A_{-}\}$ we have $ T\in B(\mathcal{G},L^2(\IR,H))$ and 
    $\p T \in B(\mathcal{L}, L^2(\IR,H))$. Then by Lemma \ref{lem:analyticsemigroupestimates}, and \eqref{eq:prop:kernelproperties:1} there are constants $C,C_{T}$, such that
    \begin{equation}
        \begin{split}
              &\norm{T_{x}k_{\rho}^{\pm}(t,x,y)}_{B(H)}=\norm{ev_{x}Te^{-\frac{t}{2}S_{\rho}^{\pm}}\left(ev_{y}\left(e^{-\frac{t}{2}S_{\rho}^{\pm}}\right)^{\ast}\right)^{\ast}}_{B(H)}\\
        \leq& 2\norm{\p Te^{-\frac{t}{2}S_{\rho}^{\pm}}}_{B(H)}^{\frac{1}{2}}\norm{Te^{-\frac{t}{2}S_{\rho}^{\pm}}}_{B(H)}^{\frac{1}{2}}\norm{\p e^{-\frac{t}{2}S_{\rho}^{\pm}}}_{B(H)}^{\frac{1}{2}}\norm{e^{-\frac{t}{2}S_{\rho}^{\pm}}}_{B(H)}^{\frac{1}{2}}\\
        \leq& C_{T}e^{2 \rho^2 t}\left(1+ \vert \rho \vert + t^{- \frac{1}{2}}\right)^2, 
        \end{split}
    \end{equation}
    and
    \begin{equation}
        \norm{k_{\rho}^{\pm}(t,x,y)}_{B(H)}\leq Ce^{2 \rho^2 t}\left(1+ \vert \rho \vert + t^{- \frac{1}{2}}\right).
    \end{equation}
        In particular the integral kernel $k_{\rho}^{\pm}$ is operator norm differentiable in $x$, and we have for $M\in\{A,A_{-}\}$,
        \begin{equation}
            \begin{split}
         \norm{k^{\pm}(t,x,y)}_{B(H)} \leq C        e^{2 \rho^2 t-\rho(x-y)}
         \left(1+ \vert \rho \vert + t^{- \frac{1}{2}}\right),
            \end{split}
        \end{equation}
        and
\begin{equation}
    \begin{split}
        \norm{M_{x}k^{\pm}(t,x,y)}_{B(H)}&\leq C e^{2 \rho^2 t-\rho(x-y)}\left(1+ \vert \rho \vert + t^{- \frac{1}{2}}\right)^2, \\
        \norm{\p_{x}k^{\pm}(t,x,y)}_{B(H)}&\leq 
        e^{-\rho(x-y)}\left(\vert \rho \vert \norm{k^{\pm}_{\rho}(t,x,y)}_{B(H)}+\norm{\p_{x}k^{\pm}_{\rho}(t,x,y)}_{B(H)} \right)\\
     &\leq   C e^{2 \rho^2 t-\rho(x-y)}\left(1+ \vert \rho \vert + t^{- \frac{1}{2}}\right)^2,
    \end{split}
\end{equation}
        where $C$ is a constant independent of $\rho,t,x,y$. 
        Now set $\rho=\frac{x-y}{4t}$. Then for $c>2$ there exists a constant $C$, such that for $t>0$, $x,y\in\IR$,
        \begin{align}
            &\norm{k^{\pm}(t,x,y)}_{B(H)}\leq C(1+t^{\frac{1}{2}})q_{ct}(x-y),\\
            &\norm{M_{x}k^{\pm}(t,x,y)}_{B(H)},\norm{\p_{x}k^{\pm}(t,x,y)}_{B(H)}\leq C(1+t)t^{-\frac{1}{2}}q_{ct}(x-y).
        \end{align}
        Finally we conclude
        \begin{equation}
            \begin{split}
          \norm{\langle A_{-}\rangle^{\frac{1}{2}}k^{\pm}(t,x,y)}_{B(H)}^2=&\sup_{\norm{\phi}_{H}=1}\langle \langle A_{-}\rangle k^{\pm}(t,x,y)\phi,k^{\pm}(t,x,y)\phi\rangle_{H} \\
          \leq&  C^2(1+t^{\frac{1}{2}})(1+t)t^{-\frac{1}{2}}q_{ct}(x-y)^2.       
            \end{split}
        \end{equation}
        Taking the square root finishes the proof.
    \end{proof}

    Next we show that the commutator with $A$ gives an integral kernel which is trace-class on the diagonal.

    \begin{lem}\label{lem:acommutatorkernel}
        Let $t>0$. Then the operator
        \begin{align}
            K_{t}:=\overline{\left[A,D^{\ast}e^{-tDD^{\ast}}\right]},
        \end{align}
        admits an integral kernel $k_{t}$ such that
        \begin{align}
            (t,h)\mapsto\left( x\mapsto k_{t}(x+h,x)\right)\in C(\IR^{+}\times\IR,L^{1}(\IR,S^1(H))).
        \end{align}
    \end{lem}

    \begin{proof}
        Let $z\in\IC$, $z\notin[0,\infty)$ and $u\in\mathcal{G}$. Let $f=(DD^{\ast}-z)^{-1}u\in\mathcal{L}$. Then
        \begin{align}
            DD^{\ast}f=zf+u\in\mathcal{G}=\dom D^{\ast},
        \end{align}
        so
        \begin{align}
            (D^{\ast}D-z)D^{\ast}f=D^{\ast}u,
        \end{align}
        which gives
        \begin{align}
            D^{\ast}(DD^{\ast}-z)^{-1}u=(D^{\ast}D-z)^{-1}D^{\ast}u.
        \end{align}
        Since the operator on the left hand side is bounded, while the operator on the right hand side is closable, density of $\mathcal{G}$ and holomorphic functional calculus imply for $t>0$,
        \begin{align}
            D^{\ast}e^{-tDD^{\ast}}=\overline{e^{-tD^{\ast}D}D^{\ast}},
        \end{align}
        and analogously,
        \begin{align}
            De^{-tD^{\ast}D}=\overline{e^{-tDD^{\ast}}D}.
        \end{align}
        With $[A,D^{\ast}]=A'$ on $\mathcal{L}$ we decompose the operator $K_{t}$ as
        \begin{equation}
            \begin{split}
    K_{t}&=K_{t}^{1}+K_{t}^{2}+K_{t}^{3},\\
            K_{t}^{1}&=\left[A,e^{-\frac{t}{2}D^{\ast}D}\right]D^{\ast}e^{-\frac{t}{2}DD^{\ast}},\\
            K_{t}^{2}&=e^{-\frac{t}{2}D^{\ast}D}A'e^{-\frac{t}{2}DD^{\ast}},\\     
            K_{t}^{3}&=D^{\ast}e^{-\frac{t}{2}DD^{\ast}}\overline{\left[A,e^{-\frac{t}{2}DD^{\ast}}\right]}.      
            \end{split}
        \end{equation}
        We first remark that the operator $K^{2}_{t}\in S^1(L^2(\IR,H))$, following the proof of Theorem \ref{thm:heatcomparable}. To be precise the operators displayed in \eqref{eq:thm:heatcomparable:1} are trace-class. If we replace both $s$ and $t-s$ in \eqref{eq:thm:heatcomparable:1} by $t$, then we obtain $K_{t}^{2}$, which is thus trace-class. According to Theorem \ref{thm:brusee} $K_{t}^{2}$ possesses an integral kernel $k_{t}^{2}$ such that $h\mapsto\left(x\mapsto k_{t}^{2}(x+h,x)\right)\in C(\IR, L^1(\IR,S^1(H)))$, and because the map $t\mapsto K_{t}^{2}$ is trace-norm continuous on $\IR^{+}$ by Lemma \ref{lem:traceconvergence}, we even have that $(t,h)\mapsto\left(x\mapsto k_{t}^{2}(x+h,x)\right)\in C(\IR^{+}\times\IR, L^1(\IR,S^1(H)))$. \\
        It remains to discuss the kernels of the operators $K_{t}^{1}$ and $K_{t}^{3}$. We only treat $K_{t}^{1}$ because we note that by interchanging $D$ with $D^{\ast}$ and taking adjoints we can make the analogous argument for $K_{t}^{3}$. \\
        Let $u,v\in\mathcal{L}$. A Duhamel type argument gives for $t>0$,
        \begin{equation}
            \begin{split}
           &\left\langle\left[A,e^{-tD^{\ast}D}\right]u,v\right\rangle \\
           =&\int_{0}^{t}\langle e^{-(t-s)D^{\ast}D}Ae^{-sD^{\ast}D}u, D^{\ast}D v\rangle\Id s \\
          & \qquad \qquad -\int_{0}^{t}\langle e^{-(t-s)D^{\ast}D}AD^{\ast}De^{-sD^{\ast}D}u, v\rangle\Id s,     
            \end{split}
        \end{equation}
        and
        \begin{equation}
            \begin{split}
              &\langle e^{-(t-s)D^{\ast}D}Ae^{-sD^{\ast}D}u, D^{\ast}D v\rangle \\
              =&\langle e^{-(t-s)DD^{\ast}}DAe^{-sD^{\ast}D}u,Dv\rangle\\
            =&\langle D^{\ast}e^{-(t-s)DD^{\ast}}A'e^{-sD^{\ast}D}u, v\rangle+\langle D^{\ast}e^{-(t-s)DD^{\ast}}Ae^{-sDD^{\ast}}Du, v\rangle\\
            =&\langle D^{\ast}e^{-(t-s)DD^{\ast}}A'e^{-sD^{\ast}D}u, v\rangle+\langle e^{-(t-s)D^{\ast}D}D^{\ast}Ae^{-sDD^{\ast}}Du, v\rangle\\
            =&\langle D^{\ast}e^{-(t-s)DD^{\ast}}A'e^{-sD^{\ast}D}u, v\rangle-\langle e^{-(t-s)D^{\ast}D}A'e^{-sDD^{\ast}}Du, v\rangle \\
            &\qquad \qquad \qquad +\langle e^{-(t-s)D^{\ast}D}AD^{\ast}De^{-sD^{\ast}D}u, v\rangle,   
            \end{split}
        \end{equation}
        which gives 
        \begin{equation}
            \begin{split}
            K^{1}_{t}=&\int_{0}^{\frac{t}{2}}D^{\ast}e^{-\left(\frac{t}{2}-s\right)DD^{\ast}}A'e^{-\frac{t}{2}D^{\ast}D}D^{\ast}e^{-sDD^{\ast}} \Id s \\
            &-\int_{0}^{\frac{t}{2}}e^{-\left(\frac{t}{2}
            -s\right)D^{\ast}D}A'e^{-\left(s+\frac{t}{4}\right)DD^{\ast}}DD^{\ast}e^{-\frac{t}{4}DD^{\ast}D}\Id s.   
            \end{split}
        \end{equation}
The integrand of the second summand is absolutely Bochner integrable in\\$S^1(L^2(\IR,H))$-norm analogous to \eqref{eq:thm:heatcomparable:1}, and thus produces by Theorem \ref{thm:brusee} an integral kernel $k$ of type $(t,h)\mapsto\left(x\mapsto k(x+h,x)\right)\in C(\IR^{+}\times\IR, L^1(\IR,S^1(H)))$. We are left with the first summand. We can not use the method of Theorem \ref{thm:heatcomparable}, because the first exponential factor would need to compensate both $D^{\ast}$ and $(H_{0}+\mu)^{\frac{1}{2}}$, which would produce a non-integrable singularity in operator norm of type $\left(\frac{t}{2}-s\right)^{-1}$. Instead we will utilize the derived integral kernels from Proposition \ref{prop:kernelproperties}. \\
        For $s\in\left(0,\frac{t}{2}\right)$ consider $R_{s}=D^{\ast}e^{-\left(\frac{t}{2}-s\right)DD^{\ast}}A'e^{-\frac{t}{2}D^{\ast}D}D^{\ast}e^{-sDD^{\ast}}$.
        We may factorize $R_{s}$ relying on the conjugate operators
        \begin{align}
            \dbrac{A}^{r}_{-}(H_{\pm}+\mu)^{-1}\dbrac{A}^{-r}_{-}=\left((T_{r}^{\pm})^{\ast}+\mu\right)^{-1},~r\in[0,\alpha),
        \end{align}
        where $(T_{r}^{\pm})^{\ast}$ is $m$-sectorial with $\dom (T_{r}^{\pm})^{\ast}=\mathcal{G}$, according to Lemma \ref{lem:sectorialextension}. We denote by $t\mapsto e^{-t(T_{r}^{\pm})^{\ast}}$ the semigroup generated by $(T_{r}^{\pm})^{\ast}$. With $n=\left\lfloor\alpha-\frac{1}{2}\right\rfloor$, we have
        \begin{equation}
            \begin{split}
            R_{s}=&\overline{D^{\ast}e^{-\left(\frac{t}{2}-s\right)DD^{\ast}}\langle A_{-}\rangle^{\frac{1}{2}}}\cdot\overline{\langle A_{-}\rangle^{-\frac{1}{2}}A'\langle A_{-}\rangle^{\frac{1}{2}-\alpha}}\\
            &\cdot\langle A_{-}\rangle^{\alpha-\frac{1}{2}}\langle A\rangle^{\frac{1}{2}-\alpha}\cdot e^{-\frac{t}{2(n+2)}\left(T^{-}_{\alpha-1/2}\right)^{\ast}}\\
            &\cdot\langle A\rangle^{\alpha-\frac{1}{2}-n}e^{-\frac{t}{2(n+2)}(T^{-}_{n})^{\ast}}\cdot\left(\prod_{j=1}^{n}(A-i)e^{-\frac{t}{2(n+2)}(T^{-}_{n-j})^{\ast}}\right)\\
            &\cdot D^{\ast}e^{-DD^{\ast}}.  
            \end{split}
        \end{equation}
        The operator function
        \begin{align}
            x\mapsto\overline{\langle A_{-}\rangle^{-\frac{1}{2}}A'(x)\langle A_{-}\rangle^{\frac{1}{2}-\alpha}}\cdot\langle A_{-}\rangle^{\alpha-\frac{1}{2}}\langle A(x)\rangle^{\frac{1}{2}-\alpha}=:F(x),
        \end{align}
        is an element in $L^1(\IR,S^1(H))$ since the first factor is in $L^1(\IR,S^{1}(H))$, and the second factor is in $C_{b}(\IR,B(H))$, according to Hypothesis \ref{hyp:mainhyp}.
        The continuous integral kernel $l$ of the first factor
        \begin{align}
            \overline{D^{\ast}e^{-\left(\frac{t}{2}-s\right)DD^{\ast}}\langle A_{-}\rangle^{\frac{1}{2}}},
        \end{align}
        is according to Proposition \ref{prop:kernelproperties} given by
        \begin{align}
            l(s,x,y)=\int_{\IR}D^{\ast}_{x}k^{+}\left(\frac{t}{4}-\frac{s}{2},x,z\right)\left(\langle A_{-}\rangle^{\frac{1}{2}}k^{+}\left(\frac{t}{4}-\frac{s}{2},y,z\right)\right)^{\ast}\Id z,
        \end{align}
        which we may estimate for $s\in\left(0,\frac{t}{2}\right)$ and constants $C_{t}$, $c>1$ independent of $s$,
        \begin{equation}
            \begin{split}
            \norm{l(s,x,y)}_{B(H)}&\leq C_{t}'\left(\frac{t}{4}-\frac{s}{2}\right)^{-\frac{3}{4}}\int_{\IR}q_{c\left(\frac{t}{4}-\frac{s}{2}\right)}(x-z)q_{c\left(\frac{t}{4}-\frac{s}{2}\right)}(z-y)\Id y \\
                &=C_{t}\left(\frac{t}{2}-s\right)^{-\frac{3}{4}}q_{c\left(\frac{t}{2}-s\right)}(x-y).
            \end{split}
        \end{equation}
        The remaining operator
        \begin{equation}
            \begin{split}
         V_{s}:=e^{-\frac{t}{2(n+2)}\left(T^{-}_{\alpha-1/2}\right)^{\ast}}&\cdot\langle A\rangle^{\alpha-\frac{1}{2}-n}e^{-\frac{t}{2(n+2)}(T^{-}_{n})^{\ast}} \\
         &\cdot\left(\prod_{j=1}^{n}(A-i)e^{-\frac{t}{2(n+2)}(T^{-}_{n-j})^{\ast}}\right)\cdot e^{-sD^{\ast}D}        
            \end{split}
        \end{equation}
        has the continuous bounded integral kernel $v$ given by
        \begin{align}
            v(s,x,y):=ev_{x}V_{s}ev_{y}^{\ast},
        \end{align}
        and with \eqref{eq:prop:kernelproperties:1}, we find a constant $C_{t}$ such that for $s\in\left(0,\frac{t}{2}\right)$,
        \begin{equation}
            \begin{split}
           &\norm{v(s,\cdot,\cdot)}_{C_{b}(\IR,B(H))}\leq 2\norm{\p e^{-\frac{t}{2(n+2)}\left(T^{-}_{\alpha-1/2}\right)^{\ast}}}^{\frac{1}{2}}\norm{e^{-\frac{t}{2(n+2)}\left(T^{-}_{\alpha-1/2}\right)^{\ast}}}^{\frac{1}{2}}\\
            &\cdot\norm{\langle A\rangle^{\alpha-\frac{1}{2}-n}e^{-\frac{t}{2(n+2)}(T^{-}_{n})^{\ast}}\cdot\left(\prod_{j=1}^{n}(A-i)e^{-\frac{t}{2(n+2)}(T^{-}_{n-j})^{\ast}}\right)}\\
            &\cdot\norm{\p D^{\ast}e^{-sDD^{\ast}}}^{\frac{1}{2}}\norm{D^{\ast}e^{-sDD^{\ast}}}^{\frac{1}{2}}\leq C_{t}s^{-\frac{3}{4}}.       
            \end{split}
        \end{equation}
        Here we used that the form domain of the sectorial forms associated to the $\left(T^{-}_{r}\right)^{\ast}$ and $D^{\ast}D$ is $\mathcal{G}$ which is contained in the domain of $A-i$, $\p$ and $\langle A\rangle^{\alpha-\frac{1}{2}-n}$. \\
     In total we may construct the following $S^{1}(H)$-norm continuous integral kernel $s\mapsto r_{s}\in C(\IR^{+}\times\IR^{2},S^{1}(H))$ of the operator $R_{s}$,
        \begin{align}
            r_{s}(x,y):=\int_{\IR}l(s,x,z)F(z)v(s,z,y)\Id z,
        \end{align}
        and for $h\in\IR$,
        \begin{equation}
            \begin{split}
           &\int_{\IR}\norm{r_{s}(x+h,x)}_{S^1(H)}\Id x \\
           \leq& C_{t}\left(\frac{t}{2}-s\right)^{-\frac{3}{4}}s^{-\frac{3}{4}}\int_{\IR}\int_{\IR}q_{c\left(\frac{t}{2}-s\right)}(x+h-z)\norm{F(z)}_{S^{1}(H)}\Id z~\Id x\\
           =& C_{t}\left(\frac{t}{2}-s\right)^{-\frac{3}{4}}s^{-\frac{3}{4}}\norm{F}_{L^1(\IR,S^{1}(H))},      
            \end{split}
        \end{equation}
        and that $(s,h)\mapsto(x\mapsto r_{s}(x+h,x))\in C(\IR^{+}\times\IR,L^1(\IR,S^{1}(H)))$, because the translation operators $h\mapsto(g\mapsto g(\cdot+h))$ are SOT continuous on $L^1(\IR)$. \\
        In particular, $t\mapsto\int_{0}^{\frac{t}{2}}(x\mapsto r_{s}(x+h,x))\Id s\in C(\IR^{+}\times\IR,L^1(\IR,S^{1}(H)))$, because the integrand is $C(K,L^1(\IR,S^{1}(H)))$-Bochner integrable on the interval $s\in\left(0,\frac{t}{2}\right)$ for any compact $K\subset R$. If we combine this with the previous integral kernel $k$, we obtain an integral kernel $k_{t}^{1}$ of $K_{t}^{1}$, such that
        \begin{align}
            (t,h)\mapsto\left( x\mapsto k_{t}^{1}(x+h,x)\right)\in C(\IR^{+}\times\IR,L^{1}(\IR,S^1(H))),
        \end{align}
        which finishes the proof.
    \end{proof}

    \begin{lem}\label{lem:internalcommutatorkernel}
        Let $x_{0}\in\IR$, and denote $D_{x_{0}}:=\p+A(x_{0})$, $H_{x_0}=\Delta+A(x_{0})^2=D_{x_{0}}^{\ast}D_{x_{0}}=D_{x_{0}}D_{x_{0}}^{\ast}$. For $n\in\IN$ denote $P_{n}^{x_{0}}:=\one_{[-n,n]}(A(x_{0}))$. Then for $t>0$, $n\in\IN$ the operator
        \begin{align}
            P_{n}^{x_{0}}\left(D^{\ast}e^{-tDD^{\ast}}-D_{x_{0}}^{\ast}e^{-tH_{x_{0}}}\right)P_{n}^{x_{0}},
        \end{align}
        admits an integral kernel $r_{t}\in C(\IR^2,S^1(H))$.
    \end{lem}

    \begin{proof}
         We factorize
         \begin{align}
              P_{n}^{x_{0}}\left(D^{\ast}e^{-tDD^{\ast}}-D_{x_{0}}^{\ast}e^{-tH_{x_{0}}}\right)P_{n}^{x_{0}}=Q_{1}+Q_{2}+Q_{3},
         \end{align}
         where
         \begin{equation}
             \begin{split}
           Q_{1}&=P_{n}^{x_{0}}\left(e^{-\frac{t}{2}D^{\ast}D}-e^{-\frac{t}{2}H_{x_{0}}}\right)D^{\ast}e^{-\frac{t}{2}DD^{\ast}}P_{n}^{x_{0}},\\
             Q_{2}&=P_{n}^{x_{0}}e^{-\frac{t}{2}H_{x_{0}}}(A-A(x_{0}))e^{-\frac{t}{2}DD^{\ast}}P_{n}^{x_{0}},\\
             Q_{3}&=P_{n}^{x_{0}}D_{x_{0}}^{\ast}e^{-\frac{t}{2}H_{x_{0}}}\left(e^{-\frac{t}{2}DD^{\ast}}-e^{-\frac{t}{2}H_{x_{0}}}\right)P_{n}^{x_{0}}.        
             \end{split}
         \end{equation}
         The operator $Q_{2}$ has the continuous integral kernel $k_{2}\in C(\IR^2,S^1(H))$ given by
         \begin{equation}
             \begin{split}
            &k_{2}(x,y) \\
            =&\langle A(x_{0})\rangle^{\alpha-\frac{1}{2}}P_{n}^{x_{0}} e^{-\frac{t}{2}A(x_{0})^2}\overline{\langle A(x_{0})\rangle^{\frac{1}{2}-\alpha}\langle A_{-}\rangle^{\alpha-\frac{1}{2}}}\\
             &\int_{\IR}q_{\frac{t}{2}}(x-z)\int_{x_{0}}^{z}\overline{\langle A_{-}\rangle^{\frac{1}{2}-\alpha}A'(w)\langle A_{-}\rangle^{-\frac{1}{2}}}\Id w~\langle A_{-}\rangle^{\frac{1}{2}}k^{+}\left(\frac{t}{2},z,y\right)\Id z~P_{n}^{x_{0}},      
             \end{split}
         \end{equation}
         which follows from the kernel properties in Proposition \ref{prop:kernelproperties} and 
         \begin{align}
             z\mapsto\int_{x_{0}}^{z}\overline{\langle A_{-}\rangle^{\frac{1}{2}-\alpha}A'(w)\langle A_{-}\rangle^{-\frac{1}{2}}}\Id w\in C_{b}(\IR,S^{1}(H)).
         \end{align}
         It remains to discuss the operators $Q_{1}$ and $Q_{3}$. We only consider $Q_{1}$ because $Q_{3}$ can be treated analogously. Let $u,v\in\mathcal{L}$. Then a Duhamel type argument gives for $t>0$,
         \begin{equation}
             \begin{split}
         \left\langle\left(e^{-tD^{\ast}D}-e^{-tH_{x_{0}}}\right)u,v\right\rangle&=\int_{0}^{t}\langle e^{-(t-s)H_{x_{0}}}e^{-sD^{\ast}D}u, D^{\ast}_{x_{0}}D_{x_{0}}v\rangle\Id s\\
         & \quad-\int_{0}^{t}\langle e^{-(t-s)H_{x_{0}}} D^{\ast}D e^{-sD^{\ast}D}u,v\rangle\Id s,        \end{split}
         \end{equation}
        and
        \begin{equation}
            \begin{split}
                &\langle e^{-(t-s)H_{x_{0}}} D^{\ast}D e^{-sD^{\ast}D}u,v\rangle\\
            =&\langle e^{-(t-s)H_{x_{0}}} (A-A(x_{0}))D e^{-sD^{\ast}D}u,v\rangle+\langle e^{-(t-s)H_{x_{0}}}D e^{-sD^{\ast}D}u,D_{x_{0}}v\rangle,\\
            &\langle e^{-(t-s)H_{x_{0}}}D e^{-sD^{\ast}D}u,D_{x_{0}}v\rangle\\
            =&\langle D_{x_{0}}^{\ast}e^{-(t-s)H_{x_{0}}}(A-A(x_{0}))e^{-sD^{\ast}D}u,v\rangle\\
            &\quad \qquad \qquad \qquad \qquad \quad +\langle e^{-(t-s)H_{x_{0}}}e^{-sD^{\ast}D}u,D_{x_{0}}^{\ast}D_{x_{0}}v\rangle, 
            \end{split}
        \end{equation}
        which gives
        \begin{equation}\label{eq:lem:internalcommutatorkernel:1}
            \begin{split}
           e^{-tD^{\ast}D}-e^{-tH_{x_{0}}}&=-\int_{0}^{t} e^{-(t-s)H_{x_{0}}} (A-A(x_{0}))D e^{-sD^{\ast}D}\Id s\\
           & \qquad \quad -\int_{0}^{t} D_{x_{0}}^{\ast}e^{-(t-s)H_{x_{0}}}(A-A(x_{0}))e^{-sD^{\ast}D}\Id s.      
            \end{split}   
            \end{equation}
            Therefore $Q_{1}$ has the integral kernel $k_{1}$ given by
            \begin{equation}
                \begin{split}
                &k_{1}(x,y)=-\langle A(x_{0})\rangle^{\alpha-\frac{1}{2}}P_{n}^{x_{0}}\int_{\IR}\int_{\IR}\int_{0}^{\frac{t}{2}}\int_{\IR}e^{-\left(\frac{t}{2}-s\right)A(x_{0})^2}\overline{\langle A(x_{0})\rangle^{\frac{1}{2}-\alpha}\langle A_{-}\rangle^{\alpha-\frac{1}{2}}}\\
            &q_{\frac{t}{2}-s}(x-z)\int_{x_{0}}^{z}\overline{\langle A_{-}\rangle^{\frac{1}{2}-\alpha}A'(w)\langle A_{-}\rangle^{-\frac{1}{2}}}\Id w~\langle A_{-}\rangle^{\frac{1}{2}}k^{+}\left(s,z,z'\right)\Id z~\Id s\\
            &D_{z'}k^{-}\left(\frac{t}{4},z',z''\right)D^{\ast}_{z''}k^{+}\left(\frac{t}{4},z'',y\right)\Id z'~\Id z''~P_{n}^{x_{0}}\\
            &-\langle A(x_{0})\rangle^{\alpha-\frac{1}{2}}\int_{\IR}\int_{0}^{\frac{t}{2}}\int_{\IR}\left(\frac{x-z}{2\left(\frac{t}{2}-s\right)}+A(x_{0})\right)P_{n}^{x_{0}}e^{-\left(\frac{t}{2}-s\right)A(x_{0})^2}\\
            &\cdot\overline{\langle A(x_{0})\rangle^{\frac{1}{2}-\alpha}\langle A_{-}\rangle^{\alpha-\frac{1}{2}}}q_{\frac{t}{2}-s}(x-z)\\
            &\cdot\int_{x_{0}}^{z}\overline{\langle A_{-}\rangle^{\frac{1}{2}-\alpha}A'(w)\langle A_{-}\rangle^{-\frac{1}{2}}}\Id w~\langle A_{-}\rangle^{\frac{1}{2}}k^{-}\left(s,z,z'\right)\Id z~\Id s\\
         &D_{z'}^{\ast}k^{+}\left(\frac{t}{2},z',y\right)\Id z'~P_{n}^{x_{0}},       
                \end{split}
            \end{equation}
        with the following estimate on the integrand of the first summand in $S^1(H)$-norm, for $c>2$, by
        \begin{equation}
            \begin{split}
    &C_{t,n,x_0}\norm{\overline{\langle A_{-}\rangle^{\frac{1}{2}-\alpha}A'\langle A_{-}\rangle^{-\frac{1}{2}}}}_{L^1(\IR,S^1(H))} \\
              \cdot & q_{\frac{t}{2}-s}(x-z)s^{-\frac{1}{4}}q_{cs}(z-z')t^{-1}q_{c\frac{t}{4}}(z'-z'')q_{c\frac{t}{4}}(z''-y), 
            \end{split}
        \end{equation}
        which justifies that the first summand of $k_{1}$ is in $C(\IR^{2},S^{1}(H))$, and with the following estimate on the integrand of the second summand in $S^1(H)$-norm by
        \begin{equation}
            \begin{split}
           &C_{t,n,x_0}\norm{\overline{\langle A_{-}\rangle^{\frac{1}{2}-\alpha}A'\langle A_{-}\rangle^{-\frac{1}{2}}}}_{L^1(\IR,S^1(H))} \\
          & \qquad \cdot   \left(\left(\frac{t}{2}-s\right)^{-\frac{1}{2}}+1\right)q_{c\left(\frac{t}{2}-s\right)}(x-z)s^{-\frac{1}{4}}q_{cs}(z-z')t^{-\frac{1}{2}}q_{c\frac{t}{2}}(z'-y),     
            \end{split}
        \end{equation}
         which also justifies that the second summand of $k_{1}$ is in $C(\IR^{2},S^{1}(H))$, hence $k_{1}\in C(\IR^{2},S^{1}(H))$ and finishes the proof.
    \end{proof}

    Returning to the trace of the semigroup difference, we show that it can be calculated as the integral over the diagonal of suitable integral kernel.

    \begin{lem}\label{lem:tracenullity}
        Let $t>\epsilon>0$. Then
        \begin{align}
            \Tr_{L^2(\IR,H)}\left(X_{t}-X_{\epsilon}\right)=\tr_{H}\left(\int_{\IR}\int_{\epsilon}^{t}p_{s}(x,x)\Id s~\Id x\right),
        \end{align}
        where $p_{s}$ is the continuous integral kernel of the operator $P_{s}:=\overline{\left[\p,D^{\ast}e^{-sDD^{\ast}}\right]}$ given by
        \begin{align}
            p_{s}(x,y)=(\p_{x}+\p_{y})D_{x}^{\ast}k^{+}(s,x,y).
        \end{align}
    \end{lem}

    \begin{proof}
        Since the operator $e^{-tD^{\ast}D}-e^{-tDD^{\ast}}-e^{-\epsilon D^{\ast}D}+e^{-\epsilon DD^{\ast}}$ is trace-class, Theorem \ref{thm:brusee} implies that it must admit an integral kernel $k$ such that $h\mapsto(x\mapsto k(x+h,x))\in C(\IR,L^1(\IR,S^{1}(H)))$, such that
        \begin{align}
            \Tr_{L^2(\IR,H)}\left(X_{t}-X_{\epsilon}\right)=\int_{\IR}\tr_{H}k(x,x)\Id x,
        \end{align}
        where the trace can be also pulled outside the then $S^1(H)$-valued Bochner integral. In Lemma \ref{lem:delcommutatordecomposition} we established that, on the other hand,
        \begin{equation}
            \begin{split}
             &e^{-tD^{\ast}D}-e^{-tDD^{\ast}}-e^{-\epsilon D^{\ast}D}+e^{-\epsilon DD^{\ast}}\\
=&\int_{\epsilon}^{t}\left(\overline{\left[\p,D^{\ast}e^{-sDD^{\ast}}\right]}+\overline{\left[A,D^{\ast}e^{-sDD^{\ast}}\right]}\right)\Id s,    
            \end{split}
        \end{equation}
        where by Lemma \ref{lem:acommutatorkernel} we have shown that $\overline{\left[A,D^{\ast}e^{-sDD^{\ast}}\right]}$ admits an integral kernel $k_{s}$ with $(s,h)\mapsto(x\mapsto k_{s}(x+h,x))\in C(\IR^{+}\times\IR,L^1(\IR,S^{1}(H)))$ which thus integrates in $s\in(\epsilon,t)$ to a function in $C(\IR,L^1(\IR,S^{1}(H)))$. It follows that the operator $\int_{\epsilon}^{t}\overline{\left[\p,D^{\ast}e^{-sDD^{\ast}}\right]}\Id s$ must also admit an integral kernel $\widetilde{p}$ with $h\mapsto(x\mapsto \widetilde{p}(x+h,x))\in C(\IR,L^1(\IR,S^{1}(H)))$. According to Proposition \ref{prop:kernelproperties} and Remark \ref{rem:brusee} this operator admits a continuous integral kernel which must coincide with $\widetilde{p}$, i.e.
        \begin{align}
            \widetilde{p}(x,y)=\int_{\epsilon}^{t}(\p_{x}+\p_{y})D_{x}^{\ast}k^{+}(s,x,y)\Id s.
        \end{align}
        Thus,
        \begin{equation}\label{eq:lem:tracenullity:1}
            \begin{split}
       &\Tr_{L^2(\IR,H)}\left(X_{t}-X_{\epsilon}\right)\\
=&\tr_{H}\left(\int_{\IR}\int_{\epsilon}^{t}p_{s}(x,x)\Id s~\Id x\right)+\lim_{R\to\infty}\int_{-R}^{R}\int_{\epsilon}^{t}\tr_{H}(k_{s}(x,x))\Id s~\Id x.         
            \end{split}
        \end{equation}
        We consider the second summand and investigate the integrand. Because $k_{s}(x_{0},x_{0})\in S^{1}(H)$ for a.e. $x_{0}\in\IR$, let us fix such an $x\in\IR$. Then Lemma \ref{lem:traceconvergence} implies that
        \begin{align}
            \tr_{H}k_{s}(x_{0},x_{0})=\lim_{n\to\infty}\tr_{H}\left(P_{n}^{x_{0}}k_{s}(x_{0},x_{0})P_{n}^{x_{0}}\right).
        \end{align}
        Because $P_{n}^{x_{0}}$ commutes with $A(x_{0})$ and because $(x,y)\mapsto D_{x}^{\ast}q_{s}(x-y)e^{-sA(x_{0})^2}$ is the continuous integral kernel of $D_{x_{0}}^{\ast}e^{-tH_{x_{0}}}$ with the property that
        \begin{align}
            \left.D_{x}^{\ast}q_{s}(x-y)e^{-sA(x_{0})^2}\right|_{y=x=x_{0}}=(4\pi s)^{-\frac{1}{2}}A(x_{0})e^{-sA(x_{0})^2},
        \end{align}
        commutes also with $A(x_{0})$, we have
        \begin{equation}
            \begin{split}
            &P_{n}^{x_{0}}k_{s}(x_{0},x_{0})P_{n}^{x_{0}}=\left[A(x_{0})P_{n}^{x_{0}},P_{n}^{x_{0}}\left.D_{x}k^{+}(s,x,y)\right|_{y=x=x_{0}}P_{n}^{x_{0}}\right]\\
            =&\left[A(x_{0})P_{n}^{x_{0}},P_{n}^{x_{0}}\left(\left.D_{x}k^{+}(s,x,y)\right|_{y=x=x_{0}}-\left.D_{x}^{\ast}q_{s}(x-y)e^{-sA(x_{0})^2}\right|_{y=x=x_{0}}\right)P_{n}^{x_{0}}\right]\\
            =&\left[A(x_{0})P_{n}^{x_{0}},r_{s}(x_{0},x_{0})\right],     
            \end{split}
        \end{equation}
        where $r_{s}\in C(\IR^2,S^1(H))$ is the continuous integral kernel constructed in Lemma \ref{lem:internalcommutatorkernel}. Because $A(x_{0})P_{n}^{x_{0}}$ is bounded and $r_{s}(x_{0},x_{0})$$r_{s}(x_{0},x_{0})$ trace-class it follows that
        \begin{align}
            \tr_{H}\left[A(x_{0})P_{n}^{x_{0}},r_{s}(x_{0},x_{0})\right]=0.
        \end{align}
        Consequently $\tr_{H}\left(P_{n}^{x_{0}}k_{s}(x_{0},x_{0})P_{n}^{x_{0}}\right)=0$, and thus $\tr_{H}(k_{s}(x,x))=0$ for a.e. $x\in\IR$. 
        Hence, it follows from \eqref{eq:lem:tracenullity:1} that
        \begin{align}
            \Tr_{L^2(\IR,H)}\left(X_{t}-X_{\epsilon}\right)=\tr_{H}\left(\int_{\IR}\int_{\epsilon}^{t}p_{s}(x,x)\Id s~\Id x\right).
        \end{align}
    \end{proof}

    We conclude this part of the section by evaluating the integral over the diagonal of the integral kernel $p_{s}$.

    \begin{thm}\label{thm:limitatinfinity}
        Let $t>\epsilon>0$. Then
        \begin{align}
            \Tr_{L^2(\IR,H)}\left(X_{t}-X_{\epsilon}\right)=\tr_{H}\left(\int_{\epsilon}^{t}(4\pi s)^{-\frac{1}{2}}\left(A_{+}e^{-sA_{+}^2}-A_{-}e^{-sA_{-}^2}\right)\Id s\right).
        \end{align}
    \end{thm}

    \begin{proof}
        By Lemma \ref{lem:tracenullity} we know that
        \begin{align}
            \Tr_{L^2(\IR,H)}\left(X_{t}-X_{\epsilon}\right)=\tr_{H}\left(\int_{\IR}\int_{\epsilon}^{t}p_{s}(x,x)\Id x~\Id s\right),
        \end{align}
        where
        \begin{align}
            p_{s}(x,y)=(\p_{x}+\p_{y})D_{x}^{\ast}k^{+}(s,x,y).
        \end{align}
        Then
        \begin{equation}\label{eq:thm:limitatinfinity:0}
            \begin{split}
         \int_{\IR} \int_{\epsilon}^t p_{s}(x,x)\Id x &= \int_{\IR} 
       \left[  \int_{\epsilon}^t (\p_{x}+\p_{y})D_{x}^{\ast}k^{+}(s,x,y) \Id s \right]_{y =x} \\
     &= \lim_{R \rightarrow \infty}  
     \int_{-R}^R \frac{\Id}{\Id x}\left( 
     \int_{\epsilon}^t D^*_2 k^{+}(s,x,x) \Id s\right) \Id x \\
     &= \lim_{x \rightarrow \infty}
     \int_{\epsilon}^t D_2^*  k^{+}(s,x,x) \Id s-\lim_{x\to-\infty}\int_{\epsilon}^t D_2^*  k^{+}(s,x,x), 
             \end{split}
        \end{equation}
   From the proof of Lemma, it \ref{lem:tracenullity} follows that $\int_{\IR}\int_{\epsilon}^{t}p_{s}(x,x)\Id x~\Id s\in S^1(H)$, so it suffices to determine $ \lim_{x \rightarrow\pm \infty}
     \int_{\epsilon}^t D_2^*  k^{+}(s,x,x) \Id s$ in any Hausdorff topology of $B(H)$. Let $\phi\in H$ and $\psi\in\h^{\alpha}$. We will determine
        \begin{align}
            \lim_{x\to\pm\infty}\langle \p_{2}k^{+}(s,x,x)\phi,\psi\rangle_{H},~\lim_{x\to\pm\infty}\langle A(x) k^{+}(s,x,x)\phi,\psi\rangle_{H}.
        \end{align}
        We will show below (\eqref{eq:thm:limitatinfinity:2} together with 
        \begin{equation}
         s\mapsto\langle A(x)k_{x}(s,x,x)\phi,\psi\rangle_{H}=(4\pi s)^{-\frac{1}{2}}\langle A(x)e^{-sA(x)^2}\phi,\psi\rangle_{H}\in L^1((\epsilon,t)),   
        \end{equation}
     and \eqref{eq:thm:limitatinfinity:3} together with $\langle \p_{2}k_{x}(s,x,x)\phi,\psi\rangle_{H}=0$ respectively, that
     \begin{equation}
       \left|\langle \p_{2}k^{+}(s,x,x)\phi,\psi\rangle_{H}\right| \quad \text{and} \quad   \left|\langle A(x)k^{+}(s,x,x)\phi,\psi\rangle_{H}\right|,
     \end{equation}
      admit integrable dominants in $s\in(\epsilon,t)$, which enables us to pass the limits by the integral on the right hand side of \eqref{eq:thm:limitatinfinity:0}.       \\   
        Fix $x_{0}\in\IR$, then $k_{x_{0}}(s,x,y):=q_{s}(x-y)e^{-sA(x_{0})^2}$ is the continuous integral kernel of the operator $e^{-tH_{x_{0}}}$, which together with the following formula which one derives analogously to \eqref{eq:lem:internalcommutatorkernel:1} in the proof of Lemma \ref{lem:internalcommutatorkernel},
        \begin{equation}
            \begin{split}
         e^{-sDD^{\ast}}-e^{-sH_{x_{0}}}&=-\int_{0}^{s} e^{-(s-w)H_{x_{0}}} (A-A(x_{0}))D^{\ast} e^{-wDD^{\ast}}\Id w \\
         & \qquad -\int_{0}^{s} D_{x_{0}}e^{-(s-w)H_{x_{0}}}(A-A(x_{0}))e^{-wDD^{\ast}}\Id w,    
            \end{split}
        \end{equation}
        so we have that the continuous integral kernel $k^{+}(s,\cdot,\cdot)$ of $e^{-sDD^{\ast}}$ from Proposition \ref{prop:kernelproperties} equals
        \begin{equation}
            \begin{split}
              &k^{+}(s,x,y)=k_{x_{0}}(s,x,y)+\int_{0}^{s}\int_{\IR}k_{x_{0}}(s-w,x,z)(A(z)-A(x_{0}))\\
             &\qquad \qquad \qquad \cdot (-\p_{z}+A(z))k^{+}(w,z,y)\Id z~\Id w \\
             &+\int_{0}^{s}\int_{\IR}(\p_{x}+A(x_{0}))k_{x_{0}}(s-w,x,z)(A(z)-A(x_{0}))\\
             &\qquad \qquad \qquad \cdot k^{+}(w,z,y)\Id z~\Id w.   
            \end{split}
        \end{equation}
        Now let $c>1$, $x_{0}=y=x$, $\phi\in H$, and $\psi\in\h^{\alpha}$ then by Proposition \ref{prop:kernelproperties}, and because the graph norms of $\langle A(x_{0})\rangle^{\sigma}$ are uniformly equivalent to $\h^{\sigma}$, $\sigma\in[0,\alpha]$, \begin{equation}\label{eq:thm:limitatinfinity:2}
            \begin{split}
       &\Bigl|
        \bigl\langle
            A(x)k^{+}(s,x,x)\phi - A(x)k_{x}(s,x,x)\phi,
            \psi
        \bigr\rangle_{H}
    \Bigr|
    \\
    &\leq C_{s}\int_{0}^{s}\int_{\IR} q_{s-w}(x-z)
    \\
    &\qquad \cdot
        \Bigl|\Bigl\langle
            \langle A_{-}\rangle^{1/2}
            (-\p_{z}+A(z))k^{+}(w,z,x)\phi,
   \\
    &
            \langle A_{-}\rangle^{-1/2}
            \bigl(A(z)-A(x)\bigr)
            \langle A_{-}\rangle^{1/2-\alpha}
            \Bigl(
                \langle A_{-}\rangle^{\alpha-1/2}
                \langle A(x)\rangle^{1/2-\alpha}
            \Bigr)
   \\
    &
            \cdot A(x)\langle A(x)\rangle^{-1/2}
            e^{-(s-w)A(x)^2}\langle A(x)\rangle^{\alpha}\psi
        \Bigr\rangle_{H}\Bigr|
        \,\Id z\,\Id w
   \\
    &\quad + C_{s}\int_{0}^{s}\int_{\IR}
        \frac{|x-z|}{2(s-w)}\,q_{s-w}(x-z)
   \\
    &\qquad \cdot
        \Bigl|\Bigl\langle
            \langle A_{-}\rangle^{1/2}k^{+}(w,z,x)\phi,
   \\
    &\hspace{5em}
            \langle A_{-}\rangle^{-1/2}
            \bigl(A(z)-A(x)\bigr)
            \langle A_{-}\rangle^{1/2-\alpha}
            \Bigl(
                \langle A_{-}\rangle^{\alpha-1/2}
                \langle A(x)\rangle^{1/2-\alpha}
            \Bigr)
   \\
    &
            \cdot A(x)\langle A(x)\rangle^{-1/2}
            e^{-(s-w)A(x)^2}\langle A(x)\rangle^{\alpha}\psi
        \Bigr\rangle_{H}\Bigr|
        \,\Id z\,\Id w
    \\
    &\quad + C_{s}\int_{0}^{s}\int_{\IR} q_{s-w}(x-z)
    \\
    &\qquad \cdot
        \Bigl|\Bigl\langle
            \langle A_{-}\rangle^{1/2}k^{+}(w,z,x)\phi,
    \\
    &
            \langle A_{-}\rangle^{-1/2}
            \bigl(A(z)-A(x)\bigr)
            \langle A_{-}\rangle^{1/2-\alpha}
            \Bigl(
                \langle A_{-}\rangle^{\alpha-1/2}
                \langle A(x)\rangle^{1/2-\alpha}
            \Bigr)
   \\
    &
            {}\cdot A(x)^2\langle A(x)\rangle^{-1/2}
            e^{-(s-w)A(x)^2}\langle A(x)\rangle^{\alpha}\psi
        \Bigr\rangle_{H}\Bigr|
        \,\Id z\,\Id w
   \\
    &\leq C_{s}'\norm{\phi}_{H}\norm{\psi}_{\h^{\alpha}}
        \int_{0}^{s}\int_{\IR}
        \bigl(1+(s-w)^{-3/4}\bigr)
        \bigl(1+w^{-3/4}\bigr)
        q_{c(s-w)}(v)\,q_{cw}(v)
    \\
    &\qquad \cdot
        \norm{
            \langle A_{-}\rangle^{-1/2}
            \bigl(A(x+v)-A(x)\bigr)
            \langle A_{-}\rangle^{1/2-\alpha}
        }_{B(H)}
        \,\Id v\,\Id w .             
            \end{split}
        \end{equation}
        We may apply the dominated convergence theorem because $\langle A_{-}\rangle^{-\frac{1}{2}}A'\langle A_{-}\rangle^{\frac{1}{2}-\alpha}\in L^1(\IR,S^{1}(H))\subset L^1(\IR,B(H))$, and for all $v\in\IR$,    
\begin{equation}\label{eq:thm:limitatinfinity:1}
\begin{split}
        &\lim_{x\to\pm\infty}\norm{\langle A_{-}\rangle^{-\frac{1}{2}}(A(x+v)-A(x))\langle A_{-}\rangle^{\frac{1}{2}-\alpha}}_{B(H)}  \\
&\leq\lim_{x\to\pm\infty}\int_{x}^{x+v}\norm{\langle A_{-}\rangle^{-\frac{1}{2}}A'(z)\langle A_{-}\rangle^{\frac{1}{2}-\alpha}}_{S^{1}(H)}\Id z=0, 
     \end{split}
 \end{equation}       
        and infer that
        \begin{align}
        \lim_{x\to\pm\infty}\left|\left\langle A(x)k^{+}(s,x,x)\phi-A(x)k_{x}(s,x,x)\phi,\psi\right\rangle_{H}\right|=0,
        \end{align}
        which implies
        \begin{align}\label{eq:thm:limitatinfinity:4}
            \lim_{x\to\pm\infty}\langle A(x)k^{+}(s,x,x)\phi,\psi\rangle_{H}=&\lim_{x\to\pm\infty}\langle A(x)k_{x}(s,x,x)\phi,\psi\rangle_{H} \nonumber \\
            =&(4\pi s)^{-\frac{1}{2}}\lim_{x\to\pm\infty}\langle A(x)e^{-sA(x)^2} \phi,\psi\rangle_{H} \\
            =&(4\pi s)^{-\frac{1}{2}}\langle A_{\pm}e^{-sA_{\pm}^2} \phi,\psi\rangle_{H}. \nonumber
        \end{align}
        Analogously for $\phi\in H$, and $\psi\in\h^{\alpha}$ we have
        \begin{equation}
            \begin{split}
        &\bigl\langle \p_{2}k^{+}(s,x,x)\phi,\psi \bigr\rangle_{H}
    \\
    &= \bigl\langle \p_{2}k_{x}(s,x,x)\phi,\psi \bigr\rangle_{H}
   \\
    &\quad + \int_{0}^{s}\int_{\IR} \p_{x}q_{s-w}(x-z)
    \\
    &\qquad \cdot \Bigl\langle
        (-\p_{z}+A(z))k^{+}(w,z,x)\phi,\,
        \bigl(A(z)-A(x)\bigr)e^{-(s-w)A(x)^2}\psi
        \Bigr\rangle_{H}
        \,\Id z\,\Id w
    \\
    &\quad + \int_{0}^{s}\int_{\IR} \p_{x}q_{s-w}(x-z) \\
        & \qquad \qquad \cdot \frac{\Id}{\Id z}
        \Bigl\langle
            k^{+}(w,z,x)\phi,\,
            \bigl(A(z)-A(x)\bigr)e^{-(s-w)A(x)^2}\psi
        \Bigr\rangle_{H}
        \,\Id z\,\Id w
   \\
    &\quad + \int_{0}^{s}\int_{\IR} q_{s-w}(x-z) \\
    &\qquad \qquad  \cdot  \frac{\Id}{\Id z}
        \Bigl\langle
            \bigl(A(z)-A(x)\bigr)k^{+}(w,z,x)\phi,\,
            A(x)e^{-(s-w)A(x)^2}\psi
        \Bigr\rangle_{H}
        \,\Id z\,\Id w
    \\
    &= \bigl\langle \p_{2}k_{x}(s,x,x)\phi,\psi \bigr\rangle_{H}
   \\
    &\quad + \int_{0}^{s}\int_{\IR} \p_{x}q_{s-w}(x-z)
        \Bigl\langle
            \langle A_{-}\rangle^{1/2}
            (-\p_{z}+A(z))k^{+}(w,z,x)\phi,
    \\
    &
            \langle A_{-}\rangle^{-1/2}
            \bigl(A(z)-A(x)\bigr)
            \langle A_{-}\rangle^{1/2-\alpha}
   \\
    &
            \cdot \langle A_{-}\rangle^{\alpha-1/2}
            \langle A(x)\rangle^{1/2-\alpha}
            e^{-(s-w)A(x)^2}
            \langle A(x)\rangle^{\alpha-1/2}\psi
        \Bigr\rangle_{H}
        \,\Id z\,\Id w
   \\
    &\quad + \int_{0}^{s}\int_{\IR} \p_{x}q_{s-w}(x-z)
        \Biggl(
        \Bigl\langle
            \langle A_{-}\rangle^{1/2}
            \p_{z}k^{+}(w,z,y)\phi,
    \\
    &
            \langle A_{-}\rangle^{-1/2}
            \bigl(A(z)-A(x)\bigr)
            \langle A_{-}\rangle^{1/2-\alpha}
   \\
    &
           \cdot \langle A_{-}\rangle^{\alpha-1/2}
            \langle A(x)\rangle^{1/2-\alpha}
            e^{-(s-w)A(x)^2}
            \langle A(x)\rangle^{\alpha-1/2}\psi
        \Bigr\rangle_{H}
    \\
    &\qquad\quad + \Bigl\langle
            \langle A_{-}\rangle^{1/2}k^{+}(w,z,y)\phi,
            \langle A_{-}\rangle^{-1/2}
            A'(z)
            \langle A_{-}\rangle^{1/2-\alpha}
   \\
    &
            \cdot \langle A_{-}\rangle^{\alpha-1/2}
            \langle A(x)\rangle^{1/2-\alpha}
            A(x)\langle A(x)\rangle^{-1/2}
    \\
    &
            \cdot e^{-(s-w)A(x)^2}
            \langle A(x)\rangle^{\alpha}\psi
        \Bigr\rangle_{H}
        \Biggr)
        \,\Id z\,\Id w
    \\
    &\quad + \int_{0}^{s}\int_{\IR} q_{s-w}(x-z)
        \Biggl(
        \Bigl\langle
            \langle A_{-}\rangle^{1/2}
            \p_{z}k^{+}(w,z,x)\phi,
   \\
    &
            \langle A_{-}\rangle^{-1/2}
            \bigl(A(z)-A(x)\bigr)
            \langle A_{-}\rangle^{1/2-\alpha}
   \\
    &
            {}\cdot \langle A_{-}\rangle^{\alpha-1/2}
            \langle A(x)\rangle^{1/2-\alpha}
            A(x)\langle A(x)\rangle^{-1/2}
   e^{-(s-w)A(x)^2}
            \langle A(x)\rangle^{\alpha}\psi
        \Bigr\rangle_{H}
    \\
    &\qquad\quad + \Bigl\langle
            \langle A_{-}\rangle^{1/2}k^{+}(w,z,x)\phi,
            \langle A_{-}\rangle^{-1/2}
            A'(z)
            \langle A_{-}\rangle^{1/2-\alpha}
   \\
    &
            {}\cdot \langle A_{-}\rangle^{\alpha-1/2}
            \langle A(x)\rangle^{1/2-\alpha}
            A(x)\langle A(x)\rangle^{-1/2}
    \\
    &
            \cdot e^{-(s-w)A(x)^2}
            \langle A(x)\rangle^{\alpha}\psi
        \Bigr\rangle_{H}
        \Biggr)
        \,\Id z\,\Id w,            
            \end{split}
        \end{equation}
        which gives by Proposition \ref{prop:kernelproperties} for $c>1$, and because the graph norms of $\langle A(x)\rangle^{\sigma}$ are uniformly equivalent to $\h^{\sigma}$, $\sigma\in[0,\alpha]$,
        \begin{equation}\label{eq:thm:limitatinfinity:3}
            \begin{split}
        &\Bigl|
        \bigl\langle
            \p_{2}k^{+}(s,x,x)\phi - \p_{2}k_{x}(s,x,x)\phi,\,
            \psi
        \bigr\rangle_{H}
    \Bigr|
   \\
    \leq& C_{s}\norm{\phi}_{H}\norm{\psi}_{\h^{\alpha}}
        \int_{0}^{s}\int_{\IR}
        \bigl(1+(s-w)^{-3/4}\bigr)
        \bigl(1+w^{-3/4}\bigr)
        q_{c(s-w)}(v)\,q_{cw}(v)
    \\
    &\qquad \cdot
        \Biggl(
            \norm{
                \langle A_{-}\rangle^{-1/2}
                A'(x+v)
                \langle A_{-}\rangle^{1/2-\alpha}
            }_{B(H)}
    \\
    &\hspace{5em}
            {}+ \norm{
                \langle A_{-}\rangle^{-1/2}
                \bigl(A(x+v)-A(x)\bigr)
                \langle A_{-}\rangle^{1/2-\alpha}
            }_{B(H)}
        \Biggr)
        \,\Id v\,\Id w.         
        \end{split}
        \end{equation}
         We may apply the dominated convergence theorem because $\langle A_{-}\rangle^{-\frac{1}{2}}A'\langle A_{-}\rangle^{\frac{1}{2}-\alpha}\in L^1(\IR,S^{1}(H))\subset L^1(\IR,B(H))$, and due to convolution,
         \begin{equation}
         \langle A_{-}\rangle^{-\frac{1}{2}}A'\langle A_{-}\rangle^{\frac{1}{2}-\alpha}\in C_{0}(\IR,S^{1}(H))\subset C_{0}(\IR,B(H)),   
         \end{equation}
         and so for all $v\in\IR$ we have \eqref{eq:thm:limitatinfinity:1}, and
        \begin{align}
            \lim_{x\to\pm\infty}\norm{\langle A_{-}\rangle^{-\frac{1}{2}}A'(x+v)\langle A_{-}\rangle^{\frac{1}{2}-\alpha}}_{B(H)}=0,
        \end{align}
        hence we infer that
        \begin{align}
            \lim_{x\to\pm\infty}\left|\left\langle \p_{2}k^{+}(s,x,x)\phi-\p_{2}k_{x}(s,x,x)\phi,\psi\right\rangle_{H}\right|=0,
        \end{align}
        which implies
        \begin{align}
            \lim_{x\to\pm\infty}\langle \p_{2}k^{+}(s,x,x)\phi,\psi\rangle_{H}=\lim_{x\to\pm\infty}\langle \p_{2}k_{x}(s,x,x)\phi,\psi\rangle_{H}=0.
        \end{align}
        In total we conclude that
        \begin{align}
            \int_{\IR} \langle p_{s}(x,x)\phi,\psi\rangle_{H}\Id x=(4\pi s)^{-\frac{1}{2}}\langle A_{+}e^{-sA_{+}^{2}}\phi- A_{-}e^{-sA_{-}^{2}}\phi,\psi\rangle_{H},
        \end{align}
        which finishes the proof.
    \end{proof}

\subsection{Passage to the limit in the approximation scheme}

    We now let $A$ satisfies Hypothesis \ref{hyp:mainhyp}, and for $m,n\in\IN$ we consider  operator functions of the form
\begin{align}
    A_{j;m}:=(\delta_{m}\ast A)_{j}^{\epsilon_{m}},~ A_{j,n;m}:=(\delta_{m}\ast A)_{j,n}^{\epsilon_{m}},
\end{align}
where $\epsilon_{m}>0$ is sufficiently small and $j=0,\ldots,N_{\epsilon_{m}}$. We fix $m$ and denote $P_{n,j}:=\one_{[-n,n]}\left((\delta_{m}\ast A)(b_{j-1}^{\epsilon_{m}})\right)$, $j=0,\ldots, N_{\epsilon_{m}}$, $n\in\IN$.

    \begin{lem}\label{lem:incrementaltracefomula}
        Let $t>0$. Then
        \begin{equation}
            \begin{split}
           &\Tr_{L^2(\IR,H)}\left(X_{t}(A_{j,n;m})-X_{t}(A_{j-1;m})\right)\\
           =&\frac{t^{\frac{1}{2}}}{\pi^{\frac{1}{2}}}\tr_{H}\int_{0}^{1}e^{-\frac{t}{2}\widetilde{A}_{j,n;m}(u)^2}Q_{j,n;m}e^{-\frac{t}{2}\widetilde{A}_{j,n;m}(u)^2}\Id u,     
            \end{split}
        \end{equation}
        where the argument of the right hand side is a $S^1(H)$-Bochner integral with
        \begin{align}
            Q_{j,n;m}=P_{n,j}\left((\delta_{m}\ast A)(b_{j}^{\epsilon_{m}})-(\delta_{m}\ast A)(b_{j-1}^{\epsilon_{m}})\right)P_{n,j},
        \end{align}
        and the affine self-adjoint operator valued function $ \widetilde{A}_{j,n;m}$ is given by
        \begin{align}
            \widetilde{A}_{j,n;m}(u)=(\delta_{m}\ast A)(b_{j-1}^{\epsilon_{m}})+uQ_{j,n;m},~u\in[0,1].
        \end{align}
    \end{lem}

    \begin{proof}
        We recall from Lemma \ref{lem:partitionapproxuniform} that with $b_{j}:=b_{j}^{\epsilon_{m}}$,
        \begin{equation}
            \begin{aligned}
          (A_{j,n;m})_{-}&=(A_{j-1;m})_{-}=A_{-},~\\
            (A_{j-1;m})_{+}&=(\delta_{m}\ast A)(b_{j-1}),\\
            (A_{j,n;m})_{+}&=(\delta_{m}\ast A)(b_{j-1})+P_{n,j}\left((\delta_{m}\ast A)(b_{j})-(\delta_{m}\ast A)(b_{j-1})\right)P_{n,j}.   
        \end{aligned}
        \end{equation}
        Denote $f_{s}(z):=ze^{-sz^2}$, $s>0$, $z\in\IR$. Then Theorem \ref{thm:limitatinfinity} gives for $t>\eta>0$,
        \begin{equation}
            \begin{aligned}
          &\Tr_{L^2(\IR,H)}\left(X_{t}(A_{j,n;m})-X_{\eta}(A_{j,n;m})-X_{t}(A_{j-1;m})+X_{\eta}(A_{j-1;m})\right)\\
          =&\tr_{H}\left(\int_{\eta}^{t}(4\pi s)^{-\frac{1}{2}}\left(f_{s}\left((A_{j,n;m})_{+}\right)-f_{s}\left((A_{j-1;m})_{+}\right)\right)\Id s\right).      
            \end{aligned}
        \end{equation}
        We introduce the affine operator function
        \begin{equation}
            \begin{split}
            \widetilde{A}(u):=&(\delta_{m}\ast A)(b_{j-1})+uP_{n,j}\left((\delta_{m}\ast A)(b_{j})-(\delta_{m}\ast A)(b_{j-1})\right)P_{n,j},\\
            \dom \widetilde{A}(u)=&\h,~u\in[0,1],     
            \end{split}
        \end{equation}
        which consist of self-adjoint operators in $H$, because 
     \begin{equation}
Q_{j,n}:=P_{n,j}\left((\delta_{m}\ast A)(b_{j})-(\delta_{m}\ast A)(b_{j-1})\right)P_{n,j},
   \end{equation}  
   are self-adjoint trace-class operators and $(\delta_{m}\ast A)(b_{j-1})$ is self-adjoint by Lemma \ref{lem:partitionapproxuniform}. We also have $\dom\widetilde{A}(u)^2=\dom \left((\delta_{m}\ast A)(b_{j-1})\right)^2$ because $P_{n,j}$ commutes with $(\delta_{m}\ast A)(b_{j-1})$, which makes $\widetilde{A}(u)^2$ a trace-class perturbation of $\left((\delta_{m}\ast A)(b_{j-1})\right)^2$. 
   Moreover, $P_{n,j}$ commutes with $\widetilde{A}(u)$ on $\h$. \\
 Duhamel's principle implies for $\phi\in\dom \left((\delta_{m}\ast A)(b_{j-1})\right)^2$, that for $h\neq 0$,
 \begin{equation}
     \begin{split}
       & h^{-1}\left(e^{-s\widetilde{A}(u+h)^2}-e^{-s\widetilde{A}(u)^2}\right)\phi\\
        =&-\int_{0}^{s}e^{-r\widetilde{A}(u+h)^2}\left[h^{-1}(\widetilde{A}(u+h)^2-\widetilde{A}(u)^2)\right]e^{-(s-r)\widetilde{A}(u)^2}\phi\Id r.  
     \end{split}
 \end{equation}
        By density of $\dom \left((\delta_{m}\ast A)(b_{j-1})\right)^2$ in $H$ and the fact that $\widetilde{A}(u)$ is an affine function of bounded perturbations, $u\mapsto e^{-s\widetilde{A}(u)^2}\phi$ is differentiable for $\phi\in H$ with derivative
        \begin{align}
            \p_{u}e^{-s\widetilde{A}(u)^2}=-\int_{0}^{s}e^{-r\widetilde{A}(u)^2}C(u)e^{-(s-r)\widetilde{A}(u)^2}\Id r,
        \end{align}
        where $C(u)=\widetilde{A}(u)Q_{j,n}+\overline{Q_{j,n}\widetilde{A}(u)}\in S^{1}(H)$. \\
    Thus, together with Leibniz rule we have 
    \begin{equation}
        \begin{split}
       &f_{s}\left((A_{j,n;m})_{+}\right)-f_{s}\left((A_{j-1;m})_{+}\right)=\int_{0}^{1}\p_{u}f_{s}(\widetilde{A}(u))\Id u\\
            =&-\int_{0}^{1}\int_{0}^{\frac{s}{2}}e^{-r\widetilde{A}(u)^2}C(u)f_{s-r}(\widetilde{A}(u))\Id r~\Id u\\
            & \qquad+\int_{0}^{1}e^{-\frac{s}{2}\widetilde{A}(u)^2}Q_{j,n}e^{-\frac{s}{2}\widetilde{A}(u)^2}\Id u\\
            &-\int_{0}^{1}\int_{0}^{\frac{s}{2}}f_{\frac{s}{2}+r}(\widetilde{A}(u))C(u)e^{-\left(\frac{s}{2}-r\right)\widetilde{A}(u)^2}\Id r~\Id u,     
        \end{split}
    \end{equation}
        where all integrals are $S^1(H)$-Bochner integrals. Because $Q_{n,j}$ is trace-class, commuting the operators under the trace gives
        \begin{equation}
            \begin{split}
&\tr_{H}\left(f_{s}\left((A_{j,n;m})_{+}\right)-f_{s}\left((A_{j-1;m})_{+}\right)\right)\\
=&\tr_{H}\int_{0}^{1}e^{-\frac{s}{2}\widetilde{A}(u)^2}Q_{j,n}\left(1-2s\widetilde{A}(u)^{2}\right)e^{-\frac{s}{2}\widetilde{A}(u)^2}\Id u\\
            =&\tr_{H}(1+2s\p_{s})\int_{0}^{1}e^{-\frac{s}{2}\widetilde{A}(u)^2}Q_{j,n}e^{-\frac{s}{2}\widetilde{A}(u)^2}\Id u,       \end{split}
        \end{equation}
        and so
        \begin{equation}\label{eq:lem:incrementaltracefomula:1}
            \begin{split}
        &\Tr_{L^2(\IR,H)}\left(X_{t}(A_{j,n;m})-X_{\eta}(A_{j,n;m})-X_{t}(A_{j-1;m})+X_{\eta}(A_{j-1;m})\right)\\
            =&\tr_{H}\left(\int_{\eta}^{t}(4\pi s)^{-\frac{1}{2}}(1+2s\p_{s})\int_{0}^{1}e^{-\frac{s}{2}\widetilde{A}(u)^2}Q_{j,n}e^{-\frac{s}{2}\widetilde{A}(u)^2}\Id u~\Id s\right)\\
            =&\pi^{-\frac{1}{2}}\left[s^{\frac{1}{2}}\tr_{H}\int_{0}^{1}e^{-\frac{s}{2}\widetilde{A}(u)^2}Q_{j,n}e^{-\frac{s}{2}\widetilde{A}(u)^2}\Id u\right]_{s=\eta}^{s=t}.       
            \end{split}
        \end{equation}
        Because $Q_{j,n}$ is trace-class, if we let $\eta\searrow 0$ the factor $\eta^{\frac{1}{2}}$ forces the argument of the trace of the right hand side to converge to
        \begin{align}
            \frac{t^{\frac{1}{2}}}{\pi^{\frac{1}{2}}}\int_{0}^{1}e^{-\frac{t}{2}\widetilde{A}(u)^2}Q_{j,n}e^{-\frac{t}{2}\widetilde{A}(u)^2}\Id u.
        \end{align}
        Theorem \ref{thm:vanishatzero} applied to the left hand side of \eqref{eq:lem:incrementaltracefomula:1} then gives for $t>0$,
        \begin{equation}
            \begin{split}
         & \Tr_{L^2(\IR,H)}\left(X_{t}(A_{j,n;m})-X_{t}(A_{j-1;m})\right)\\
         =&\frac{t^{\frac{1}{2}}}{\pi^{\frac{1}{2}}}\tr_{H}\int_{0}^{1}e^{-\frac{t}{2}\widetilde{A}(u)^2}Q_{j,n}e^{-\frac{t}{2}\widetilde{A}(u)^2}\Id u.     
            \end{split}
        \end{equation}
    
    \end{proof}

    We now apply Theorem \ref{thm:traceclassconvergence}.

    \begin{lem}\label{lem:incrementaltracefomula2}
        Let $t>0$. Then
        \begin{equation}\label{eq:lem:incrementaltracefomula2:1}
            \begin{split}
            &\Tr_{L^2(\IR,H)}\left(X_{t}(A_{j;m})-X_{t}(A_{j-1;m})\right)\\
                =&\frac{t^{\frac{1}{2}}}{\pi^{\frac{1}{2}}}\tr_{H}\int_{0}^{1}e^{-\frac{t}{2}\widetilde{A}_{j;m}(u)^2}Q_{j;m}e^{-\frac{t}{2}\widetilde{A}_{j;m}(u)^2}\Id u, 
            \end{split}
        \end{equation}
        where the argument of the right hand side is a $S^1(H)$-Bochner integral with
        \begin{align}
            Q_{j;m}=(\delta_{m}\ast A)(b_{j}^{\epsilon_{m}})-(\delta_{m}\ast A)(b_{j-1}^{\epsilon_{m}}),
        \end{align}
        and the affine self-adjoint operator valued function
        \begin{align}
            \widetilde{A}_{j;m}(u)=(\delta_{m}\ast A)(b_{j-1}^{\epsilon_{m}})+uQ_{j;m},~u\in[0,1].
        \end{align}
    \end{lem}

   \begin{proof}
       We continue from Lemma \ref{lem:incrementaltracefomula} by applying Theorem \ref{thm:traceclassconvergence} to the left hand side. For the right hand side we write for $u\in[0,1]$,
       \begin{equation}
      e^{-\frac{t}{2}\widetilde{A}_{j,n;m}(u)^2}Q_{j,n;m}e^{-\frac{t}{2}\widetilde{A}_{j,n;m}(u)^2}=R_{n}S_{n}T_{n}^{\ast},     
       \end{equation}
       where
       \begin{align}
        R_{n}&=\overline{e^{-\frac{t}{2}\widetilde{A}_{j,n;m}(u)^2}\left\langle (\delta_{m}\ast A)(b_{j-1}^{\epsilon_{m}})\right\rangle^{\frac{1}{2}}},\\
           S_{n}&=P_{n,j}\left(\left\langle (\delta_{m}\ast A)(b_{j-1}^{\epsilon_{m}})\right\rangle^{-\frac{1}{2}}Q_{j;m}\left\langle (\delta_{m}\ast A)(b_{j-1}^{\epsilon_{m}})\right\rangle^{\frac{1}{2}-\alpha}\right)P_{n,j},\\
           T_{n}&=\overline{e^{-\frac{t}{2}\widetilde{A}_{j,n;m}(u)^2}\left\langle (\delta_{m}\ast A)(b_{j-1}^{\epsilon_{m}})\right\rangle^{\alpha-\frac{1}{2}}}.
       \end{align}
       In order to apply Lemma \ref{lem:traceconvergence}, we need to show that
      \begin{align}
\slim_{n\to\infty}R_{n}&=R=\overline{e^{-\frac{t}{2}\widetilde{A}_{j;m}(u)^2}\left\langle (\delta_{m}\ast A)(b_{j-1}^{\epsilon_{m}})\right\rangle^{\frac{1}{2}}},\\
          \slim_{n\to\infty}T_{n}&=T=\overline{e^{-\frac{t}{2}\widetilde{A}_{j;m}(u)^2}\left\langle (\delta_{m}\ast A)(b_{j-1}^{\epsilon_{m}})\right\rangle^{\alpha-\frac{1}{2}}},\\
          \operatorname{tr-lim}_{n\to\infty}S_{n}&=S=\left\langle (\delta_{m}\ast A)(b_{j-1}^{\epsilon_{m}})\right\rangle^{-\frac{1}{2}}Q_{j;m}\left\langle (\delta_{m}\ast A)(b_{j-1}^{\epsilon_{m}})\right\rangle^{\frac{1}{2}-\alpha}.
      \end{align}
      For the SOT limits we first note the fact that the graph norm of $\langle\widetilde{A}_{j,n;m}(u)\rangle^{\sigma}$ is $u,n$-uniformly equivalent to $\h^{\sigma}$ for $\sigma\in[0,\alpha]$, which is also uniformly equivalent to the graph norm of $\left\langle (\delta_{m}\ast A)(b_{j-1}^{\epsilon_{m}})\right\rangle^{\sigma}$. Both norm equivalences follow from the proof of Lemma \ref{lem:partitionapproxuniform}, where in the case of $\widetilde{A}_{j,n;m}(u)$ we additionally add that
      \begin{align}
          \widetilde{A}_{j,n;m}(u)-(\delta_{m}\ast A)(b_{j-1}^{\epsilon_{m}})=u\left(A_{j,n;m}(b_{j}^{\epsilon_{m}})-(\delta_{m}\ast A)(b_{j-1}^{\epsilon_{m}})\right),
      \end{align}
      and $A_{j,n;m}(b_{j}^{\epsilon_{m}})-(\delta_{m}\ast A)(b_{j-1}^{\epsilon_{m}})$ can be estimated via \eqref{eq:lem:partitionapproxuniform:2}, which gives the uniform graph norm equivalence. Hence both $R_{n}$ and $T_{n}$ are uniformly bounded in operator norm, and it suffices to show strong operator convergence on a dense subset of $H$, which means it suffices in both cases to show that $e^{-\frac{t}{2}\widetilde{A}_{j,n;m}(u)^2}$ converges in SOT to $e^{-\frac{t}{2}\widetilde{A}_{j;m}(u)^2}$. According to Lemma \ref{lem:sotconvergence} it suffices to check that for $\phi\in\h$,
      \begin{align}
          \lim_{n\to\infty}\widetilde{A}_{j,n;m}(u)\phi=\widetilde{A}_{j;m}(u)\phi.
      \end{align}
      Indeed, because $P_{n,j}$ converges in SOT of $H$ and $\h$ to the respective identity, it follows that
      \begin{equation}
          \begin{split}
           &\widetilde{A}_{j,n;m}(u)\phi\\
           =&(\delta_{m}\ast A)(b_{j-1}^{\epsilon_{m}})\phi+uP_{n,j}\left((\delta_{m}\ast A)(b_{j}^{\epsilon_{m}})-(\delta_{m}\ast A)(b_{j-1}^{\epsilon_{m}})\right)P_{n,j}\phi\\
          &\xrightarrow{n\to\infty}(\delta_{m}\ast A)(b_{j-1}^{\epsilon_{m}})\phi+u\left((\delta_{m}\ast A)(b_{j}^{\epsilon_{m}})-(\delta_{m}\ast A)(b_{j-1}^{\epsilon_{m}})\right)\phi\\
          &\qquad \quad =\widetilde{A}_{j;m}(u)\phi.    
          \end{split}
      \end{equation}
      For the convergence in trace norm of $S_{n}$, we note that $S\in S^1(H)$, because the graph norm of $\left\langle (\delta_{m}\ast A)(b_{j-1}^{\epsilon_{m}})\right\rangle^{\sigma}$ is equivalent to $\h^{\sigma}$, $\sigma\in[0,\alpha]$, and thus
      \begin{equation}
          \begin{split}
         \norm{S}_{S^1(H)}&\leq C\norm{\langle A_{-}\rangle^{-\frac{1}{2}}Q_{j;m}\langle A_{-}\rangle^{\frac{1}{2}-\alpha}}_{S^{1}(H)}\\
         &\leq C\int_{b_{j-1}^{\epsilon_{m}}}^{b_{j}^{\epsilon_{m}}}\norm{\langle A_{-}\rangle^{-\frac{1}{2}}(\delta_{m}\ast A)'(z)\langle A_{-}\rangle^{\frac{1}{2}-\alpha}}_{S^1(H)}\Id z\\
         &\leq C\tau_{\alpha}(A)<\infty.
         \end{split}
      \end{equation}
      Since $S_{n}=P_{n,j}SP_{n,j}$, the trace norm convergence of $S_{n}$ to $S$ follows again from Lemma \ref{lem:traceconvergence}. \\
      Finally, because we showed that the involved convergences hold uniformly in $u$, the dominated convergence theorem allows us to conclude the claim.
   \end{proof}

   We are ready to state the main theorem of this paper, the principal trace formula.

  \begin{thm}\label{thm:finaltheorem}
      There exists $\alpha$-controlled $\epsilon>0$, and $N_{\epsilon}\in\IN$ and monotonously increasing $b_{j}^{\epsilon}\in\IR\cup\{\pm\infty\}$ with $b_{0}^{\epsilon}=-\infty$ and $b_{N_{\epsilon}}^{\epsilon}=+\infty$ such that for $t>0$,
        \begin{align}
            \Tr_{L^2(\IR,H)}X_{t}(A)=\frac{t^{\frac{1}{2}}}{\pi^{\frac{1}{2}}}\sum_{j=1}^{N_{\epsilon}}\tr_{H}\int_{0}^{1}e^{-\frac{t}{2}\widetilde{A}_{j}(u)^2}Q_{j}e^{-\frac{t}{2}\widetilde{A}_{j}(u)^2}\Id u,
        \end{align}
        where the integral on the right hand side is a $S^1(H)$-Bochner integral with
        \begin{align}
            Q_{j}=A(b_{j}^{\epsilon})-A(b_{j-1}^{\epsilon}),
        \end{align}
        and the affine self-adjoint operator valued function
        \begin{align}
            \widetilde{A}_{j}(u)=A(b_{j-1}^{\epsilon})+uQ_{j},~u\in[0,1].
        \end{align}
  \end{thm}

    \begin{proof}
        We recall that by definition
        \begin{align}
        \norm{(\delta_{m}\ast A)(x)-A(x)}_{B(\h^{s+1},\h^{s})}\leq\sup_{z\in\left(x-\frac{1}{m},x+\frac{1}{m}\right)}\norm{A(z)-A(x)}_{B(\h^{s+1},\h^{s})}.
    \end{align}
    Since $A$ is uniformly continuous on $\IR$ in the topology of $B(\h^{s+1},\h^{s})$ for $s\in\mathbb{S}$, for $\epsilon>0$ there exists $m_{0}\in\IN$ such that for $m\geq m_{0}$ and $s\in\mathbb{S}$, $x\in\IR$,
    \begin{align}
        \sup_{z\in\left(x-\frac{1}{m},x+\frac{1}{m}\right)}\norm{A(z)-A(x)}_{B(\h^{s+1},\h^{s})}\leq\frac{\epsilon}{3}.
    \end{align}
    It follows that if we cover $\IR$ by the intervals $I_{j}^{\frac{\epsilon}{3}}=(a_{j}^{\frac{\epsilon}{3}},b_{j}^{\frac{\epsilon}{3}})$ given in Lemma \ref{lem:partitiondef}, we obtain for $m\geq m_{0}$, $s\in\mathbb{S}$,
    \begin{equation}\label{eq:thm:finaltheorem:1}
        \begin{split}
          &\sup_{x,y\in I_{j}^{\frac{\epsilon}{3}}}\norm{(\delta_{m}\ast A)(x)-(\delta_{m}\ast A)(y)}_{B(\h^{s+1},\h^{s})}\\
          \leq&\frac{2\epsilon}{3}+\sup_{x,y\in I_{j}^{\frac{\epsilon}{3}}}\norm{A(x)-A(y)}_{B(\h^{s+1},\h^{s})}<\epsilon.     
        \end{split}
    \end{equation}
        In other words, we may uniformly choose $\epsilon_{m}=\frac{\epsilon}{3}$ and $b_{j}^{\epsilon_{m}}=b_{j}^{\frac{\epsilon}{3}}$.
  For the rest of the proof we rename $\frac{\epsilon}{3}$ to $\epsilon$. \\
Starting from Lemma \ref{lem:incrementaltracefomula2}, we show that both arguments of the traces of both sides of \eqref{eq:lem:incrementaltracefomula2:1} converge in the respective trace norms. For the left hand side, this follows from Theorem \ref{thm:traceclassconvergence}. For the right hand side, we proceed analogously to the proof of Lemma \ref{lem:incrementaltracefomula2}, and factorize
\begin{equation}
    e^{-\frac{t}{2}\widetilde{A}_{j;m}(u)^2}Q_{j;m}e^{-\frac{t}{2}\widetilde{A}_{j;m}(u)^2}=R_{m}S_{m}T_{m}^{\ast},
\end{equation}
where
\begin{equation}
    \begin{aligned}
           R_{m}&=\overline{e^{-\frac{t}{2}\widetilde{A}_{j;m}(u)^2}\left\langle A(b_{j-1}^{\epsilon})\right\rangle^{\frac{1}{2}}},\\
           S_{m}&=\left\langle A(b_{j-1}^{\epsilon})\right\rangle^{-\frac{1}{2}}Q_{j;m}\left\langle A(b_{j-1}^{\epsilon})\right\rangle^{\frac{1}{2}-\alpha},\\
           T_{m}&=\overline{e^{-\frac{t}{2}\widetilde{A}_{j;m}(u)^2}\left\langle A(b_{j-1}^{\epsilon})\right\rangle^{\alpha-\frac{1}{2}}}.
       \end{aligned}
\end{equation}
       In order to apply Lemma \ref{lem:traceconvergence}, we need to show that
       \begin{equation}
           \begin{aligned}
\slim_{m\to\infty}R_{m}&=R=\overline{e^{-\frac{t}{2}\widetilde{A}_{j}(u)^2}\left\langle A(b_{j-1}^{\epsilon})\right\rangle^{\frac{1}{2}}},\\
          \slim_{m\to\infty}T_{m}&=T=\overline{e^{-\frac{t}{2}\widetilde{A}_{j}(u)^2}\left\langle A(b_{j-1}^{\epsilon})\right\rangle^{\alpha-\frac{1}{2}}},\\
          \operatorname{tr-lim}_{m\to\infty}S_{m}&=S=\left\langle A(b_{j-1}^{\epsilon})\right\rangle^{-\frac{1}{2}}Q_{j}\left\langle A(b_{j-1}^{\epsilon})\right\rangle^{\frac{1}{2}-\alpha}.
      \end{aligned}
       \end{equation}
      For the SOT limits we first note the fact that the graph norm of $\langle\widetilde{A}_{j;m}(u)\rangle^{\sigma}$ is $u,m$-uniformly equivalent to $\h^{\sigma}$ for $\sigma\in[0,\alpha]$, which is also uniformly equivalent to the graph norm of $\left\langle A(b_{j-1}^{\epsilon})\right\rangle^{\sigma}$. Both norm equivalences follow from the proof of Lemma \ref{lem:partitionapproxuniform}, where in the case of $\widetilde{A}_{j,m}(u)$ we additionally add that
      \begin{equation}
          \begin{split}
         &\widetilde{A}_{j;m}(u)-A(b_{j-1}^{\epsilon})\\
         =&u\left((\delta_{m}\ast A)(b_{j}^{\epsilon})-(\delta_{m}\ast A)(b_{j-1}^{\epsilon})\right)+(\delta_{m}\ast A)(b_{j-1}^{\epsilon})-A(b_{j-1}^{\epsilon}),      
          \end{split}
      \end{equation}
      and the summands can be estimated via \eqref{eq:thm:finaltheorem:1}, and the graph norm equivalence of $\langle A(b_{j-1}^{\epsilon})\rangle^{\sigma}$ with $\h^{\sigma}$ for $\sigma\in[0,\alpha]$ after choosing $\epsilon>0$ small enough, which gives the $u,m$-uniform graph norm equivalence. Hence both $R_{m}$ and $T_{m}$ are uniformly bounded in operator norm, and it suffices to show strong operator convergence on a dense subset of $H$, which means it suffices in both cases to show that $e^{-\frac{t}{2}\widetilde{A}_{j;m}(u)^2}$ converges in SOT to $e^{-\frac{t}{2}\widetilde{A}_{j}(u)^2}$. According to Lemma \ref{lem:sotconvergence} it suffices to check that for $\phi\in\h$,
      \begin{align}
          \lim_{m\to\infty}\widetilde{A}_{j;m}(u)\phi=\widetilde{A}_{j}(u)\phi.
      \end{align}
      This is the case because $(\delta_{m}\ast A)(x)\phi\xrightarrow{m\to\infty}A(x)\phi$ for all $x\in\IR\cup\{\pm\infty\}$, which follows from the uniform continuity in $B(\h,H)$-norm of $A$. \\
      For the convergence in trace norm of $S_{m}$, because the graph norm of $\left\langle A(b_{j-1}^{\epsilon})\right\rangle^{\sigma}$ is equivalent to $\h^{\sigma}$, $\sigma\in[0,\alpha]$ we estimate
      \begin{equation}
          \begin{split}
          &\norm{S_{m}-S}_{S^1(H)}\\
          \leq& C\int_{b_{j-1}^{\epsilon}}^{b_{j}^{\epsilon}}\norm{\langle A_{-}\rangle^{-\frac{1}{2}}\left[(\delta_{m}\ast A')(z)-A'(z)\right]\langle A_{-}\rangle^{\frac{1}{2}-\alpha}}_{S^1(H)}\Id z\\
          \leq& C\tau_{\alpha}(\delta_{m}\ast A'-A')\xrightarrow{m\to\infty}0,      \end{split}
      \end{equation}
    where the last line follows from the fact that $\delta_{m}\ast f\xrightarrow{m\to\infty}f$ converges in $L^1(\IR)$-norm if $f\in L^1(\IR)$. \\
      Finally, because we showed that the involved convergences hold uniformly in $u$, the dominated convergence theorem allows us to conclude that
      \begin{align}
          \Tr_{L^2(\IR,H)}\left(X_{t}(A_{j}^{\epsilon})-X_{t}(A_{j-1}^{\epsilon})\right)=\frac{t^{\frac{1}{2}}}{\pi^{\frac{1}{2}}}\tr_{H}\int_{0}^{1}e^{-\frac{t}{2}\widetilde{A}_{j}(u)^2}Q_{j}e^{-\frac{t}{2}\widetilde{A}_{j}(u)^2}\Id u,
      \end{align}
      where the left hand side integral is a $S^1(H)$-Bochner integral. Summing over $j=1,\ldots,N_{\epsilon}$, we obtain
      \begin{align}
            \Tr_{L^2(\IR,H)}\left(X_{t}(A_{N_{\epsilon}}^{\epsilon})-X_{t}(A_{0}^{\epsilon})\right)=\frac{t^{\frac{1}{2}}}{\pi^{\frac{1}{2}}}\sum_{j=1}^{N_{\epsilon}}\tr_{H}\int_{0}^{1}e^{-\frac{t}{2}\widetilde{A}_{j}(u)^2}Q_{j}e^{-\frac{t}{2}\widetilde{A}_{j}(u)^2}\Id u.
        \end{align}
        Because $A_{N_{\epsilon}}^{\epsilon}\equiv A$ and $A_{0}^{\epsilon}\equiv A_{-}$, the claim follows from the fact that
        \begin{align}
            X_{t}(A_{-})=e^{-tH_{0}}-e^{-tH_{0}}=0.
        \end{align}
  \end{proof}

\subsection{Witten index and generalized spectral flow}

  An immediate consequence of the principal trace formula in Theorem \ref{thm:finaltheorem} is a generalized "Index=Spectral Flow"-Theorem. To that end we introduce the (semi-group regularized) Witten index and generalized spectral flow.

    \begin{defn}[\cite{GesSim}]\label{def:wittenindex}
        For $T$ a closed, linear, densely defined operator in a separable Hilbert space $X$. Suppose that for some $t_{0}>0$,
        \begin{align}\label{eq:defn:witten:1}
            e^{-t_{0}T^{\ast}T}-e^{-t_{0}TT^{\ast}}\in S^1(X).
        \end{align}
        Then
        \begin{align}
            X_{t}=e^{-tT^{\ast}T}-e^{-tTT^{\ast}}\in S^1(X),~t\geq t_{0},
        \end{align}
        and we define the (semi-group regularized) Witten index $\ind_{W}T$ of $T$,
        \begin{align}
            \ind_{W}T:=\lim_{t\to\infty}\Tr_{X}X_{t},
        \end{align}
        whenever the limit exists.
    \end{defn}

    \begin{rem}\label{rem:wittenindex}
        If \eqref{eq:defn:witten:1} holds for some $t_{0}>0$ and $T$ is Fredholm, then $\ind T=\ind_{W}T$, where $\ind T=\dim\ker T-\dim\ker T^{\ast}$ is the usual Fredholm index (cf. \cite{GesSim}).
    \end{rem}

    In analogy to \cite{CarLev1}[Definition 5.3.1] we introduce the following notion of generalized spectral flow. 
    
    \begin{defn}\label{defn:specflow}
        Let $A_{-}$ be a self-adjoint operator in a complex separable Hilbert space $H$. For $\alpha>1$ denote by $\Gamma_{\alpha}(A_{-})$ all self-adjoint operator functions $A$ which satisfy Hypothesis \ref{hyp:mainhyp} with model operator $A_{-}$ and parameter $\alpha$. Let $\epsilon(A)>0$, $N(A)\in\IN$ denote the $\alpha$-controlled $\epsilon>0$ respectively $N_{\epsilon}\in\IN$ from Theorem \ref{thm:finaltheorem}, and let $b_{j}(A)\in[-\infty,+\infty]$ denote the monotonously increasing $b_{j}^{\epsilon}$, $j=0,\ldots,N_{\epsilon}$ from Theorem \ref{thm:finaltheorem}. Then we define the generalized spectral flow $\operatorname{sf}(A)$ as
        \begin{align}\label{eq:defn:specflow:1}
            \operatorname{sf}(A):=\lim_{t\to\infty}\frac{t^{\frac{1}{2}}}{\pi^{\frac{1}{2}}}\sum_{j=1}^{N(A)}\tr_{H}\int_{0}^{1}e^{-\frac{t}{2}\widetilde{A}_{j}(u)^2}Q_{j}(A)e^{-\frac{t}{2}\widetilde{A}_{j}(u)^2}\Id u,
        \end{align}
        with
        \begin{align}
            Q_{j}(A)=A(b_{j}(A))-A(b_{j-1}(A)),
        \end{align}
        and the affine self-adjoint operator valued function
        \begin{align}
            \widetilde{A}_{j}(u)=A(b_{j-1}(A))+uQ_{j}(A),~u\in[0,1],
        \end{align}
        whenever the limit in \eqref{eq:defn:specflow:1} exists.
    \end{defn}

    \begin{rem}
        It is clear that this definition of generalized spectral flow is not yet phrased optimally, in so far as the conditions on the paths in the space $\Gamma_{\alpha}(A_{-})$ can probably be relaxed. However Definition \ref{defn:specflow} enables us to use this version of generalized spectral flow in the corresponding "Index=Spectral Flow"-theorem, below in Corollary \ref{cor:indexspecflow}.\\
        Corollary \ref{cor:indexspecflow} also implies that $\operatorname{sf}(A)$ is well-defined in the sense that another amenable choice of $\epsilon(A)$, $N(A)$ and $b_{j}(A)$, $j=1,\ldots,N-1$, gives the same value $\operatorname{sf}(A)$, because it equals the Witten index of $D=\p+A$.        
    \end{rem}

    \begin{rem}
        The threshold from above on the quantity $\epsilon(A)>0$ in Definition \ref{defn:specflow} can theoretically be tracked down, following all the estimates throughout this paper which lead to the statement that $\epsilon(A)>0$ is $\alpha$-controlled. This means there is a uniform finite set $\mathbb{S}\subset[0,\alpha-1]$ and there exist $\epsilon_{s}>0$ for all $s\in\mathbb{S}\backslash\IN_{0}$, such that $\epsilon(A)>0$ is a continuous function of $c(A)^{-1}$, $C(A)$, $z\geq 1$, $\sigma_{s,0}(A',z)$ with $s\in\mathbb{S}\cap\IN_{0}$ and $\sigma_{s,\epsilon_{s}}(A',z)$ with $s\in\mathbb{S}\backslash\IN_{0}$.

        We then choose the number $N(A)$ and the points $b_{j}(A)$ such that there is a covering of $\IR$ by $(a_{j}(A),b_{j}(A))_{j=1}^{N(A)}$ for some $a_{j}(A)\in (b_{j-1}(A),b_{j}(A))$, such that for all $s\in\mathbb{S}$, $j=1,\ldots, N(A)$,
        \begin{align}
            \sup_{x,y\in (a_{j}(A),b_{j}(A))}\norm{A(x)-A(y)}_{B(\dom \langle A_{-}\rangle ^{s+1},\langle A_{-}\rangle^{s})}<\epsilon(A).
        \end{align}
    \end{rem}

    A direct consequence of these definitions and the principal trace formula \ref{thm:finaltheorem} is the following Corollary, which gives a non-Fredholm version of the "Index=Spectral Flow theorem" for the path space defined in Definition \ref{defn:specflow}.

  \begin{cor}\label{cor:indexspecflow}
         Let $A_{-}$ be a self-adjoint operator in a complex separable Hilbert space $H$, let $\alpha>1$ and let $A\in\Gamma_{\alpha}(A_{-})$. Assume that $\operatorname{sf}(A)$ exists. Then $D=\p+A$ admits the Witten index
        \begin{align}
            \ind_{W} D=\operatorname{sf}(A).
        \end{align}
  \end{cor}

  An interesting question arises naturally in the context of classical Fredholm theory. It is known that $D$ can be Fredholm even if $A(x)$ is not Fredholm at each $x\in\IR$. A particularly simple example is to take the function $A(x)=(1-\phi(x))\one_{H}$ for infinite dimensional $H$, where $\phi\in C_{c}^{\infty}(\IR)$ and $\phi\equiv 1$ in some compact region $K$ of $\IR$. Then $A(x)$ is not Fredholm on $K$ but $D=\p+A$ is Fredholm (and even boundedly invertible). Clearly the trace class condition $\tau_{\alpha}(A')<\infty$ fails in this case, so $A$ does not satisfy Hypothesis \ref{hyp:mainhyp}.
  
  Are there examples of operator functions $A$ satisfying Hypothesis \ref{hyp:mainhyp} such that $A(x)$ is non-Fredholm at some $x\in\IR$, while $D=\p+A$ is Fredholm?
  
  We do not have a conclusive answer here, but we can show that in such a case all $A(x)$, $x\in\IR\cup\{\pm\infty\}$, need to be non-Fredholm.

  \begin{lem}
      Assume that $A$ satisfies Hypothesis \ref{hyp:mainhyp} and that $A(x)$ is Fredholm for some $x\in\IR\cup\{\pm\infty\}$. Then $A(x)$ is Fredholm for all $x\in\IR\cup\{\pm\infty\}$.
  \end{lem}

  \begin{proof}
        By the uniform equivalence of all graph norms, we may assume without loss of generality that $A_{-}$ is Fredholm. Let $x\in\IR\cup\{+\infty\}$. Assume that $A(x)$ is not Fredholm. Then $0\in\sigma_{ess}(A(x))$ and so there exists a sequence $(u_{n})_{n\in\IN}\subset\h$ such that for all $\phi\in H$,
        \begin{align}
            \norm{u_{n}}_{H}=1,~\langle u_{n},\phi\rangle_{H}\xrightarrow{n\to\infty}0,~\norm{A(x)u_{n}}_{H}\xrightarrow{n\to\infty}0.
        \end{align}
        Due to the equivalence of graph norms we see that
        \begin{align}
            C:=\sup_{n\in\IN}\norm{u_{n}}_{\h}<\infty,
        \end{align}
        and thus also
        \begin{align}
            \sup_{n\in\IN}\norm{u_{n}}_{\h^{\frac{1}{2}}}<\infty.
        \end{align}
        Then for $\phi\in\h^{\frac{1}{2}}$,
        \begin{align}
            \langle \langle A_{-}\rangle^{\frac{1}{2}}u_{n},\phi\rangle_{H}=\langle u_{n},\langle A_{-}\rangle^{\frac{1}{2}}\phi\rangle_{H}\xrightarrow{n\to\infty}0,
        \end{align}
        which extends by density of $\h^{\frac{1}{2}}$ to all $\phi\in H$.
        
        Now denote $S:=\overline{\langle A_{-}\rangle^{\frac{1}{2}-\alpha}(A(x)-A_{-})\langle A_{-}\rangle^{-\frac{1}{2}}}$, which is trace-class because\\
        $\tau_{\alpha}(A')<\infty$. In particular, $S$ is compact and hence
        \begin{align}
            \langle A_{-}\rangle^{\frac{1}{2}-\alpha}(A(x)-A_{-})u_{n}=S\langle A_{-}\rangle^{\frac{1}{2}}u_{n}\xrightarrow{n\to\infty}0
        \end{align}
        in $H$-norm. On the other hand $\langle A_{-}\rangle^{\frac{1}{2}-\alpha}$ is bounded and $A(x)u_{n}\xrightarrow{n\to\infty}0$. Thus
        \begin{align}
            \langle A_{-}\rangle^{\frac{1}{2}-\alpha}A_{-}u_{n}\xrightarrow{n\to\infty}0.
        \end{align}
        Because $A_{-}$ is Fredholm there exists $\delta>0$ such that $\sigma(A_{-})\cap(-\delta,\delta)\subseteq\{0\}$. Let $P_{0}$ denote the finite rank projection onto the finite dimensional kernel of $A_{-}$, so
        \begin{align}
            P_{0}u_{n}\xrightarrow{n\to\infty}0,
        \end{align}        
        and for $R>\delta$ let $P_{R}:=\one_{[\delta,R]}(|A_{-}|)$. Then $\left(\langle A_{-}\rangle^{\frac{1}{2}-\alpha}A_{-}\right)^{-1}P_{R}$ is bounded and thus
        \begin{align}
            P_{R}u_{n}\xrightarrow{n\to\infty}0.
        \end{align}
        By functional calculus we find
        \begin{align}
            \norm{\one_{(R,\infty)}(A_{-})u_{n}}_{H}\leq \norm{\langle A_{-}\rangle^{-1}\one_{(R,\infty)}(A_{-})}_{B(H)}\norm{u_{n}}_{\h}\leq\frac{C}{R}.
        \end{align}
        Thus
\begin{equation}
    \begin{aligned}
            1=\norm{u_{n}}_{H}\leq&\limsup_{n\to\infty}\norm{P_{0}u_{n}}_{H}+\limsup_{n\to\infty}\norm{P_{R}u_{n}}_{H}\\
            &+\limsup_{n\to\infty}\norm{\one_{(R,\infty)}(A_{-})u_{n}}_{H}\\
            \leq&\frac{C}{R}.
        \end{aligned}
\end{equation}
        Because $R$ can be chosen arbitrarily large we have a contradiction.
  \end{proof}

In any case, should Fredholmness of $D$, $A$ satisfying Hypothesis \ref{hyp:mainhyp} and $A(x)$ non-Fredholm at some point $x\in\IR$ should not be mutually exclusive, we note the following simple consequence.
  
  \begin{cor}\label{cor:Fredholmindex}
      Assume that $A$ satisfies Hypothesis \ref{hyp:mainhyp} and assume that $D=\p+A$ is Fredholm in $L^2(\IR,H)$. Then the generalized spectral flow of $A$ exists, and
      \begin{align}
            \ind D=\operatorname{sf}(A).
        \end{align}
  \end{cor}

  \begin{proof}
     This is direct consequence of Remark \ref{rem:wittenindex} and Corollary \ref{cor:indexspecflow}.
 \end{proof}

  For the rest of this section we assume that all operator functions $A$ are defined over a finite interval $[a,b]$ instead of $\IR$. Whenever we say $A$ satisfies Hypothesis \ref{hyp:mainhyp}, we mean that the extension by constant ends of $A$ satisfies Hypothesis \ref{hyp:mainhyp}.

  The point of the remainder of this section is to give a reason why $\operatorname{sf}$ deserves to be called a generalized spectral flow, apart from the fact that it generalizes the "Index=Spectral Flow theorem". Here we paraphrase the axiomatic characterization of (Fredholm) spectral flow due to Matthias Lesch \cite{lesch2005}: A map from the (Fredholm) path space $\Omega$ to $\mathbb{Z}$ is the (Fredholm) spectral flow if it satisfies the concatenation, homotopy and normalization property.

  For normalization, we note that the generalized index we introduce in Definition \ref{defn:specflow} will contain the normalizing affine path $f_{P}$ (constantly extended to both ends from the compact interval its defined on) from \cite{lesch2005}[Theorem 5.4] as example with model operator $T_{0}$. Then, because $D=\p+f_{P}$ is Fredholm, the Witten index of $D$ equals its Fredholm index, by Remark \ref{rem:wittenindex}, which in turn must equal its Fredholm spectral flow by the classical "Index=Spectral Flow theorem", which is $1$. On the other hand the generalized spectral flow of $f_{P}$ equals the Witten index by Corollary \ref{cor:indexspecflow}, so it is also $1$ and hence normalized.
  
    Next we treat the concatenation (or path additivity) property.

  \begin{lem}\label{lem:specflowadditive}
      Let $A_{-}$ be a self-adjoint operator in a complex separable Hilbert space $H$, let $\alpha>1$ and let $A\in\Gamma_{\alpha}(A_{-})$ with $\lim_{x\to b}A(x)=A_{+}$ in $B(\dom \h ^{s+1},\h^{s})$-norm for all $s\in[0,\alpha-1]$. Then the path
      \begin{align}
          (\iota A)(x):=A(b+a-x),\ x\in[a,b],
      \end{align}
      satisfies $\iota A\in\Gamma_{\alpha}(A_{+})$ with $A_{-}=(\iota A)_{+}$.

      If $A_{1}\in\Gamma_{\alpha}(A_{-})$ and $A_{2}\in\Gamma_{\alpha}(A_{+})$, both defined on the interval $[0,1]$, then the path
      \begin{align}
          \left(A_{2}\circ A_{1}\right)(x):=\begin{cases}
              A_{1}\left(2x\right),&x\in\left[0,\frac{1}{2}\right],\\
              A_{2}\left(2x-1\right),&x\in\left(\frac{1}{2},1\right],
          \end{cases}
      \end{align}
      satisfies $A_{2}\circ A_{1}\in\Gamma_{\alpha}(A_{-})$ and
      \begin{align}
          \operatorname{sf}\left(A_{2}\circ A_{1}\right)=\operatorname{sf}A_{1}+\operatorname{sf}A_{2}.
      \end{align}
      \end{lem}

      \begin{proof}
        Because the graph norm of $\langle A_{+}\rangle^{s}$, $s\in[0,\alpha]$ is equivalent to that of $\langle A_{-}\rangle^{s}$ by Hypothesis \ref{hyp:mainhyp}, it follows that $\iota A$ satisfies Hypothesis \ref{hyp:mainhyp} with $A_{+}$ instead of $A_{-}$.

        For the same reason, also $A_{2}\in\Gamma_{\alpha}^{C^1}(A_{+})$, implies that $A_{2}$ satisfies Hypothesis \ref{hyp:mainhyp} with model operator $A_{-}$ with the exception of the statement that
        \begin{align}
            \lim_{x\to-\infty}\norm{A_{2}(x)-A_{+}}_{B(\h^{s+1},\h^{s})}=0,
        \end{align}
        where $\h^s=\dom\langle A_{-}\rangle^{s}$ is equipped with its graph norm. But then it follows from the properties of the function involved affine functions that $A_{2}\circ A_{1}$ satisfies Hypothesis \ref{hyp:mainhyp}.

        For the additivity of spectral flow we start with the constants $\epsilon_{i}$, $N_{i}$ and $b_{j,i}$ for $i=1,2$ of the respective operator functions $A_{i}$, both with respect to the model operator $A_{-}$. Because we restrict to operator function defined over the interval $[0,1]$, in our convention we may put $b_{0,i}=0$ and $b_{N_{i},i}=1$. With $\epsilon=\min(\epsilon_{1},\epsilon_{2})$, $N=N_{1}+N_{2}$ and,
        \begin{align}
            b_{j}:=\begin{cases}
                \frac{b_{j}(A_{1})}{2},&0\leq j\leq N_{1},\\
                \frac{b_{j-N_{1}}(A_{2})+1}{2},&N_{1}+1\leq j\leq N_{1}+N_{2},
            \end{cases}
        \end{align}
        we have
        \begin{equation}
            \begin{aligned}
            &\frac{t^{\frac{1}{2}}}{\pi^{\frac{1}{2}}}\sum_{j=1}^{N}\tr_{H}\int_{0}^{1}e^{-\frac{t}{2}\widetilde{A_{2}\circ A_{1}}_{j}(u)^2}Q_{j}(A_{2}\circ A_{1})e^{-\frac{t}{2}\widetilde{A_{2}\circ A_{1}}_{j}(u)^2}\Id u\\
            =& \frac{t^{\frac{1}{2}}}{\pi^{\frac{1}{2}}}\sum_{j=1}^{N_{1}}\tr_{H}\int_{0}^{1}e^{-\frac{t}{2}\widetilde{A_{1}}_{j}(u)^2}Q_{j}(A_{1})e^{-\frac{t}{2}\widetilde{A_{1}}_{j}(u)^2}\Id u\\
            &+\frac{t^{\frac{1}{2}}}{\pi^{\frac{1}{2}}}\sum_{j=1}^{N_{2}}\tr_{H}\int_{0}^{1}e^{-\frac{t}{2}\widetilde{A_{2}}_{j}(u)^2}Q_{j}(A_{2})e^{-\frac{t}{2}\widetilde{A_{2}}_{j}(u)^2}\Id u\\
            \xrightarrow{t\to\infty}&\operatorname{sf}A_{1}+\operatorname{sf}A_{2},
        \end{aligned}
        \end{equation}
        which finishes the proof.
      \end{proof}

      Finally we have to define what we mean by homotopies in this context. The caveat here is, apart from stricter requirements on continuity, that the endpoints of the homotopy have to agree, which is not required in the Fredholm case.

      \begin{defn}
            Let $A_{-}$ be a self-adjoint operator in a complex separable Hilbert space $H$, let $\alpha>1$. We call a function $[0,1]\ni\lambda\mapsto A(\cdot,\lambda)\in\Gamma_{\alpha}(A_{-})$ a homotopy of paths from $A_{-}$ to $A_{+}$ if, for all $s\in[0,\alpha-1]$, we have limits 
           \begin{equation}
\lim_{x\to 0}\sup_{\lambda\in[0,1]}\norm{A(x,\lambda)-A_{-}}_{B(\h ^{s+1},\h^{s})}=0,~ \lim_{x\to 1}\sup_{\lambda\in[0,1]}\norm{A(x,\lambda)-A_{+}}_{B(\h ^{s+1},\h^{s})}=0,
           \end{equation}
            if for any finite set $\mathbb{S}\subset[0,\alpha-1]$ it is continuous with respect to the following norm on ${\Gamma_{\alpha}(A_{-})}$:
            \begin{equation}
                 \begin{aligned}
              \norm{A}_{\Gamma_{\alpha}(A_{-})}:=&\max_{s\in\mathbb{S}}\norm{A}_{C_{b}^{1}\left([0,1],B(\h^{s+1},\h^{s})\right)}\\
              &+\int_{0}^{1}\norm{\overline{\langle A_{-}\rangle^{-\frac{1}{2}}A'(x)\langle A_{-}\rangle^{\frac{1}{2}-\alpha}}}_{S^1(H)}\Id x,~ A\in {\Gamma_{\alpha}(A_{-})},
          \end{aligned}
            \end{equation}
          and if
          \begin{align}
              \sup_{\substack{x,\lambda\in[0,1],\\
              \phi\in\h^{\alpha}}}\frac{\norm{\langle A(x,\lambda)\rangle^{\alpha}\phi}_{H}}{\norm{\phi}_{\h^{\alpha}}}+\sup_{\substack{x,\lambda\in[0,1],\\
              \phi\in\h^{\alpha}}}\frac{\norm{\phi}_{\h^{\alpha}}}{\norm{\langle A(x,\lambda)\rangle^{\alpha}\phi}_{H}}<\infty.
          \end{align}
      \end{defn}

      Under this type of homotopy the generalized spectral flow is invariant.

      \begin{lem}\label{lem:specflowhomotopy}
          Let $A_{-}$ be a self-adjoint operator in a complex separable Hilbert space $H$, let $\alpha>1$ and let $[0,1]\ni\lambda\mapsto A(\cdot,\lambda)\in\Gamma_{\alpha}(A_{-})$ be a homotopy of paths from $A_{-}$ to $A_{+}$. Then
          \begin{align}
              \operatorname{sf}(A(\cdot,0))=\operatorname{sf}(A(\cdot,1)).
          \end{align}
      \end{lem}

    \begin{proof}
        The homotopy $A$ is uniformly continuous in the norm of ${\Gamma_{\alpha}(A_{-})}$ on the compact rectangle $[0,1]^2$ and the graph norms of $\langle A(x,\lambda)\rangle^{\alpha}$ are $(x,\lambda)$-uniformly equivalent to $\h^{\alpha}$. In particular, any point $A(x,\lambda)$ can serve as a model operator. For two points $(x,\lambda)\in[0,1]^2$ and $(x',\lambda')\in[0,1]^{2}$ denote
        \begin{align}
            L_{(x,\lambda)}^{(x',\lambda')}(u):=A(x,\lambda)+u\left(A(x',\lambda')-A(x,\lambda)\right),~u\in[0,1]
        \end{align}
        For $\epsilon>0$ small enough we can find finitely many $b_{0}=0,\ldots, b_{N}=1$ and $s_{0}=0,\ldots,s_{N}=1$ such that the operator functions $R_{j,l}$, $L^{i}_{j,l}$, $j,l=1,\ldots,N$, $i=1,\ldots,4$ given by
        \begin{equation}
            \begin{aligned}
           R_{j,l}&:=L_{j,l}^{4} \circ L_{j,l}^{3}\circ L_{j,l}^{2}\circ L_{j,l}^{1}\in \Gamma_{\alpha}(A(b_{j-1},\lambda_{l-1})),\\
           L^{4}_{j,l}&:=L_{(b_{j-1},\lambda_{l})}^{(b_{j-1},\lambda_{l-1})}\in \Gamma_{\alpha}(A(b_{j-1},\lambda_{l})),~L^{3}_{j,l}:=L_{(b_{j},\lambda_{l})}^{(b_{j-1},\lambda_{l})}\in \Gamma_{\alpha}(A(b_{j},\lambda_{l})),\\
           L^{2}_{j,l}&:=L_{(b_{j},\lambda_{l-1})}^{(b_{j},\lambda_{l})}\in \Gamma_{\alpha}(A(b_{j},\lambda_{l-1})),~L_{j,l}^{1}:=L_{(b_{j-1},\lambda_{l-1})}^{(b_{j},\lambda_{l-1})}\in \Gamma_{\alpha}(A(b_{j-1},\lambda_{l-1}))
        \end{aligned}
        \end{equation}
       themselves satisfy the condition of Definition \ref{defn:specflow} with $N(R_{j,l})=N(L_{j,l}^{i})=1$, $j,l=1,\ldots,N$, $i=1,\ldots,4$. Because $(R_{j,l})_{\pm}=A(b_{j-1},\lambda_{l-1})$, it follows that
       \begin{align}
           Q_{1}(R_{j,l})=0,
       \end{align}
       and thus
       \begin{align}
           0=\sum_{i=1}^{4}\tr_{H}\int_{0}^{1}e^{-\frac{t}{2}L_{j,l}^{i}(u)^2}Q_{1}(L_{j,l}^{i})e^{-\frac{t}{2}L_{j,l}^{i}(u)^2}\Id u,
       \end{align}
       which after summation over all $j,l=1,\ldots,N$ and noting that $A(b_{0},\lambda)=A_{-}$, $A(b_{N},\lambda)=A_{+}$ gives $Q_{1}(L^{4}_{1,l})=Q_{1}(L^{2}_{N,l})=0$ gives
       \begin{equation}
            \begin{aligned}
             0=&\sum_{j=1}^{N}\tr_{H}\int_{0}^{1}e^{-\frac{t}{2}L_{j,N}^{3}(u)^2}Q_{1}(L_{j,N}^{3})e^{-\frac{t}{2}L_{j,N}^{3}(u)^2}\Id u\\
             &+\sum_{j=1}^{N}\tr_{H}\int_{0}^{1}e^{-\frac{t}{2}L_{j,1}^{1}(u)^2}Q_{1}(L_{j,1}^{1})e^{-\frac{t}{2}L_{j,1}^{1}(u)^2}\Id u.
        \end{aligned}
       \end{equation}
       Because $L^{3}_{j,N}(u)=\left(\iota \widetilde{A(\cdot,1)_{j}}\right)(u)$, and $L^{1}_{j,1}(u)=\widetilde{A(\cdot,0)_{j}}(u)$, $u\in[0,1]$, after change of variables $u\mapsto 1-u$ for the integrals involving $\iota \widetilde{A(\cdot,1)_{j}}$, we obtain
       \begin{equation}
           \begin{aligned}
               &\sum_{j=1}^{N}\tr_{H}\int_{0}^{1}e^{-\frac{t}{2}\widetilde{A(\cdot,0)_{j}}(u)^2}Q_{j}(A(\cdot,0))e^{-\frac{t}{2}\widetilde{A(\cdot,0)_{j}}(u)^2}\Id u\\
               =&\sum_{j=1}^{N}\tr_{H}\int_{0}^{1}e^{-\frac{t}{2}\widetilde{A(\cdot,1)_{j}}(u)^2}Q_{j}(A(\cdot,1))e^{-\frac{t}{2}\widetilde{A(\cdot,1)_{j}}(u)^2}\Id u.
           \end{aligned}
       \end{equation}
       It follows that $\operatorname{sf}(A(\cdot,0))=\operatorname{sf}(A(\cdot,1))$.
    \end{proof}

\section{Examples}\label{examples}

This section consists of a non exhaustive collection of illustrative examples showcasing the feasibility of the conditions on the operator function $A$ in Hypothesis \ref{hyp:mainhyp} for the case $\alpha>1$.

\begin{ex}[Dirac operator on the circle]
\addcontentsline{toc}{subsection}
        {Example~\theex: Dirac operator on the circle}
Let $H = L^2(S^1)$, where $S^1 \subset \mathbb{C}$ denotes the unit circle parametrized by $z = e^{i \theta}$ and 
consider 
\begin{equation}
    A_-:=i\frac{d}{d\theta},
    \qquad
    \dom(A_-)=H^1(S^1).
\end{equation}
Fix $0<\beta<1$, $\alpha>\beta+1$ and  assume that
\begin{equation}
    f\in C^1(\mathbb{R};\mathbb{R}),
    \qquad
    f'\in L^1(\mathbb{R})\cap L^\infty(\mathbb{R}),
    \qquad
    \lim_{t\to-\infty}f(t)=0,
\end{equation}
We then set 
\begin{equation}
    A(t):=A_-+f(t)\langle A_-\rangle^\beta,
    \qquad
    \dom(A(t))=H^1(S^1).
\end{equation}
and show that $A$ satisfies Hypothesis \ref{hyp:mainhyp}. \\
Since $f'\in L^1(\mathbb{R})$ and 
$\lim_{t\to-\infty}f(t)=0$, we have that 
$M:=\sup_{t\in\mathbb{R}}|f(t)|
    \le \|f'\|_{L^1}<\infty$ and that 
    $f_+:=\lim_{t\to+\infty}f(t)
    =\int_{\mathbb{R}}f'(r)\Id r$ exists.
Consider now the orthonormal Fourier basis
$ e_n(\theta):=(2\pi)^{-1/2}e^{-in\theta}$
with $n\in\mathbb{Z}$.
Writing $\langle n\rangle=(1+n^2)^{1/2}$, we have $A_-e_n=ne_n$, $\langle A_-\rangle e_n=\langle n\rangle e_n$
and $A(t)e_n=\lambda_n(t)e_n$, where 
\begin{equation}
    \lambda_n(t):=n+f(t)\langle n\rangle^\beta.
\end{equation}
We first establish the uniform graph-norm equivalence. Note that the upper bound
\begin{equation}
    \langle\lambda_n(t)\rangle
    \le \langle n\rangle+|f(t)|\langle n\rangle^\beta
    \le (1+M)\langle n\rangle
\end{equation}
holds for all $n$ and $t$. Since $\beta<1$, we may choose
$R\ge1$ such that $M\langle n\rangle^\beta\le\frac{|n|}{2}$ 
and $|n|\ge R$.
For these indices, $ \langle\lambda_n(t)\rangle
    \ge\frac12\langle n\rangle$.
For $|n|<R$, we instead use
$\langle\lambda_n(t)\rangle
    \ge1\ge\langle R\rangle^{-1}\langle n\rangle$.
Consequently, with
\begin{equation}
    c_0:=\min\left\{\frac12,\langle R\rangle^{-1}\right\},
    \qquad C_0:=1+M,
\end{equation}
we obtain
\begin{equation}\label{eq:circle-eigenvalue-comparison}
    c_0\langle n\rangle
    \le\langle\lambda_n(t)\rangle
    \le C_0\langle n\rangle,
    \qquad n\in\mathbb{Z},\quad t\in\mathbb{R}.
\end{equation}
 Fourier expansion then gives, for every $r\ge0$, $ \dom\langle A(t)\rangle^r=H^r(S^1)$ 
and
\begin{equation}
    c_0^r\|\langle A_-\rangle^r u\|_{L^2}
    \le\|\langle A(t)\rangle^r u\|_{L^2}
    \le C_0^r\|\langle A_-\rangle^r u\|_{L^2},
\end{equation}
uniformly in $t$. In particular, the Hilbert scale is
\begin{equation}
    H_s :=\dom\langle A_-\rangle^s=H^s(S^1),
    \qquad
    \|u\|_{H_s}=\|\langle A_-\rangle^s u\|_{L^2},
\end{equation}
and the graph-norm condition in Hypothesis \ref{hyp:mainhyp} holds with $c(A)=C_0^{-\alpha}$ and 
$C(A)=c_0^{-\alpha}$.
For every $s\ge0$, the Fourier representation also gives
\begin{equation}
    \|\langle A_-\rangle^\beta\|_{B(H_{s+1},H_s)}
    =\sup_{n\in\mathbb{Z}}\langle n\rangle^{\beta-1}
    =1,
\end{equation}
so that
\begin{equation}
    A'(t)=f'(t)\langle A_-\rangle^\beta,
    \qquad
    \|A'(t)\|_{B(H_{s+1},H_s)}=|f'(t)|.
\end{equation}
Since $f'\in L^1(\mathbb{R})$, the identity
$A(t)-A(r)=\int_r^t f'(\tau)\langle A_-\rangle^\beta\Id\tau$
shows that 
\begin{equation}
    A\in\operatorname{AC}\bigl(
        \mathbb{R};B(H_{s+1},H_s)
    \bigr).
\end{equation}
Furthermore, defining $A_+:=A_-+f_+\langle A_-\rangle^\beta$, 
we obtain
\begin{equation}
    \|A(t)-A_+\|_{B(H_{s+1},H_s)}
    =|f(t)-f_+|\longrightarrow0,
    \qquad t\to+\infty,
\end{equation}
and similarly for $A_-$. 
Next, let $K:=\|f'\|_{L^\infty}$. Then
$  A'\in L^2_{\mathrm{loc}}\bigl(
        \mathbb{R};B(H_{s+1},H_s)
    \bigr)$ 
and, for every $z>0$ and $\epsilon \ge0$,
\begin{equation}
    \begin{split}
    \sigma_{s,\epsilon}(A',z)
    &=z^{-1+2\epsilon}
      \sup_{a\in\mathbb{R}}
      \int_a^{a+z^{-1}}|f'(t)|^2\Id t \le K^2z^{-2+2\epsilon}.     \end{split}
\end{equation}
For integer $s$, choosing $\epsilon=0$ proves the required limit.
For noninteger $s$, choosing $\epsilon=\tfrac12$ gives
\begin{equation}
    \sigma_{s,1/2}(A',z)\le K^2z^{-1}
    \longrightarrow0.
\end{equation}
Finally, since $A'(t)$ commutes with $\langle A_-\rangle$, we have
\begin{equation}
  \langle A_-\rangle^{-1/2}A'(t)\langle A_-\rangle^{1/2-\alpha}
    =f'(t)\langle A_-\rangle^{\beta-\alpha}.  
\end{equation}
The operator $\langle A_-\rangle^{\beta-\alpha}$ is positive and trace-class
because
\begin{equation}
    \operatorname{Tr}(\langle A_-\rangle^{\beta-\alpha})
    =\sum_{n\in\mathbb{Z}}
      (1+n^2)^{(\beta-\alpha)/2}<\infty,
\end{equation}
precisely when $\alpha-\beta>1$. Consequently,
\begin{equation}
    \begin{split}
      \tau_\alpha(A')
    &=
    \int_{\mathbb{R}}
    \bigl\|\langle A_-\rangle^{-1/2}A'(t)\langle A_-\rangle^{1/2-\alpha}\bigr\|_{\mathcal{S}^1}
    \Id t\\
    &=
    \|f'\|_{L^1}
    \sum_{n\in\mathbb{Z}}
    (1+n^2)^{(\beta-\alpha)/2}
    <\infty,    
    \end{split}
\end{equation}
therefore verifying all conditions of Hypothesis \ref{hyp:mainhyp}.

\end{ex}
We next consider an extension of the classical fractional Schrödinger operator example to the regime $\alpha \geq 1$.
This example was originally studied  by Simon \cite{Simon_2005} and Birman--Solomyak \cite{BirSol}.
The case $\alpha \leq 1$ was subsequently investigated by Gesztesy--Latushkin--Makarov--Sukochev--Tomilov
\cite{GLMST}, see Example 3.15, while a further generalization to
$1<\alpha<2$ was obtained in the thesis \cite{Furst4}, see Example 2.17, and for general $\alpha>1$ by Carey--Levitina--Potapov--Sukochev in \cite{CLPS} for a related Dirac-type operator. We note that the framework of \cite{CLPS} could be applied to the fractional Schrödinger operators below as well, however we still include them here as an example because it illustrates very well the interplay of the order of the (elliptic) differential operators constituting the operator family $A$ and the parameter $\alpha$, and because we retain the lower $C^1$-regularity in the variable $t\in\IR$ below.

\begin{ex}[Fractional Schrödinger operators]
\addcontentsline{toc}{subsection}
        {Example~\theex: Fractional Schrödinger operators}
    Let $n \in \mathbb{N}$, $p>0$, $\alpha>1$ with
    $p\alpha >n$, $\frac{n}{2}<q < \alpha p - \frac{n}{2}$ and $\epsilon >0$. 
Set $N = \lceil \alpha \rceil$ and choose 
$m > p(N-1)$. 
Write $L^2_q(\mathbb{R}^n)
    :=
    L^2\bigl(\mathbb{R}^n;\langle y\rangle^{2q}\,dy\bigr)
  $.
Assume that 
\begin{itemize}
    \item $V_-$ and $V(t,\cdot)$ 
    are real-valued and non-negative, 
    and
   \begin{equation}
 V_- \in W^{m, \infty}(\mathbb{R}^n), \quad  \sup_{t \in \mathbb{R}} \norm{V(t, \cdot)}_{ W^{m, \infty}(\mathbb{R}^n)} < \infty;     
   \end{equation} 
    \item $V\in C^1\bigl(\mathbb{R};L^\infty(\mathbb{R}^n)\bigr),$ and 
    $\partial_tV\in
    L^1\bigl(\mathbb{R};L^2_q(\mathbb{R}^n)\bigr)$;
    \item $\partial_t V
    \in L^1\bigl(\mathbb{R};W^{m,\infty}(\mathbb{R}^n)\bigr)
    \cap L^\infty\bigl(\mathbb{R};W^{m,\infty}(\mathbb{R}^n)\bigr)$;
    \item $ \lim_{t\to-\infty}
    \|V(t,\cdot)-V_-\|_{W^{m,\infty}}=0$.
\end{itemize}
In $H:=L^2(\mathbb{R}^n)$, define
\begin{equation}
     T:=(-\Delta)^{p/2},
    \qquad
    A_-:=T+M_{V_-}+\epsilon I,
    \qquad
    A(t):=T+M_{V(t,\cdot)}+\epsilon I,
\end{equation} 
where $M_h$ denotes multiplication by $h$. These operators
are self-adjoint on the common domain
$  \dom A_-
    =
    \dom A(t)
    =
    H^p(\mathbb{R}^n),$
and, by  writing $A(t)=A_-+B(t)$, we have
$B(t)=M_{V(t,\cdot)-V_-}$ and 
$A'(t)=M_{\partial_tV(t,\cdot)}$.
We now verify  conditions \textup{2(a)} until \textup{2(d)} of
Hypothesis \ref{hyp:mainhyp}, while establishing 
 condition \textup{2(b)} first. \\
For every $s\geq0$, the Fourier representation of $T$ gives
\begin{equation}
 c(\|Tu\|_{H^s}+\|u\|_{H^s}) \leq    \|u\|_{H^{s+p}}
    \leq C(
    \|Tu\|_{H^s}+\|u\|_{H^s}),
    \label{eq:frac-free-estimate}
\end{equation}
while the assumptions imply 
$ \sup_{t\in\mathbb{R}}
    \|M_{V(t,\cdot)}\|_{B(H^s)}
    <\infty$ and $0\leq s\leq p(N-1)$.
Using $Tu=A(t)u-(V(t,\cdot)+\epsilon)u$,
in \eqref{eq:frac-free-estimate}, we obtain
\begin{equation}
    \|u\|_{H^{s+p}}
    \leq C_s
    \bigl(
        \|A(t)u\|_{H^s}+\|u\|_{H^s}
    \bigr),
    \qquad
    0\leq s\leq p(N-1),
    \label{eq:frac-elliptic-estimate}
\end{equation}
with constants independent of $t$. 
Conversely, also
\begin{equation}
    \|A(t)u\|_{H^s}
    \leq C_s'\|u\|_{H^{s+p}},
    \qquad
    0\leq s\leq p(N-1),
    \label{eq:frac-upper-estimate}
\end{equation}
again uniformly in $t$.
We now claim that, for $k=1,\ldots,N$,
\begin{equation}
    \dom A(t)^k=H^{pk}(\mathbb{R}^n),
    \qquad
    \|u\|_{H^{pk}}
    \asymp
    \|A(t)^ku\|_2+\|u\|_2,
    \label{eq:frac-integer-domains}
\end{equation}
for all $t$. 
For $k=1$, the domain identity follows from Kato-Rellich, and the norm equivalence
follows from \eqref{eq:frac-elliptic-estimate} and
\eqref{eq:frac-upper-estimate} with $s=0$.
Suppose that the claim holds for $k-1$.
If $u\in\dom A(t)^k$, then
$u,\ A(t)u\in H^{p(k-1)}(\mathbb{R}^n)$.
Equation \eqref{eq:frac-elliptic-estimate}, with
$s=p(k-1)$, therefore implies that $u\in H^{pk}$.
Conversely, if $u\in H^{pk}$, then
\eqref{eq:frac-upper-estimate} gives
$A(t)u\in H^{p(k-1)}
    =
    \dom A(t)^{k-1}$,
so $u\in\dom A(t)^k$. For the lower norm estimate, the induction hypothesis yields
\begin{equation}
    \begin{split}
      \|u\|_{H^{pk}}
    &\leq
    C\bigl(
        \|A(t)u\|_{H^{p(k-1)}}
        +
        \|u\|_{H^{p(k-1)}}
    \bigr)\\
    &\leq
    C'\bigl(
        \|A(t)^ku\|_H
        +
        \|A(t)u\|_H
        +
        \|A(t)^{k-1}u\|_H
        +
        \|u\|_H
    \bigr)\\
    &\leq
    C''\bigl(
        \|A(t)^ku\|_H+\|u\|_H
    \bigr),    
    \end{split}
\end{equation}
and the  upper norm estimate follows by composing the uniformly
bounded maps
\begin{equation}
    A(t):H^{p\ell}\longrightarrow H^{p(\ell-1)},
    \qquad \ell=1,\ldots,k.
\end{equation}
This proves \eqref{eq:frac-integer-domains}, 
which implies $\dom\langle A(t)\rangle^N=H^{pN}$, $\|\langle A(t)\rangle^N u\|_H
    \asymp\|u\|_{H^{pN}}$, 
for all $t$ so that
complex interpolation gives 
\begin{equation}
    \dom\langle A(t)\rangle^r=H^{pr},
    \qquad
    \|\langle A(t)\rangle^r u\|_2
    \asymp\|u\|_{H^{pr}},
    \qquad 0\leq r\leq\alpha,
    \label{eq:frac-fractional-domains}
\end{equation}
with constants independent of $t$.
Since the same argument applies to $A_-$, we have,  for each
$r\in[0,\alpha]$, that there are constants $a_r,b_r>0$ such that
\begin{equation}
    a_r\|u\|_{H^{pr}}
    \leq
    \|\langle A_*\rangle^r u\|_H
    \leq
    b_r\|u\|_{H^{pr}},
    \qquad
    A_*\in\{A_-,A(t)\},
\end{equation}
uniformly in $t$. Hence
\begin{equation}
    \left(\frac{a_r}{b_r}\right)^2
    \|\langle A(t)\rangle^r u\|_H^2
    \leq
    \|\langle A_-\rangle^r u\|_H^2
    \leq
    \left(\frac{b_r}{a_r}\right)^2
    \|\langle A(t)\rangle^r u\|_H^2,
\end{equation}
thus proving condition \textup{2(b)}. \\
Let us now show condition \textup{2(d)}.
Set
\begin{equation}
    W:=\langle A_-\rangle,
    \qquad
    J:=(I-\Delta)^{p/2},
    \qquad
    w_t:=\partial_tV(t,\cdot).
\end{equation}
We start by first establishing the  trace-class estimate
\begin{equation}
    \|M_{w_t}W^{-\alpha}\|_{S^1}
    \leq C\|w_t\|_{L^2_q}.
    \label{eq:frac-one-sided-trace}
\end{equation}
The Birman--Solomyak  estimate \cite{Simon_2005} [Corollary 4.8] implies that,
for $q>n/2$,
\begin{equation}
    \|M_wg(-i\nabla)\|_{S^1}
    \leq
    C_{n,q}\|w\|_{L^2_q}\|g\|_{L^2_q},
    \label{eq:frac-bs-estimate}
\end{equation}
where $g(-i\nabla)$ denotes the Fourier multiplier with
symbol $g$.
Here, $g_\alpha(\xi):=\langle\xi\rangle^{-p\alpha}$,
and $J^{-\alpha}=g_\alpha(-i\nabla)$ with
\begin{equation}
    \|g_\alpha\|_{L^2_q}^2
    =
    \int_{\mathbb{R}^n}
    \langle\xi\rangle^{2q-2p\alpha}\Id\xi
    <\infty,
\end{equation}
because $q<p\alpha-n/2$. Therefore
\begin{equation}
    \|M_{w_t}J^{-\alpha}\|_{S^1}
    \leq C\|w_t\|_{L^2_q}.
    \label{eq:frac-free-trace}
\end{equation}
Since by Equation \eqref{eq:frac-fractional-domains}, applied to $A_-$,
the operator $ K_\alpha:=J^\alpha W^{-\alpha}$
is bounded on $L^2(\mathbb{R}^n)$, the factorization $ M_{w_t}W^{-\alpha}
    =
    \bigl(M_{w_t}J^{-\alpha}\bigr)K_\alpha$
and \eqref{eq:frac-free-trace} prove
\eqref{eq:frac-one-sided-trace}.
Since $w_t$ is real-valued, taking adjoints gives that $W^{-\alpha}M_{w_t}$ is trace-class 
and $\|W^{-\alpha}M_{w_t}\|_{S^1}
    =
    \|M_{w_t}W^{-\alpha}\|_{S^1}$.
Complex interpolation between these two trace-class
operators yields then
\begin{equation}
    \|W^{-\beta}M_{w_t}W^{\beta-\alpha}\|_{S^1}
    \leq
    \|M_{w_t}W^{-\alpha}\|_{S^1},
    \qquad 0\leq\beta\leq\alpha.
    \label{eq:frac-trace-interpolation}
\end{equation} 
Taking $\beta=1/2$ and using
\eqref{eq:frac-one-sided-trace}, we obtain
\begin{equation}
    \|W^{-1/2}A'(t)W^{1/2-\alpha}\|_{S^1}
    \leq C\|\partial_tV(t,\cdot)\|_{L^2_q},
\end{equation}
so that integration in $t$ yields 
\textup{2(d)}. \\
We now show the remaining conditions of 
Hypothesis \ref{hyp:mainhyp}. 
For ease of notation, we write 
$H_r:=\dom\langle A_-\rangle^r
    $, and $
    \|u\|_{H_r}:=\|\langle A_-\rangle^r u\|_{L^2}$.
Let $s\in[0,\alpha-1]$. Since
$ ps\le p(\alpha-1)\le p(N-1)<m$,
multiplication by $h\in W^{m,\infty}(\mathbb{R}^n)$ is bounded
on $H^{ps}(\mathbb{R}^n)$. 
Using the identification of the
Hilbert scale in \eqref{eq:frac-fractional-domains}
and the continuous embedding
$H^{p(s+1)}\hookrightarrow H^{ps}$, we obtain
\begin{equation}
    \begin{split}
     \|M_hu\|_{H_s}
    &\le C_s\|hu\|_{H^{ps}}\\
    &\le C_s'\|h\|_{W^{m,\infty}}\|u\|_{H^{ps}}\\
    &\le C_s''\|h\|_{W^{m,\infty}}\|u\|_{H_{s+1}},    
    \end{split}
\end{equation}
so that, after renaming the constants, 
\begin{equation}\label{eq:frac-multiplier-scale}
    \|M_h\|_{B(H_{s+1},H_s)}
    \le C_s\|h\|_{W^{m,\infty}}.
\end{equation}
 Since
$V\in C^1(\mathbb{R};L^\infty(\mathbb{R}^n))$, the fundamental
theorem of calculus gives 
$V(t,\cdot)-V(r,\cdot)=\int_r^t w_\tau \Id\tau$
in $L^\infty(\mathbb{R}^n)$. The integrability of $w$ in
$W^{m,\infty}(\mathbb{R}^n)$ shows that the same identity holds
in that space. Consequently,
$A(t)-A(r)=\int_r^t M_{w_\tau}\Id\tau$
in $B(H_{s+1},H_s)$ and,
\begin{equation}
    \|A(t)-A(r)\|_{B(H_{s+1},H_s)}
    \le C_s\int_r^t\|w_\tau \|_{W^{m,\infty}}\,d\tau,
    \qquad r<t.
\end{equation}
Hence $ A\in
    \operatorname{AC}\bigl(
        \mathbb{R};B(H_{s+1},H_s)
    \bigr)$, and $A'(t)=M_{w_t}$ for almost every $t$.
Define
\begin{equation}
    V_+:=V_-+\int_{\mathbb{R}}w_\tau \Id\tau
    \in W^{m,\infty}(\mathbb{R}^n),
    \qquad
    A_+:=(-\Delta)^{p/2}+M_{V_+}+\varepsilon I.
\end{equation}
Then
\begin{equation}
    \|V(t)-V_-\|_{W^{m,\infty}}
    \le \int_{-\infty}^t
        \|w_\tau \|_{W^{m,\infty}}\Id\tau
        \longrightarrow0,
        \quad t\to-\infty,
\end{equation}
and similarly for $V_+$.
By \eqref{eq:frac-multiplier-scale}, this implies
\begin{equation}
    \lim_{t\to\pm\infty}
    \|A(t)-A_\pm\|_{B(H_{s+1},H_s)}=0.
\end{equation}
It remains to verify the conditions involving $\sigma_{s,\eta}$.
Set $K:=
    \operatorname*{ess\,sup}_{t\in\mathbb{R}}
    \|w(t)\|_{W^{m,\infty}}<\infty$.
Equation~\eqref{eq:frac-multiplier-scale} gives
$\|A'(t)\|_{B(H_{s+1},H_s)}
    \le C_sK$ for almost every $t$ so that, 
in particular, $ A'\in L^2_{\mathrm{loc}}\bigl(
        \mathbb{R};B(H_{s+1},H_s)
    \bigr)$.
For $z>0$ and $\eta\ge0$, we obtain
\begin{equation}
    \begin{split}
       \sigma_{s,\eta}(A',z)
    &=
    z^{-1+2\eta}
    \sup_{a\in\mathbb{R}}
    \int_a^{a+z^{-1}}
    \|A'(t)\|_{B(H_{s+1},H_s)}^2\Id t\\
    &\le C_s^2K^2z^{-2+2\eta}.  
    \end{split}
\end{equation}
Thus, for $s\in\mathbb{N}_0\cap[0,\alpha-1]$,
\begin{equation}
    \sigma_{s,0}(A',z)
    \le C_s^2K^2z^{-2}\longrightarrow0,
    \qquad z\to\infty,
\end{equation}
while for 
$s\in[0,\alpha-1]\setminus\mathbb{N}_0$, choosing
$\eta=\tfrac12$ gives
\begin{equation}
    \sigma_{s,1/2}(A',z)
    \le C_s^2K^2z^{-1}\longrightarrow0,
    \qquad z\to\infty.
\end{equation}

\end{ex}

The dependence of Dirac operators on variations of the underlying 
Riemannian metric has been studied, among others, by Bourguignon and Gauduchon 
\cite{BourguignonGauduchon1992}, see also 
\cite{BaerGauduchonMoroianu2005}. 
Before moving to the general case, we first focus on the
particular example of conformally varying metrics and establish 
sufficient conditions for the resulting families of Dirac operators 
to fall within the scope of Theorem 
\ref{thm:finaltheorem}.

\begin{ex}[Conformal families of Dirac operators]\label{ex:conformaledirac}
\addcontentsline{toc}{subsection}
        {Example~\theex: Conformal families of Dirac operators}
    Let $(M,g_0)$ be an $n$-dimensional, 
    oriented Riemannian spin manifold 
without boundary.
    Assume that $M$ is either closed or
    of bounded geometry in the case it is
    non-compact.
    Set $\Sigma_0 := \Sigma_{g_0} M$, $H := L^2(M, \Sigma_0; \Id \text{vol}_{g_0})$ and 
    $A_- := \slashed{\partial}_0$ to be the 
    self-adjoint Dirac operator associated with $g_0$ and domain 
    $\dom(A_-) = H^1(\Sigma,M)$.
    Fix 
    \begin{equation}
      \alpha > n+1, \quad N := \lceil \alpha \rceil, \quad m := N +2.  
    \end{equation}
    Let $f_t = f(t, \cdot)$ be a 
    family of real-valued functions on 
    $M$, and consider the conformal metrics
    given by 
    \begin{equation}
        g_t := e^{2 f_t} g_0.
    \end{equation}
Choose now a fixed covering $\mathcal U=(U_j)_{j\in J}$ of $M$ by
geodesic balls $U_j=B_{g_0}(p_j,r)$, with $r$ sufficiently small, such that 
$\widetilde U_j=B_{g_0}(p_j,2r)$ have uniformly bounded overlap. 
Let $(\chi_j)_{j\in J}$ be a smooth, 
subordinate partition of unity 
such that 
\begin{equation}
     0\leq\chi_j\leq1,\qquad
    \operatorname{supp}\chi_j\subset U_j,\qquad
    \sum_{j\in J}\chi_j=1,
\end{equation}
and 
$\eta_j\in C_c^\infty(\widetilde U_j)$ smooth cut-offs such that $ \eta_j=1$ on 
$U_j$.
For a scalar function $v$ on $M$, consider the norm 
\begin{equation}
    \|v\|_{\ell^1(L^2;\mathcal U)}
    :=\sum_{j\in J}\|v\|_{L^2(U_j)},
\end{equation}
and define 
\begin{equation}
     \mathcal L_{\mathcal U}(v)
    :=\|v\|_{\ell^1(L^2;\mathcal U)}
      +\|d_Mv\|_{\ell^1(L^2;\mathcal U)}.
\end{equation}
 Assume that 
    \begin{itemize}
        \item $f_t\in C^1\bigl(\mathbb R;C_b^m(M;\mathbb R)\bigr)$;
        \item $h_t := \partial_t f_t
    \in L^1\bigl(\mathbb R;C_b^m(M)\bigr)
       \cap L^\infty\bigl(\mathbb R;C_b^m(M)\bigr)$;
       \item $\lim_{t\to-\infty}\|f_t\|_{C_b^m}=0$,
       \item $\int_{\mathbb R}\mathcal L_{\mathcal U}(h_t)\,dt<\infty$,
    \end{itemize}
where the $C_b^m$-norm is defined using covariant derivatives
with respect to $g_0$, and Banach-valued integrals are understood
in the Bochner sense. 
Note that the last condition already follows from $h\in L^1(\mathbb R;C_b^m(M))$ when $M$ is closed. \\   
For each $t\in\mathbb{R}$, let
$\widetilde{\slashed{\partial}}_t$ denote the  Dirac operator
associated with $g_t$ and acting in
$ H_t
    :=
    L^2(M,\Sigma_{g_t}M;\Id\text{vol}_{g_t})$.
There is then a fiberwise unitary
identification given by
\begin{equation}
\mathcal{I}_t:\Sigma_0\longrightarrow\Sigma_{g_t}M,
\end{equation}
associated with the map of orthonormal frames, 
\begin{equation}
   (e_1,\ldots,e_n)
    \longmapsto
    (e^{-f_t}e_1,\ldots,e^{-f_t}e_n). 
\end{equation}
Since $\Id \text{vol}_{g_t}
    =
    e^{n f_t}\,\Id\text{vol}_{g_0}$,
    we have that the map 
    $\beta_t:H_t\longrightarrow H,
    $ $
    \beta_t\psi
    :=
    e^{\frac n2 f_t}\mathcal{I}_t^{-1}\psi$
    is unitary and has as its inverse, 
    and thus adjoint, 
    $\beta_t^*\varphi
    =
    e^{-\frac n2 f_t}\mathcal{I}_t\varphi$.
    We then define the transported family 
    on the fixed Hilbert space $H$, 
    $A(t)
    :=
    \beta_t\widetilde{\slashed{\partial}}_t\beta_t^*.$
Using the conformal covariance formula
$ \mathcal{I}_t^{-1}
    \widetilde{\slashed{\partial}}_t
    \mathcal{I}_t
    =
    e^{-\frac{n+1}{2}f_t}
    \slashed{\partial}_0
    e^{\frac{n-1}{2}f_t}$,
we obtain 
\begin{equation}
    \begin{split}
       A(t)
    &=
    e^{\frac n2f_t}
    e^{-\frac{n+1}{2}f_t}
    \slashed{\partial}_0
    e^{\frac{n-1}{2}f_t}
    e^{-\frac n2f_t}\\
    &=
    e^{-\frac12f_t}
    \slashed{\partial}_0
    e^{-\frac12f_t}.  
    \end{split}
\end{equation}
Let now $c_0$ denote Clifford multiplication with respect to $g_0$, with the
convention that for smooth functions $h$, $[\slashed{\partial}_0,h]=c_0(dh)$.
Then, $A(t)
    =
    e^{-f_t}\slashed{\partial}_0
    -
    \frac12e^{-f_t}c_0(\Id_Mf_t)$, with 
    $\Id_M$ denoting differentiation with
    respect to the variable on the manifold 
    $M$.
Each $A(t)$ is self-adjoint on the common
domain $\dom A(t)
    =
    H^1(M,\Sigma_0)
    =
    \dom A_-$.
The associated APS-type 
differential operator is then
\begin{equation}
    D := \partial_t + A(t),
\end{equation}
on $L^2(\mathbb{R};H)$.
We now show that $A(t)$ satisfies Hypothesis \ref{hyp:mainhyp}. 
Throughout the proof, $H^r$ denotes the Sobolev space of spinors
defined using $g_0$. \\
To ease notation, set
$ h_t:=\partial_t f_t$ and 
$F:=\int_{\mathbb R}\|h_t\|_{C_b^m}\Id t<\infty$.
The fundamental theorem of calculus and the normalization at
$-\infty$ give 
$\sup_{t\in\mathbb R}\|f_t\|_{C_b^m}\le F$.
Hence, the limit 
\begin{equation}
   f_+:=\int_{\mathbb R}h_r\Id r, 
\end{equation}
exists in  $C_b^m(M)$ and 
$f_t \rightarrow f_+$ in  $C_b^m(M)$  
as $t \rightarrow \infty$
In the non-compact case, we can also see that $\operatorname{supp}f_t\subset K$.
Write now $ u_t:=e^{-f_t/2}$.
This allows us to set 
\begin{equation}
   A_+:=e^{-f_+/2} \slashed{\partial}_0e^{-f_+/2}. 
\end{equation}
The functions $u_t$ and $u_t^{-1}$ have uniformly bounded
$C_b^m$-norms and 
\begin{equation}
    e^{-F/2}\le u_t(y)\le e^{F/2},
\end{equation}
so that multiplication by $u_t$ and $u_t^{-1}$ is uniformly bounded
on all Sobolev spaces that are used in the proof that follows. \\
Observe now that differentiation of $A(t)$
yields, together with $\partial_tu_t=-\tfrac12h_tu_t$, 
\begin{equation}\label{eq:aps-conformal-derivative}
\begin{aligned}
    A'(t)
    &=-\frac12\bigl(M_{h_t}A(t)+A(t)M_{h_t}\bigr)\\
    &=-h_te^{-f_t}\slashed{\partial}_0
      +\frac12h_te^{-f_t}c_0(d_Mf_t)
      -\frac12e^{-f_t}c_0(d_Mh_t).
\end{aligned}
\end{equation}
We now proceed to show the graph-norm estimates. For that, we will use the 
standard ellipticity estimates for the Dirac operator,
\begin{equation}\label{eq:aps-base-elliptic}
    \|\psi\|_{H^{k+1}}
    \le C_k\bigl(\|\slashed{\partial}_0\psi\|_{H^k}+\|\psi\|_{H^k}\bigr),
    \qquad k\in\mathbb N_0,
\end{equation}
as well as 
\begin{equation}
\|\slashed{\partial}_0\psi\|_{H^k}\le C_k'\|\psi\|_{H^{k+1}}.
\end{equation}
For $k=0,\ldots,N-1$, we apply
\eqref{eq:aps-base-elliptic} to $u_t\psi$, together with $\slashed{\partial}_0(u_t\psi)=u_t^{-1}A(t)\psi$, to obtain
\begin{equation}\label{eq:aps-uniform-elliptic}
\begin{aligned}
    \|\psi\|_{H^{k+1}}
    &\le C\|u_t\psi\|_{H^{k+1}}\\
    &\le C_k\bigl(
        \|u_t^{-1}A(t)\psi\|_{H^k}
        +\|u_t\psi\|_{H^k}
    \bigr)\\
    &\le C_k'\bigl(
        \|A(t)\psi\|_{H^k}+\|\psi\|_{H^k}
    \bigr),
\end{aligned}
\end{equation}
and, conversely,
\begin{equation}\label{eq:aps-uniform-upper}
    \|A(t)\psi\|_{H^k}
    \le C_k''\|\psi\|_{H^{k+1}},
\end{equation}
where both estimates are uniform in $t$.
We now claim that, for $j=1,\ldots,N$,
\begin{equation}\label{eq:aps-integer-domains}
    \dom A(t)^j=H^j,
    \qquad
    \|\psi\|_{H^j}
    \asymp
    \|A(t)^j\psi\|_{ H}+\|\psi\|_{ H},
\end{equation}
uniformly in $t$.
The case $j=1$ was established above.
By  induction and regularity, we have
$\psi\in H^j$ when 
$\psi\in\dom A(t)^j$ and, conversely, 
$\psi\in H^j$ implies
$A(t)\psi\in H^{j-1}$ by
\eqref{eq:aps-uniform-upper}, and hence
$\psi\in\dom A(t)^j$.
The norm estimates then follow by induction from
\eqref{eq:aps-uniform-elliptic} and
\eqref{eq:aps-uniform-upper}, using 
$ \|A(t)^k\psi\|_H
    \le C_j\bigl(\|A(t)^j\psi\|_H+\|\psi\|_H \bigr)$
    for 
    $ 0\le k\le j$.
Interpolating \eqref{eq:aps-integer-domains} gives therefore 
\begin{equation}\label{eq:aps-fractional-domains}
    \dom\langle A(t)\rangle^r=H^r,
    \qquad
    \|\langle A(t)\rangle^r\psi\|_H
    \asymp\|\psi\|_{H^r},
    \qquad 0\le r\le\alpha,
\end{equation}
uniformly in $t$.
Since the same argument applies to 
$\slashed{\partial}_0$, we obtain 
$ H_r:=\dom\langle A_- \rangle^r=H^r$ with equivalent norms, and comparing the two estimates at
$r=\alpha$ proves the  graph-norm condition
of Hypothesis \ref{hyp:mainhyp}. \\
Now, for  $0\le s\le\alpha-1$, Equation
\eqref{eq:aps-conformal-derivative}, Sobolev 
estimates, and \eqref{eq:aps-fractional-domains} give
\begin{equation}\label{eq:aps-derivative-bound}
    \|A'(t)\|_{ B(H_{s+1},H_s)}
    \le C_s\|h_t\|_{C_b^m},
\end{equation} 
which is integrable over 
    $\mathbb{R}$.
Hence, we have 
$ A(t)-A(r)=\int_r^t A'(\tau)\Id\tau$ 
in $ B(H_{s+1},H_s)$, showing absolute continuity of $A$.
The convergence of $f_t$ to $0$ and $f_+$ in $C_b^m$ then implies that 
$A(t)$ converges to $A_-= \slashed{\partial}_0$, respectively 
$A_+ = e^{-f_+/2}\slashed{\partial}_0 e^{-f_+/2}$, as $t \rightarrow \pm \infty$. \\
Equation~\eqref{eq:aps-derivative-bound} implies $A'\in L^2_{\mathrm{loc}}\bigl(
        \mathbb R; B(H_{s+1},H_s)
    \bigr)$ and 
setting $ L:=\operatorname*{ess\,sup}_{t\in\mathbb R}
       \|h_t\|_{C_b^m}<\infty$
       yields, 
for $z>0$ and $\epsilon\ge0$, 
\begin{equation}
    \begin{split}
    \sigma_{s,\epsilon}(A',z)
    &=
    z^{-1+2\epsilon}
    \sup_{x\in\mathbb R}
    \int_x^{x+z^{-1}}
    \|A'(t)\|_{ B(H_{s+1},H_s)}^2\,dt \le C_s^2L^2z^{-2+2\eta}.     
    \end{split}
\end{equation}
For integer $s$, take $\eta=0$ and
for noninteger $s$, take $\eta=\tfrac12$. 
Before passing to the trace-class condition, we will need the following observation.
\begin{lem}\label{lem:conformaldiraclemma}
    Let $s>n$, and let $v$ be a measurable endomorphism of $\Sigma_0$.
For each $j$ such that $v|_{U_j}\in L^2(U_j)$,
\begin{equation}\label{eq:conformal-local-multiplication}
    \|M_{\chi_jv}\|_{S^1(H^s(M,\Sigma_0),H)}
    \leq C_s\|v\|_{L^2(U_j)},
\end{equation}
where $C_s$ is independent of $j$ and $v$.
Hence, if $\|v\|_{\ell^1(L^2;\mathcal U)}<\infty$, then
\begin{equation}\label{eq:conformal-global-multiplication}
    M_v\in S^1\bigl(H^s(M,\Sigma_0),H\bigr),\qquad
    \|M_v\|_{S^1\bigl(H^s(M,\Sigma_0),H\bigr)}\leq C_s\|v\|_{\ell^1(L^2;\mathcal U)}.
\end{equation}
\end{lem}
\begin{proof}
    First consider the torus $\mathbb T^n=(\mathbb R/2\pi\mathbb Z)^n$ and 
    $v\in L^2(\mathbb T^n;\operatorname{End}\mathbb C^q)$.
Let
\begin{equation}
    e_k(y):=(2\pi)^{-n/2}e^{ik\cdot y},\qquad
    u_{k,a}:=\langle k\rangle^{-s}e_k\varepsilon_a,
\end{equation}
where $k\in\mathbb Z^n$ and $(\varepsilon_a)_{a=1}^q$ is the
standard orthonormal basis of $\mathbb C^q$.
Then $(u_{k,a})_{k,a}$ is an orthonormal basis of
$H^s(\mathbb T^n;\mathbb C^q)$, and 
$\|vu_{k,a}\|_{L^2}
    \leq (2\pi)^{-n/2}\langle k\rangle^{-s}\|v\|_{L^2}$ so that the rank-one expansion of $M_v$ in this basis satisfies
\begin{equation}
    \begin{split}
        \|M_v\|_{S^1(H^s(\mathbb T^n),L^2(\mathbb T^n))}
    &\leq\sum_{k\in\mathbb Z^n}\sum_{a=1}^q
                \|vu_{k,a}\|_{L^2}\\
    &\leq C_q\|v\|_{L^2}
                \sum_{k\in\mathbb Z^n}\langle k\rangle^{-s},
    \end{split}
\end{equation}
where the last series is finite since $s>n$.
Note that the operator defined by the rank-one series agrees with
multiplication by $v$ on trigonometric polynomials. 
Since $v\in L^2(\mathbb T^n)$ and
$H^s(\mathbb T^n)\hookrightarrow L^\infty(\mathbb T^n)$,
multiplication by $v$ defines a bounded map  $M_v \: : \: H^s(\mathbb T^n) \rightarrow L^2(\mathbb T^n)$.
Both operators are therefore bounded between these spaces,
and density of the trigonometric polynomials in $H^s(\mathbb T^n)$
implies that they agree on all of $H^s(\mathbb T^n)$. \\
We now factor the map $M_{\chi_j v}$ as 
\begin{equation}
\begin{array}{ccc}
    H^s(M,\Sigma_0)
    & \xrightarrow{\;L_j\;}
    & H^s(\mathbb T^n;\mathbb C^q)
    \\[1ex]
    {\scriptstyle M_{\chi_jv}}\ \downarrow
    &&
    \downarrow\ {\scriptstyle M_{v_j}}
    \\[1ex]
    H
    & \xleftarrow{\;R_j\;}
    & L^2(\mathbb T^n;\mathbb C^q),
\end{array}
\end{equation}
where  $L_j$ and $R_j$ are bounded, and 
$M_{v_j}$ is trace-class when $s>n$.
Let $q=\operatorname{rank}\Sigma_0$. 
By the ideal property, we therefore have 
\begin{equation}
    \begin{split}
        &\|M_{\chi_jv}\|_{
    S^1(H^s(M,\Sigma_0),L^2(M,\Sigma_0))
}\\
&\quad\leq
    \|R_j\|_{
        B(L^2(\mathbb T^n;\mathbb C^q),L^2(M,\Sigma_0))
    }\\
&\qquad{}\cdot
    \|M_{v_j}\|_{
        S^1(H^s(\mathbb T^n;\mathbb C^q),
            L^2(\mathbb T^n;\mathbb C^q))
    }\\
&\qquad{}\cdot
    \|L_j\|_{
        B(H^s(M,\Sigma_0),H^s(\mathbb T^n;\mathbb C^q))
    }\\
&\quad\leq
    C_s\|v_j\|_{
        L^2(\mathbb T^n;\operatorname{End}(\mathbb C^q))
    }\\
&\quad\leq
    C_s'\|v\|_{
        L^2(U_j;\operatorname{End}(\Sigma_0|_{U_j}))
    }.
    \end{split}
\end{equation}
Thus, if $\sum_j\|v\|_{L^2(U_j)}<\infty$, then $\sum_j
    \|M_{\chi_jv}\|_{S^1(H^s(M,\Sigma_0),H)}
    <\infty$. 
    Since on\\
    $C_c^\infty(M,\Sigma_0)$, the sum equals $M_v$ because
the partition is locally finite and $\sum_j\chi_j=1$, we can conclude by density.
\end{proof}

We now continue by first showing a one-sided trace-class estimate. 
For that,  recall that 
$ A'(t)=M_{a_t}\slashed{\partial}_0+M_{b_t}$, where 
\begin{equation}
    \begin{split}
        a_t&=-h_te^{-f_t},\\
    b_t&=\frac12e^{-f_t}
         \bigl(h_tc_0(d_Mf_t)-c_0(d_Mh_t)\bigr),
    \end{split}
\end{equation}
hence 
\begin{equation}\label{eq:conformal-coefficient-bound}
    \begin{aligned}
    \|a_t\|_{L^2(U_j)}+\|b_t\|_{L^2(U_j)}
    \leq C\bigl(
    \|h_t\|_{L^2(U_j)}+\|d_Mh_t\|_{L^2(U_j)}
    \bigr),
    \end{aligned}
\end{equation}
with the constant being independent on 
$j$ and $t$.
Given that the operators 
\begin{equation}
    \begin{split}
         \slashed{\partial}_0 \langle A_- \rangle^{-\alpha}&:H\longrightarrow H^{\alpha-1}(M,\Sigma_0),\\
    \langle A_- \rangle^{-\alpha}&:H\longrightarrow H^\alpha(M,\Sigma_0),
    \end{split}
\end{equation}
are bounded and  $\alpha-1>n$, we can apply 
Lemma \ref{lem:conformaldiraclemma}
to both terms of 
\begin{equation}
S_{t,j}:=M_{\chi_ja_t}\slashed{\partial}_0 \langle A_- \rangle^{-\alpha}+M_{\chi_jb_t} \langle A_- \rangle^{-\alpha}
            =M_{\chi_j}A'(t) \langle A_- \rangle^{-\alpha},
\end{equation}
which together with \eqref{eq:conformal-coefficient-bound} yields 
\begin{equation}
    \|S_{t,j}\|_{S^1(H)}
    \leq C\bigl(
        \|h_t\|_{L^2(U_j)}+\|d_Mh_t\|_{L^2(U_j)}
    \bigr).
\end{equation}
Since, for almost every $t$, the right-hand side is summable over $j$, $\sum_jS_{t,j}$ converges absolutely in $S^1(H)$ to 
$A'(t) \langle A_- \rangle^{- \alpha}$.
Hence
\begin{equation}\label{eq:aps-one-sided-trace}
    A'(t)\langle A_- \rangle^{-\alpha}\in S^1( H),
    \qquad
    \|A'(t)\langle A_- \rangle^{-\alpha}\|_{ S^1(H)}
    \le C\mathcal L_{\mathcal U}(h_t).
\end{equation}
Let us consider 
$ E_R:=\mathbf 1_{[1,R]}(\langle A_- \rangle)$ for $ R>1$.
The operator
\begin{equation}
   T_R := E_R A'(t) E_R = E_R A'(t) \langle A_- \rangle^{-\alpha} \cdot \langle A_- \rangle^{\alpha} E_R,  
\end{equation}
is bounded, self-adjoint and trace-class.

Complex interpolation (cf. \cite{GLST}) then gives
\begin{equation}
    \|\langle A_- \rangle^{-1/2}A'(t)\langle A_- \rangle^{1/2-\alpha}\|_{ S^1} \le \|A'(t)\langle A_- \rangle^{-\alpha}\|_{ S^1}
    {\le}  C\mathcal L_{\mathcal U}(h_t).
\end{equation}
Finally, 
\begin{equation}
    \begin{split}
    \tau_\alpha(A')
    &=
    \int_{\mathbb R}
    \|\langle A_- \rangle^{-1/2}A'(t)\langle A_- \rangle^{1/2-\alpha}\|_{ S^1}\,dt\\
    &\le
    C\int_{\mathbb R} \mathcal{L}_{\mathcal U}(h_t)\Id t
    <\infty,    
    \end{split}
\end{equation}
which lets us conclude.
\begin{rem}
    The condition $\int_{\mathbb R}\mathcal L_{\mathcal U}(h_t)\,dt<\infty$
follows from any of the following assumptions, while retaining the other hypotheses of the example.
\begin{enumerate}
    \item If $\operatorname{supp}h_t\subseteq K$ for a fixed compact set,
    then $\mathcal L_{\mathcal U}(h_t)
        \leq C_K\|h_t\|_{C_b^1(M)}$ since 
        $h\in L^1(\mathbb R;C_b^m(M))$.
        \item Suppose that $\operatorname{supp}h_t$ meets at most $\nu(t)$
    balls of the fixed covering $\mathcal{U}$, where 
    $\nu$ is a measurable function, and that
    $\int_{\mathbb R}\nu(t)\|h_t\|_{C_b^1(M)}\,dt<\infty$.
    Then again $\mathcal L_{\mathcal U}(h_t)
      \leq C\nu(t)\|h_t\|_{C_b^1(M)}$ so that it suffices to assume that $\nu$
      is uniformly bounded.
      \item If $M = \mathbb{R}^n$, then, for any fixed  $q>n/2$, we may assume 
      that 
      \begin{equation}
          \int_{\mathbb R}\left(
            \|\langle y\rangle^q h_t\|_{L^2(\mathbb R^n)}
            +\|\langle y\rangle^q \Id_M h_t\|_{L^2(\mathbb R^n)}
        \right)\Id t<\infty.
      \end{equation}
To verify the desired condition, let us consider the unit cubes
$Q_k:=k+[0,1)^n$, $k\in\mathbb Z^n$.
Since $\langle y\rangle\asymp\langle k\rangle$
uniformly for $y\in Q_k$, Cauchy--Schwarz gives
\begin{equation}
    \begin{split}
        \sum_{k\in\mathbb Z^n}\|v\|_{L^2(Q_k)}
        &\leq
        C_q\sum_{k\in\mathbb Z^n}
        \langle k\rangle^{-q}
        \|\langle y\rangle^qv\|_{L^2(Q_k)}\\
        &\leq
        C_q
        \left(
            \sum_{k\in\mathbb Z^n}
            \langle k\rangle^{-2q}
        \right)^{1/2}
        \|\langle y\rangle^qv\|_{L^2(\mathbb R^n)},
    \end{split}
\end{equation}
where the series is finite because $2q>n$.
Since the sums over the unit cubes and the fixed-radius, bounded-overlap balls of the covering are comparable, we also obtain $\sum_j\|v\|_{L^2(U_j)}
    \leq C\sum_{k\in\mathbb Z^n}\|v\|_{L^2(Q_k)}.$ Applying this to
    $h_t$ and $\Id_Mh_t$ yields the conclusion.

      \item For an integer $k>1+n/2$, assume that
      \begin{equation}
          \int_{\mathbb R}\|h_t\|_{W^{k,1}(M)}\,dt<\infty,
        \qquad
        \|v\|_{W^{k,1}(M)}
        :=\sum_{\ell=0}^k\|\nabla^\ell v\|_{L^1(M)}.
      \end{equation}
      Choose now enlarged balls $\widetilde U_j\supset U_j$ with uniformly bounded
overlap and smooth cutoffs
$\eta_j\in C_c^\infty(\widetilde U_j)$ satisfying
$\eta_j=1$ on $U_j$, with uniformly bounded derivatives.
Local Sobolev estimates then give 
\begin{equation}\label{eq:local-Wk1-H1}
     \|v\|_{L^2(U_j)}
    +
    \|\Id_Mv\|_{L^2(U_j)}
    \leq
    C\sum_{\ell=0}^k
    \|\nabla^\ell v\|_{L^1(\widetilde U_j)},
\end{equation}
where $C$ is independent on $j$.
Note that this estimate follows by writing $\eta_jv$ in normal coordinates on
$\widetilde U_j$ and extending the resulting function
by zero to a fixed cube containing the ball, as to obtain a function on the torus.
For such a function on the torus, integrating by parts in the Fourier coefficients will yield a convergent series due to $k>1+n/2$.
Summing \eqref{eq:local-Wk1-H1} over $j$ and using
the bounded overlap of the enlarged balls $\widetilde U_j$ gives 
\begin{equation}
    \begin{split}
         \mathcal L_{\mathcal U}(v)
        &\leq
        C\sum_{\ell=0}^k
        \sum_j
        \|\nabla^\ell v\|_{L^1(\widetilde U_j)}\\
        &\leq
        C'\sum_{\ell=0}^k
        \|\nabla^\ell v\|_{L^1(M)}
        =
        C'\|v\|_{W^{k,1}(M)},
    \end{split}
\end{equation}
so that integrating over $t$ lets us conclude.

\end{enumerate}

Let us remark that on $\IR^n$, 
the $\ell^1(L^2)$-condition 
is the Birman--Solomyak type spatial summability discussed after
Example~3.15 of \cite{GLMST}.

\end{rem}

\end{ex}

\begin{ex}[Dirac operators under general metric variations]\label{ex:deformeddirac}
\addcontentsline{toc}{subsection}
        {Example~\theex: Dirac operators under general metric variations}
   Let $(M,g_0)$ be a complete Riemannian spin manifold without
boundary, of dimension $n\geq 1$, and assume that $(M,g_0)$
has bounded geometry.
As in the Example \ref{ex:conformaledirac}, set 
 $\Sigma_0 := \Sigma_{g_0} M$, $H := L^2(M, \Sigma_0; \Id \operatorname{vol}_{g_0})$ and 
    $A_- := \slashed{\partial}_0$.
Fix 
\begin{equation}
     \alpha>n+1,
    \qquad
    m:=\lceil\alpha\rceil+3,
\end{equation}
and let $g_t$, $t\in\mathbb R$, be a family of smooth
Riemannian metrics of $M$.
Consider now a positive endomorphism
$G(t)$ of $TM$, which is self-adjoint with respect to $g_0$
and defined via 
\begin{equation}
    g_t(X,Y)=g_0(G(t)X,Y).
\end{equation}
Furthermore, we retain the notations 
from Example \ref{ex:conformaledirac} 
concerning $\h^s$, the covering 
$\mathcal{U}$ and the 
$\ell^1(L^2;\mathcal U)$-norms, which, in this case, are given by 
\begin{equation}
    \begin{split}
    \|G'(t)\|_{\ell^1(L^2;\mathcal U)}
    &:=
    \sum_{j\in J}
    \left(
        \int_{U_j}
        \|G'(t,p)\|_{\operatorname{End}(T_pM,g_0)}^2
        \Id\operatorname{vol}_{g_0}(p)
    \right)^{1/2},\\    \|\nabla^0G'(t)\|_{\ell^1(L^2;\mathcal U)}
    &:=
    \sum_{j\in J}
    \left(
        \int_{U_j}
        |\nabla^0G'(t,p)|_{g_0}^2
        \Id\operatorname{vol}_{g_0}(p)
    \right)^{1/2},
    \end{split}
\end{equation} 
where $\nabla^0$ is the connection 
induced by the Levi-Civita connection 
of $g_0$ on $\operatorname{End}(TM)$.
Assume that 
\begin{itemize}
    \item There exists a constant $c>0$ such that $ G(t,p)\geq cI$
    for all $(t,p)\in\mathbb R\times M$,
    \item We have $G\in C^1\bigl(
            \IR;
            C_b^m(M;\operatorname{End}(TM))
        \bigr)$  and 
        \begin{equation}
            G'\in L^1(\IR;C_b^m)
             \cap L^\infty(\IR;C_b^m),
        \qquad
        \lim_{t\to-\infty}G(t)=I
        \quad\text{in }C_b^m,
        \end{equation}
\item \begin{equation}
    \int_{\IR}
        \left(
            \|G'(t)\|_{\ell^1(L^2;\mathcal U)}
            +
            \|\nabla^0G'(t)\|_{\ell^1(L^2;\mathcal U)}
        \right)\Id t
        <\infty.
\end{equation}
    
\end{itemize}
Let $\mathcal I_t:\Sigma_0\longrightarrow\Sigma_{g_t}$ be the 
fibrewise unitary identification constructed in
\cite[Section~II, p.~588]{BourguignonGauduchon1992},
induced by the isometry $G(t)^{-1/2}:(TM,g_0)\to(TM,g_t)$.
Writing 
\begin{equation}
    \rho_t
    :=
    \frac{\Id\operatorname{vol}_{g_t}}
         {\Id\operatorname{vol}_{g_0}}
    =(\det G(t))^{1/2},
\end{equation}
the map $\beta_t:=\rho_t^{1/2}\mathcal I_t^{-1}$ 
is unitary from $L^2(M,\Sigma_{g_t})$ onto $H$ 
and allows us to set 
\begin{equation}
     A(t)
    :=
    \beta_t
    \widetilde{\slashed{\partial}}_{g_t}
    \beta_t^{-1},
\end{equation}
where $\widetilde{\slashed{\partial}}_{g_t}$ denotes
the self-adjoint Dirac operator 
with respect to $g_t$.
By the formula of \cite[Th\'eor\`eme~20]{BourguignonGauduchon1992}, including 
the conjugation by the $\rho_t^{1/2}$-factor, the operator 
$A(t)$ has the expression 
\begin{equation}\label{eq:Ametricvariationdirac}
    A(t)
    =
    \sum_{j=1}^n
        S_j(t,\cdot)\nabla^0_{e_j}
    +V(t,\cdot).
\end{equation}
Here, $(e_j)_{j=1}^n$ is a local orthonormal 
frame with respect to $g_0$, 
\begin{equation}
    S_j(t,p)
    :=
    c_0\bigl(G(t,p)^{-1/2}e_j(p)\bigr),
\end{equation}
where $c_0$ denotes Clifford multiplication with respect to $g_0$.
The zeroth-order term $V$  
is a globally
defined endomorphism of $\Sigma_0$ 
and depends smoothly
on $G(t)$ and $\nabla^0G(t)$, which follows
again from the formula of 
\cite[Th\'eor\`eme~20]{BourguignonGauduchon1992}.
    Then $A$ satisfies 
    Hypothesis \ref{hyp:mainhyp}. \\
    Let us now sketch the proof, indicating the main modifications
    to the proof in Example \ref{ex:conformaledirac}.
First, the Fundamental Theorem of Calculus gives a uniform $C_b^m$ bound on $G$, which, together with 
uniform positivity, also gives
uniform $C_b^m$ bounds on $G^{-1}$ and $G^{-1/2}$. 
In particular, for some $c>0$ and $C<\infty$, 
$c\,g_0\leq g_t\leq C\,g_0$ for all
$t$, so that every $g_t$ is complete.
Note that 
the principal symbol of 
\ref{eq:Ametricvariationdirac} satisfies
\begin{equation}
    \|\sigma_{A(t)}(p,\xi)u\|^2
    =
    |\xi|_{g_t}^2\|u\|^2
    \asymp
    |\xi|_{g_0}^2\|u\|^2,
\end{equation}
    uniformly in $t$ and $p$
so that completeness, uniform elliptic
regularity, and the interpolation argument used in Example \ref{ex:conformaledirac} show that $A(t)$
is self-adjoint on $\h$ and 
\begin{equation}
    \dom \langle A(t)\rangle^r = \h^r, \quad  \|\langle A(t)\rangle^r u\|_H
    \asymp\|u\|_{\mathcal H^r},
    \qquad 0\leq r\leq\alpha,
\end{equation}
where the constants are independent on $t$. \\
The smooth dependence of \ref{eq:Ametricvariationdirac} on
$G$ and $\nabla^0G$ in the formula 
of \cite[Th\'eor\`eme~20]{BourguignonGauduchon1992}, together with the uniform bounds on
$G$ and $G^{-1}$, the chain rule, Sobolev multiplication
estimates and the equivalence 
$\h^r = H^r(M, \Sigma_0)$
yields
\begin{equation}
    \|A'(t)\|_{B(\h^{s+1},\h^s)}
    \leq C_s\|G'(t)\|_{C_b^m},
    \qquad 0\leq s\leq\alpha-1,
\end{equation}
so that absolute continuity, the limits $A(t) \xrightarrow{t \rightarrow \pm \infty} A_\pm$, 
local $L^2$-integrability, and 
the required
$\sigma_{s,\eta}$-estimates follow exactly as in Example \ref{ex:conformaledirac}. \\
It remains to discuss the trace-class estimate. 
Let us denote  by $S(t)$ the global 
bundle homomorphism 
\begin{equation}
    S(t) \: : \: T^*M\otimes\Sigma_0\longrightarrow\Sigma_0, \quad S(t)(\xi\otimes u)
    =
    c_0\bigl(G(t)^{-1/2}\xi^{\sharp_{g_0}}\bigr)u, 
\end{equation}
    which admits $S_j(t)$ as its local 
    components and 
    \begin{equation}\label{eq:globalAdermetricvariation}
A'(t)=M_{S'(t)}\nabla^0+M_{V'(t)}.
    \end{equation}
    Differentiating the formula 
    of \cite[Th\'eor\`eme~20]{BourguignonGauduchon1992} and using the
uniform bounds on $G$, $G^{-1}$ and $\nabla^0G$ gives
the pointwise estimates,
\begin{equation}
    \begin{split}
        | S'(t)|
    &\leq C|G'(t)|,\\
    |V'(t)|
    &\leq C\bigl(
        |G'(t)|+|\nabla^0G'(t)|
    \bigr).
    \end{split}
\end{equation}
Using \eqref{eq:globalAdermetricvariation} 
and Lemma \ref{lem:conformaldiraclemma}, we obtain
\begin{equation}
     \|A'(t)\langle A_-\rangle^{-\alpha}\|_{S^1(H)}
    \leq C_\alpha\left(
        \|G'(t)\|_{\ell^1(L^2;\mathcal U)}
        +
        \|\nabla^0G'(t)\|_{\ell^1(L^2;\mathcal U)}
    \right),
\end{equation}
where we used that $\nabla^0\langle A_-\rangle^{-\alpha}$ maps $H$
boundedly into
$H^{\alpha-1}(M,T^*M\otimes\Sigma_0)$, and
$\alpha-1>n$.
Since $A'(x)$ is symmetric on  $\h$, 
taking adjoints and applying the same interpolation argument as in 
Example \ref{ex:conformaledirac}, 
gives $\tau_\alpha(A')<\infty$.

\end{ex}

Families of Dirac operators with unitarily equivalent endpoints arise 
naturally in noncommutative geometry, where the pairing between odd 
$K$-theory and odd $K$-homology can be computed in terms of the spectral 
flow between a Dirac operator and its unitary conjugate, 
see for instance Connes 
\cite{Connes1994} or 
van den Dungen \cite{VanDenDungen2025}.

\begin{ex}[Dirac operators with unitarily equivalent endpoints]
\addcontentsline{toc}{subsection}
        {Example~\theex: Dirac operators with unitarily equivalent endpoints}
Let $(M,g)$ be a complete Riemannian spin manifold without
boundary, of dimension $n\geq 1$, and assume that $M$ has
bounded geometry. 
Denote by $\Sigma\to M$ the spinor bundle of $M$, fix $q\in\mathbb N$ and 
let $E:=\Sigma\otimes\mathbb C^q$, 
$H:=L^2(M, E)$.
Moreover, let $\slashed \partial_0:=\slashed \partial\otimes I_q$
    be the self-adjoint  Dirac operator with domain
$H^1(M, E)$.
Write $ \mathcal H^s:=\dom(\langle \slashed \partial_0 \rangle^s)$,
$ \|u\|_{\mathcal H^s}:=\|\langle \slashed \partial_0 \rangle^su\|_H$.
Again, note that for $s\geq0$, we have, by bounded geometry of $M$, that 
$\mathcal H^s=H^s(M, E)$. \\
Fix a uniformly locally finite cover $\mathcal U=(U_j)_{j\in J}$ of $M$ by geodesic balls of a fixed,
sufficiently small radius and a subordinate
smooth partition of unity having uniformly bounded
derivatives.
For a measurable endomorphism
$v\colon M\to\operatorname{End}( E)$, define
\begin{equation}
    \|v\|_{\ell^1(L^2;\mathcal U)}
    :=
    \sum_{j\in J}
    \left(
        \int_{U_j}
        \|v(p)\|_{\operatorname{End}( E_p)}^2
        \,d\operatorname{vol}_g(p)
    \right)^{1/2},
\end{equation}
where  the pointwise norm is the operator norm induced by the
Hermitian metric on $E$. 
Fix now $\alpha >n$, set 
$m:=\lceil\alpha\rceil+2$ and
suppose that the following conditions hold.
\begin{itemize}
    \item The map $U\in C^1\bigl(\mathbb R;
    C_b^m(M;M_q(\mathbb C))\bigr)$ is pointwise unitary and\\ 
    $\sup_{t\in\mathbb R}
        \|U(t)\|_{C_b^m}<\infty$.
        \item There exists a pointwise unitary
    $U_+\in C_b^m(M;M_q(\mathbb C))$ such that 
    \begin{equation}
        U(t)\longrightarrow U_+
        \quad\text{in }C_b^m(M;M_q(\mathbb C))
        \quad\text{as }t\to+\infty.
    \end{equation}
    \item Define the endomorphisms $v(t):=U(t)^*[\slashed\partial_0,U(t)]$ 
    and 
    \begin{equation}
        \begin{split}
             w(t)
            &:=
            \frac{d}{dt}\bigl(\theta(t)v(t)\bigr)\\
            &=
            \theta'(t)U(t)^*[\slashed\partial_0,U(t)]\\
            &\quad
            +\theta(t)\dot U(t)^*
                [\slashed\partial_0,U(t)]\\
            &\quad
            +\theta(t)U(t)^*
                [\slashed\partial_0,\dot U(t)].
        \end{split}
    \end{equation}
 Assume that 
 \begin{equation}
     w\in
        L^1\bigl(\mathbb R;
            C_b^{m-1}(M;\operatorname{End}(E))\bigr)
        \cap
        L^\infty\bigl(\mathbb R;
            C_b^{m-1}(M;\operatorname{End}(E))\bigr),
 \end{equation}
 and 
 \begin{equation}\label{eq:unitary-time-spatial}
        \int_{\mathbb R}
        \|w(t)\|_{\ell^1(L^2;\mathcal U)}\,dt
        <\infty.
    \end{equation}
    \item  The function $\theta\in C^1(\mathbb R)$
    is such that
    \begin{equation}
        \lim_{t\to-\infty}\theta(t)=0,
        \qquad
        \lim_{t\to+\infty}\theta(t)=1,
        \qquad
        \theta'\in L^1(\mathbb R)\cap L^\infty(\mathbb R).
    \end{equation}
\end{itemize}
Setting $b(t):=\theta(t)v(t)$, we define 
\begin{equation}
    A(t):=\slashed\partial_0+M_{b(t)},
    \qquad
    \dom(A(t)):=\h
\end{equation}
We will now show that $A(t)$ satisfies 
Hypothesis \ref{hyp:mainhyp}  with 
\begin{equation}
     A_-=\slashed\partial_0,
    \qquad
    A_+=U_+^*\slashed\partial_0U_+,
    \qquad
    A'(t)=M_{w(t)}.
\end{equation}
First of all, observe that, since $U(t)$
commutes with Clifford multiplication, the Leibniz rule yields 
\begin{equation}
     v(t)
    =
    \sum_{\ell=1}^n
    c(e^\ell)\otimes
    \bigl(U(t)^*\nabla_{e_\ell}U(t)\bigr),
\end{equation}
where $(e_1,\ldots,e_n)$ is a local orthonormal frame
of $TM$, with dual coframe $(e^1,\ldots,e^n)$. Hence, 
$v(t)$ is an endomorphism of order zero.
The assumptions on $U$ and $\theta$ imply
\begin{equation}
    b\in C^1\bigl(
        \mathbb R;C_b^{m-1}(M;\operatorname{End}(E))
    \bigr),
    \qquad
    \sup_{t\in\mathbb R}\|b(t)\|_{C_b^{m-1}}<\infty,
\end{equation}
and $\dot b=w$. 
Since multiplication by $U(t)$ and $U(t)^*$ preserves $H^1(M,E)$, we
have $M_{v(t)}=U(t)^*\slashed\partial_0U(t)-\slashed\partial_0$ so that 
$M_{v(t)}$ is bounded and self-adjoint.
Therefore, $A(t)=\slashed \partial_0+M_{b(t)}$ is self-adjoint on $\h$. 
Differentiating $b(t)^*=b(t)$ also gives $w(t)^*=w(t)$.
Now, for every $s\in[0,\alpha-1]$,
Sobolev estimates give
\begin{equation}
    \|M_{w(t)}\|_{B(\mathcal H^{s+1},\mathcal H^s)}
    \leq C_s\|w(t)\|_{C_b^{m-1}},
\end{equation}
which, together with $b(t)-b(r)=\int_r^t w(s)\Id s$ and the assumed $L^1$-integrability of $w$ in $C_b^{m-1}$, 
proves the required absolute continuity 
and $ A'(t)=M_{w(t)}$. \\
Repeating the argument concerning the graph-norm estimates from Example \ref{ex:conformaledirac}, yields 
\begin{equation}
    \dom\langle A(t)\rangle^\alpha
    =\mathcal H^\alpha,
    \qquad
    \|\langle A(t)\rangle^\alpha u\|_H
    \asymp\|u\|_{\mathcal H^\alpha},
\end{equation}
uniformly in $t$. 
Likewise, the argument from the previous example also gives 
\begin{equation}
    \sigma_{s,\epsilon}(A',z)
    \leq
    C_s\|w\|_{L^\infty(\mathbb R;C_b^{m-1})}^2
    z^{-2+2\epsilon},
\end{equation}
which proves the required limits, with $\epsilon=0$
for integer $s$ and $\epsilon=\frac12$ otherwise. \\
Finally, Lemma \ref{lem:conformaldiraclemma} yields
\begin{equation}
    \|M_{w(t)}\langle A(t)\rangle^{-\alpha}\|_{S^1(H)}
    \leq
    C_\alpha\|w(t)\|_{\ell^1(L^2;\mathcal U)},
\end{equation}
for almost every $t$, where $\alpha>n$ suffices because $M_{w(t)}$ is of
order zero.
Since $M_{w(t)}$ is self-adjoint, the same interpolation argument as in Example \ref{ex:conformaledirac} gives 
\begin{equation}
    \|\langle A(t)\rangle^{-1/2}M_{w(t)}\langle A(t)\rangle^{1/2-\alpha}\|_{S^1(H)}
    \leq
    C_\alpha\|w(t)\|_{\ell^1(L^2;\mathcal U)},
\end{equation}
and then also
\begin{equation}
    \tau_\alpha(A')
    \leq
    C_\alpha\int_{\mathbb R}
    \|w(t)\|_{\ell^1(L^2;\mathcal U)}\,dt
    <\infty,
\end{equation}
which lets us conclude.

\end{ex}

\begin{ex}[Maxwell's equations on $\IR^3$]
\addcontentsline{toc}{subsection}
        {Example~\theex: Maxwell's equations on $\IR^3$}
Let 
\begin{equation}
    \mathcal K:=L^2(\mathbb R^3;\mathbb C^6),
    \qquad
    \mathcal H:=
    \left\{
        (e,h)\in\mathcal K:
        \operatorname{div}e=\operatorname{div}h=0
    \right\},
\end{equation}
 denote by 
$P_T$ the orthogonal Helmholtz-Leray
projection on divergence-free vector fields and set $P:=\operatorname{diag}(P_{\mathrm T},P_{\mathrm T})$, so that 
$P$  is the orthogonal projection from $\mathcal K$
onto $\mathcal H$.
Observe that its Fourier symbol is 
\begin{equation}
     P(\xi)
    =
    \begin{pmatrix}
        p(\xi)&0\\
        0&p(\xi)
    \end{pmatrix},
    \qquad
    p(\xi):=I_3-\frac{\xi\otimes\xi}{|\xi|^2},
    \qquad \xi\neq0,
\end{equation}
and that $P$ is bounded on $H^s(\mathbb R^3;\mathbb C^6)$
for every $s\in\mathbb R$. 
Fix now $c_0 >0$ and define 
\begin{equation}
    \mathcal M
    :=
    c_0
    \begin{pmatrix}
        0&i\,\operatorname{curl}\\
        -i\,\operatorname{curl}&0
    \end{pmatrix},
    \qquad
    \dom(\mathcal M)
    :=
    H^1(\mathbb R^3;\mathbb C^6)\cap\mathcal H,
\end{equation}
with Fourier symbol equal to
\begin{equation}
     \mathcal M(\xi)
    =
    c_0
    \begin{pmatrix}
        0&-\xi\times\\
        \xi\times&0
    \end{pmatrix}.
\end{equation}
Then, on the subspace $ \mathcal H_\xi
    :=
    \{(e,h)\in\mathbb C^6:
          \xi\cdot e=\xi\cdot h=0\},$
  this matrix is Hermitian and         
$\mathcal M(\xi)^2
    =
    c_0^2|\xi|^2I_{\mathcal H_\xi},$ 
    so that $\mathcal M$ is self-adjoint on $\dom(\mathcal M)$.
Writing $\mathcal H^s:=\dom(\langle\mathcal M\rangle^s)$, 
$\|u\|_{\mathcal H^s}:=\|\langle\mathcal M\rangle^su\|_{\mathcal H}$, we obtain, for every $s\geq0$, that
\begin{equation}
    \mathcal H^s
    =
    H^s(\mathbb R^3;\mathbb C^6)\cap\mathcal H,
\end{equation}
with equivalent norms, $\|u\|_{\mathcal H^s}^2
    =
    \int_{\mathbb R^3}
    (1+c_0^2|\xi|^2)^s|\widehat u(\xi)|^2\,d\xi.$
As before, fix now  a uniformly locally finite covering
$\mathcal U=(U_j)_{j\in J}$ of $\mathbb R^3$
by balls of a fixed radius and  uniformly bounded
overlap, and choose a subordinate smooth partition
of unity $(\chi_j)_{j\in J}$ with uniformly bounded
derivatives.
For a measurable matrix-valued function $f$, set 
\begin{equation}
    \|f\|_{\ell^1(L^2;\mathcal U)}
    :=
    \sum_{j\in J}
    \left(
        \int_{U_j}
        \|f(x)\|_{B(\mathbb C^6)}^2\,dx
    \right)^{1/2}.
\end{equation}
Let $\alpha>3$ and fix $m:=\lceil\alpha\rceil+2$.
Suppose that 
\begin{equation}
     v\in C^1\bigl(
        \mathbb R;C_b^m(\mathbb R^3;M_6(\mathbb C))
    \bigr),
\end{equation}
satisfies the following assumptions.
\begin{itemize}
    \item For all $(t,x)\in\mathbb R\times\mathbb R^3$, $v(t,x)^*=v(t,x).$
    \item $\lim_{t\to-\infty}
        \|v(t)\|_{C_b^m}=0.$
        \item  Writing $\dot v:=\partial_tv$, we have
 \begin{equation}
     \dot v
        \in
        L^1\bigl(\mathbb R;C_b^m(\mathbb R^3;M_6(\mathbb C))\bigr)
        \cap
        L^\infty\bigl(\mathbb R;C_b^m(\mathbb R^3;M_6(\mathbb C))\bigr).
 \end{equation}   
 \item $ \int_{\mathbb R}
        \|\dot v(t)\|_{\ell^1(L^2;\mathcal U)}\Id t
        <\infty$.
\end{itemize}
Defining the bounded operators $V(t):=
    P M_{v(t)}P\big|_{\mathcal H}$ and 
\begin{equation}
    A(t):=\mathcal M+V(t),
    \qquad
    \dom(A(t)):=\h.
\end{equation}
We  can then show, similarly to the arguments employed in Example \ref{ex:conformaledirac}, that $A$          satisfies 
Hypothesis \ref{hyp:mainhyp} with 
$ A_-=\mathcal M$, $A_+=\mathcal M+
        P M_{v_+}P\big|_{\mathcal H}$, 
        $ v_+:=\int_{\mathbb R}\dot v(t)\Id t$
        and 
$A'(t)=P M_{\dot v(t)}P\big|_{\mathcal H}$.

\end{ex}

\section*{Acknowledgements}

We thank Matthias Lesch for  discussions  related 
to this work, Koen van den Dungen 
for pointing us towards the 
example of Dirac operators with unitarily equivalent endpoints, 
and Juan José López Velázquez for suggesting  symmetric hyperbolic  
systems as an example. \\
J. Kevo acknowledges the financial support of the
Bonn International Graduate School for Mathematics (BIGS Mathematics) as part of  the Hausdorff Center for Mathematics (HCM),
funded by the Deutsche Forschungsgemeinschaft (DFG, German Research Foundation) under
Germany's Excellence Strategy - GZ 2047/1, Projekt-ID 390685813.

\subsection*{AI disclosure}

Besides using the freely available version of ChatGPT (developed by OpenAI) to assist with the literature search, as well as 
 minor stylistic improvements regarding the LaTeX typesetting, no AI was used in the writing of the paper. 
We have written and verified the manuscript, and take full responsibility for its content.

    \bibliographystyle{amsplain}
\bibliography{References}

\bigskip
\noindent
Oliver F\"{u}rst\\
\href{ofuerst@math.uni-bonn.de}{\Letter ~ofuerst@math.uni-bonn.de}
\\
\noindent
Mathematisches Institut\\
Universit\"{a}t Bonn\\
Endenicher Allee 60\\
53115 Bonn\\
Germany

\bigskip
\noindent
Jilly Kevo\\
\href{jkevo@uni-bonn.de}{\Letter ~jkevo@uni-bonn.de}
\\
\noindent
Institute for Applied Mathematics
 \\
Universit\"{a}t Bonn\\
Endenicher Allee 60\\
53115 Bonn\\
Germany
\end{document}